\pdfoutput=1
\documentclass[11pt]{article}
\usepackage[T1]{fontenc}
\usepackage[english]{babel}

\usepackage{amsmath,amssymb,amsthm,mathtools}
\usepackage{array,bm,dsfont,mathrsfs,scalerel,stmaryrd,tikz-cd}
\SetSymbolFont{stmry}{bold}{U}{stmry}{m}{n}
\usepackage[shortlabels]{enumitem}
\usepackage{indentfirst,tocloft,titlesec}
\usepackage[margin=1in]{geometry}
\usepackage{csquotes,xurl}
\usepackage[
backend=bibtex,
style=numeric-comp,
sorting=nyt,
giveninits=true,
maxbibnames=99,
doi=true,
url=true,
eprint=true,
isbn=false
]{biblatex}

\AtEveryBibitem{\clearfield{urlyear}}
\AtEveryBibitem{\iffieldundef{doi}{}{\clearfield{url}}}
\AtEveryBibitem{\iffieldundef{journaltitle}{}{\clearfield{eprint}}}
\DeclareFieldFormat{doi}{\url{https://doi.org/#1}}
\DeclareNameAlias{default}{family-given}
\DeclareNameAlias{sortname}{family-given}
\DeclareFieldFormat[article,incollection,inproceedings]{title}{#1\isdot}
\DeclareDelimFormat[bib]{nametitledelim}{\addcolon\space}
\renewbibmacro{in:}{\ifentrytype{article}{}{\printtext{\bibstring{in}\intitlepunct}}}
\AtEveryBibitem{\clearlist{language}\clearfield{isbn}\clearfield{issn}
  \clearfield{month}\clearfield{day}}

\usepackage{hyperref}
\hypersetup{hidelinks,pdfstartview=XYZ,hypertexnames=false,
  pdftitle={Theta classes on modular curves and Euler systems II: A rank-zero p-adic Gross-Zagier formula and applications},
  pdfauthor={Ashay Burungale and Marco Sangiovanni Vincentelli}}
\newcommand{\periodafter}[1]{#1.}

\titleformat{\section}[block]
  {\normalfont\Large\bfseries\filcenter}{\thesection}{.5em}{}
\titleformat{\subsection}[runin]
  {\normalfont\large\bfseries}{\thesubsection}{.5em}{\periodafter}
   \titleformat{\subsubsection}[runin]
  {\normalfont\normalsize\bfseries}{\thesubsubsection}{.5em}{\periodafter}

  \renewcommand{\thesubsubsection}{(\thesection.\arabic{subsection}.\arabic{subsubsection})}
\renewcommand{\thesubsection}{(\thesection.\arabic{subsection})}

\numberwithin{equation}{subsubsection}
\renewcommand{\theequation}{\ifnum\value{section}=0 \arabic{equation}\else\thesection.\arabic{subsection}.\arabic{subsubsection}.\alph{equation}\fi}

\newtheoremstyle{introthmstyle}
  {8pt}
  {8pt}
  {\itshape}
  {}
  {\bfseries}
  {.}
  {.5em}
  {\thmname{#1}\thmnumber{ #2}\thmnote{ \textnormal{(#3)}}}

\theoremstyle{introthmstyle}
\newtheorem{introthm}{Theorem}

\newtheorem{recalledthm}{Theorem}

{\swapnumbers
\theoremstyle{plain}
\newtheorem{theo}[subsubsection]{Theorem}
\newtheorem{prop}[subsubsection]{Proposition}
\newtheorem{coro}[subsubsection]{Corollary}
\newtheorem{lemm}[subsubsection]{Lemma}
\newtheorem{defi}[subsubsection]{Definition}
\newtheorem{nota}[subsubsection]{Notation}
}
{\swapnumbers
\theoremstyle{definition}
\newtheorem{rema}[subsubsection]{Remark}
}
\newcommand{\Z}{\mathbb{Z}}
\newcommand{\Q}{\mathbb{Q}}
\newcommand{\C}{\mathbb{C}}
\newcommand{\Cp}{{\mathbb{C}_p}}
\newcommand{\Fbb}{\mathbb{F}}
\newcommand{\N}{\mathbb{N}}
\newcommand{\Qp}{\mathbb{Q}_p}
\newcommand{\Zp}{\Z_p}
\newcommand{\Qpbar}{\overline{\mathbb{Q}_p}}
\newcommand{\SL}{\mathbf{SL}}

\newcommand{\GL}{\mathbf{GL}}
\newcommand{\Aut}{\mathrm{Aut}}
\newcommand{\Gm}{\mathbf{G}_{\mathrm{m}}}
\newcommand{\Dcris}{\mathbf{D}_{\mathrm{cris}}}
\newcommand{\DdR}{\mathbf{D}_{\mathrm{dR}}}
\newcommand{\Dst}{\mathbf{D}_{\mathrm{st}}}
\newcommand{\BdR}{\mathbf{B}_{\dR}}
\newcommand{\Bcris}{\mathbf{B}_{\mathrm{cris}}}

\newcommand{\Hom}{\mathrm{Hom}}
\newcommand{\End}{\mathrm{End}}
\newcommand{\Tr}{\mathrm{Tr}}
\newcommand{\Fil}{\mathrm{Fil}}
\newcommand{\st}{\mathrm{st}}

\newcommand{\crit}{\mathrm{crit}}
\newcommand{\Frob}{\mathrm{Frob}}
\newcommand{\Gal}{\mathrm{Gal}}
\newcommand{\Cores}{\mathrm{Cores}}
\newcommand{\ur}{\mathrm{ur}}

\newcommand{\Res}{\mathrm{Res}}
\newcommand{\Filt}{\mathrm{Fil}}
\newcommand{\diag}{\mathrm{diag}}
\newcommand{\gr}{\mathrm{gr}}
\newcommand{\vol}{\mathrm{vol}}
\newcommand{\loc}{\mathrm{loc}}
\newcommand{\Sym}{\mathrm{Sym}}

\newcommand{\cyc}{\mathrm{cyc}}
\newcommand{\defeq}{\overset{\mathrm{def}}{=\joinrel=}}
\newcommand{\loccit}{\textit{loc cit.}}
\newcommand{\Hrm}{\mathrm{H}}

\newcommand{\et}{\mathrm{et}}
\newcommand{\dR}{\mathrm{dR}}

\newcommand{\Ccal}{\mathcal{C}}

\newcommand{\Ecal}{\mathcal{E}}
\newcommand{\Fcal}{\mathcal{F}}
\newcommand{\Gcal}{\mathcal{G}}
\newcommand{\Hcal}{\mathcal{H}}
\newcommand{\Kcal}{\mathcal{K}}
\newcommand{\Lcal}{\mathcal{L}}
\newcommand{\Mcal}{\mathcal{M}}
\newcommand{\Ncal}{\mathcal{N}}
\newcommand{\Ocal}{\mathcal{O}}
\newcommand{\Pcal}{\mathcal{P}}
\newcommand{\Ucal}{\mathcal{U}}
\newcommand{\Xcal}{\mathcal{X}}
\newcommand{\Ycal}{\mathcal{Y}}
\newcommand{\Zcal}{\mathcal{Z}}

\newcommand{\Hscr}{\mathscr{H}}
\newcommand{\Kscr}{\mathscr{K}}
\newcommand{\Xscr}{\mathscr{X}}
\newcommand{\Zscr}{\mathscr{Z}}
\newcommand{\afrk}{\mathfrak{a}}
\newcommand{\cfrk}{\mathfrak{c}}
\newcommand{\dfrk}{\mathfrak{d}}
\newcommand{\ffrk}{\mathfrak{f}}
\newcommand{\lfrk}{\mathfrak{l}}
\newcommand{\mfrk}{\mathfrak{m}}
\newcommand{\pfrk}{\mathfrak{p}}
\newcommand{\qfrk}{\mathfrak{q}}
\newcommand{\zfrk}{\mathfrak{z}}
\newcommand{\Nfrk}{\mathfrak{N}}
\newcommand{\Qfrk}{\mathfrak{Q}}
\newcommand{\ebf}{\mathbf{e}}

\newcommand{\Bbf}{\mathbf{B}}
\newcommand{\Dbf}{\mathbf{D}}
\newcommand{\Nbf}{\mathbf{N}}
\newcommand{\Rbf}{\mathbf{R}}

\newcommand{\Qbar}{\overline{\Q}}
\newcommand{\mubf}{\boldsymbol{\mu}}

\newcommand{\Spa}{\mathrm{Spa}}
\newcommand{\proet}{\mathrm{pro\acute{e}t}}
\newcommand{\ab}{\mathrm{ab}}
\newcommand{\abs}{\mathrm{abs}}
\newcommand{\rec}{\mathrm{rec}}
\newcommand{\AJ}{\mathrm{AJ}}

\newcommand{\pfrkbar}{\overline{\mathfrak{p}}}

\providecommand{\Ncal}{\mathcal{N}}
\providecommand{\Fil}{\operatorname{Fil}}
\newcommand{\Falt}{\mathrm{Falt}}
\newcommand{\Oh}{\mathrm{Oh}}
\newcommand{\Tw}{\mathrm{Tw}}
\newcommand{\TSym}{\mathrm{TSym}}
\newcommand{\mom}{\mathrm{mom}}
\newcommand{\comp}{\mathrm{comp}}

\newcommand{\Bb}{\mathbb{B}}
\newcommand{\Abb}{\mathbb{A}}
\newcommand{\Obb}{\Ocal \Bb}
\newcommand{\proket}{\mathrm{proket}}
\newcommand{\ket}{\mathrm{ket}}
\newcommand{\ES}{\operatorname{ES}_p}
\newcommand{\ESC}{\operatorname{ES}_{\Cp}}
\newcommand{\Tate}{\operatorname{Tate}}
\newcommand{\geom}{\mathrm{geom}}
\newcommand{\tq}{\tilde{q}}
\newcommand{\Qpr}{\Q_{p,r}}
\newcommand{\Qpinf}{\Q_{p, \infty}}
\newcommand{\Kum}{\mathrm{Kum}}
\newcommand{\pr}{\mathrm{pr}}

\newcommand{\cX}{\mathcal{X}}
\newcommand{\EXP}{\mathrm{EXP}}

\newcommand{\CM}{\operatorname{CM}}
\newcommand{\CMconj}{\operatorname{conj}}
\newcommand{\aux}{\mathrm{aux}}

\newcommand*{\PartIref}[1]{\textup{\ref*{PartI:#1}}}
\newcommand*{\PartIeqref}[1]{\textup{(\ref*{PartI:#1})}}

\title{Theta classes on modular curves and Euler systems\\[3pt]
II: A rank-zero $p$-adic Gross--Zagier formula and applications}

\author{Ashay Burungale\thanks{Department of Mathematics, University of Texas at Austin, Austin, TX 78712, USA.\newline Email: \texttt{ashayburungale@gmail.com}.}
\and Marco Sangiovanni Vincentelli\thanks{Department of Mathematics, Columbia University, New York, NY 10027, USA.
Corresponding author.\newline Email: \texttt{ms7020@columbia.edu}.}}

\date{November 11, 2026}

\begin{document}
\maketitle
\begin{abstract}
  Let $\mathcal K$ be an imaginary quadratic field in which the odd prime $p$ splits. In a companion paper, we constructed a universal Euler system defined over ray class fields of $\mathcal K$, varying along the maximal $\mathbf Z_p$-extension of $\mathcal K$ unramified outside a prime of degree one above $p$. This Euler system takes values in the completed homology of modular curves.
  In this paper, we deform $p$-adically this Euler system, both in the weight and Galois variable, and compute the Bloch--Kato dual exponential of the corresponding local classes at a fixed place above $p$.
  The resulting formula is a theta analogue of Kato's explicit reciprocity law for elliptic newforms over $\mathbf Q$: for example, in weight 2,
  the dual exponential is expressed in terms of the product of a weight one
  Eisenstein series and a weight one theta series. We interpret this formula as a rank zero, $p$-adic analog of the Gross--Zagier formula.
  Via the Rankin--Selberg
  method, this connects the non-triviality of the Euler system to special $L$-values.
  This relation implies the rank-zero Bloch--Kato conjecture for certain Hecke character twists of elliptic newforms $f$, while not imposing any condition on the type of $f$ at $p$.
\end{abstract}

\tableofcontents
\newpage

\section*{Introduction}
\phantomsection\addcontentsline{toc}{section}{Introduction}

\subsection*{Overview}
\phantomsection\addcontentsline{toc}{subsection}{Overview}

This is the second paper in a series on theta classes and Euler systems for elliptic newforms base changed to an imaginary quadratic field $\Kcal$.
In a companion paper, Part~I \cite{thetaPartI}, we attached integral classes in the $p$-adic \'etale cohomology of modular curves to certain theta series of $\Kcal$, where $p>2$ is a prime which is totally split in $\Kcal$.
We then combined these \emph{theta classes} with Eisenstein classes to construct a universal Euler system for the Galois representations of elliptic newforms base changed to $\Kcal$.
In the present paper, we prove a \emph{critical explicit reciprocity law} which relates the local classes of this Euler system at a prime $\pfrk$ above $p$ to special $L$-values.
Our main arithmetic result is the rational Bloch--Kato conjecture in analytic rank zero for the twists of $f_{/\Kcal}$ by arbitrary Hecke characters of $\Kcal$ of infinity type $(j,0)$, where $f$ is a non-CM elliptic newform of weight $k\geq2$ and $0\leq j\leq k-2$.
For this qualitative result, we do not make any assumption on the type of $f$ at $p$, the conductor of the character or on the residual representation of $f$. In Part~III, we will study quantitative results \emph{via} Iwasawa theory.

The model for our critical explicit reciprocity law is the explicit reciprocity law of Kato \cite{katoLecturesApproachIwasawa1993,katoPadicHodgeThoery2004}.
In his work, the cup product of two Eisenstein cohomology classes gives\footnote{As with the other Euler systems discussed in this introduction, for the sake of brevity, this is obviously a simplified account!} the zeta elements of an Euler system for an elliptic modular form over $\Q$. His celebrated reciprocity law computes the Bloch--Kato dual exponential of these elements after deformation into the critical range.
In the construction of the Euler system of Part~I, one of the two Eisenstein classes is replaced by a \emph{theta class}.
It is then natural to expect, although somewhat naively, that our reciprocity law should equate the Bloch--Kato exponential dual of the Euler system base class with a product of an Eisenstein series and a \emph{theta series}.
We shall see that this expectation is indeed correct.

The calculation of our reciprocity law takes place entirely at the prime $\pfrk$ above $p$.
Following Kato, we deform the local Euler system classes into the critical range by a Soul\'e twist, and then compute their Bloch--Kato dual exponentials.
In weight $2$, the answer has a strikingly classical description: roughly,
\begin{equation}\label{eqnIntroSchematicCriticalERL}
 \exp^*\bigl(\Zcal^{\crit}\bigr)=E^{(1)}\cdot\Theta^{(1)}\,\frac{dq}{q},
\end{equation}
where $\Zcal^{\crit}$ is the Soul\'e twist of the local Euler system class at $\pfrk$, $E^{(1)}$ is an Eisenstein series of weight one and $\Theta^{(1)}$ is a theta series of weight one attached to $\Kcal$. The precise statement is Theorem~\ref{thmIntroCriticalERL} below.
Kato's law over $\Q$ produces, in the same critical range, a product of \emph{two} Eisenstein series of weight one. Our formula, as expected, replaces one Eisenstein factor by a theta factor, mirroring the construction of the Euler system classes.
This product of a theta series with an Eisensenstein series appears in the work of Gross--Zagier \cite{grossHeegnerPointsDerivatives1986}; in fact, it is usually referred to as the Gross--Zagier kernel. Gross--Zagier differentiate this product in the real analytic Eisenstein parameter and, by computing the Fourier coefficients of its holomorphic projection, obtain their celebrated Heegner point height formula.
Here, the product itself acquires arithmetic meaning, \emph{before} taking the derivative, and in this sense we view \eqref{eqnIntroSchematicCriticalERL} as a rank-zero $p$-adic analogue of the Gross--Zagier formula.

A crucial feature of \eqref{eqnIntroSchematicCriticalERL} is that it is proved at the universal level, before projection to an eigenform: the Euler system of Part~I takes values in the cohomology of a tower of open modular curves with arbitrary level at $p$, and the dual exponential is computed as a differential form on these curves.
We make no hypothesis on the type of $f$ at $p$, and this allows us to reach newforms with arbitrary automorphic type at $p$ in the arithmetic applications.
In its shape, as was already remarked, this law is entirely analogous to the explicit reciprocity law of Kato. To our knowledge, however, it is the first universal explicit reciprocity law for classes which do not have, \emph{a priori}, a motivic origin.

We now discuss briefly our method to prove the explicit reciprocity law Theorem~\ref{thmIntroCriticalERL}. We stress that our proof is entirely $p$-adic Hodge theoretic in nature and thus allows us to circumvent the lack of a known motivic origin (contrary to the the reciprocity law of Kato~\cite{katoPadicHodgeThoery2004}).
In fact, the theta classes constructed in Part~I do not have \emph{a priori} a motivic origin.
The structure of the proof follows instead Colmez's reinterpretation \cite{colmez2004conjecture} of Kato's work (see also \cite{Wang2013}).

It is worth pointing out that our reciprocity law breaks with the modern methods employed to prove these types of relations.
These methods were pioneered by Bertolini--Darmon--Prasanna and Bertolini--Darmon--Rotger \cite{bertoliniBeilinsonFlachEulerI2015,bertoliniDarmonPrasanna2013}, and significantly extended by Kings--Loeffler--Zerbes \cite{kingsRankinEisensteinClassesExplicit2017}.
The modern method computes the \emph{Bloch--Kato logarithm} of the un-twisted Euler system base class: the computation takes place in the range in which one uses the geometry of Shimura varieties to construct Galois cohomology classes.
Here, instead, we compute \emph{the Bloch--Kato exponential dual} of the Soul\'e-twisted Euler system class.
This is a significant departure from the modern literature.
Indeed, the modern method requires a $p$-adic $L$-function, whose existence can be leveraged to then transfer information from the geometric range to the critical range (i.e., after Soul\'e twist in the critical range) \emph{via} Perrin-Riou's big logarithm machinery. In contrast, the explicit reciprocity law of Theorem \ref{thmIntroCriticalERL} is a universal relation, and is not \emph{a priori} the value of a $p$-adic $L$-function.

We now comment briefly on the dependence of the present paper on Part~I. The key result of the present paper is the critical explicit reciprocity law (\emph{cf.} Theorem~\ref{thmIntroCriticalERL}).
This result is largely independent from Part~I, and only uses Theorem~I.A (\emph{cf}. Section~\PartIref{secThetaClasses}\footnote{All references to sections, theorems, propositions or Lemmas of Part~I are preceded by the symbol 'I.'} of Part~I), which provides the characterization of theta classes \emph{via} $p$-adic Hodge theory.
Indeed, the reciprocity law of Theorem~\ref{thmIntroCriticalERL} requires only a local characterization of the hybrid Eisenstein--theta classes.
The situation is analogous for the explicit reciprocity law of Kato \cite{katoPadicHodgeThoery2004}: his reciprocity law is independent of the tame norm relations of his Euler system, but it does depend on Kummer theory, which supplies explicit representatives for the Eisenstein classes.
For theta classes, Kummer theory is not available, but the characterization of these classes by their de Rham realizations, through the very comparison isomorphisms which were used to construct them in Part~I, provides the crucial local representatives.
In fact, if one is willing to assume that the Hecke characters under consideration are $p$-distinguished, then Theorem~I.A follows from the work of Ohta \cite{ohtaPadicEichlerShimuraIsomorphism1995,ohtaOrdinaryPadicEtale1999} (\emph{cf.} the argument for the non-exceptional components in Subsubsection~\PartIref{subsubCMThetaLifting}).
Theorem~I.B and the Euler system machinery are only used in the arithmetic applications to the Bloch--Kato conjecture in Section~\ref{secArithmeticApplications}.

We now comment on the structure of the proof of the reciprocity law.
The key observation is that the dual exponential takes values in global differential forms on a curve, so that it is determined by its restriction to a small neighbourhood of a cusp, where the calculation becomes a manipulation of $q$-expansions.
Schematically, the strategy is the following:
\begin{enumerate}
 \item represent the local Eisenstein and theta classes by cocycles with values in Fontaine's period ring $\BdR^+$, through the $p$-adic Eichler--Shimura map;
 \item restrict these cocycles to a $p$-adic ball around the cusp $\infty$, where they are expressed through primitives of $q$-expansions, following Colmez--Wang \cite{colmez2024unefactorisationlacohomologie};
 \item descend the coefficients by normalized Tate traces, and compute the resulting analytic cohomology by Lie algebra methods, which identifies it with a space of $q$-expansions;
 \item deform the whole Eisenstein and theta families into the critical range, by means of measure-valued cocycles, and pass to the limit.
\end{enumerate}
We give more details in the paragraph \emph{About the proofs} below.

\subsection*{Theta classes and the Euler system of Part~I}
\phantomsection\addcontentsline{toc}{subsection}{Theta classes and the Euler system of Part~I}

We begin by recalling the theorem of Part~I.
References prefixed by $\mathrm{I}$ refer to Part~I.
Throughout, $p$ is an odd prime which splits in the imaginary quadratic field $\Kcal$:
\(
 p\Ocal_\Kcal=\pfrk\pfrkbar .
\)
We fix embeddings $\iota_\infty:\Qbar\hookrightarrow\C$ and $\iota_p:\Qbar\hookrightarrow\Qpbar$, and $\pfrk$ is the prime above $p$ determined by $\iota_p$.
Let $\Delta_\Kcal$ be the absolute discriminant of $\Kcal$.
For an integral ideal $\mfrk$ of $\Kcal$ we write $\Kcal[\mfrk]$ for the ray class field of modulus $\mfrk$, and we put $\Kcal[\mfrk\pfrk^\infty]=\bigcup_{r}\Kcal[\mfrk\pfrk^r]$.
For a fractional ideal $\afrk$ prime to the modulus under consideration, $\sigma_\afrk$ is the Artin symbol of $\afrk$, normalized so that $\sigma_{\lfrk}$ is the arithmetic Frobenius at a prime $\lfrk$.
For an integer $L\geq1$, let $Y^1(L)$ be the open modular curve over $\Q$ which parametrizes elliptic curves $E$ endowed with an embedding $\mu_L\hookrightarrow E[L]$, and let $X^1(L)$ be its compactification.
In this model the cusp $\infty$ is defined over $\Q$.
These conventions are recalled in Section~\ref{secRecollectionsPartI}.

Let $\Nfrk\subset\Ocal_\Kcal$ be an ideal prime to $p$, and put $N=\Delta_\Kcal N_{\Kcal/\Q}(\Nfrk)$.
Let $r\geq1$ be an integer and let $\cfrk$ be a fractional ideal of $\Kcal$ prime to $\Nfrk\pfrk$.
The \emph{partial theta series}
\begin{equation}\label{eqnIntroPartialTheta}
 {}_{\cfrk}\vartheta_{\Nfrk\pfrk^r}\coloneq
 \sum_{\substack{\beta\in\cfrk\\ \beta\equiv1\bmod\Nfrk\pfrk^r}}
 \beta\,q^{N_{\Kcal/\Q}(\cfrk^{-1}\beta)}
\end{equation}
is the $q$-expansion at the cusp $\infty$ of a cusp form of weight two on $X^1(Np^r)$, the coefficients $\beta\in\Kcal$ being viewed in $\Qp$ through $\iota_p$.
Every theta series of weight two attached to an algebraic Hecke character of $\Kcal$ of infinity type $(1,0)$ and conductor dividing $\Nfrk\pfrk^r$ is a linear combination of these forms \PartIeqref{eqnRearrangedQExp}.
These forms are ordinary at $p$, as the $U_p$ operator maps ${}_{\cfrk}\vartheta_{\Nfrk\pfrk^r}$ to ${}_{\cfrk\pfrkbar}\vartheta_{\Nfrk\pfrk^r}$.

Let $\breve{\Z}_p=W(\bar\Fbb_p)$, and let $\mathbf c=(c_n^{\ur})_{n\geq1}\in\varprojlim_nW(\Fbb_{p^n})$, with $c_1^{\ur}=1$, be the basis fixed in Subsection~\PartIref{subsecUnramifiedPeriods}, that is, a trace-compatible system of normal basis generators.
This choice attaches to every unramified $G_{\Qp}$-module $H$ a \emph{universal unramified period} $\Omega_H$, an automorphism of $H\widehat\otimes_{\Zp}\breve{\Z}_p$ which trivializes the unramified $G_{\Qp}$-action on this module (\emph{cf}. Proposition~\PartIref{propUnramifiedPeriods}).
We write $\Omega_{\Nfrk\pfrk^r}$ for the universal unramified period of the $\Zp$-span of the forms ${}_{\cfrk}\vartheta_{\Nfrk\pfrk^r}$, on which Frobenius is made to act as $U_p$.
Finally, $\comp_{\et}^{\dR}$ denotes the Faltings--Tsuji comparison isomorphism between $p$-adic \'etale and de Rham cohomology.
The first main result of Part~I is that the theta series \eqref{eqnIntroPartialTheta} have integral \'etale realizations.

\begin{recalledthm}[Theta classes]\label{thmIntroThetaClasses}
There are classes
\[
 {}_{\cfrk}\vartheta^{\et}_{\Nfrk\pfrk^r}\in\Hrm^1_{\et}\bigl(X^1(Np^r)_{/\Qbar},\Zp(1)\bigr)
\]
which are uniquely characterized by the identity
\(
 \comp_{\et}^{\dR}\bigl({}_{\cfrk}\vartheta^{\et}_{\Nfrk\pfrk^r}\bigr)
 =\Omega_{\Nfrk\pfrk^r}\cdot{}_{\cfrk}\vartheta_{\Nfrk\pfrk^r}.
\)
The action of $G_\Kcal$ on ${}_{\cfrk}\vartheta^{\et}_{\Nfrk\pfrk^r}$ is unramified away from $\bar\Nfrk\pfrkbar$, and for every fractional ideal $\afrk$ prime to $\bar\Nfrk\pfrkbar$ one has
\(
 \sigma_\afrk\cdot{}_{\cfrk}\vartheta^{\et}_{\Nfrk\pfrk^r}
 ={}_{\cfrk\bar\afrk}\vartheta^{\et}_{\Nfrk\pfrk^r}.
\)
\end{recalledthm}

The key point of Theorem~I.A is the characterization of the theta classes through the $p$-adic Hodge theoretic comparison map between \'etale and de Rham cohomology.
This characterization by the underlying modular forms makes it possible to access the local invariants of the Euler system classes, and the guiding principle of the present paper is to treat theta classes and Eisenstein classes on an equal footing in the local calculations.
These classes depend on the choice of the basis $\mathbf c$, and the same basis is used throughout the present paper.
They are the specializations in weight two of a single class in Ohta's tower \cite{ohtaPadicEichlerShimuraIsomorphism1995,ohtaOrdinaryPadicEtale1999}, which is attached to the universal ordinary CM family of tame level $\Nfrk$ (\emph{cf.} Theorem~\PartIref{thmCMThetaLifting}).

We now explain the nature of these classes, and we refer the reader to the introduction of Part~I for a more thorough account.
An Eisenstein class is controlled by its residues, so that on a modular curve it can be viewed as being lifted from the boundary, a disjoint union of cusps, that is, of Shimura varieties for $\GL_1$ (\emph{cf.} \cite{sangiovanniEulerSystemsUnitary,sangiovanniEulerSystemSymmetric}).
The existence of Eisenstein classes thus expresses a form of arithmetic Langlands functoriality: the transfer from $\GL_1\times\GL_1$ to $\GL_2$ effected by parabolic induction is visible already in \emph{integral} \'etale cohomology.
In Part~I this point of view led us to seek analogous classes for the next simplest source of Langlands functoriality, the theta correspondence, which transfers algebraic Hecke characters of $\Kcal$ from the torus $\Res_{\Kcal/\Q}\Gm$ to theta series on $\GL_2$.
Theta series of weight $2$ are cuspidal, so that there is no boundary from which to lift, no residue to exploit, and no evident algebraic cycle whose class one might take.
At split primes, however, the CM splitting of the Hodge filtration also produces a splitting of the local Galois representation, and in Part~I these splittings take the role that residues played for Eisenstein classes.
The analogy between the two types of classes is summarized in the following table.
\begin{center}
\small \renewcommand{\arraystretch}{1.25}
\begin{tabular}
{@{}>{\raggedright\arraybackslash}p{0.18\linewidth}>{\raggedright\arraybackslash}p{0.38\linewidth}>{\raggedright\arraybackslash}p{0.38\linewidth}@{}} \hline & Eisenstein classes & Theta classes\\ \hline Transfer & Parabolic induction from $\GL_1\times\GL_1$ & Theta correspondence from $\Res_{\Kcal/\Q}\Gm$\\ Structure used & Residues at the cusps & CM splitting at $p$\\ Euler system & Kato: Eisenstein $\cup$ Eisenstein & Part~I: theta $\cup$ Eisenstein\\ Critical law & Eisenstein $\times$ Eisenstein & This paper: Eisenstein $\times$ theta\\ \hline
\end{tabular}
\end{center}

The universal Euler system of Part~I combines theta classes with Eisenstein classes.
Roughly, a \emph{hybrid Eisenstein--theta class} is the cup product of a theta class with the \'etale realization of an Eisenstein series of weight two, pushed forward to a product of two modular curves.
Let $M,s\geq1$ be integers with $p\nmid M$, and let
\begin{equation}\label{eqnIntroYMs}
 Y^1(M)_s\coloneq
 Y\left(\begin{pmatrix}1+Mp^s\hat\Z&p^s\hat\Z\\ Mp^s\hat\Z&\hat\Z\end{pmatrix}\cap\GL_2(\hat\Z)\right)
\end{equation}
be the open modular curve of the indicated level.
Let $\epsilon_\pfrk$ be the $p$-adic Hecke character of $\Kcal$ of infinity type $(1,0)$ and conductor $\pfrk$ fixed in \eqref{eqnRecallEpsilonPfrk}, with values in the ring of integers $\Ocal$ of a finite extension of $\Qp$.

\begin{recalledthm}[The universal Eisenstein--theta Euler system]
  \label{thmRecalledPartIES}
For every integer $r\geq1$ and every ideal $\Nfrk$ in a suitable set of squarefree ideals of $\Kcal$ prime to $p$, there are classes
\[
 \Zscr_{\Nfrk\pfrk^r}\in\Hrm^1\Bigl(\Kcal[\Nfrk\pfrk^r],\,\Hrm^1_{\et}\bigl(Y^1(M)_s/\Qbar,\Ocal(1)\bigr)(\epsilon_\pfrk)\Bigr)
\]
which satisfy the norm relations of an Euler system when $\Nfrk$ and $r$ vary, and which are compatible with the trace maps along the natural maps $Y^1(M)_{s+1}\to Y^1(M)_s$.
The base classes $\Zscr_{\pfrk^r}$ are the Abel--Jacobi images of hybrid Eisenstein--theta classes.
\end{recalledthm}
The classes $\Zscr_{\Nfrk\pfrk^r}$ depend on auxiliary data which we omit from the notation in this introduction: the level $Mp^s$, the fractional ideal $\cfrk$, an integer $c_\circ$ which enters the definition of the Eisenstein classes, and a character of finite order by which the coefficients are also twisted.
The precise statement is Theorem~\PartIref{thmEulerSystemAtPfrk}, which is recalled in Subsection~\ref{subsecRecalledEulerSystems}.

\subsection*{Main results}
\phantomsection\addcontentsline{toc}{subsection}{Main results}
We keep the notation of the preceding paragraphs: $\Nfrk$ is an ideal of $\Ocal_\Kcal$ prime to $p$, $\cfrk$ is a fractional ideal prime to $\Nfrk\pfrk$, $M\geq1$ is an integer prime to $p$, and $c_\circ$ is an auxiliary integer prime to $6M\Delta_\Kcal p$ and to $\Nfrk$.

We work at the prime $\pfrk$, where the theta family is ramified.
For $s\geq1$, put
\[
 T_s=\Hrm^1_{\et}\bigl(Y^1(M)_s/\Qpbar,\Zp(1)\bigr),\qquad V_s=T_s\otimes_{\Zp}\Qp,
\]
and for $r\geq1$ let $k_r$ be the completion of $\Kcal[\Nfrk\pfrk^r]$ at the place above $\pfrk$ determined by $\iota_p$.
The zeta elements $\Zscr_{\Nfrk\pfrk^r}$ of Theorem~I.B are built from the Abel--Jacobi images of the hybrid Eisenstein--theta classes.
The localizations of these images at the place above $\pfrk$ are compatible under corestriction, and we write $\Zcal_\infty$ for the resulting class in the Iwasawa cohomology of the tower $(k_r)_{r\geq1}$, with the normalization \eqref{eqnCriticalLocalClass}.
Following Kato, we deform $\Zcal_\infty$ into the critical range by the usual Soul\'e twist construction (\emph{cf.} Subsubsection~\ref{subsectionSoule}).
After this $p$-adic deformation, we obtain a class:
\[
 \Zcal_r^{\crit}\in\Hrm^1(k_r,T_s).
\]
The key fact that we prove in Section \ref{secCriticalERL} is that the Bloch--Kato dual exponential $\exp^*_{V_s,k_r}$ of the de Rham representation $V_s$ connects $\Zcal_r^{\crit}$ to the central $L$-value. This $p$-adic Hodge-theoretic map takes values in the space
\[
 \Hrm^0\bigl(X^1(M)_s/k_r,\Omega^1_{X^1(M)_s}(\log\mathrm{cusps})\bigr)
\]
of modular forms of weight two on $Y^1(M)_s$ with coefficients in $k_r$, so that $\exp^*_{V_s, k_r}(\Zcal_r^{\crit})$ is a weight 2 modular form. The question is then: which one? and how is it related to $L$-values?

In order to identify this modular form and thus state the result, let $\dfrk_\Kcal$ be the different of $\Kcal$ and $\ffrk=\dfrk_\Kcal\Nfrk$, so that $N=N_{\Kcal/\Q}(\ffrk)$, and let $\ebf_{\ffrk\pfrk}$ be the usual additive character of $\prod_{v\mid\ffrk\pfrk}\Kcal_v$ as in Definition~\PartIref{defnTwistedThetaSeriesQExp}.
For integers $m\geq r\geq1$, we consider the theta series of weight one
\begin{equation}\label{eqnIntroWeightOneTheta}
 {}_{\cfrk}\Theta^1_{\Nfrk\pfrk^r,m}(q)\coloneq
 -i\,\Delta_\Kcal^{1/2}N^{-1}p^{-r}
 \sum_{\alpha\in(\bar\cfrk\bar\ffrk)^{-1}\pfrkbar^{-r}\pfrk^{m}}
 \ebf_{\ffrk\pfrk}(\bar\alpha)\,q^{N\,N_{\Kcal/\Q}(\cfrk\alpha)},
\end{equation}
and, writing $h=h_{\Nfrk\pfrk^r}$ for the order of the ray class group of $\Kcal$ of modulus $\Nfrk\pfrk^r$, we consider the linear combination
\begin{equation}\label{eqnIntroBreveTheta}
 {}_{\cfrk}\breve\Theta^1_{\Nfrk\pfrk^r,m}\coloneq
 \sum_{i=0}^{h-1}\Frob_p^i\bigl(c^{\ur}_{h}\bigr)\,
 {}_{\cfrk\pfrkbar^i}\Theta^1_{\Nfrk\pfrk^r,m},
\end{equation}
where $c^{\ur}_h\in W(\Fbb_{p^h})$ is the member of index $h$ of the basis $\mathbf c$.
Finally, for an integer $L\geq1$, let ${}_{c_\circ}E^1_{L}={}_{c_\circ}E^{(1)}_{1/L,0}$ be Kato's Eisenstein series of weight one \cite[p.~139]{katoPadicHodgeThoery2004}.
We also put $N_{\mathrm{hyb}}\coloneq\operatorname{lcm}(M,N)$, where $M$ is the tame level of the curves $Y^1(M)_s$ and $N=\Delta_\Kcal N_{\Kcal/\Q}(\Nfrk)$ is the tame level of the theta classes.
The integer $N_{\mathrm{hyb}}$ is the tame level of the hybrid Eisenstein--Theta classes.
Our first main result is the following.
\begin{introthm}[Critical explicit reciprocity law (Theorem~\ref{thmCriticalERL})]\label{thmIntroCriticalERL}
Let $r,s\geq1$ and put $m=\max(r,s)$. Then
\[
 \exp^*_{V_s,k_r}\bigl(\Zcal_r^{\crit}\bigr)
 =\frac1{N_{\mathrm{hyb}}\,p^m}\,
 (\pi^m_s)_*\!\left({}_{c_\circ}E^1_{N_{\mathrm{hyb}}p^m}\bigl(q^{N_{\mathrm{hyb}}}\bigr)\cdot
 {}_{\cfrk}\breve\Theta^1_{\Nfrk\pfrk^r,m}(q)\,\frac{dq}{q}\right),
\]
where $\pi^m_s:Y^1(N_{\mathrm{hyb}})_m\to Y^1(M)_s$ is the natural forgetful map.
\end{introthm}

The formula of Theorem~\ref{thmIntroCriticalERL} is the precise form of the relation expressed in Equation~\eqref{eqnIntroSchematicCriticalERL}.
Its generalization to the modular forms of higher weight is Theorem~\ref{thmCriticalERLHigherWeight}.
For integers $k\geq2$ and $0\leq j\leq k-2$, the moment maps of Kings, Loeffler and Zerbes \cite{kingsRankinEisensteinClassesExplicit2017} deform the classes $\Zcal_r^{\crit}$ to classes with coefficients in the cohomology of weight $k$, and the dual exponential of these classes is the product of an Eisenstein series of weight $k-1-j$ and of a theta series of weight $j+1$. This is again in complete analogy with Kato's explicit reciprocity law for higher weight modular forms.

We emphasize two of the features of these formulas.
First, they are identities of modular forms at the universal level: we are not taking any projection to an eigenform, and we are not making any hypothesis at $p$.
Second, the theta series \eqref{eqnIntroWeightOneTheta} is not cuspidal, a feature reflecting the Siegel--Weil formula.\footnote{This coincidence was the starting point of the second-named author's interest in theta classes, as it suggests a base-change relation for Euler systems.}
Its constant term is invisible in the cuspidal specializations of weight two of the theta family, and recovering it requires considering the whole $\Lambda$-adic family. This is one of the main difficulties of the proof, as explained in \emph{About the proofs} below.

Our calculation of the explicit reciprocity law takes place entirely at the prime $\pfrk$ above $p$.
One may wonder whether a reciprocity law at the other prime above $p$ can be formulated. This will be in fact the object of Part~III, in which we shall see that the Bloch--Kato logarithm at $\bar \pfrk$ is a special value of the Greenberg $p$-adic $L$-function.
In Part~III, we will also deduce several results towards Iwasawa main conjectures.

We now turn to the arithmetic applications, which we state for the modular forms of general weight.
Let $k\geq2$ and $0\leq j\leq k-2$ be integers.
Let $f$ be an elliptic newform of weight $k$ and level $N_f$, let $F$ be its Hecke field and $\lambda\mid p$ a prime of $F$, with completion $F_\lambda$ and ring of integers $\Ocal_\lambda$.
Let $V_{f,\lambda}$ be the $\lambda$-adic Galois representation attached to $f$, realized as a quotient of the \'etale cohomology of the open modular curve $Y_1(N_f)$ with coefficients in $\TSym^{k-2}\Hscr_{\Zp}$, where $\Hscr_{\Zp}$ is the relative Tate module of the universal elliptic curve, and let $T\subset V_{f,\lambda}$ be the image of the cohomology with coefficients in $\Ocal_\lambda$.
For $k=2$, the lattice $T(1)$ is the $\lambda$-adic Tate module of an abelian variety of $\GL_2$-type attached to $f$.
Let $\xi$ be an algebraic Hecke character of $\Kcal$ of infinity type $(j,0)$.
We identify it with its $p$-adic avatar, a character of $G_\Kcal$ with values in a finite extension of $F_\lambda$, which we still denote by $F_\lambda$ by abuse of notation. We note that for $j=0$, and in particular in weight two, $\xi$ is a character of finite order.
We consider the following representation of $G_\Kcal$ and its Tate dual
\[
 V_\xi\coloneq V_{f,\lambda}(1)|_{G_\Kcal}\otimes\xi^{-1},\qquad V_\xi^\dagger\coloneq\Hom_{F_\lambda}\bigl(V_\xi,F_\lambda(1)\bigr)=V_{f,\lambda}^{\vee}|_{G_\Kcal}\otimes\xi,
\]
where $V_{f,\lambda}^{\vee}=\Hom_{F_\lambda}(V_{f,\lambda},F_\lambda)$.
Let $L(f_{/\Kcal},\xi^{-1},s)$ be the Rankin--Selberg $L$-function of $f$ and of the theta series of $\xi$.
The critical values of this $L$-function are at the integers $1\leq s\leq k-1-j$, and its functional equation exchanges $s$ and $k-j-s$.
For $k=2$ and $\chi\coloneq\xi^{-1}$, the value at $s=1$ is the central value $L(f_{/\Kcal}\otimes\chi,1)$.

After projection to $f$ and to $\xi$, the Rankin--Selberg method relates the product of Theorem~\ref{thmIntroCriticalERL}, and of its generalization in weight $k$, to the value of this $L$-function at the end $s=k-1-j$ of the critical strip.
Theorem~\ref{thm_ERL_L_value} expresses the dual exponential of the $(f,\xi)$-component of the critical class as the product of $L(f_{/\Kcal},\xi^{-1},k-1-j)$ with an explicit local factor which, under a techinical condition on the Euler factor at $p$\footnote{we note that this condition always holds in weight two}, is non-zero for a suitable choice of the auxiliary level and of the projection to $f$ (\emph{cf.} Corollary~\ref{corCriticalNonVanishing}).
By the functional equation, this value is non-zero if and only if $L(f_{/\Kcal},\xi^{-1},1)$ is non-zero, and for $j\leq k-3$ both values are non-zero by a theorem of Jacquet and Shalika \cite{jacquetShalika1976}.
This is the bridge between the Euler system and the Bloch--Kato conjecture in analytic rank zero for the Galois representation attached to the $\xi$-twist of $f_{/\Kcal}$.

We first record that, after projection to $f$, the classes of Theorem~I.B give Euler systems in the sense of \cite{rubinEulerSystems2000}.
For an integer $L$, we write $\mathcal S^\natural(L)$ for the set of the squarefree ideals of $\Kcal$ whose prime factors lie above pairwise distinct rational primes prime to $L$.

\begin{introthm}[Theorem~\ref{thm, ES}]\label{thmIntroES}
Let $f$, $\lambda$, $T$ and $\xi$ be as above, and assume that $\xi$ is unramified at $\pfrkbar$; let $\Nfrk$ be the prime-to-$p$ part of its conductor.
The projections to $f$ of the classes of Theorem~I.B, deformed to the weight $k$ by the moment maps of \cite{kingsRankinEisensteinClassesExplicit2017} and Soul\'e-twisted by $\epsilon_\pfrk^{-1-j}$, form an Euler system for the lattice $T(1)\otimes\xi^{-1}$ of $V_\xi$ over $\Kcal$ along the towers $\Kcal[\Nfrk\mfrk\pfrk^\infty]$, indexed by the ideals $\mfrk\in\mathcal S^\natural(\Ncal)$, where $\Ncal$ is the product of a finite collection of 'bad' primes.
\end{introthm}

The conjecture of Bloch and Kato relates the Selmer groups of $V_\xi^\dagger$ and of $V_\xi$ over $\Kcal$ to the values of $L(f_{/\Kcal},\xi^{-1},s)$ at the two ends $s=1$ and $s=k-1-j$ of the critical strip.
In particular, it predicts that both Selmer groups vanish when $L(f_{/\Kcal},\xi^{-1},1)\neq0$.
Our main arithmetic result is the following.

\begin{introthm}[Theorem~\ref{thm, BK-rank 0}]\label{thmIntroBKrankzero}
Let $\Kcal$ be an imaginary quadratic field and $p$ an odd prime which splits in $\Kcal$.
Let $k\geq2$ and $0\leq j\leq k-2$ be integers, let $f$ be an elliptic newform of weight $k$ without complex multiplication, let $\lambda\mid p$ be a prime of the Hecke field of $f$, and let $\xi$ be a Hecke character of $\Kcal$ of infinity type $(j,0)$.
Then
\begin{equation}\tag{BK}\label{eq:BK}
 L(f_{/\Kcal},\xi^{-1},1)\neq0\ \implies\ \Hrm^1_{\rm f}\bigl(\Kcal,V_\xi^\dagger\bigr)=\Hrm^1_{\rm f}\bigl(\Kcal,V_\xi\bigr)=0 .
\end{equation}
In particular~\cite{jacquetShalika1976}, both Selmer groups vanish if $j\leq k-3$.
\end{introthm}
In weight two, the character $\chi\coloneq\xi^{-1}$ is of finite order, and \eqref{eq:BK} contains the implication
\[
 L(f_{/\Kcal}\otimes\chi,1)\neq0\ \implies\ \Hrm^1_{\rm f}\bigl(\Kcal,V_{f,\lambda}^{\vee}\otimes\chi^{-1}\bigr)=0 ,
\]
which also holds when $f$ has complex multiplication by $\Kcal$ (see below).
\smallskip

\subsection*{{Relation to the literature}}
\phantomsection\addcontentsline{toc}{subsection}{Relation to the literature}\phantomsection\label{ss, intro-history}
 We first discuss the earlier results in weight two in the literature.
We point out that Theorem~\ref{thmIntroBKrankzero} retrieves the known cyclotomic and anticyclotomic cases i.e., when the character $\chi$ factors through the norm or when it is self-dual.
In fact, earlier results towards (\ref{eq:BK}) depend on the nature of $\chi$.
For cyclotomic $\chi$ the base-change $L$-function factors, and the assertion reduces to Kato's theorem for modular forms over $\Q$ twisted by Dirichlet characters \cite{katoLecturesApproachIwasawa1993,katoPadicHodgeThoery2004}, whose method already imposes no condition on the reduction of $f$ at $p$.
For anticyclotomic $\chi$ the result is due to Bertolini--Darmon \cite{bertoliniRigidAnalyticGross1997}, whose method uses congruences between CM points on definite and indefinite quaternionic Shimura curves.
This structure was later axiomatized by Howard \cite{howardBipartiteEulerSystems2006} as a bipartite Euler system, and Nekov\'a\v r \cite{nekovarLevelRaisingAnticyclotomic2012} extended the result to arbitrary reduction type.
For general $\chi$, Bertolini--Darmon--Rotger \cite{bertoliniBeilinsonFlachEulerI2015,bertoliniBeilinsonFlachEulerII2015} bound the Mordell--Weil group using Beilinson--Flach elements.
Lei--Loeffler--Zerbes constructed Euler systems of Beilinson--Flach elements over $\Q$ \cite{leiEulerSystemsRankinSelberg2014} and over $\Kcal$ \cite{leiEulerSystemsModular2015}.
For the characters $\chi$ of finite order, Kings--Loeffler--Zerbes \cite[Theorems~11.7.3 and~11.7.4]{kingsRankinEisensteinClassesExplicit2017} deduced \eqref{eq:BK} from their explicit reciprocity law under a big image hypothesis and the following hypotheses at $p$: the prime $p\geq5$ divides neither $N_f$ nor the conductor of $\chi$, the form $f$ is ordinary and $p$-distinguished, and the character $\chi$ is $p$-distinguished.
Loeffler--Zerbes \cite[Theorems~8.2.1 and~8.4.1]{loefflerRankinEisensteinClasses2016} extended the result to finite slope $f$, and weakened $p$-distinction to $p$-regularity, which for $\chi$ is the condition $\chi(\pfrk)\neq\chi(\pfrkbar)$.
For the non-ordinary forms of level prime to $p$, divisibilities in Iwasawa main conjectures are due to B\"uy\"ukbod\"uk--Lei \cite{buyukbodukIwasawaTheoryElliptic2021} and, by means of ultra-Kolyvagin systems in the sense of Sweeting \cite{sweetingKolyvaginConjecturePatched2020}, to Loeffler--Zerbes \cite{loefflerUltraKolyvaginSystems2025}.

Two restrictions of the previous Rankin--Selberg constructions are particularly relevant here: conditions separating modulo $p$ the Hecke character and its conjugate ($p$-distinction), and good reduction of $f$ at $p$.
The $p$-distinction condition requires the restrictions of $\chi$ at $\pfrk$ and at $\pfrkbar$ to remain distinct modulo $p$. This condition fails for example for characters factoring through the norm modulo $p$.
Theorem~\ref{thmIntroBKrankzero} requires neither $p$-distinction nor good reduction, and places no restriction on the conductor of $\chi$ at $p$.
In particular, it applies to the forms $f$ which are supercuspidal at $p$, and it requires no big image hypothesis beyond the assumption that $f$ be non-CM.
Removing $p$-distinction requires the weight-one analysis of Subsubsection~\PartIref{subsubCMThetaLifting}.
For $f$ with CM by $\Kcal$, the Bloch--Kato statement reduces to Hecke characters, and follows from \cite{CoWi,rubinMainConjecturesIwasawa1991,johnsonLeungKingsEquivariant2011}.

The Euler system bound of \cite[\S7.1]{leiEulerSystemsModular2015} also requires Momose's quaternion algebra attached to $f$ to be split at $\lambda$ \cite[Assumption~7.1.2]{leiEulerSystemsModular2015}, which is automatic when the Hecke field is $\Q$.
Theorem~\ref{thmIntroBKrankzero} does not require it: in Subsection~\ref{ss, strict-Selmer} we extend Rubin's argument by a calculation near the identity of Momose's quaternion algebra.
Since the Kummer map embeds the $\chi$-part of the Mordell--Weil group into the Bloch--Kato Selmer group, our theorem also recovers, for $f$ non-CM, the imaginary quadratic case of \cite{bertoliniBeilinsonFlachEulerII2015}, with no coprimality hypothesis on $N_f$, $\Delta_\Kcal$ and the conductor of $\chi$.
For weight-two $f$, the following table summarizes the methods and hypotheses in the literature. We give a vague account of the hypotheses. We refer the reader to the cited works for more precise statements.
{\centering
\small
\renewcommand{\arraystretch}{1.25}
\setlength{\tabcolsep}{3pt}
\begin{tabular}{@{}>{\raggedright\arraybackslash}p{.14\linewidth}
                  >{\raggedright\arraybackslash}p{.15\linewidth}
                  >{\raggedright\arraybackslash}p{.17\linewidth}
                  >{\raggedright\arraybackslash}p{.31\linewidth}
                  >{\raggedright\arraybackslash}p{.16\linewidth}@{}}
\hline
$\chi$ & reduction at $p$ & method & hypotheses & ref. \\
\hline
cyclotomic & any & Siegel units & --- &
  \cite{katoPadicHodgeThoery2004}\\
anti\-cyclotomic & any & bipartite ES & residual repn., level &
  \cite{bertoliniRigidAnalyticGross1997,nekovarLevelRaisingAnticyclotomic2012}\\
general & ---$^\dagger$ & Beilinson--Flach &
  $E_{/\Q}$, $\gcd(N,\Delta_{\Kcal} N(\mathfrak f_\chi))=1$ &
  \cite{bertoliniBeilinsonFlachEulerI2015,bertoliniBeilinsonFlachEulerII2015}\\
general & good ordinary & Beilinson--Flach & $p\geq5$, $p\nmid N\,N(\mathfrak f_\chi)$, $\chi$ $p$-distinguished,
  residual repn., big image & \cite{kingsRankinEisensteinClassesExplicit2017}\\
general & good & Beilinson--Flach & $p\nmid N\,N(\mathfrak f_\chi)$, $\chi(\pfrk)\neq\chi(\pfrkbar)$,
  $\alpha_f\neq\beta_f$, big image & \cite{loefflerRankinEisensteinClasses2016}\\
general & good non-ordinary & signed ES & $\chi$ $p$-distinguished, $p\nmid N$,
  $f$ non-CM & \cite{buyukbodukIwasawaTheoryElliptic2021}\\
\hline
general & any & theta classes &
  $p$ odd and split in $\Kcal$; $f$ non-CM or CM by $\Kcal$ &
  Thm~\ref{thmIntroBKrankzero}\\
\hline
\end{tabular}
\par}

\smallskip
\noindent{\small $^\dagger$ Bounds the Mordell--Weil group rather than the
Bloch--Kato Selmer group; the prime $p$ is auxiliary and unconstrained.}

\smallskip
We now discuss the weight $k>2$, in which the earlier results towards \eqref{eq:BK} again depend on the nature of the character.
When $\xi$ factors through the norm, the assertion reduces to the theorem of Kato \cite{katoPadicHodgeThoery2004}, which holds in every weight and imposes no condition on the type of $f$ at $p$.
In the anticyclotomic setting, Chida--Hsieh \cite{chidaHsiehAnticyclotomic2015} extended the method of Bertolini--Darmon to the modular forms of higher weight.
For anticyclotomic Hecke characters of higher infinity type, Castella--Hsieh \cite{castellaHsiehHeegnerCycles2018} proved rank-zero cases of the conjecture for $p$-ordinary forms, by relating generalized Heegner cycles to $p$-adic $L$-functions, and Castella--Do \cite{castellaDoDiagonalCycles} constructed an anticyclotomic Euler system from diagonal cycles, which gives the vanishing of the Selmer group when the central $L$-value is non-zero.
For general characters, the Euler system of Beilinson--Flach elements was deformed in $p$-adic families in the pioneering work of Kings--Loeffler--Zerbes \cite{kingsRankinEisensteinClassesExplicit2017,klz2020} and of Loeffler--Zerbes \cite{loefflerRankinEisensteinClasses2016}. They proved the conjecture of Bloch and Kato in analytic rank zero for the Rankin--Selberg convolution of two newforms $f$ and $g$ of weights $k>k'\geq1$ and of levels prime to $p$, at every critical value of the $L$-function, under hypotheses which we now recall.
In \cite[Theorem~11.7.3]{kingsRankinEisensteinClassesExplicit2017}, the prime $p$ is at least $5$, the forms $f$ and $g$ are ordinary and $p$-distinguished, and the residual representation of the convolution satisfies a big image hypothesis \cite[Hypothesis~11.1.2]{kingsRankinEisensteinClassesExplicit2017}.
In \cite[Theorem~8.2.1 and Corollary~8.3.2]{loefflerRankinEisensteinClasses2016}, the hypothesis of ordinarity is replaced by several hypotheses at $p$ \cite[\S8.1]{loefflerRankinEisensteinClasses2016}, among which, if $k'\geq2$, the restriction of the Galois representation of $g$ to a decomposition group at $p$ is required not to be a direct sum of two characters.
Since $p$ splits in $\Kcal$, the Galois representation of a theta series is a direct sum of two characters on a decomposition group at $p$. Therefore, the hypotheses of \cite{loefflerRankinEisensteinClasses2016} hold only if $j=0$, in which case they require that $\xi(\pfrk)\neq\xi(\pfrkbar)$.

In contrast, Theorem~\ref{thmIntroBKrankzero} treats the Hecke characters of infinity type $(j,0)$ with $0\leq j\leq k-2$, for which the theta series has smaller weight than $f$, and it concerns the values of the $L$-function at the two ends of the critical strip.
In this setting, it requires none of the hypotheses above.
The local component of $f$ at $p$ is arbitrary. In the supercuspidal case, no twist of $f$ has finite slope at $p$, and $f$ does not belong to a Coleman family.
Moreover, the conductor of $\xi$ is arbitrary, the prime $p=3$ is allowed, and we make no hypothesis of ordinarity, of $p$-distinction or of big image beyond the assumption that $f$ be non-CM.

\subsection*{About the proofs}
\phantomsection\addcontentsline{toc}{subsection}{About the proofs}
The construction of the global classes and the proof of their norm relations are carried out in Part~I.
Here we sketch the local calculation at $\pfrk$ in weight two, its extension to higher weights, and the way in which the resulting reciprocity laws give the vanishing of the Bloch--Kato Selmer groups.

\paragraph{\emph{The critical explicit reciprocity law.}}\phantomsection\label{ss, intro-critical-erl}
The proof of Theorem~\ref{thmIntroCriticalERL} occupies Section~\ref{secCriticalERL} and is the technical heart of the present paper.
It proceeds in the four steps listed in the Overview.
The principle underlying the whole calculation is that the dual exponential takes values in differential forms on the modular curve, and that such a form is determined by its restriction to any non-empty admissible open subset.
Subsection~\ref{subsectionAdicDiscs} constructs the $p$-adic balls around the cusps which we use.
This is the principle behind Colmez's computation \cite{colmez2004conjecture}.
Kato \cite[Chapter~II, \S11.6]{katoPadicHodgeThoery2004} uses the same principle over the function field of the curve.
As in these papers, the calculation is universal: it precedes the projection to an eigenform.

The first step provides explicit local representatives on these $p$-adic balls arount the $\infty$ cusp.
We note that in the case of theta classes, Kummer theory cannot be invoked to obtain such formulas: we use $p$-adic Hodge theory instead, whose comparison homomorphisms are used to \emph{define} our theta classes in Part~I.
In fact, the $p$-adic Eichler--Shimura map represents the local Eisenstein and theta classes by $\BdR^+$-valued cocycles attached to logarithmic differentials (\emph{cf.} Proposition~\ref{propBdRClassesAreEichlerShimura}).
As mentioned above, for theta classes, the comparison of this map with Faltings' extension and with Ohta's map \cite[Theorem~9.5.2]{kingsRankinEisensteinClassesExplicit2017} is essential: these are the comparisons which characterize the classes in Part~I, so that the construction of the theta class also determines the local representative needed for the reciprocity law.
The advantage of working near the cusp is that these representatives can be written through primitives of $q$-expansions.
Proposition~\ref{propPrimitiveColmezWang} makes this precise for differentials, following \cite[Th\'eor\`eme~13.3]{colmez2024unefactorisationlacohomologie}.
Applied to the Eisenstein and theta differentials, it gives the cocycles of Proposition~\ref{propExplicitCocycleThetaAndEis}.

The third step turns the calculation of the dual exponential into a calculation with $q$-expansions.
The normalized Tate trace replaces the period-sheaf coefficients by convergent $q$-series with a formal variable (\emph{cf.} Proposition~\ref{propNormalizedTraceIsIso}).
After this descent the Galois action is analytic, and it can be studied through Lie algebra derivations (\emph{cf.} Proposition~\ref{propDelta2} and Lemma~\ref{lemH1Issimple}).
The resulting cohomology group is identified with a space of $q$-expansions in Proposition~\ref{propIdentifyingH2WithQExp}.

The last step, which is also the most technical, is the actual deformation of the Euler system class into the critical range. This step requires control of the entire theta and Eisenstein families.
In fact, the norm relations verified by these classes provide cocycles with values in spaces of measures, following Colmez \cite{colmez1998theorieIwasawaDeRham,colmez2004conjecture}. Unfortunately, the finite-level cocycles alone do not contain all the information which is needed for performing the deformation successfully.
The need for the whole family is already visible in the answer, since the constant term of the non-cuspidal theta series \eqref{eqnIntroWeightOneTheta} is invisible in the individual cuspidal specializations of weight two.
Passing to measure-valued cocycles introduces a constant term ambiguity in the explicit representatives. This ambiguity is closely related to the kernel of the Katz--Serre differential operator $\partial_q$.
In the Eisenstein case, Colmez resolves it by Kummer theory.
For theta series, we determine how much of the measure-valued cocycle is already determined by the finite-level classes: Proposition~\ref{propCriticalPrimitiveAmbiguity} confines the ambiguity to the constant Fourier coefficient.
An important input is the boundedness criterion of Appendix~\ref{appBoundedPrimitives}, applied to functions vanishing at the cusp, on which the operator $\partial_q$ is injective.

A simple weight argument gets rid of the constant term ambiguity and yields the formula of Proposition~\ref{propDualExponentialLimitFormulaGeometric}.
Finally, we write the critical specialization as the integral of the inverse of a determinant against the cup product of the two measure-valued cocycles (\emph{cf.} Proposition~\ref{propLimitSouleTwist}), and we apply the Lie algebra operator $\delta^2$ to this integral.
The integral is a limit of finite sums, and passing this operator through the limit requires justification, since the convergence of cocycles as continuous functions does not by itself imply the convergence of their Taylor coefficients.\footnote{This point is not discussed in \cite{colmez2004conjecture} or \cite{Wang2013}. A previous version of this draft missed this subtlety: it was pointed out to us by OpenAI's LLM. }
The explicit $q$-expansions reduce the question to estimates for the moments of bounded measures against analytic test functions, and Appendix~\ref{secDeltaLimitCriterion} proves the required convergence on a fixed space of test functions.
This permits the extraction of the coefficient before the passage to the limit, and the calculation then yields the product of Eisenstein and theta series of weight one of Theorem~\ref{thmIntroCriticalERL}.

\paragraph{\emph{Higher weight and the reflected classes}.}
The moment maps of Kings, Loeffler and Zerbes \cite{kingsRankinEisensteinClassesExplicit2017} deform the universal Euler system to the modular forms of every weight $k\geq2$.
For $0\leq j\leq k-2$, they produce classes with coefficients in the cohomology of weight $k$, twisted by $\epsilon_\pfrk^{-j}$ (\emph{cf.} Subsection~\ref{subsecHigherWeight}).
The moment maps are compatible with the measure-valued cocycles of the last step, so that the calculation of the weight two applies to these classes.
The calculation then follows entirely the calculation in weight $2$.
The dual exponential of the deformed class is the product of an Eisenstein series of weight $k-1-j$ and of a theta series of weight $j+1$ (\emph{cf.} Theorem~\ref{thmCriticalERLHigherWeight}), which is the theta analogue of the reciprocity law of Kato in weight $k$ \cite[Theorem~9.5]{katoPadicHodgeThoery2004}.
The Rankin--Selberg method then expresses the projection of this product to $f$ and to $\xi$ as the product of the value $L(f_{/\Kcal},\xi^{-1},k-1-j)$ at the end of the critical strip and of local factors (\emph{cf.} Theorem~\ref{thm_ERL_L_value}).
At the primes different from $p$, these factors are non-zero for a suitable test vector.
At $p$, however, the Eisenstein series is the Fourier transform of an indicator function, and the local factor vanishes when the Euler factor at $p$ of the $L$-function has a pole at the other end $s=1$ of the critical strip.
This can only happen in two exceptional cases, namely $j=k-3$ for a principal series and $j=k-4$ for a twist of the Steinberg representation; in these cases the dual exponential vanishes on the whole local cohomology group (\emph{cf.} Remark~\ref{rmqCriticalKatoComparison}).

In the exceptional cases, we use the \emph{reflected classes} of Subsection~\ref{subsecReflected}, which follow an idea of Kato \cite[\S8.4]{katoPadicHodgeThoery2004}.
These classes are obtained from slightly different moments, and correspond to the other end of the critical strip.
Their dual exponential is the product of the same theta series and of an Eisenstein series whose component at $p$ is an indicator function, and no longer a Fourier transform\footnote{This switches between the Eisenstein series $F_{\alpha, \beta}$ the Eisenstein series $E_{\alpha, \beta}$ of Kato \cite{katoPadicHodgeThoery2004}.}, so that the local factor at $p$ never vanishes (\emph{cf.} Theorem~\ref{thmReflectedERL}). The existence of these reflected classes mirrors the functional equation of the $L$-function which in turn mirrors the functional equation of the Eisenstein series.

\paragraph{\emph{The Bloch--Kato Selmer groups.}}
For Theorem~\ref{thmIntroBKrankzero}, we assume that the value $L(f_{/\Kcal},\xi^{-1},1)$ is non-zero.
Outside the exceptional cases, the critical reciprocity law, together with the Rankin--Selberg calculation of Theorem~\ref{thm_ERL_L_value}, shows that the dual exponential of the base class of the Euler system of Theorem~\ref{thmIntroES} is non-zero at $\pfrk$.
This is the input needed to apply the Euler system machinery. The Euler system argument then shows that the Selmer group of $V_\xi^\dagger$ which is strict at $\pfrk$ (\emph{cf.} Theorem~\ref{propRationalMixedSelmerBound}) vanishes, and local and global duality then force the Bloch--Kato Selmer group of $V_\xi^\dagger$ to vanish as well.
In the exceptional cases, the reflected classes play the same role for the conjugate of the Tate dual: they form an Euler system whose base class is not finite at $\pfrk$, and this gives the vanishing of the Selmer group of $V_\xi$.
In both cases, the vanishing of the other Selmer group follows from the reflection principle of Kato \cite[\S14.13]{katoPadicHodgeThoery2004}, that is, from the formula of Greenberg and Wiles, by which the two Selmer groups, for a given representation and its Tate dual, have the same dimension.

\subsection*{Organization of the paper}
\phantomsection\addcontentsline{toc}{subsection}{Organization of the paper}

Section~\ref{secRecollectionsPartI} is a collection of notation: it fixes the conventions, and it recalls from Part~I the theta classes, the Eisenstein classes and the universal Euler system used in the calculation of the reciprocity law.

Section~\ref{secCriticalERL} proves the critical reciprocity law at $\pfrk$, in the four steps described above. Subsection~\ref{subsecHigherWeight} extends it to the modular forms of higher weight, Subsection~\ref{ssCriticalLValues} relates the dual exponential to the Rankin--Selberg $L$-values, and Subsection~\ref{subsecReflected} constructs the reflected classes and proves their reciprocity law.

Section~\ref{secArithmeticApplications} defines the projected Euler system and proves the vanishing of the Bloch--Kato Selmer group in Subsection~\ref{ss, BK}.

\subsection*{{Use of AI tools}}
\phantomsection\addcontentsline{toc}{subsection}{Use of AI tools}
Following the recommendations of the
\href{https://leidendeclaration.ai/}{Leiden Declaration on
Artificial Intelligence and Mathematics}, we disclose our use
of large language models (LLMs) in preparing this paper.

The main mathematical ideas and the strategy of this
work were developed independently of these tools. For example, conversations with P. Colmez at the IAS were decisive for the strategy employed in Section \ref{secCriticalERL}.
The paper builds on the second-named
author's thesis and his ongoing collaboration with Christopher Skinner.
We subsequently used OpenAI models and Anthropic's Claude models for the following purposes:
\begin{itemize}
    \item \emph{Reader's guides.}
    We used LLMs to prepare the notation tables and diagrams at the ends of the main sections. These guides appear in Subsections~4.9, 5.9 and~6.9 of the \href{https://drive.google.com/file/d/1ZYcuGcoxRc3ua1p3ZRh_HIfZeu48aTmy/view}{longer, combined version} on the \href{https://sites.google.com/princeton.edu/masv/preprints}{second-named author's website}. We have omitted them here for reasons of length.

    \item \emph{Review of an earlier draft.}
    We submitted an earlier version of the manuscript to OpenAI's Astra model for review. The model identified a missing justification in our argument in Section~\ref{secCriticalERL}, which follows \cite{colmez2004conjecture} and  \cite{Wang2013}. The point concerns the interchange of
    the Lie algebra operator $\delta^2$ with a limit, as used in \cite[\S 2.4.5]{colmez2004conjecture}.
    Appendix~\ref{secDeltaLimitCriterion} supplies the justification needed in our setting.
    A later version of the manuscript was reviewed in full by Anthropic's Claude models; the resulting report was used to correct typographical errors, inconsistencies of notation and normalization across sections, imprecise statements, and to correct minor gaps in our arguments.

    \item \emph{LaTeX coding.}
    LLMs were very useful for producing LaTeX text from the second-named author's handwritten calculations. Appendix~\ref{appBoundedPrimitives} and Subsection~\ref{ssCriticalLValues} were prepared in this
    way and subsequently revised by us. We also used an OpenAI model to adapt the manuscript to the journal's \LaTeX{} class, create and redirect the references to Part~I, and reformat long displays.
    \footnote{Somewhat ironically, this use of a new technology revives an older division of labour: mathematicians wrote by hand and entrusted the preparation of typescript preprints to secretaries or mathematical typists. For an account of this practice at Princeton and the Institute for Advanced Study, see Elyse Graham, \href{https://paw.princeton.edu/article/adventures-fine-hall}{``Adventures in Fine Hall,''} \emph{Princeton Alumni Weekly}, January 10, 2018.}
\end{itemize}

We take full responsibility for the content of this paper, including the correctness of its arguments and the accuracy and completeness of its references. The use of these tools does not replace, of course, the usual processes of peer review and scrutiny by the mathematical community.
\vskip4mm {\bf Acknowledgments}.
We are grateful to Pierre Colmez and Christopher
Skinner for their advice and inspiring discussions. Conversations with Pierre Colmez at the IAS
were decisive for the strategy of the critical reciprocity law;
we are grateful for his generosity with his time. We are also grateful to David Loeffler and Lue Pan for numerous insightful discussions.
We also thank K\^az\i m B\"uy\"ukbod\"uk, Francesc Castella, Shinichi Kobayashi, Antonio Lei, Kentaro Nakamura, Ye Tian, Sarah Zerbes and Wei Zhang for helpful discussions.

\newpage

\section{Notation and recollections from Part I}
\label{secRecollectionsPartI}

This section serves merely as a collection of notation.
We fix the conventions which are used throughout the paper, and we recall from Part~I \cite{thetaPartI} the classes which play a key role in the critical reciprocity law.
We do not introduce any new global construction in the present paper, and we refer to Part~I for the detailed definitions and for all proofs.
The \emph{universal} Euler system recalled in Subsection~\ref{subsecRecalledEulerSystems} varies along the $\Zp$-extension of $\Kcal$ unramified outside $\pfrk$. Contrary to the two variable Euler system, it does not require an ordinarity hypothesis.

\subsection{Conventions}
\label{subsecRecalledConventions}

\subsubsection{Fields and characters}\label{subsecRecalledFields}
We fix embeddings $\iota_p:\Qbar\hookrightarrow\Qpbar$ and $\iota_\infty:\Qbar\hookrightarrow\C$, and an isomorphism $i:\Qpbar\simeq\C$ such that $i\circ\iota_p=\iota_\infty$.
The field $\Kcal$ is imaginary quadratic, with absolute discriminant $\Delta_\Kcal$ and different $\dfrk_\Kcal$, and $p$ is an odd prime such that $p\Ocal_\Kcal=\pfrk\pfrkbar$, where $\pfrk$ is the prime determined by $\iota_p$.
Complex conjugation is denoted by $c$, and by $\CMconj$ when the letter $c$ has another meaning.
The local reciprocity map $\rec_{\Kcal_w}$ sends a uniformizer to a geometric Frobenius.
We write $\Frob_w$ for the arithmetic Frobenius at a finite place $w$, and $\sigma_\afrk$ for the arithmetic Artin symbol of a fractional ideal $\afrk$ which is prime to the modulus under consideration.
The field $\Kcal[\mfrk]$ is the ray class field of modulus $\mfrk$, and $\Kcal[\mfrk\pfrk^\infty]=\bigcup_{r\geq1}\Kcal[\mfrk\pfrk^r]$.
The conventions for algebraic Hecke characters are those of Subsection~\PartIref{subsectionAlgebraicHeckeChars}.
In particular, a character of infinity type $(m,n)$ is identified with its $p$-adic avatar, which is Hodge--Tate of weight $m$ at $\pfrk$ and of weight $n$ at $\pfrkbar$.

We fix a compatible system $(\zeta_n)_{n\geq1}$ of roots of unity such that $\iota_\infty(\zeta_n)=e^{2\pi i/n}$.
The system $(\zeta_{p^r})_{r\geq1}$ is a basis of $\Zp(1)$, which we denote by $e_1$ and call the \emph{Tate basis}.
We write $\varepsilon_{\cyc}$ for the $p$-adic cyclotomic character, $\omega_{\cyc}$ for the Teichm\"uller character, and $\breve{\Z}_p=W(\bar\Fbb_p)$.
For $v\in\{\pfrk,\pfrkbar\}$, let $\Gamma^v_\Kcal$ be the Galois group of the $\Zp$-extension of $\Kcal$ which is unramified outside $v$.
We use constantly the characters
\begin{equation}\label{eqnRecallEpsilonPfrk}
 \epsilon_v:G_\Kcal\twoheadrightarrow\Gamma^v_\Kcal\longrightarrow\bar\Z_p^\times,\qquad v\in\{\pfrk,\pfrkbar\},
\end{equation}
of \PartIeqref{eqnCycloForK}.
The character $\epsilon_\pfrk$ is a $p$-adic Hecke character of infinity type $(1,0)$ and conductor $\pfrk$, its conjugate is $\epsilon_{\pfrkbar}$, and $\epsilon_\pfrk\epsilon_{\pfrkbar}=\epsilon_\cyc := \varepsilon_{\cyc}\omega_{\cyc}^{-1}$ on $G_\Kcal$.
We write $\Ocal$ for the ring of integers of a finite extension of $\Qp$ which contains the values of $\epsilon_\pfrk$ and of the characters of $\Gal(\Kcal[\pfrk]/\Kcal)$, and we enlarge it when necessary.
The remaining universal characters are those of Subsection~\PartIref{subsubIwasawaAlgebras}.

\subsubsection{Modular curves and Hecke operators}\label{subsecRecalledModularCurves}
For a compact open subgroup $U\subseteq\GL_2(\hat\Z)$, we write $Y(U)$ for the open modular curve of level $U$ over $\Q$ and $X(U)$ for its compactification, with the models and the right translations of Subsection~\PartIref{secModularCurvesProduct}.
For subsets $A,B,C,D$ of $\hat\Z$, we write $Y\begin{psmallmatrix}A&B\\C&D\end{psmallmatrix}$ for the curve of level $\begin{psmallmatrix}A&B\\C&D\end{psmallmatrix}\cap\GL_2(\hat\Z)$.
For an integer $L\geq1$, the curve $Y^1(L)$ parametrizes elliptic curves $E$ with an embedding $\mubf_L\hookrightarrow E[L]$, and $Y_1(L)$ parametrizes elliptic curves with an embedding $\Z/L\Z\hookrightarrow E[L]$.
In the model $X^1(L)$ the cusp $\infty$ is defined over $\Q$.
We write $w_L:Y^1(L)\xrightarrow{\sim}Y_1(L)$ for the Atkin--Lehner isomorphism, and $V_L:Y_1(L)\xrightarrow{\sim}Y^1(L)$ for the change of model which is defined over $\Q(\mubf_L)$ by the root of unity $\zeta_L$.
The isomorphism $V_L^*$ modifies the Galois action on \'etale cohomology by a diamond operator \PartIeqref{eqnChangeInGaloisAction}.
For an integer $M\geq1$ prime to $p$ and $s\geq1$, the curve $Y^1(M)_s$ is the curve of Equation~\eqref{eqnIntroYMs}.
The theta classes live on products with an auxiliary modular curve, and we put
\begin{equation}\label{eqnRecallSurfaces}
 \Sigma(U)\coloneq X(U)\times_\Q X^1(\Delta_\Kcal p),\qquad
 S(U)\coloneq Y(U)\times_\Q Y^1(\Delta_\Kcal p).
\end{equation}
We write $\Sigma^1(L)$, $S^1(L)$ and $S^1(M)_s$ for the surfaces obtained in this way from $X^1(L)$, $Y^1(L)$ and $Y^1(M)_s$, and $p_1,p_2$ for the two projections.

The Hecke operators $T_\ell$ and $U_p$ act on the cohomology of these curves, and $U_p$ acts on $q$-expansions at the cusp $\infty$ by $\sum_na_nq^n\mapsto\sum_na_{np}q^n$.
We write $T'_\ell$ and $U'_p$ for their adjoints under Poincar\'e duality.
Finally, $\comp_{\et}^{\dR}$ denotes the comparison isomorphism of Faltings--Tsuji.

\subsection{Theta and Eisenstein classes}
\label{subsecRecalledThetaClasses}

Let $\Nfrk$ be an ideal of $\Ocal_\Kcal$ prime to $p$, let $r\geq1$, and put $N_\Theta\coloneq\Delta_\Kcal\,N_{\Kcal/\Q}(\Nfrk)$.

\subsubsection{Theta classes}\label{subsecRecalledWeightTwoClasses}
For a fractional ideal $\cfrk$ of $\Kcal$ prime to $\Nfrk\pfrk$, the theta class ${}_{\cfrk}\vartheta^{\et}_{\Nfrk\pfrk^r}\in\Hrm^1_{\et}(X^1(N_\Theta p^r)_{/\Qbar},\Zp(1))$ is the class of Theorem~I.A.
It is the \'etale realization of the partial theta series \eqref{eqnIntroPartialTheta}, up to a universal unramified period.
This period depends on the trace-compatible system $\mathbf c=(c^{\ur}_n)_{n\geq1}$ of normal basis generators fixed in Subsection~\PartIref{subsecUnramifiedPeriods}, and the same system is used throughout this paper.
Let $\chi$ be an algebraic Hecke character of $\Kcal$ of infinity type $(1,0)$ and conductor dividing $\Nfrk\pfrk^r$, with values in $\Ocal$.
The $\chi$-component of the theta classes is the class
\begin{equation}\label{eqnRecallThetaChi}
 \vartheta^{\et}_{\Nfrk\pfrk^r}(\chi)\in\Hrm^1_{\et}\bigl(X^1(N_\Theta p^r)_{/\Qbar},\Ocal(1)\bigr)
\end{equation}
of Definition~\PartIref{defnWeight2Specialisations}, the \'etale realization of the theta series of $\chi$.
The group $G_\Kcal$ acts on it through the conjugate character $\chi^c$ (\emph{cf.} Lemma~\PartIref{lemGaloisActionInWt2Theta}), and $U_p$ acts on it by $\chi(\sigma_{\pfrkbar})$.

\subsubsection{The auxiliary theta class}\label{subsecRecalledAbsoluteTheta}
By Theorem~I.A, there is no open subgroup of $G_\Kcal$ that fixes the theta class.
Part~I compensates the Galois action by means of an auxiliary theta class on the curve $X^1(\Delta_\Kcal p)$.
For a character $\tau$ of $\Gal(\Kcal[\pfrk]/\Kcal)$ with values in $\Ocal^\times$, let
\begin{equation}\label{eqnRecallAuxTheta}
 b_\tau\coloneq\vartheta^{\et,-1}_\pfrk(\tau)\in\Hrm^1_{\et}\bigl(X^1(\Delta_\Kcal p)_{/\Qbar},\Ocal\bigr),\qquad
 \chi_\tau\coloneq\varepsilon_{\cyc}^{-1}\epsilon_\pfrk\tau=\omega_{\cyc}^{-1}\epsilon_{\pfrkbar}^{-1}\tau,
\end{equation}
be the conjugate theta class of Definition~\PartIref{defnInverseBranchWithCharacter} and the character through which $G_\Kcal$ acts on it \PartIeqref{eqnDefnInverseBranchGalois}.
We put $\CM_\tau\coloneq\Ocal\,b_\tau$, as in Definition~\PartIref{defnCMProjectionOfZetaElements}.
Let $\ell\nmid N_\Theta p$ be a prime which is inert in $\Kcal$ and satisfies $\ell\not\equiv-1\bmod p$, and for $i\in\{1,2\}$ let $e^{(i)}_{T_\ell}=\lim_n\bigl(1-T^{(i)}_\ell/(\ell+1)\bigr)^{n!}$, where $T^{(i)}_\ell$ is the operator $T_\ell$ on the $i$-th factor.

These projectors select the absolute lift in \eqref{eqnRecallTwistedTheta} (\emph{cf.} Proposition~\PartIref{propAbsoluteTwistedClasses}). For a fractional ideal $\cfrk'$ prime to $\pfrk$, the corresponding integral auxiliary class ${}_{\cfrk'}\vartheta^{\et,-1}_\pfrk$ is defined in Definition~\PartIref{defnInverseWeight2Specialisations}.

\subsubsection{Eisenstein classes}\label{subsecRecalledEisensteinClasses}
Let $(\alpha,\beta)$ be a non-zero element of $(\Q/\Z)^2$ which is killed by an integer $L\geq1$, and let $c_\circ$ be an integer prime to $6L$.
The Eisenstein class ${}_{c_\circ}F^{\et}(\alpha,\beta)\in\Hrm^1_{\et}(Y(L)_{/\Q},\Zp(1))$ of Theorem~\PartIref{thmConstructionEisensteinClasses} and Subsection~\PartIref{subsecAbsoluteEisClasses} is the negative of the Kummer class of the Siegel unit ${}_{c_\circ}g_{\alpha,\beta}$.
Its de Rham realization is the smoothed Eisenstein series of weight two ${}_{c_\circ}F(\alpha,\beta)=c_\circ^2F^{(2)}_{\alpha,\beta}-F^{(2)}_{c_\circ\alpha,c_\circ\beta}$ of Kato \cite[\S3]{katoPadicHodgeThoery2004}.
The smoothing integer $c_\circ$ is always prime to $6p$ and to the levels under consideration.
Let $N\geq1$ be an integer prime to $p$ and let $m\geq1$.
The classes ${}_{c_\circ}G^{\et}_{Np^m}(1,0;1)$ and ${}_{c_\circ}H^{\et}_{Np^m}(1,0;1)$ of Definitions~\PartIref{defnModifiedKatoEisTame} and~\PartIref{defnTwistedHybridClassesHVariant} are defined on the curve $Y\begin{psmallmatrix}1+Np^m\hat\Z&p^m\hat\Z\\ N\hat\Z&\hat\Z\end{psmallmatrix}$, with coefficients in $\Zp(1)$ and in $\Ocal[\zeta_N](1)$, respectively.
For the normalizations of the Eisenstein series and their primitives, see Appendix~A of Part~I.

\subsection{The universal Euler system}
\label{subsecRecalledEulerSystems}

We fix integers $M,s\geq1$ with $p\nmid M$, an integer $c_\circ$ prime to $6M\Delta_\Kcal p$, an ideal $\Nfrk$ of $\Ocal_\Kcal$ prime to $Mpc_\circ$, a fractional ideal $\cfrk$ prime to $\Nfrk\pfrk$ and a character $\tau$ of $\Gal(\Kcal[\pfrk]/\Kcal)$.
For $r\geq1$, we put $N_{\mathrm{hyb}}\coloneq\operatorname{lcm}(M,N_\Theta)$ and $m\coloneq\max(r,s)$.
One forms the cup product of an absolute theta class with an Eisenstein class of tame level $N_{\mathrm{hyb}}$, one pushes the resulting \emph{hybrid class} forward to tame level $M$, and one applies the \'etale Abel--Jacobi map $\AJ_{\et}$ of Subsection~\PartIref{subsectionAbelJacobi}.
The second K\"unneth component of the resulting class lies in the line $\CM_\tau$ (\emph{cf.} Lemma~\PartIref{lemZetaElementIsCMSecondFactor}).
Since $\varepsilon_{\cyc}\chi_\tau=\epsilon_\pfrk\tau$, the generator $b_\tau$ identifies the resulting Galois cohomology class with a class valued in the \'etale cohomology of a modular curve with coefficients in $\Ocal(1)$ and twisted by $\epsilon_\pfrk\tau$.

\subsubsection{Hybrid classes and zeta elements}\label{subsecRecalledPTower}
The theta class is the \emph{twisted} theta class
\begin{equation}\label{eqnRecallTwistedTheta}
 \prescript{\tau}{\cfrk}{\bm{\theta}}^{\abs}_{\Nfrk\pfrk^r,m},\qquad\text{the absolute lift of}\qquad
 w_{N_\Theta p^m}\circ U_p^{-m}\circ V^*_{N_\Theta p^m}\bigl(p_1^*\,{}_{\cfrk}\vartheta^{\et}_{\Nfrk\pfrk^r}\cup p_2^*\,b_\tau\bigr),
\end{equation}
where the three operators act on the first factor (\emph{cf.} Definition~\PartIref{defnTwistedThetaClasses} and Proposition~\PartIref{propAbsoluteTwistedClasses}).

The twist changes the Galois action: the twisted class is fixed by $\Gal(\Qbar/\Kcal[\Nfrk\pfrk^r])$ (\emph{cf.} Lemma~\PartIref{lemGaloisInvariance}), and the twisted classes are compatible with the push-forward maps along the tower of modular curves (\emph{cf.} Lemma~\PartIref{lemTwistedThetaTraceCompatible}).
The Eisenstein factor of the hybrid class is the class ${}_{c_\circ}G^{\et}_{N_{\mathrm{hyb}}p^m}(1,0;1)$ of Subsubsection~\ref{subsecRecalledEisensteinClasses}, and we recall its relation with the Siegel units ${}_{c_\circ}g_{\alpha,\beta}$ of Kato \cite[\S1]{katoPadicHodgeThoery2004}.
For a smooth variety $Y$ over a field of characteristic zero, we write $\partial_{\Kum}:\Ocal(Y)^\times\to\Hrm^1_{\et}(Y,\Zp(1))$ for the Kummer map.
Let $N'\geq1$ be an integer prime to $p$, let $a,b,c$ be integers with $p\nmid a$, and let $a'$ be an integer such that $a'\equiv a$ modulo $p^m$ and $a'\equiv c$ modulo $N'$.
By the construction of the Eisenstein classes (\emph{cf.} Theorem~\PartIref{thmConstructionEisensteinClasses} and Definition~\PartIref{defnAbsoluteEtaleGH}), we have ${}_{c_\circ}F^{\et}(\alpha,\beta)= - \partial_{\Kum}\bigl({}_{c_\circ}g_{\alpha,\beta}\bigr)$ and
\begin{equation}\label{eqnRecallGIsKummer}
\begin{aligned}
 {}_{c_\circ}G^{\et}_{N_{\mathrm{hyb}}p^m}(1,0;1)=-\frac1{N_{\mathrm{hyb}}}\,\partial_{\Kum}\Bigl({}_{c_\circ}g_{1/N_{\mathrm{hyb}}p^m,\,0}\bigl(q^{N_{\mathrm{hyb}}}\bigr)\Bigr).
\end{aligned}
\end{equation}
The de Rham realization of this class is the differential
\[
 {}_{c_\circ}G_{N_{\mathrm{hyb}}p^m}(1,0;1)\,dq/q=-N_{\mathrm{hyb}}^{-1}\,d\log\,{}_{c_\circ}g_{1/N_{\mathrm{hyb}}p^m,0}(q^{N_{\mathrm{hyb}}})
\]
of Equation~\PartIeqref{eqnPrimitiveOfGEis}.
Therefore, the Eisenstein factor is the one of Kato's Euler system \cite[\S2]{katoPadicHodgeThoery2004}, and the classes ${}_{c_\circ}G^{\et}_{N_{\mathrm{hyb}}p^m}(1,0;1)$, for $m\geq1$, are compatible for the trace maps by the distribution relations of the Siegel units (\emph{cf.} \cite[Lemma~1.7]{katoPadicHodgeThoery2004}, Proposition~\PartIref{propDistributionRelationF}).
The hybrid class is the class
\begin{equation}\label{eqnRecallHybrid}
\begin{aligned}
  &\prescript{\tau}{\cfrk,c_\circ}{G\Theta}_{\Nfrk\pfrk^r,Mp^s}\coloneq(\pi_{N_{\mathrm{hyb}}p^m/Mp^s})_*\Bigl(\prescript{\tau}{\cfrk}{\bm{\theta}}^{\abs}_{\Nfrk\pfrk^r,m}\cup p_1^*\,{}_{c_\circ}G^{\et}_{N_{\mathrm{hyb}}p^m}(1,0;1)\Bigr)\\
  &\qquad {}\in\Hrm^3_{\et}\bigl(S^1(M)_s/\Kcal[\Nfrk\pfrk^r],\Ocal(2)\bigr)
\end{aligned}
\end{equation}
of Definition~\PartIref{defnTwistedHybridClasses}, where both factors are pulled back to $S^1(N_{\mathrm{hyb}})_m$ and $\pi_{N_{\mathrm{hyb}}p^m/Mp^s}$ is the forgetful map to $S^1(M)_s$.
The class $\prescript{\tau}{\cfrk,c_\circ}{H\Theta}_{\Nfrk\pfrk^r,Mp^s}$ is defined by the same formula with ${}_{c_\circ}H^{\et}$ in place of ${}_{c_\circ}G^{\et}$ (\emph{cf.} Definition~\PartIref{defnTwistedHybridClassesHVariant}).
The Abel--Jacobi images of the classes $G\Theta$ and $H\Theta$ are the zeta elements
\[
\begin{aligned}
  &\prescript{\tau}{\cfrk,c_\circ}{\Zcal}_{\Nfrk\pfrk^r,Mp^s},\ \ \prescript{\tau}{\cfrk,c_\circ}{\Zcal}^{\aux}_{\Nfrk\pfrk^r,Mp^s}\ \in\ \Hrm^1\bigl(\Kcal[\Nfrk\pfrk^r],T^\tau_s\bigr),\\
  &T^\tau_s=\Hrm^1_{\et}\bigl(Y^1(M)_s/\Qbar,\Ocal(1)\bigr)(\epsilon_\pfrk\tau),
\end{aligned}
\]
of Definitions~\PartIref{defnTraceCompatibleZeta} and~\PartIref{defnCMProjectionOfZetaElements}.
The classes $\prescript{\tau}{\cfrk,c_\circ}{\Zscr}_{\Nfrk\pfrk^r,Mp^s}$ of Theorem~I.B are linear combinations of zeta elements of this kind, and their base classes are the classes $\Zcal^{\aux}$ (\emph{cf.} Theorem~\PartIref{thmEulerSystemAtPfrk}).
We write $\prescript{\tau}{\cfrk,c_\circ}{\Zscr}_{\Nfrk\pfrk^\infty,Mp^s}$ for their limit over $r$ (\emph{cf.} Definition~\PartIref{defnInfiniteLevelEulerSystems}).

\section{The critical explicit reciprocity law}\label{secCriticalERL}

We compute the dual exponential at $\pfrk$ of the critical twist of the universal zeta element. Here $r$ indexes the ray class fields $\Kcal[\Nfrk\pfrk^r]$, and $s$ specifies the modular curve level $Y^1(M)_s$.
We move the computation to $p$-adic geometry and characterize our classes on a well-behaved subset of the modular curve.
We start with a description of the local \'etale classes that constitute the Euler system.
This description is crucial for the calculation and is the technical heart of this section.

        \paragraph{Organization of the section}
The guiding idea is that, in the geometric situations considered here, the computation of the dual exponential is local on the adic space attached to the modular curve.
More precisely, if $X$ is a geometrically connected smooth proper variety of dimension $d$ over a local field $L$ and $T=\Hrm^d_{\et}(X_{\overline L},\Zp(d))$ is the corresponding lattice, then the target of the dual exponential is identified with
\[
  \Hrm^0(L,T\otimes_{\Zp}\BdR^+)
  =
  \Hrm^0(X,\Omega_X^d)\otimes_L \widehat L .
\]
The dual exponential is then obtained by passing to cohomology with $\BdR^+$-coefficients and inverting the 'cup product with $\log(\epsilon_{\cyc})$' map.
Therefore, once the localized Euler-system class has been written as an explicit $\BdR^+$-valued cocycle, its dual exponential may be read as a global differential form. Such a form is determined by its restriction to any non-empty admissible open subset.
On the modular-curve component containing $\infty$, we choose a closed $p$-adic ball around this cusp, as in Subsection~\ref{subsectionAdicDiscs}. On the other components we use its translates, in accordance with the componentwise $q$-expansion principle.
This is the same local philosophy underlying Colmez's computation of the dual exponential of the Beilinson--Kato element \cite{colmez2004conjecture}, while Kato's original calculation \cite{katoPadicHodgeThoery2004} realizes a very similar local principle by working directly with the function field of the curve.

The first part of the section supplies the key local inputs.
The Eisenstein and theta classes constructed in Sections~\PartIref{secEisensteinClasses} and~\PartIref{secThetaClasses} are identified with images of the $p$-adic Eichler--Shimura map in Definition~\ref{defnEisThetaBigDeRham} and Proposition~\ref{propBdRClassesAreEichlerShimura}.
After restriction to the $\infty$-cusp ball, Proposition~\ref{propPrimitiveColmezWang} and Proposition~\ref{propExplicitCocycleThetaAndEis} express these classes by explicit cocycles attached to the $q$-expansion of their primitives.
The normalized trace (\emph{cf.} Proposition~\ref{propNormalizedTraceIsIso}) and the computation in Lie algebra cohomology carried out in Subsubsection~\ref{subsectionLieAlgebraCoho}, especially Propositions~\ref{propDelta2} and~\ref{propIdentifyingH2WithQExp}, then turn the resulting analytic two-cocycle into a $q$-series.
The critical deformation is expressed as a Soul\'e twist as Subsubsection~\ref{subsectionSoule}. Proposition~\ref{propLimitSouleTwist} then identifies this deformation with the determinant twist of the cup product of the two measure-valued classes.
These ingredients make it possible to compute Colmez's geometric dual exponential in Proposition~\ref{propDualExponentialLimitFormulaGeometric} and Corollary~\ref{corFinalCalculationOfBigEXP}.
The comparison with the usual Bloch--Kato dual exponential is given in Proposition~\ref{propCompatibilityOfColmezExpAndTheUsualOne}. Theorem~\ref{thmCriticalERL} is then deduced from this comparison.
Subsection~\ref{subsecHigherWeight} deforms the Euler system to the modular forms of higher weight by means of moment maps, and it proves the corresponding reciprocity law (\emph{cf.} Theorem~\ref{thmCriticalERLHigherWeight}).
Finally, Subsection~\ref{ssCriticalLValues} projects the dual exponential to the $f$- and $\chi$-isotypic components. Theorem~\ref{thm_ERL_L_value} expresses this projection in terms of a Rankin--Selberg $L$-value, and Corollary~\ref{corCriticalNonVanishing} characterizes its non-vanishing.
Subsection~\ref{subsecReflected} treats the \emph{reflected classes}\footnote{The existence of this classes is based on a "functional equation" principle of Euler systems due to Kato.}, which are attached to the other end of the critical strip and which remove the condition at $p$ of Subsection~\ref{ssCriticalLValues}.

        \subsection{Eisenstein and theta local cohomology classes}

        In this subsection we explicitly describe the Eisenstein (see Section \PartIref{secEisensteinClasses}) and theta \'etale classes (see Section \PartIref{secThetaClasses}) from a local point of view: we characterize their images in the cohomology of the base change of the modular curve to an extension of $\Qp$.

        \subsubsection{Logarithmic adic spaces}
We first introduce notation for adic logarithmic schemes and logarithmic cotangent complexes.
Our main references for what follows are \cite{koshikawa-yao:log-prismatic-II:2023}, and \cite{diao-yao:log-ainf:2024}.
We assume that all our adic spaces $X$ are \'etale sheafy, in the terminology used in~\cite[Appendix A]{diao-lan-liu-zhu:log-adic:2023}, so that $X$ endowed with the \'etale topology is a site $X_{\et}$. Then $X_\et$ carries the structure sheaf $\Ocal_{X_\et}$.
A pre-logarithmic ring consists of a ring $R$, a monoid $M_R$ and a morphism of monoids $\alpha_R: M_R \to (R, \times)$, where $(R, \times)$ is the multiplicative monoid underlying $R$.
We say that a pre-logarithmic ring is logarithmic when $\alpha_R$ induces an isomorphism $ \alpha_R^{-1}R^\times \overset{\sim}{\to } R^\times$.
We often denote (pre-)logarithmic rings by $ \underline{R}$.
If $u: \underline{S} \to \underline{R}$ is a map of pre-logarithmic rings, we denote by $\Omega^{i, \log}_{\underline{R}/\underline{S}} = \wedge^i \Omega^{1, \log}_{\underline{R}/\underline{S}}$ the logarithmic differentials (see \cite[\S 3.2]{diao-lan-liu-zhu:log-adic:2023}).

A pre-logarithmic adic space is an adic space $X$ endowed with a sheaf of monoids $\Mcal_X$ and a morphism of multiplicative monoids $\alpha_X : \Mcal_X \to (\Ocal_{X_\et}, \times)$.
A pre-logarithmic adic space $X$ is logarithmic when $\alpha_X$ induces an isomorphism $\alpha_X^{-1}\Ocal_{X_\et}^\times \overset{\sim}{\to}\Ocal_{X_\et}^\times $.
Then for any \'etale $U \to X$, we have that $\Ocal_{X_{\et}}(U)$ is naturally endowed with a structure of a (pre)-logarithmic ring \textit{via} $\alpha_U: \Mcal_X(U)\to \Ocal_{X_\et}(U)$.
If $Y \to X$ is a map of pre-logarithmic adic spaces, we denote by $\Omega^{i, \log}_{Y/X}$ the sheaf of (relative) logarithmic differentials.
We refer to \cite[Definition 2.2.2]{diao-lan-liu-zhu:log-adic:2023} for additional vocabulary concerning logarithmic adic spaces, which we will use freely in the rest of the section.

For a logarithmic adic space ${X}$, there are the associated Kummer \'etale site $X_{\ket}$ and pro-Kummer \'etale site $X_{\proket}$ (see \cite[\S 4, \S 5]{diao-lan-liu-zhu:log-adic:2023}).
As in the \'etale case, following \cite[Definition 5.4.1]{diao-lan-liu-zhu:log-adic:2023}, when the logarithmic structure on $X$ is fs, $X_{\proket}$ carries integral structure sheaves ${\Ocal}_{X_\proket}^+$ and $\widehat{{\Ocal}}_{X_\proket}^+$ along with the structure sheaf $\Ocal_{X_{\proket}}$.
Moreover, there is a sheaf of monoids $\Mcal_{X_\proket}$ and a structure morphism $\alpha_X:\Mcal_{X_\proket}\to (\Ocal_{X_\proket}, \times)$.
We denote by $\underline{\Ocal}_{X_\proket}$ the structure sheaf viewed as a sheaf of logarithmic rings on $X_\proket$, and we employ similar notation for $\widehat{\Ocal}_{X_\proket}$.
When the underlying site is clear, we simply write $\Ocal_{X}$ for the structure sheaf.
For example, we write $\Hrm^i_{\proket}(X, \Ocal_{X})$ instead of $\Hrm^i(X_{\proket}, \Ocal_{X_\proket})$ for the sheaf cohomology of $\Ocal_{X_\proket}$ on the site $X_{\proket}$.

We also have a notion of logarithmic formal schemes: if $\mathscr{X}$ is an admissible formal scheme (we use the convention fixed in~\cite[\S 1.4]{zavyalov2024modppoincaredualitypadic} for the meaning of `admissible'), a pre-logarithmic structure on $\mathscr{X}_\et$ is the data of a sheaf of monoids $\Mcal_{\Xscr}$ and a morphism of monoids $\alpha_{\mathscr{X}}: \Mcal_{\Xscr}\to (\Ocal_{\Xscr},\times)$.
The pre-logarithmic structure is logarithmic when $\alpha_{\mathscr{X}}$ induces an isomorphism $\alpha^{-1}\Ocal_{\mathscr{X}}^\times \simeq \Ocal_{\mathscr{X}}^\times$.
We denote by $\underline{\Ocal}_{\Xscr}$ the sheaf of logarithmic rings on $\Xscr_\et$ afforded by $\Mcal_{\Xscr}\to \Ocal_{\Xscr}$.
If $X$ is the adic rigid analytic generic fibre of $\mathscr{X}$ then the logarithmic structure on $\mathscr{X}$ induces a logarithmic structure on $X$.

        \subsubsection{Analytification of modular curves}

        We start by introducing several topologies which we use to study the cohomology of the modular curve as an adic space.

        For a log-smooth scheme $Z$ over $\Qp$, we consider the (pro-)\'etale and (pro-)Kummer-\'etale topologies on $Z$, and we denote the corresponding sites by $Z_{\bullet}$, where $\bullet \in \{ \et,\proet, \ket, \proket\}$.
There are natural projections of sites that fit into the commutative diagram:
        \[ \begin{tikzcd} Z_{\proket} \arrow[r]\arrow[d]& Z_{\ket} \arrow[d]\\
        Z_{\proet} \arrow[r, "\nu_{Z}"]& Z_{\et}. \end{tikzcd} \]
        For a log-adic space $\Zcal$ we have similarly defined and denoted sites \cite[Section 4.1, 5.1]{diao-lan-liu-zhu:log-adic:2023}.
We systematically denote by calligraphic letters the adic spaces attached to schemes by the analytification functor, which is denoted by $\lambda: Z_{\bullet} \to \Zcal_{\bullet}$ in~\cite{Diao2023,diao-lan-liu-zhu:log-adic:2023}.

        If $ \Fcal$ is an \'etale sheaf on $Z$, then we have \[ \Hrm^i(Z_{\et}, \Fcal) = \Hrm^i(Z_{\proet}, \nu_Z^{-1}\Fcal)\] by Lemma 19.6 of \cite[\href{https://stacks.math.columbia.edu/tag/099R}{Tag 099R}]{stacks-project}.
Moreover $\nu_Z^{-1}$ induces a fully faithful embedding of the category of \'etale sheaves on $Z$ to pro\'etale sheaves on $Z$ by Lemma 19.5 of \loccit{} Therefore, \'etale sheaves on $Z$ may be regarded as pro\'etale sheaves on $Z$.
Denote by $\hat{\Z}_p = \varprojlim \underline{\Z/p^n\Z}$ the constant pro\'etale sheaf on $Z$.
By Lemma 19.8 of \loccit, we have $$\Hrm^i(Z_{\proet}, \hat{\Z}_p) = \varprojlim_n \Hrm^i(Z_{\et}, \Z/p^n\Z) = \Hrm^i_{\et}(Z, \Zp).$$ Similarly define $\hat{\Z}_p(1) = \varprojlim_n \mubf_{p^n}$.
Analogous results hold for adic spaces and (pro)-Kummer-\'etale sites (see \cite[\S 5.1.6, 5.1.7, 5.1.8]{diao-lan-liu-zhu:log-adic:2023}).

        In this section we are interested in the case where $Z \hookrightarrow \overline{Z}$ is an open subset of a proper scheme $\overline{Z}$ such that $D \defeq \overline{Z} - Z $ is a normal-crossings divisor, for example an open modular curve $Z=Y$.
Equip $\overline Z$ with the divisorial log structure of $D$ and $Z$ with its restriction, which is trivial.
        \begin{prop}\label{propComparisonTheoremToAdicSpaces}
            Let $Z$ and $\overline{Z}$ be as above.
For any $i \in \Z_{\geq 0}$, there are canonical isomorphisms
            \[ \begin{tikzcd} \Hrm^i\big(Z_{\et}, {\Z}_p(1) \big)\arrow[d, "\sim"] \arrow[r, "\sim"]& \Hrm^i\big(\overline{Z}_\ket, \Zp(1)\big) \arrow[d, "\sim"]\\
            \Hrm^i\big( \Zcal_\et, \Zp(1) \big) \arrow[r, "\sim"]& \Hrm^i\big(\overline{\Zcal}_{\ket}, \Zp(1)\big)\end{tikzcd} \]
            which induce an isomorphism
            \[ \begin{tikzcd}
                \Hrm^i\big( Z_{\et}, \Zp(1)\big) \arrow[r, "\sim"]& \Hrm^i\big(\overline{\Zcal}_{\proket}, \hat{\Z}_p(1)\big).
            \end{tikzcd}\]
        \end{prop}
        \begin{proof}
            While the top horizontal isomorphism is a consequence of Theorem 7.4 of \cite{illusie2002overview}, the left vertical and the bottom horizontal ones follow from \cite[Proposition 2.1.4, Theorem 3.8.1]{huber1996etale} and \cite[Corollary~4.6.7]{diao-lan-liu-zhu:log-adic:2023}, respectively, first with $\Z/p^n\Z$-coefficients. Over algebraically closed fields, the passage to integral coefficients follows from~\cite[Corollary~6.3.4]{diao-lan-liu-zhu:log-adic:2023}, because the finiteness of the torsion cohomology implies the Mittag--Leffler condition. The arithmetic comparison then follows by applying continuous Galois descent to these compatible geometric comparisons.
            The last claim follows from the isomorphism  \[ \begin{tikzcd}
                \Hrm^i\big( \overline{\Zcal}_{\ket}, \Zp(1)\big) \arrow[r, "\sim"] & \Hrm^i\big(\overline{\Zcal}_{\proket}, \hat{\Z}_p(1)\big)
            \end{tikzcd}\] provided by Proposition 5.1.7 of \cite{diao-lan-liu-zhu:log-adic:2023}.
        \end{proof}

        \subsubsection{The \text{$p$}-adic Eichler--Shimura map}\label{subsecPadicEichlerShimura}
         In this section, we review the theory of a $p$-adic Eichler--Shimura map that allows one to view modular forms as \'etale classes over local fields.
Our main reference is \cite{colmez2024unefactorisationlacohomologie}.
We first introduce the relevant notation.
Let $L\subset\Cp$ be an algebraic extension of $\Qp$.
Let $\Ycal$ and $\Xcal$ be the adic analytifications over $L$ of $Y=Y^1(N)_r$ and $X=X^1(N)_r$, respectively.
We regard $\Xcal$ as a log-adic space with logarithmic structure defined by the cuspidal divisor (see Example 2.1.2 of \cite{Diao2023} or Example 2.3.17 of \cite{diao-lan-liu-zhu:log-adic:2023}).

        Let $f: \Ecal \to \Ycal$ be the universal elliptic curve over $\Ycal$.
Define the relative de Rham and \'etale realizations separately by
\[
 \Hscr_{\dR}=R^1f_*\Omega^\bullet_{\Ecal/\Ycal},\qquad
 \Hscr_{\et}=R^1f_*\Qp.
\]
In degree two put
\[
 \Hscr^2_{\dR}=R^2f_*\Omega^\bullet_{\Ecal/\Ycal},\qquad
 \Hscr^2_{\et}=R^2f_*\Qp.
\]
Both sheaves are invertible in their respective categories.
Note that $\Hscr^2_\et \simeq \Qp(-1)$.
For integers $k\geq 0$ and $j$, define \[ W_{k,j}^{\bullet} = \Sym^k \Hscr_\bullet \otimes (\Hscr^2_\bullet)^{-j},\] where $\bullet \in \{\dR, \et\}$.
Similarly define $\omega^{k,j} = \omega^{\otimes k} \otimes (\Hscr^2_{\rm dR})^{-j}$ which is a subsheaf of $W_{k,j}^{\dR}$.

        Note that $\Hscr_{\dR}$ is endowed with the Gauss--Manin connection $\nabla$ and $\omega = f_*(\Omega^1_{\Ecal/\Ycal})$ is a subsheaf of $\Hscr_{\dR}$.
We obtain a two step filtration on $\Hscr_{\dR}$ given by
        \[ \Filt^0 \Hscr_{\dR} = \Hscr_{\dR}, \quad \Filt^1 \Hscr_{\dR} = \omega, \quad \Filt^2 \Hscr_{\dR} = 0. \]
        Since $\Hscr_\dR^2 = \wedge^2 \Hscr_\dR$, the induced filtration on $\Hscr^2_{\dR}$ is a one step filtration
        \[ \Filt^1 \Hscr^2_{\dR} = \Hscr^2_{\dR}, \quad \Filt^2 \Hscr^2_{\dR} = 0.\]
        By the Kodaira--Spencer isomorphism, we have \[ \omega^{2,1} \simeq \Omega^1_{\Ycal}\] and so the Gauss--Manin connection can be viewed as a map \[ \nabla: W_{k,j}^{\dR} \longrightarrow  W_{k+2, j+1}^{\dR}.\]

       We now introduce relevant $p$-adic Hodge theoretic period sheaves on the pro-\'etale site of $\Ycal$ and $\Xcal$.
Our main references are \cite{Scholze_2013}, \cite{Diao2023} and \cite{Pan2022}.

       Let $\Obb_{\dR,\log}$ be the structural logarithmic de Rham sheaf on $\Xcal_{\proket}$.
It is equipped with a decreasing filtration and a logarithmic connection
       \[ \nabla: \Obb_{\dR,\log} \longrightarrow \Obb_{\dR,\log}\otimes_{\Ocal_{\Xcal}}\Omega^1_{\Xcal}(\log), \]
       where $\Omega^1_{\Xcal}(\log)$ denotes differentials with at most logarithmic poles along the cusps.
Denote by $\Obb_{\dR,\log}^+$ its positive version, in which Fontaine's period $t$ is not inverted, and put $\Abb_{\mathrm{inf}}=W((\widehat{\Ocal}_{\Xcal}^+)^{\flat})$.
We reserve $\Bb_{\mathrm{inf}}$, $\Bb_{\dR}$, and $\Bb_{\dR}^+$ for the coefficient period sheaves.
The sheaves $\Ocal_{\Xcal}$ and $\widehat{\Ocal}_{\Xcal}$ denote the structural and completed structural sheaves on $\Xcal_{\proket}$ (see the beginning of Section 2.2 of \cite{Diao2023}).

       The canonical map $\Abb_{\mathrm{inf}}\to\widehat{\Ocal}_{\Xcal}^+$ induces the filtration $\Filt^a\Bb_{\dR}^+=\ker(\theta_{\mathrm{inf}})^a\Bb_{\dR}^+$ (see Definitions 2.2.3 and 2.2.10 of \cite{Diao2023}).
On $\operatorname{Spa}(\Cp,\Ocal_{\Cp})$ with trivial logarithmic structure, the global sections of $\Bb_{\dR}$ are Fontaine's ring $\BdR$, and similarly for the other coefficient sheaves.
The connection on $\Obb_{\dR,\log}^+$ is $\Bb_{\dR}^+$-linear and extends the universal derivation on $\Ocal_{\Xcal}$.

       \begin{lemm}\label{lemTateTwistandBdR}
            For all $r \geq 0$, there is a canonical map
           \[\hat{\Z}_p(r) \longrightarrow \Filt^r \Bb_{\dR}^+\] of pro-Kummer-\'etale sheaves on $\cX$.
On taking the $r$th graded piece, its $\widehat{\Ocal}_{\Xcal}$-linearization is an isomorphism:
           \[ \mathrm{gr}^r \Bb_{\dR} = \widehat{\Ocal}_{\Xcal}(r).\]
       \end{lemm}
      \begin{proof}
           Let $L_{\cyc}$ be the completion of the compositum of $L$ with $\Qp(\zeta_{p^\infty})$.
The compatible roots of unity of Subsubsection~\ref{subsecRecalledFields} define
\begin{equation}\label{eqnCriticalEpsilon}
 \epsilon\coloneq(1,\zeta_p,\dots,\zeta_{p^r},\dots)\in\Ocal_{L_{\cyc}}^{\flat}\subset\Ocal_{\Cp}^{\flat}.
\end{equation}
The Teichm\"uller lift of $\epsilon$ defines a section $[\epsilon]\in\Abb_{\mathrm{inf}}(\Xcal_{L_{\cyc}})$ by pull-back from $\Spa(L_{\cyc},\Ocal_{L_{\cyc}})$.
Its logarithm $t=\log[\epsilon]$ belongs to $\Filt^1\Bb_{\dR}^+$ and satisfies $\sigma(t)=\varepsilon_{\cyc}(\sigma)t$.
Therefore, the rule $\underline{\zeta}_p^{\otimes r}\mapsto t^r$ defines a $G_L$-equivariant morphism $\hat{\Z}_p(r)\to\Filt^r\Bb_{\dR}^+$ on the pro-Kummer-\'etale site.
The assertion on the graded piece follows from $\mathrm{gr}^r\Bb_{\dR}^+\simeq\widehat{\Ocal}_{\Xcal}(r)$, as in \cite[Proposition 6.7]{Scholze_2013}.
      \end{proof}

      For $r \geq 0$, define
       \[ \Ocal\C_{\log}(r) \defeq \gr^r \Obb_{\dR,\log}^+. \]

       We now recall the log Faltings' extension as defined in Corollary 2.4.5 of \cite{Diao2023} (see also \cite[Section 4.2.1]{Pan2022}).
By Corollary 2.4.2 of \cite{Diao2023}, there is a short exact sequence
       \begin{equation}\label{eqnPoincareLemma}
           0 \longrightarrow \Bb_{\dR}^+ \longrightarrow \Obb_{\dR, \log}^+ \overset{\nabla}{\longrightarrow} \Obb_{\dR, \log}^+ \otimes_{\Ocal_\Xcal} \Omega^1_\Xcal(\log) \to 0
       \end{equation}
       of sheaves on $\Xcal_{\proket}$.
This exact sequence is usually called the Poincar\'e lemma exact sequence.
As in~\cite{colmez2024unefactorisationlacohomologie}, we use the convention that $\Omega^1_\Xcal(\log)$ has the trivial filtration concentrated in degree $1$, and that $\Obb_{\dR, \log}^+ \otimes_{\Ocal_\Xcal} \Omega^1_\Xcal(\log)$ has the tensor product filtration.
For any $r \geq 1$, since $\nabla$ satisfies Griffith's transversality, we have
     \begin{equation}\label{eqnFilteredPoincare}
         0 \longrightarrow \Filt^r \Bb_{\dR}^+ \longrightarrow \Filt^r\Obb_{\dR, \log}^+ \longrightarrow \Filt^{r-1}\Obb_{\dR, \log}^+ \otimes_{\Ocal_\Xcal} \Omega^1_\Xcal(\log) \to 0 \end{equation} (see \cite[Corollary 2.4.2 (3)]{Diao2023}).
Taking graded pieces, we obtain \textit{Faltings' extension}:
     \begin{equation}\label{eqnFaltingsExtension}
         0 \longrightarrow \widehat{\Ocal}_{\Xcal}(1) \longrightarrow \Ocal\C_{\log}(1) \overset{\nabla}{\longrightarrow}\widehat{\Ocal}_{\Xcal} \otimes_{\Ocal_\Xcal} \Omega^1_{\Xcal}(\log) \longrightarrow 0.
     \end{equation}
     This extension induces a canonical map:
     \begin{equation}\label{eqnFaltingsMap}
     \Falt: \Hrm^0(X, \Omega^1_X(\log))\otimes_{L}\Cp \longrightarrow \Hrm^1_{\proket}(\Xcal_{\Cp}, \widehat{\Ocal}_{\Xcal_{\Cp}}(1))
     \end{equation}

     By Theorem~\ref{propPrimitiveComparisonTheorem} below, there is a geometric identification
\[
 \Hrm^1_{\proket}(\Xcal_{\Cp},\widehat{\Ocal}_{\Xcal_{\Cp}}(1))
 \simeq\Hrm^1_{\proket}(\Xcal_{\Cp},\Qp(1))\otimes_{\Qp}\Cp.
\]
We thus often view $\Falt$ as a map:
     \[ \Falt: \Hrm^0(X, \Omega^1_X(\log))\otimes_{L}\Cp \longrightarrow  \Hrm^1_{\proket}(\Xcal_{\Cp}, \Qp(1))\otimes_{\Qp}\Cp. \]

     \begin{theo}[Faltings' Primitive Comparison Theorem]\label{propPrimitiveComparisonTheorem}
         Let $\Xcal$ be a proper smooth log-adic space over $\Spa(\Cp, \Ocal_{\Cp})$.
The natural map $\hat{\Z}_p \to \widehat{\Ocal}_{\Xcal}^+$ induces an almost isomorphism:
         \[ \Hrm^i_{\proket}(\Xcal, \hat{\Z}_p)\otimes_{\Zp}\Ocal_{\Cp} \xrightarrow{\, \sim^a\, } \Hrm^i_{\proket}(\Xcal, \widehat{\Ocal}_{\Xcal}^+).\]
         In particular, the natural map
         \[  \Hrm^i_{\proket}(\Xcal, \Qp)\otimes_{\Qp}\Cp \xrightarrow{\sim} \Hrm^i_{\proket}(\Xcal, \widehat{\Ocal}_{\Xcal}) \]
         is an isomorphism.
     \end{theo}
     \begin{proof}
         This is \cite[Theorem 6.2.1]{diao-lan-liu-zhu:log-adic:2023}.
     \end{proof}

   \begin{rema}\label{rmqAlmostOModules}
       We refer the reader to \cite{gabberAlmostRingTheory2002} for the foundations of 'almost' mathematics.
   \end{rema}

     Let $\Gcal \to \Xcal$ be the generalized elliptic curve over $\Xcal$, whose pull-back to $\Ycal$ is $\Ecal$.
At the cusps, $\Hscr_{\dR}$ is extended by the canonical logarithmic de Rham bundle of the generalized elliptic curve, with its logarithmic Gauss--Manin connection. The sheaf $\Hscr_{\et}$ is extended as the corresponding Kummer-\'etale local system.
For simplicity of notation we denote these extensions by the same symbol, likewise for $W_{k,j}^\bullet$.
Then $W_{k,j}^\et$ is a sheaf on $X_{\ket}$, the Kummer-\'etale site of $\Xcal$ (see \cite[p.~11]{Diao2023}).
Let $\nu: X_{\proket} \to X_{\ket}$ be the natural projection of sites and
     we also denote by $W_{k,j}^\et$ the pro-Kummer-\'etale sheaf $\nu^* W_{k,j}^\et$.
This notation is justified as the pull-back by $\nu$ identifies the pro-Kummer \'etale cohomology of $\nu^*W_{k,j}^\et $ and the Kummer \'etale cohomology of $W_{k,j}^\et$ (see \cite[Proposition 5.1.6, 5.1.7, Corollary 5.1.8]{diao-lan-liu-zhu:log-adic:2023} generalizing \cite[Corollary 3.17]{Scholze_2013}).

     Tensoring the Poincar\'e lemma exact sequence \eqref{eqnPoincareLemma} with $W_{k,j}^\et$ and taking the long exact sequence in cohomology one obtains the $p$-adic Eichler--Shimura map:
    \begin{equation}\label{eqnEichlerShimuraAbsolute}
    \ES: \Hrm^0_{\proket}\big(\Xcal, \Obb_{\dR, \log}^+\otimes_{\Ocal_{\Xcal}} \Omega^1_{\Xcal}(\log) \otimes W_{k,j}^\et\big) \longrightarrow \Hrm^1_{\proket}\big(\Xcal, \Bb_{\dR}^+ \otimes_{\Qp} W_{k,j}^\et\big) \end{equation} (see Section 6.4.2 of \cite{colmez2024unefactorisationlacohomologie}), that is compatible with the natural filtrations on both sides.
We are mainly interested in the case $W_{k,j}^\et = \hat{\Q}_p$, that is, $k = 0$ and $j = 0$.
In this case, $\ES$ is just the connecting homomorphism associated to the Poincar\'e Lemma sequence \eqref{eqnPoincareLemma}.

    We now analyze the pull-back of the map $\ES$ to $\Xcal_{\Cp}$ in the case of trivial coefficients.
There is an identification compatible with filtrations
    \[ \Hrm^0_{\proket}(\Xcal_{\Cp},\Obb_{\dR,\log}\otimes_{\Ocal_\Xcal}\Omega^1_{\Xcal_{\Cp}}(\log))\simeq\BdR\otimes_L\Hrm^0(X,\Omega^1_X(\log)), \]
    as in \cite[Paragraph 6.4.2]{colmez2024unefactorisationlacohomologie}.
    The filtration on $\Omega^1_X(\log)$ is concentrated in degree $1$.
Since $\Filt^0\BdR=\BdR^+$, it follows that
    \[ \Filt^1\Hrm^0_{\proket}(\Xcal_{\Cp},\Obb_{\dR,\log}\otimes_{\Ocal_\Xcal}\Omega^1_{\Xcal_{\Cp}}(\log))=\BdR^+\otimes_L\Hrm^0(X,\Omega^1_X(\log)). \]

    \begin{defi}\label{defnPadicEichlerShimura}
         We define $\ESC$ as the canonical map  \[ \ESC : \BdR^+ \otimes \Hrm^0(X, \Omega^1_{X}(\log))  \longrightarrow \Hrm^1_{\proket}(\Xcal_{\Cp}, \Filt^1\Bb_{\dR}^+) \] and we write $\ES$ for the arithmetic Eichler--Shimura map \eqref{eqnEichlerShimuraAbsolute}, where $\Xcal$ is viewed over the extension $L$ of $\Qp$.
By construction of Faltings extension, we have
         \begin{equation}\label{eqnHodgeTateIsFalt}
            \ESC \otimes_{\BdR^+, \theta} \Cp = \Falt: \Cp\otimes \Hrm^0(X, \Omega^1_{X}(\log)) \to \Hrm^1_{\proket}(\Xcal_{\Cp}, \widehat{\Ocal}_{\Xcal}(1)).
         \end{equation}
     \end{defi}

    We end this subsubsection with an explicit description of the map $\ES$ defined in Equation~\eqref{eqnEichlerShimuraAbsolute}, following~\cite[Section 6.4.3]{colmez2024unefactorisationlacohomologie}.
    \begin{lemm}\label{lemColmezWangDescr}
        Let $L/\Qp$ be finite and let $X_{/L}$ be a log-smooth curve.
Let $f\in\Hrm^0(X,\Omega^1_X(\log))$, and let $\Ucal\subset\Xcal$ be a sufficiently small open affinoid.
Choose a perfectoid pro-Kummer-\'etale Galois cover $\widetilde\Ucal\to\Ucal$, and denote its arithmetic Galois group by $G_{\Ucal}$.
Writing $f_{\Ucal}$ for the pull-back of $f$, there exists
        \[ g\in\Filt^1\Obb_{\dR,\log}^+(\widetilde\Ucal) \qquad\text{with}\qquad \nabla g=f_{\Ucal}. \]
        The restriction of $\ES(f)$ to $\Ucal$ is represented by the continuous cocycle
        \[ G_{\Ucal}\longrightarrow\Filt^1\Bb_{\dR}^+(\widetilde\Ucal),\qquad \sigma\longmapsto(\sigma-1)g. \]
        After base change to $\Cp$, the restriction of this cocycle to the geometric fundamental group represents the corresponding geometric class.
    \end{lemm}
    \begin{proof}
        Pull back the filtered Poincar\'e sequence \eqref{eqnFilteredPoincare} with $r=1$ to $\widetilde\Ucal$ and choose a lift $g$ of $f_{\Ucal}$ in $\Filt^1\Obb_{\dR,\log}^+$.
        Then the cocycle in the statement of the lemma is the usual description of the connecting homomorphism (see also~\cite[\S 6.4.3]{colmez2024unefactorisationlacohomologie}).
    \end{proof}

    \subsubsection{The dual exponential}

    In this subsubsection, we recall the Bloch--Kato dual exponential for de Rham representations.

    Let $L\subset\Cp$ be an algebraic extension of $\Qp$, and let $\widehat L$ be its completion.
The following definition is extracted from \cite{IovitaZaharescu1999GaloisBdR}.

    \begin{defi}
         We say that $L$ is deeply ramified if it is not fixed by any ramification subgroup of $G_{\Qp}$.
    \end{defi}

    In our applications, $L$ is a finite extension of the maximal unramified extension of $\Qp$, and is therefore not deeply ramified.

    \begin{lemm}\label{lemNotDeeplyRamifiedBasicLemma}
        Suppose that $L$ is not deeply ramified.
        \begin{enumerate}[a)]
            \item The natural map $\BdR^+\to\Cp$ induces canonical isomorphisms
            \[ \Hrm^i(L,\BdR^+)\xrightarrow{\sim}\Hrm^i(L,\Cp) \qquad (i\geq 0). \]
            \item $\Hrm^i(L,\Cp)=0$ for $i\geq2$.
            \item For $i\in\{0,1\}$, the group $\Hrm^i(L,\Cp)$ is one-dimensional over $\widehat L$.
            \item For every $i\geq0$ and every $n\geq1$, one has $\Hrm^i(L,\Cp(n))=0$.
        \end{enumerate}
    \end{lemm}
    \begin{proof}
        Parts b)--d) are \cite[Proposition 3.2]{IovitaZaharescu1999GaloisBdR}, and part a) follows from~\cite[Theorems 3.1(b) and 4.1]{IovitaZaharescu1999GaloisBdR}.
    \end{proof}

    \begin{rema}\label{rmqBaseChangeNotDeeplyRamified}
        Let $V$ be a de Rham $G_{\Qp}$-representation, so that
        \[ V\otimes_{\Qp}\Cp\simeq\bigoplus_w \Cp(w)\otimes_{\Qp}W_w, \qquad W_w=\Hrm^0(\Qp,V\otimes\Cp(-w)). \]
        Applying Lemma~\ref{lemNotDeeplyRamifiedBasicLemma} to each summand, we obtain an isomorphism
        \[ \Hrm^i(\Qp,V\otimes\Cp)\otimes_{\Qp}\widehat L
           \xrightarrow{\sim}\Hrm^i(L,V\otimes\Cp). \]
        In weight zero, the class $\sigma\mapsto\log(\epsilon_{\cyc}(\sigma))$ generates $\Hrm^1(\Qp,\Cp)$ and remains non-zero after restriction to $G_L$. The summands of the other Hodge--Tate weights have vanishing cohomology by Lemma~\ref{lemNotDeeplyRamifiedBasicLemma}(d).
    \end{rema}

    The following lemma is classical over finite extensions of $\Qp$\footnote{See, for example, \cite[Proposition II.5]{Berger2003BlochKatoExp}.}, and the same description extends to the algebraic extensions of $\Qp$ which are not deeply ramified.

    \begin{lemm}\label{lemDualExpForNotDeeplyRam}
        Let $V$ be a de Rham representation of $G_{\Qp}$, and let $L/\Qp$ be algebraic and not deeply ramified.
        \begin{enumerate}[a)]
            \item The natural map $\Fil^0\DdR(V)\otimes_{\Qp}\Hrm^0(L,\BdR^+)\to\Hrm^0(L,V\otimes\BdR^+)$ is an isomorphism; since $\Hrm^0(L,\BdR^+)=\widehat L$ by Lemma~\ref{lemNotDeeplyRamifiedBasicLemma}, this gives
            \[ \Hrm^0(L,V\otimes\BdR^+)\simeq\Fil^0\DdR(V)\otimes_{\Qp}\widehat L. \]
            If the Hodge--Tate weights of $V$ are non-negative, then reduction modulo $t$ induces isomorphisms
            \[ \Hrm^i(L,V\otimes\BdR^+)\xrightarrow{\sim}\Hrm^i(L,V\otimes\Cp)\qquad(i\geq0), \]
            and it identifies $\Fil^0\DdR(V)$ with $W_0\coloneq\Hrm^0(\Qp,V\otimes_{\Qp}\Cp)$.
            \item Cup product with $\log(\epsilon_{\cyc})\in\Hrm^1(L,\Qp)$ induces a functorial isomorphism
            \[ \Hrm^0(L,\BdR^+\otimes V)\xrightarrow{\sim}\Hrm^1(L,\BdR^+\otimes V). \]
            \item The composite of the natural map $V \to V \otimes \BdR^+$ with the inverse of part b) is the Bloch--Kato dual exponential:
            \begin{equation}\label{eqnExpDual}
                \exp^*_{V,L}:\Hrm^1(L,V)\longrightarrow \Hrm^0(L,V\otimes\BdR^+)\simeq \Fil^0\DdR(V)\otimes_{\Qp}\widehat L.
            \end{equation}
        \end{enumerate}
    \end{lemm}
    \begin{proof}
        Let $(d_i)_i$ be a basis of $\DdR(V)$ which is adapted to the Hodge filtration, with $d_i\in\Fil^{f_i}\DdR(V)$ and $d_i\notin\Fil^{f_i+1}\DdR(V)$, so that $V\otimes_{\Qp}\BdR^+=\bigoplus_it^{-f_i}\,\BdR^+\,d_i$ as a $G_{\Qp}$-module, and the Hodge--Tate weights of $V$ are the integers $-f_i$.
The graded pieces of $t^a\BdR^+$ are the modules $\Cp(n)$ with $n\geq a$, and $\Hrm^i(L,\Cp(n))=0$ for $n\neq0$ and $i\geq0$ \cite[Proposition~3.2]{IovitaZaharescu1999GaloisBdR}.
By d\'evissage and by an inverse limit argument over the quotients $t^a\BdR^+/t^b\BdR^+$, as in \cite[Theorems 3.1(b) and 4.1]{IovitaZaharescu1999GaloisBdR}, we obtain $\Hrm^i(L,t^a\BdR^+)=0$ for $a\geq1$ and $\Hrm^i(L,\BdR^+)\simeq\Hrm^i(L,t^a\BdR^+)$ for $a\leq0$.
Therefore, only the vectors $d_i$ with $f_i\geq0$, which span $\Fil^0\DdR(V)$, contribute to the cohomology of $V\otimes\BdR^+$, and a) and b) follow from Lemma~\ref{lemNotDeeplyRamifiedBasicLemma} and Remark~\ref{rmqBaseChangeNotDeeplyRamified}; if the Hodge--Tate weights are non-negative, then $f_i\leq0$ for all $i$, the kernel $\bigoplus_it^{1-f_i}\,\BdR^+\,d_i$ of the reduction modulo $t$ has no cohomology, and the vectors $d_i$ with $f_i=0$ reduce to a basis of $W_0$.
Finally, over a finite extension of $\Qp$ contained in $L$ the composite of c) is the dual exponential of Bloch and Kato \cite[Proposition II.5]{Berger2003BlochKatoExp}, and c) follows by restriction to $L$.
    \end{proof}

    \subsubsection{Theta--Eisenstein classes with coefficients in \text{$\Bb_{\dR}^+$}}

    In this subsubsection, we use the Eichler--Shimura map introduced in Definition~\ref{defnPadicEichlerShimura} to analyze the \textit{local} \'etale classes associated to Eisenstein and theta series.

    Let
    \[ \Qpr = \Qp(\zeta_{p^r})\] and denote by $\Qpinf$ the completion of the increasing union of the $\Qpr$.
Recall that $\breve{\Z}_p = W(\bar \Fbb_p)$ and $\breve{\Q}_p = \breve{\Z}_p[1/p]$ is its fraction field.
Write $\Qp^{\ur}$ for the maximal unramified extension of $\Qp$: its completion is canonically $\breve{\Q}_p$.

    We now introduce simplifying notation for Eisenstein and theta classes.

    \begin{nota}\label{notForQExpansionsCriticalERL}
        Throughout the rest of the section, two families of modular forms play an important role.
        \begin{itemize}
        \item The Eisenstein series at tame level $M$.
We write
        \[ E_{a/Mp^r}\coloneq G_{Mp^r}(a,0;a), \qquad
           E^0_{a/Mp^r}\coloneq G^{(0)}_{Mp^r}(a,0;a), \]
        where Proposition~\PartIref{propGEisensteinSeriesQExp} computes the $q$-expansion, and
        \begin{equation}\label{eqnExplicitQExpEisPrimitive}
            E^0_{a/Mp^r}=-\frac1M\log\bigl(g_{a/Mp^r,0}(q^M)\bigr)
        \end{equation}
        is the primitive defined in Equation~\PartIeqref{eqnPrimitiveOfGEis}.
Its $c_\circ$-modified version satisfies
        \[ {}_{c_\circ}E_{a/Mp^r}=c_\circ^2E_{a/Mp^r}-E_{c_\circ a/Mp^r}. \]

        \item Put
        \[ N_{\Theta}\coloneq N_{\Kcal/\Q}(\ffrk)
           =\Delta_{\Kcal}N_{\Kcal/\Q}(\Nfrk),
           \qquad \ffrk=\Nfrk\dfrk_{\Kcal}. \]
        Throughout this section we abbreviate $N_{\Theta}$ to $N$.
This is the tame level of the theta series.
The theta differential introduced in Definition~\PartIref{defnTwistedThetaSeriesQExp} is
        \[
          {}_{\cfrk}\Theta_{x/\Nfrk\pfrk^r}
          =-i\Delta_{\Kcal}^{1/2}N(\cfrk)p^{-r}
          \sum_{\alpha\in(\bar\cfrk\bar\ffrk)^{-1}\pfrkbar^{-r}\pfrk^r}
          \alpha\,\ebf_{\ffrk\pfrk}(x\bar\alpha)
          q^{N N(\cfrk\alpha)}.
        \]
        We also use its weight-zero primitive
        \[
\begin{aligned}
  &{}_{\cfrk}\Theta^0_{x/\Nfrk\pfrk^r}
\coloneq \Delta_Np^{-r}
\sum_{\substack{0\ne\alpha\in(\bar\cfrk\bar\ffrk)^{-1}\pfrkbar^{-r}\pfrk^r}}
\bar\alpha^{-1}\ebf_{\ffrk\pfrk}(x\bar\alpha)
q^{N N(\cfrk\alpha)},\\
  &\Delta_N=-i\Delta_{\Kcal}^{1/2}N^{-1},
\end{aligned}
        \]
        which verifies
        \[ q\frac d{dq}{}_{\cfrk}\Theta^0_{x/\Nfrk\pfrk^r}
           ={}_{\cfrk}\Theta_{x/\Nfrk\pfrk^r}. \]
        We use the additive characters $\ebf_v$ and $\ebf_\afrk=\bigotimes_{v\mid\afrk}\ebf_v$ of Definition~\PartIref{defnTwistedThetaSeriesQExp}.
When $x\in\Zp^\times$ occurs in these formulas, its components at the primes dividing $\ffrk$ are taken to be $1$.
Therefore, $\ebf_{\ffrk\pfrk}(x\bar\alpha)=\ebf_{\ffrk}(\bar\alpha)\ebf_{\pfrk}(x\bar\alpha)$.
        \end{itemize}
    \end{nota}

    Write $c_n^{\ur}$ for the normal basis generator denoted by $c_n$ in Subsection~\PartIref{subsecUnramifiedPeriods}.
Throughout the rest of this section, unless explicitly stated otherwise, we fix a fractional ideal $\cfrk$, an ideal $\Nfrk$ prime to $p$, and an integer $M\geq1$, with $(\cfrk,\Nfrk p)=1$.
Let $k_r$ be the completion of $\Kcal[\Nfrk\pfrk^r]$ at the place determined by $\iota_p$.
Put
    \[ K_r=\Qp^{\ur}\Q_{p,r},\qquad \breve K_r=\breve\Q_p\Q_{p,r}, \]
where $\breve K_r$ is the completion of $K_r$. Local class field theory implies that $\Qp^{\ur}k_r\subseteq K_r$, with equality when $\Ocal_\Kcal^\times\cap(1+\Nfrk)=\{1\}$, and that $\Gal(K_r/\Qp^{\ur})\simeq(\Z/p^r\Z)^\times$. We perform the local calculation over $K_r$ and descend to $k_r$ by compatibility of the dual exponential with restriction.
Let $\breve K_\infty$ be the completion of $\Qp^{\ur}\Qp(\zeta_{p^\infty})=\Qp^{\ab}$.

    We distinguish the theta level from the modular-curve level of the Euler system by writing
    \[
\begin{aligned}
  &Y_r\coloneq Y^1(N)_r,\qquad X_r\coloneq X^1(N)_r,\\
  &Y_{M,r}\coloneq Y^1(M)_r,\qquad X_{M,r}\coloneq X^1(M)_r.
\end{aligned}
    \]
    Let $\Xcal_r$ and $\cX_r$ denote, respectively, the underlying adic and log-adic spaces attached to $X_r$, and let $\Xcal_{M,r}$ and $\cX_{M,r}$ denote the analogous spaces attached to $X_{M,r}$.
Thus an unadorned subscript $r$ in the local theta calculation refers to the theta level $Np^r$, while a subscript $M,r$ refers to the Euler-system level $Mp^r$.

    We recall the compatibility between $\Falt$ and Ohta's map $\Oh$ (see \cite[Theorem 9.5.1]{kingsRankinEisensteinClassesExplicit2017}).
    \begin{lemm}\label{lemFaltThetaCritical}
        For $x\in(\Ocal_{\Kcal}/\Nfrk\pfrk^r)^\times$, put
        \[ {}_{\cfrk}\Theta^{\et}_{x/\Nfrk\pfrk^r}
           \coloneq w_{Np^r}U_p^{-r}
           {}_{\cfrk}\vartheta^{\et}_{x/\Nfrk\pfrk^r}. \]
        Then
        \[ \Falt\!\left(\Omega_{\Nfrk\pfrk^r}\,
             {}_{\cfrk}\Theta_{x/\Nfrk\pfrk^r}\right)
           ={}_{\cfrk}\Theta^{\et}_{x/\Nfrk\pfrk^r}. \]
    \end{lemm}
    \begin{proof}
        Lemma~\PartIref{lemOhtaAndEtaleClassesPbComp} identifies the Ohta image of the basic theta class with $\Omega_{\Nfrk\pfrk^r}{}_{\cfrk}\vartheta_{x/\Nfrk\pfrk^r}$.
The de Rham comparison isomorphism commutes with $U_p$, the Atkin--Lehner operator $w_{Np^r}$, and base change to $K_r$.
Applying $w_{Np^r}U_p^{-r}$ to the identity proved in Lemma~\PartIref{lemOhtaAndEtaleClassesPbComp}, we obtain the formula in the statement of the lemma.
    \end{proof}

    \begin{lemm}\label{lemArithmeticThetaLiftCritical}
        The geometric class ${}_{\cfrk}\Theta^{\et}_{1/\Nfrk\pfrk^r}$ has an arithmetic lift, denoted by the same symbol,
        \[ {}_{\cfrk}\Theta^{\et}_{1/\Nfrk\pfrk^r}
           \in\Hrm^1_{\et}(X_r/K_r,\Zp(1)). \]
    \end{lemm}
    \begin{proof}
        The residue field of $K_r$ is algebraically closed, so $\Hrm^2(K_r,\Zp(1))=0$.
The Hochschild--Serre exact sequence therefore shows that the geometric class admits an arithmetic lift.
We use the lift obtained from the absolute-lifting construction in the proof of Theorem~\PartIref{thmAbsoluteTheta}, applied in degree one.
Its image with coefficients in $t\Bb_{\dR}^+$ is independent of the choice of lift, since $\Hrm^1(K_r,t\BdR^+)=0$ by Lemma~\ref{lemNotDeeplyRamifiedBasicLemma}.
    \end{proof}

    It will be clear from context whether ${}_{\cfrk}\Theta^{\et}_{1/\Nfrk\pfrk^r}$ is viewed geometrically or as its arithmetic lift over $K_r$.

    \begin{defi}\label{defnEisThetaBigDeRham}
        We define ${}_{\cfrk}\Theta^{\BdR}_{x/\Nfrk\pfrk^r}$ as the image of ${}_{\cfrk}\Theta^{\et}_{x/\Nfrk\pfrk^r}$ under
        \[
\begin{tikzcd}[column sep=1.65em,every cell/.style={font=\small}]
\Hrm^1_{\et}(X_r/K_r,\breve{\Z}_p(1)) \arrow[r,"\sim"] &
\Hrm^1_{\proet}(\Xcal_r/K_r,\hat{\breve{\Z}}_p(1)) \arrow[dl] \\
\Hrm^1_{\proket}(\cX_r/K_r,\hat{\breve{\Z}}_p(1)) \arrow[r] &
\Hrm^1_{\proket}(\cX_r/K_r,\Filt^1\Bb_{\dR}^+).
\end{tikzcd}
        \]
        The first isomorphism is Proposition~\ref{propComparisonTheoremToAdicSpaces}, and the final arrow is induced by Lemma~\ref{lemTateTwistandBdR}.
Analogously define
        \[ {}_{c_\circ}E^{\BdR}_{a/Mp^r}
           \in\Hrm^1_{\proket}(\cX_{M,r}/\Qp,\Filt^1\Bb_{\dR}^+). \]
    \end{defi}
    We also use the same symbol for the base change of ${}_{c_\circ}E^{\BdR}_{a/Mp^r}$ to $K_r$.

    \begin{lemm}\label{lemGaloisActionExplicitOnCocycle}
        Let $\sigma\in\Gal(K_r/\Qp^{\ur})\simeq(\Z/p^r\Z)^\times$, and let $d_\sigma\in(\Z/Np^r\Z)^\times$ be characterized by
        \[ d_\sigma\equiv1\pmod N, \qquad
           \sigma(\zeta_{p^r})=\zeta_{p^r}^{d_\sigma}. \]
        Then
        \[
        \sigma^*{}_{\cfrk}\Theta^{\et}_{1/\Nfrk\pfrk^r}
        ={}_{\cfrk}\Theta^{\et}_{d_\sigma/\Nfrk\pfrk^r}
        =\Falt\!\left(\Omega_{\Nfrk\pfrk^r}
          {}_{\cfrk}\Theta_{d_\sigma/\Nfrk\pfrk^r}\right).
        \]
    \end{lemm}
    \begin{proof}
        The element $\sigma$ acts on the Fourier coefficients of the differential $\Omega_{\Nfrk\pfrk^r}\,{}_{\cfrk}\Theta_{1/\Nfrk\pfrk^r}$ introduced in Notation~\ref{notForQExpansionsCriticalERL}.
It replaces the additive character $\ebf_{\ffrk\pfrk}(\bar\alpha)$ by $\ebf_{\ffrk\pfrk}(d_\sigma\bar\alpha)$, and it fixes the other factors of these coefficients, which belong to $\breve\Q_p$.
Therefore, $\sigma$ sends this differential to $\Omega_{\Nfrk\pfrk^r}\,{}_{\cfrk}\Theta_{d_\sigma/\Nfrk\pfrk^r}$.
The map $\Falt$ is Galois equivariant, so that the two equalities follow from Lemma~\ref{lemFaltThetaCritical}.
    \end{proof}

    \begin{prop}\label{propBdRClassesAreEichlerShimura}
        In the notation above,
        \[
        {}_{\cfrk}\Theta^{\BdR}_{x/\Nfrk\pfrk^r}
          =\ES\!\left(\Omega_{\Nfrk\pfrk^r} \cdot \,
                 {}_{\cfrk}\Theta_{x/\Nfrk\pfrk^r}\right),
        \qquad
        {}_{c_\circ}E^{\BdR}_{a/Mp^r}
          =\ES({}_{c_\circ}E_{a/Mp^r}).
        \]
        The two equalities hold, respectively, in
\[
 \Hrm^1_{\proket}(\cX_r/K_r,\Filt^1\Bb_{\dR}^+)
 \quad\text{and}\quad
 \Hrm^1_{\proket}(\cX_{M,r}/\Qp,\Filt^1\Bb_{\dR}^+).
\]
    \end{prop}
    \begin{proof}
        We give the argument for the theta class, and the argument for the Eisenstein class is analogous.
We have the following commutative diagram:
        \[
        \begin{tikzcd}[row sep=large]
        \Hrm^1_{\et}(X_{r,\Cp},\Zp(1)) \arrow[r] \arrow[dr,"-\otimes\Cp"'] &
        \Hrm^1_{\proket}(\cX_{r,\Cp},\Filt^1\Bb_{\dR}^+) \arrow[d,"\bmod t^2"]\\
        & \Hrm^1_{\proket}(\cX_{r,\Cp},\widehat\Ocal_{\cX_r}(1)).
        \end{tikzcd}
        \]
        By Equation~\eqref{eqnHodgeTateIsFalt}, the reduction of $\ESC$ modulo $t^2$ is the map $\Falt$.
Lemma~\ref{lemFaltThetaCritical} therefore shows that the two sides of the first equality, viewed as geometric classes, have the same image modulo $t^2$.

Write $Y_r$ for the relevant open modular curve and $X_r$ for its
compactification, at the theta or Eisenstein level as appropriate,
and put $V=\Hrm^1_{\et}(Y_{r,\Cp},\Qp(1))$.
The theta class belongs to the subspace $\Hrm^1_{\et}(X_{r,\Cp},\Qp(1))$ of $V$.
Theorem~\ref{propPrimitiveComparisonTheorem}, applied first to the graded pieces and then by induction
on the period filtration, yields compatible identifications
\[
\begin{gathered}
 \Hrm^j_{\proket}\!\left(\cX_{r,\Cp},
             t^a\Bb_{\dR}^+/t^b\Bb_{\dR}^+\right)\\
 \simeq
 \Hrm^j_{\et}(Y_{r,\Cp},\Qp)
             \otimes_{\Qp}(t^a\BdR^+/t^b\BdR^+)
 \qquad(b>a).
\end{gathered}
\]
The comparison is induced by the coefficient period map and is
compatible with multiplication by $t$ and reduction. The transition
maps on these cohomology groups are surjective, so their
$\varprojlim^1$ terms vanish. Passing to the complete inverse limit
therefore identifies the image of
$\Hrm^1(t^2\Bb_{\dR}^+)\to\Hrm^1(t\Bb_{\dR}^+)$ with the submodule
$V\otimes t\BdR^+$ of $V\otimes\BdR^+$.

Both arithmetic classes restrict to geometric classes which are invariant under $G_{K_r}$.
By the first step, the difference of these two geometric classes belongs to the submodule $V\otimes t\BdR^+$. The Hodge--Tate weights of
$V$ are $0$ and $1$. Therefore, the successive
quotients of $V\otimes t\BdR^+$ have positive Hodge--Tate weights.
Lemma~\ref{lemNotDeeplyRamifiedBasicLemma}(d), followed by the
inverse limit argument used in the proof of Lemma~\ref{lemDualExpForNotDeeplyRam}(a),
implies that
\[
 \Hrm^0(K_r,V\otimes t\BdR^+)=0.
\]
We deduce that the two geometric classes agree.

        The Hochschild--Serre spectral sequence implies that the difference of the two arithmetic classes defines an element of
        \( \Hrm^1\!\left(K_r,\Hrm^0(\cX_{r,\Cp},t\Bb_{\dR}^+)\right). \)
        This group vanishes because $\Hrm^1(K_r,t\BdR^+)=0$, which is a consequence of Lemma~\ref{lemNotDeeplyRamifiedBasicLemma}.
Therefore, the two arithmetic classes agree. For the Eisenstein class, the same argument applies over $\Qp$, and its last step uses the vanishing of $\Hrm^1(\Qp,t\BdR^+)$.
    \end{proof}

    The task ahead is to describe explicitly the arithmetic classes ${}_{\cfrk}\Theta^{\BdR}_{x/\Nfrk\pfrk^r}$ and ${}_{c_\circ}E^{\BdR}_{a/Mp^r}$, using their description as images of the $p$-adic Eichler--Shimura map.
We characterize these two classes after pull-back to a closed adic disc around the cusp $\infty$.
In Subsection~\ref{subsectionAdicDiscs}, we introduce the relevant notation.

        \subsection{A neighborhood of the infinity cusp}

        \subsubsection{Adic discs: notations}\label{subsectionAdicDiscs}

        Our main reference for this subsection is \cite[Subsection 6.2.2]{colmez2024unefactorisationlacohomologie}.

        Let $Z(1)$ be the increasing union of the closed balls
        \[ \Spa(\Qp\langle q^a/p\rangle,\Zp\langle q^a/p\rangle), \qquad a\geq1. \]
        It is the open adic unit disc with parameter $q$.
Let
        \[ B(1)=\Spa(\Qp\langle q/p\rangle,\Zp\langle q/p\rangle). \]

        For non-negative integers $r,s$, let $Z^s$, $Z_r$, and $Z_r^s$ be obtained from $Z(1)$ by adjoining $q^{1/p^s}$, by extending scalars to $\Q_{p,r}$, and by performing both operations, respectively.
Let $B^s\subset Z^s$, $B_r\subset Z_r$, and $B_r^s\subset Z_r^s$ be the closed subdiscs defined by $|q|\leq|p|$, and put $\breve B_r^s=B_r^s\widehat\otimes_{\Q_{p,r}}\breve K_r$.
Their radius in the coordinate $q_s=q^{1/p^s}$ is $|p|^{1/p^s}$.
Therefore,
        \[ B^s=\Spa\!\left(\Qp\langle(q/p)^{1/p^s}\rangle,
                    \Zp\langle(q/p)^{1/p^s}\rangle\right). \]
        For a complete valued extension $L/\Qp$ and $a\in\Q_{>0}$, the notation $L\langle(q/p)^a\rangle$ means the ring of power series $\sum_{i\geq0}b_iq^{ia}$ with $v_p(b_i)+ia\to+\infty$, endowed with the norm $\sup_i|b_i|_p p^{-ia}$. In contrast, $L\langle q^a/p\rangle$ has norm $\sup_i|b_i|_p p^{-i}$, and its disc is defined by $|q|^a\leq|p|$.

        Let $\breve K_\infty^+$ be the valuation ring of $\breve K_\infty$.
Define
        \[
        B_\infty^s=\Spa\!\left(\breve K_\infty\langle(q/p)^{1/p^s}\rangle,
             \breve K_\infty^+\langle(q/p)^{1/p^s}\rangle\right),
        \]
        and define $B_\infty^\infty$ by adjoining all $p$-power roots of $q$.
Its affinoid algebra is the $p$-adic completion of $\varinjlim_{r,s}\breve K_r\langle(q/p)^{1/p^s}\rangle$, so $B_\infty^\infty$ is perfectoid.

        For $a\geq1$, let $B_r^s(a)$ be the closed subdisc of $Z_r^s$ defined by $|q|^a\leq|p|$.
Therefore, its radius in the coordinate $q_s$ is $|p|^{1/(ap^s)}$.
By extending scalars to $\breve K_\infty$ and adjoining all $p$-power roots of $q$ we define $B_\infty^s(a)$ and $B_\infty^\infty(a)$, respectively.
Then
        \[ Z_\infty^s=\bigcup_{a\geq1}B_\infty^s(a), \qquad
           Z_\infty^\infty=\bigcup_{a\geq1}B_\infty^\infty(a), \]
        and $Z_\infty^\infty$ is a perfectoid open disc.

       \subsubsection{Discs around the infinity-cusp}

        We now describe geometrically a convenient neighborhood of the cusps, following~\cite[Subsection 6.2.2]{colmez2024unefactorisationlacohomologie}.

        We first recall a few facts about the cusps of $X(N)$.
Fix compatible roots of $q$ in an algebraic closure of the fraction field of $\Zp\llbracket q\rrbracket$, and let
        \[ \Tate(q)=\widehat\Gm/q^\Z \]
        be the Tate curve.
A cusp of $X(N)$ is specified by a full level structure $A:\mu_N^{\oplus2}\xrightarrow{\sim}\Tate(q)[N]$.
The cusps above infinity are defined over $\Zp(\zeta_N)\llbracket q^{1/N}\rrbracket$ and are represented by
        \[ (\zeta_N^a,\zeta_N^b)\longmapsto\zeta_N^{xa}q^{b/N},
           \qquad x\in(\Z/N\Z)^\times. \]
        We normalize $q^{1/N}$ so that the Weil pairing of $\zeta_N^x$ and $q^{1/N}$ is $\zeta_N^x$, and write $\infty$ for $x=1$.

        A cusp of $X_s=X^1(N)_s$ consists of an embedding $\alpha:\mu_{Np^s}\hookrightarrow\Tate(q)[Np^s]$ and a subgroup $C\subset\Tate(q)[p^s]$ complementary to $\operatorname{im}(N\alpha)$.
The degeneracy map is
        \[
        (A:\mu_{Np^s}^{\oplus2}\xrightarrow{\sim}\Tate(q)[Np^s])
        \longmapsto
        \bigl(\alpha=A(\zeta_{Np^s},1),\ C=\langle A(1,\zeta_{p^s})\rangle\bigr).
        \]

        The component $Z(1)\subset X(1)$ parametrizes Tate curves with multiplicative reduction.
On this disc the Tate parameter satisfies $v_p(q)>0$.
Let $Z^s\subset X_s$ be the corresponding locus with the above level data. It is an open disc with parameter $q_s=q^{1/p^s}$.
We endow $Z^s$ and $B^s$ with the logarithmic structure defined by $(q_s)$ whenever they are viewed inside $\cX_s$.

        Finally, define
        \begin{equation}\label{defnTildeQ}
        \tq=[q,q^{1/p},q^{1/p^2},\ldots]\in \Hrm^0(Z_\infty^\infty,\Abb_{\mathrm{inf},\log})\subset\Hrm^0(Z_\infty^\infty,\Obb_{\dR,\log}^+)
        \end{equation}
        and
        \begin{equation}\label{eqnLogQ}
        u\coloneq\log(q/\tq)\in\Hrm^0(Z_\infty^\infty,\Filt^1\Obb_{\dR,\log}^+).
        \end{equation}
        The element $u$ satisfies the key relation $\nabla u=dq/q$.

        \subsubsection{Fundamental groups and cohomology of the neighborhoods}\label{subsecFundGroups}

        We now briefly describe the cohomology of closed balls in terms of fundamental groups, essentially following the exposition in~\cite[Section 8.1]{colmez2024unefactorisationlacohomologie}.

        Let
        \[ B=\Spa(L\langle q/p\rangle,\Ocal_L\langle q/p\rangle) \]
        be a closed adic disc over an algebraic extension $L\subset\Cp$ of $\Qp$.
Let $B^{\geom}=B\widehat\otimes_L\Cp$.
Denote the arithmetic and geometric pro-Kummer-\'etale fundamental groups of $B$ by $\Gcal_B$ and $\Gcal_B^{\geom}$. They fit into the exact sequence
        \[ 1\to\Gcal_B^{\geom}\to\Gcal_B\to G_L\to1. \]
        If $B^{\Kum}$ is the maximal Kummer-\'etale cover and
        \[ B^\infty=\Spa\!\left(\Cp\langle(q/p)^{1/p^\infty}\rangle,
                    \Ocal_{\Cp}\langle(q/p)^{1/p^\infty}\rangle\right), \]
        set
        \[ \Hcal_B=\Aut(B^{\Kum}/B^\infty),\quad
           \Pcal_B^{\geom}=\Aut(B^\infty/B^{\geom}),\quad
           \Pcal_B=\Aut(B^\infty/B). \]
        The group $\Pcal_B^{\geom}\simeq\Zp$ is identified with $U=\{\psmallmatrix 1&x\\0&1\endpsmallmatrix:x\in\Zp\}$.
For the generator $\gamma=\psmallmatrix1&1\\0&1\endpsmallmatrix$, we have
        \[ \gamma^*(q^i)=\ebf_p(i)q^i, \qquad i\in\Z[1/p]. \]

        \begin{prop}\label{propClosedBallColmezWang}
            Let $\BdR^+\{\tq^{1/p^\infty}\}_1$ be the ring of global sections of the coefficient sheaf $\Bb_{\dR}^+$ on $B^\infty$.
            \begin{enumerate}[a)]
                \item It consists of the series $\sum_{i\in p^{-\infty}\N}a_i\tq^i$ such that, for every $m>0$,
                \[ v_{\BdR^+/t^m}(a_i)+i\longrightarrow+\infty \]
                along the filter of finite subsets of $p^{-\infty}\N$.
                \item There is a canonical isomorphism
                \[ \Hrm^1_{\proket}(B^{\geom},\Bb_{\dR}^+)
                   \simeq\Hrm^1(\Pcal_B^{\geom},\BdR^+\{\tq^{1/p^\infty}\}_1). \]
                \item There is a canonical arithmetic isomorphism
                \[ \Hrm^1_{\proket}(B,\Bb_{\dR}^+)
                   \simeq\Hrm^1(\Pcal_B,\BdR^+\{\tq^{1/p^\infty}\}_1). \]
            \end{enumerate}
        \end{prop}
        \begin{proof}
            Part a) is the explicit description of $\Bb_{\dR}^+(B^\infty)$ in \cite[\S 8.3.1]{colmez2024unefactorisationlacohomologie}, specialized to $|q|\leq|p|$, and b) is the geometric case of \cite[Lemma 8.10]{colmez2024unefactorisationlacohomologie}.
For c), we apply the Hochschild--Serre spectral sequence to the pro-Kummer-\'etale Galois cover $B^\infty\to B$ with Galois group $\Pcal_B$.
The acyclicity of affinoid perfectoid spaces implies that $\Hrm^j(B^\infty,\Bb_{\dR}^+)=0$ for $j>0$, so that the spectral sequence degenerates in total degree one and yields
            \[ \Hrm^1_{\proket}(B,\Bb_{\dR}^+)
               \simeq\Hrm^1(\Pcal_B,\Bb_{\dR}^+(B^\infty)). \]
            Part a) identifies the coefficient module $\Bb_{\dR}^+(B^\infty)$ with $\BdR^+\{\tq^{1/p^\infty}\}_1$.
        \end{proof}

        \subsection{The pull-back to \texorpdfstring{$p$}{p}-adic balls centered at the infinity cusp}
            In this subsection, we calculate the restriction of the Eisenstein and theta $\Bb_{\dR}^+$-classes to adic discs around the cusp $\infty$.

        \subsubsection{The reciprocity law of Colmez--Wang}

        The following proposition is extracted from a beautiful theorem of Colmez--Wang \cite[Th\'eor\`eme 13.3]{colmez2024unefactorisationlacohomologie}.

        \begin{prop}\label{propPrimitiveColmezWang}
            Let $L\subset\Cp$ be algebraic and let $\omega\in\Hrm^0(X_s/L,\Omega^1_{X_s}(\log))$ have expansion
            \[ \omega=f(q_s)\frac{dq}{q}, \qquad
               f(q_s)=\sum_{n\geq0}a_nq_s^n\in L\llbracket q_s\rrbracket. \]
            Put $\tq_s=[q_s,q_s^{1/p},\ldots]$, $\tq=\tq_s^{p^s}$, and $u=p^s\log(q_s/\tq_s)$, so that $\nabla u=dq/q$.
Define the cocycle $c(\sigma)$ by $\sigma(u)=u-c(\sigma)t$.
If $F$ is normalized by
            \[ q\frac d{dq}F(q_s)=f(q_s)-a_0, \]
            then $\Res_{B^s}(\ES(\omega))$ is represented by
            \[ \sigma\longmapsto-a_0c(\sigma)t-(\sigma-1)F(\tq_s)
               \quad\text{in}\quad
               \Hrm^1(\Pcal_{B^s},t\BdR^+\{\tq_s^{1/p^\infty}\}_1). \]
            More generally, let $\widetilde F$ be a lift of $F$ modulo $t$ such that $\widetilde F(\tq_s)$ belongs to the ring $\BdR^+\{\tq_s\}_1$ of the convergent sections on the closed ball. Then the cocycle $\sigma\mapsto-a_0c(\sigma)t-(\sigma-1)\widetilde F(\tq_s)$ is cohomologous to the cocycle above.
        \end{prop}
        \begin{proof}
           We paraphrase the first two paragraphs of the proof of~\cite[Th\'eor\`eme 13.3]{colmez2024unefactorisationlacohomologie}, in the simpler case of trivial coefficients.
Write $\partial=q\frac d{dq}$.
The logarithmic Taylor series
            \[ G=a_0u-\sum_{n\geq1}\partial^{n-1}(f(q_s)-a_0)\frac{(-u)^n}{n!} \]
            converges on the closed ball and equals $a_0u+F(q_s)-F(\tq_s)$.
Since $\nabla\tq_s=0$, it satisfies $\nabla G=\omega$.
By the logarithmic Taylor formula, we then have
            \[
            (\sigma-1)G
              =-a_0c(\sigma)t-F(\tq_s e^{c(\sigma)t/p^s})+F(\tq_s)
              =-a_0c(\sigma)t-(\sigma-1)F(\tq_s).
            \]
            Lemma~\ref{lemColmezWangDescr} identifies this cocycle with the restriction of $\ES(\omega)$.
Finally, $\widetilde F(\tq_s)-F(\tq_s)$ lies in $t\BdR^+\{\tq_s\}_1$, so replacing $F$ by $\widetilde F$ changes the cocycle by a coboundary.
        \end{proof}

        \subsubsection{Explicit local cocycles}

        In this subsubsection, we apply Proposition~\ref{propPrimitiveColmezWang} to the Eisenstein and theta series.
To this end, we introduce lifts of the formal primitives defined in Notation~\ref{notForQExpansionsCriticalERL}.
These lifts lead to a representation of the two classes by \textit{analytic} cocycles.

        Let $\epsilon\in\Ocal_{\Cp}^{\flat}$ be as in \eqref{eqnCriticalEpsilon}, and let $[\epsilon]$ be its Teichm\"uller lift.
For $s\geq0$, write $[\epsilon_s]$ for the lift of $(\zeta_{p^s},\zeta_{p^{s+1}},\ldots)$, so $[\epsilon_s]^{p^s}=[\epsilon]$.
Since $v^{\flat}(\epsilon_s-1)>0$, the binomial series defines $\epsilon_s^x$ for every $x\in\Zp$.
We obtain the multiplicative lift
        \[ \widetilde\ebf:\Qp\longrightarrow\Abb_{\mathrm{inf}}^{\times},\qquad
           \widetilde\ebf(p^{-s}x)=[\epsilon_s^x], \]
        satisfying
        \begin{equation}\label{eqnExpTildeAndExp}
        \widetilde\ebf(y)=\ebf(y)e^{ty}\qquad(y\in\Qp).
        \end{equation}

        We view $\Bbf_{\dR}^+\{\tq_s\}_1$ and $\Bbf_{\dR,\log}^+\{\tq_s\}_1$ as rings of sections of $\Bb_{\dR}^+$ and $\Obb_{\dR,\log}^+$, respectively, on the perfectoid cover $B_\infty^\infty\widehat\otimes_{\breve K_\infty}\Cp$.
The ring $\Bbf_{\dR,\log}^+\{\tq_s\}_1$ contains $u = \log(q/\tq)$.

        \begin{defi}\label{defnBdRQExp}
            For $x\in\Ocal_{\Kcal}$, define
            \[
            {}_{\cfrk}\widetilde\Theta^0_{x/\Nfrk\pfrk^r}
            \coloneq \Delta_Np^{-r}
            \sum_{\substack{0\ne\alpha\in(\bar\cfrk\bar\ffrk)^{-1}\pfrkbar^{-r}\pfrk^r}}
            \bar\alpha^{-1}\ebf_{\ffrk}(x\bar\alpha)
            \widetilde\ebf(x\bar\alpha)\tq^{N N(\cfrk\alpha)}.
            \]
            It belongs to $\BdR^+\{\tq\}_1$.
We also define
            \[
            {}_{c_\circ}\widetilde E^0_{a/Mp^r}
              \coloneq-\frac1M\log g_{c_\circ}(\tq^M,\tq_r^a)
              \in\Bbf_{\dR,\log}^+\{\tq_r\}_1,
            \]
            using Wang's logarithmic lift of the Siegel unit \cite{Wang2013}.
        \end{defi}

        For an ideal $\afrk$ prime to $\Nfrk\pfrkbar$, set
        \[ [\afrk]\,{}_{\cfrk}\Theta^0_{x/\Nfrk\pfrk^r}
           ={}_{\cfrk\bar\afrk}\Theta^0_{x/\Nfrk\pfrk^r}. \]
        Therefore, $U'_p{}_{\cfrk}\Theta^0={}_{\cfrk\pfrkbar}\Theta^0$, where the action on primitives is transported from the action on the theta differentials through $q\frac d{dq}$.
The primitives have zero constant coefficient, so this transport is well defined.
The universal period acts through these ideal operators, and
        \[ q\frac d{dq}\left(\Omega_{\Nfrk\pfrk^r}
             {}_{\cfrk}\Theta^0_{x/\Nfrk\pfrk^r}\right)
           =\Omega_{\Nfrk\pfrk^r}
             {}_{\cfrk}\Theta_{x/\Nfrk\pfrk^r}. \]
        We use the same action of ideals on the lifted primitives ${}_{\cfrk}\widetilde\Theta^0$.

       The choice of the $q$-parameter identifies the cusp discs at tame levels $N$ and $M$ with the disc $B^r$ defined in Subsubsection~\ref{subsectionAdicDiscs}. The two coefficient sheaves and their sections are then compared on $B^r$.

        \begin{prop}\label{propExplicitCocycleThetaAndEis}
            The restriction of ${}_{\cfrk}\Theta^{\BdR}_{x/\Nfrk\pfrk^r}$ to $B^r$ is represented by
            \[ \sigma\longmapsto-(\sigma-1)
               \left(\Omega_{\Nfrk\pfrk^r}
               {}_{\cfrk}\widetilde\Theta^0_{x/\Nfrk\pfrk^r}\right)
            \]
            in $\Hrm^1(\Pcal_{B^r/K_r},t\BdR^+\{\tq^{1/p^\infty}\}_1)$.
Likewise, on the copy of the same $q$-disc at level $Mp^r$, the restriction of ${}_{c_\circ}E^{\BdR}_{a/Mp^r}$ is represented by
            \[ \sigma\longmapsto-(\sigma-1){}_{c_\circ}\widetilde E^0_{a/Mp^r}. \]
        \end{prop}
        \begin{proof}
            Proposition~\ref{propBdRClassesAreEichlerShimura} identifies the two classes with images of the Eichler--Shimura map.
By Definition~\ref{defnBdRQExp}, the reductions modulo $t$ of the lifts ${}_{\cfrk}\widetilde\Theta^0_{x/\Nfrk\pfrk^r}$ and ${}_{c_\circ}\widetilde E^0_{a/Mp^r}$ are primitives of the theta and Eisenstein differentials.
For the Eisenstein differential, the multiple of $u=\log(q/\tq)$ which the lift ${}_{c_\circ}\widetilde E^0_{a/Mp^r}$ contains contributes the term $-a_0c(\sigma)t$ which appears in Proposition~\ref{propPrimitiveColmezWang}.
Therefore, Proposition~\ref{propPrimitiveColmezWang} implies that the restrictions of the two classes are represented by the cocycles in the statement of the proposition.
        \end{proof}

        \subsection{Cyclotomic descent and Lie algebra cohomology}
        In this subsection, we recall general results that simplify the explicit theta and Eisenstein cocycles constructed in Proposition~\ref{propExplicitCocycleThetaAndEis}.
We then state an explicit formula for their cup product.

            \subsubsection{Cyclotomic descent}

            Let $B=B(1)$ be the closed ball $|q|\leq|p|$ over $\Qp$ and let $B^\infty_{\Cp}$ be obtained after base change to $\Cp$ by adjoining all $p$-power roots of $q$.
Put $\breve B=B\widehat\otimes_{\Qp}\breve\Q_p$ and
            \[
            B^\infty_{\cyc}=\Spa\!\left(\Q_{p,\infty}\langle(q/p)^{1/p^\infty}\rangle,
                       \Ocal_{\Q_{p,\infty}}\langle(q/p)^{1/p^\infty}\rangle\right),
            \]
            \[
            \breve B^\infty_{\cyc}=\Spa\!\left(\breve K_\infty\langle(q/p)^{1/p^\infty}\rangle,
                       \breve K_\infty^+\langle(q/p)^{1/p^\infty}\rangle\right).
            \]
            These perfectoid balls are acyclic for the period sheaves.
The Hochschild--Serre spectral sequence therefore identifies the pro-Kummer-\'etale cohomology of $B$ with continuous group cohomology.
Write
            \[ P_B=\Aut(B^\infty_{\cyc}/B),\qquad
               \breve P_B=\Aut(\breve B^\infty_{\cyc}/B). \]
            Let $M_{\cyc}$ and $M_{\breve\cyc}$ be the rings of the sections of $\Bb_{\dR}^+$ on $B^\infty_{\cyc}$ and on $\breve B^\infty_{\cyc}$. Then
            \begin{equation}\label{eqnInflationIsIsoForPB}
            \Hrm^1_{\proket}(B,\Bb_{\dR}^+) \simeq\Hrm^1(\breve P_B,M_{\breve\cyc}) \simeq\Hrm^1(P_B,M_{\cyc}).
            \end{equation}
            Moreover $\breve P_B\simeq P_B\times\Gal(\Qp^{\ur}/\Qp)$.

            \begin{lemm}\label{lemUnramifiedExtensionFundamentalGroup}
                There is a natural identification
                \[ M_{\cyc}\widehat\otimes_{\Qp}\breve\Q_p\xrightarrow{\sim}M_{\breve\cyc}. \]
                Under the splitting of $\breve P_B$, restriction induces an injection
                \[ \Hrm^1(\breve P_B,M_{\breve\cyc})
                   \hookrightarrow
                   \Hrm^1(P_B,M_{\cyc})\widehat\otimes_{\Qp}\breve\Q_p. \]
            \end{lemm}
            \begin{proof}
                The factor $\Gal(\Qp^{\ur}/\Qp)$ of $\breve P_B$ fixes every $\tq^{1/p^m}$, so that only the coefficient field changes. This proves the first isomorphism.
For the second claim, we use the inflation--restriction sequence of the extension $1\to P_B\to\breve P_B\to\Gal(\Qp^{\ur}/\Qp)\to1$.
The kernel of restriction is $\Hrm^1(\Gal(\Qp^{\ur}/\Qp),M_{\breve\cyc}^{P_B})$.
The group $\Gal(\Qp^{\ur}/\Qp)$ acts on the coefficients, and $\varphi-1$ is surjective on $W(\bar\Fbb_p)$.
Applying this surjectivity coefficientwise modulo the period filtration and passing to the complete inverse limit, we obtain the vanishing of the kernel of the restriction.
Therefore, the restriction is injective.
            \end{proof}

            Put $\breve P_{\breve B}=\Aut(\breve B^\infty_{\cyc}/\breve B)$.
Then
            \begin{equation}\label{eqnCohomologyOfBbreveAndPB}
            \Hrm^1_{\proket}(\breve B,\Bb_{\dR}^+) \simeq\Hrm^1(P_B,M_{\cyc})\widehat\otimes_{\Qp}\breve\Q_p.
            \end{equation}

            We use the discs $B_r^s$ and $\breve B_r^s$ defined in Subsubsection~\ref{subsectionAdicDiscs}, with respective coefficient fields $\Q_{p,r}$ and $\breve K_r$.
            \begin{defi}
                Define
                \[ P_r^s\coloneq\Aut(\breve B^\infty_{\cyc}/\breve B_r^s). \]
            \end{defi}
            There is an exact sequence
            \[ 1\longrightarrow U_s\longrightarrow P_r^s
               \longrightarrow\Gamma_r\longrightarrow1, \]
            where $U_s=p^s\Zp$ and $\Gamma_r=\Gal(\Qp(\zeta_{p^\infty})/\Qp(\zeta_{p^r}))$.
We abbreviate $P_r=P_r^r$.

            \subsubsection{Normalized traces}

            \begin{defi}\label{defnFieldDescendedKcurly}
                Put
                \[ \Kscr_r=\breve K_r\langle(q/p)^{1/p^r}\rangle,
                   \qquad \widetilde\Kscr_r=\Kscr_r\llbracket t\rrbracket. \]
                The ring $\Kscr_r$ consists of the convergent series $\sum_{n\geq0}a_nq_r^n$ satisfying $v_p(a_n)+n/p^r\to+\infty$.
The normalized Tate trace
                \[ \Rbf_r:M_{\breve\cyc}\longrightarrow\widetilde\Kscr_r \]
                is characterized by
                \[
                \Rbf_r([\epsilon_n]^a\tq_m^b)=
                \begin{cases}
                [\epsilon_n]^a\tq_m^b,&p^{-n}a,p^{-m}b\in p^{-r}\Zp,\\
                0,&\text{otherwise},
                \end{cases}
                \]
                for $a\in\Zp$, $b\in\Z$, and $m,n\geq0$.
            \end{defi}
            Since $\zeta_{p^r}=[\epsilon_r]e^{-t/p^r}$, both $[\epsilon_r]$ and $\tq_r$ belong to $\widetilde\Kscr_r$, and $\Rbf_r$ is $P_r$-equivariant.

            \begin{prop}\label{propNormalizedTraceIsIso}
                For every $i\geq0$, $\Rbf_r$ induces an isomorphism
                \[ \Hrm^i(P_r,M_{\breve\cyc})
                   \xrightarrow{\sim}\Hrm^i(P_r,\widetilde\Kscr_r). \]
            \end{prop}
            \begin{proof}
Put $C_r=\ker(\Rbf_r)$. The decomposition of $M_{\breve\cyc}$ into the monomials $[\epsilon_n]^a\tq_m^b$ defines a continuous
$P_r$-equivariant splitting
\[
 M_{\breve\cyc}=\widetilde\Kscr_r\oplus C_r,
\]
compatible with every quotient modulo $t^m$. By~\cite[Propositions~4.15 and 4.19]{Wang2013}, the module $C_r$ has no cohomology.
\end{proof}

            \subsubsection{Lie algebra cohomology}\label{subsectionLieAlgebraCoho}
We recall the analytic cohomology of the group $P_r=P_r^r$.
It is an extension $1\to U_r\to P_r\to\Gamma_r\to1$ of two copies of $\Zp$.
We write
\[
 (u,v)\coloneq\begin{pmatrix}e^v&u\\0&1\end{pmatrix},\qquad u,v\in p^r\Zp,
\]
so that $(u_1,v_1)(u_2,v_2)=(u_1+e^{v_1}u_2,\,v_1+v_2)$, and we put $\upsilon_r\coloneq(p^r,0)\in U_r$.
We also put
\[
 \rho(u,v)\coloneq\begin{pmatrix}1&u\\0&e^v\end{pmatrix}.
\]
The map $\rho$ is an anti-homomorphism from $P_r$ to $\GL_2(\Zp)$, and its image is the matrix group defined in Appendix~\ref{appBoundedPrimitives}.
All the actions are left actions, and all the group cohomology is continuous.
For a representation $V$ of a topological group $\Pi$, an element $B\in V$ and a cochain $A:\Pi\to V$, we use the differentials
\[
 (dB)(\sigma)=\sigma B-B,\qquad(dA)(\sigma,\tau)=\sigma A(\tau)+A(\sigma)-A(\sigma\tau),
\]
and the cup product of two cochains $A$ and $A'$ is $(\sigma,\tau)\mapsto A(\sigma)\cdot\sigma A'(\tau)$.

In this subsubsection, $V$ is a representation of $P_r$ of one of the following two kinds.
Either $V$ has finite dimension and the action is given by power series which converge on $(p^r\Zp)^2$, or $V$ is the module $t\widetilde\Kscr_r$ or one of its quotients by a power of $t$.
We define the derivations $\partial_1$ and $\partial_2$ of $V$ by
\[
 (u,v)\,x=x+u\,\partial_1(x)+v\,\partial_2(x)+O\bigl((u,v)^2\bigr).
\]
            \begin{lemm}\label{lemDifferentialOperatorsCritical}
The group $P_r$ acts on $\widetilde\Kscr_r$ by
\[
 (u,v)\,t=e^v\,t,\qquad(u,v)\,\tq_r=\exp(tu/p^r)\,\tq_r .
\]
Therefore,
\[
 \partial_1(t)=0,\qquad\partial_1(\tq_r)=\frac t{p^r}\,\tq_r,\qquad\partial_2(t)=t,\qquad\partial_2(\tq_r)=0 .
\]
            \end{lemm}
            \begin{proof}
The first formula is the action of the cyclotomic character on $t$, and the second one is the Kummer action on the compatible roots of $q_r$ (compare~\cite[Lemma~5.1]{Wang2013}).
            \end{proof}
We deduce that $\partial_2$ acts on $t^j\Kscr_r$ by $j$, and $\partial_1$ maps $t^j\Kscr_r$ into $t^{j+1}\Kscr_r$.
More generally, the group $P_r$ acts on the monomials of $M_{\breve\cyc}$ as follows: for $y\in\Qp$ and $\lambda\in\Z[1/p]_{\geq0}$,
\begin{equation}\label{eqnCriticalMonomialAction}
 (u,v)\,\bigl(\widetilde\ebf(y)\,\tq^{\lambda}\bigr)=\widetilde\ebf\bigl(e^vy+u\lambda\bigr)\,\tq^{\lambda}.
\end{equation}
            \begin{prop}\label{propDelta2}
Every class in $\Hrm^2(P_r,V)$ is represented by an analytic cocycle, and
\[
 \Hrm^2(P_r,V)\simeq V/\bigl(\partial_1V+(\partial_2-1)V\bigr).
\]
The image of an analytic cocycle
\[
 c\bigl((u,v),(x,y)\bigr)=\sum_{i+j+k+l\geq2}c_{i,j,k,l}\,u^iv^jx^ky^l
\]
under this isomorphism is the class of
\[
 \delta^2(c)\coloneq c_{1,0,0,1}-c_{0,1,1,0}.
\]
            \end{prop}
            \begin{proof}
For a representation of finite dimension, this is~\cite[Corollaire~4.9 and Proposition~4.10]{Wang2013}.
Let $V_m$ be the quotient of $t\widetilde\Kscr_r$ by $t^m\widetilde\Kscr_r$.
By Lemma~\ref{lemDifferentialOperatorsCritical}, the operator $\partial_1$ is nilpotent on $V_m$ and $\partial_2$ is diagonalizable with the eigenvalues $1,\dots,m-1$, so that the argument of \emph{loc.~cit.} applies to $V_m$.
The groups $\Hrm^1(P_r,V_m)$ and $\Hrm^2(P_r,V_m)$ which it computes do not depend on $m\geq2$.
Therefore, the statement for $t\widetilde\Kscr_r$ follows by passing to the inverse limit over $m$.
            \end{proof}
            \begin{lemm}\label{lemH1Issimple}
Every class in $\Hrm^1(U_r,V)$ is represented by an analytic cocycle $c(u)=\sum_{i\geq1}c_iu^i$, and the map $c\mapsto\delta^1(c)\coloneq c_1$ induces an isomorphism
\[
 \Hrm^1(U_r,V)\simeq V/\partial_1V .
\]
The same holds for the module $M_r\coloneq t\BdR^+\{\tq_r\}_1$.
            \end{lemm}
            \begin{proof}
For a representation of finite dimension, this is~\cite[Proposition~4.5]{LemmaWang2013}.
On the quotients of the period modules by the powers of $t$, the operator $\partial_1$ is nilpotent and $\upsilon_r-1=\exp(p^r\partial_1)-1$ is the product of $\partial_1$ and an invertible operator, so that the same argument applies and passes to the inverse limit.
            \end{proof}
            \begin{prop}\label{propIdentifyingH2WithQExp}
Put $\widetilde V\coloneq t\widetilde\Kscr_r$.
The map
\[
 \mathrm{lift}_r:\Kscr_r\longrightarrow\widetilde V/\bigl(\partial_1\widetilde V+(\partial_2-1)\widetilde V\bigr),\qquad f(q_r)\longmapsto t\,f(\tq_r),
\]
is an isomorphism.
We denote its inverse by $\pr_r$.
Together with Proposition~\ref{propDelta2} and the Hochschild--Serre isomorphism, it gives
\[
 \Hrm^1\bigl(\Gamma_r,\Hrm^1(U_r,\widetilde V)\bigr)\simeq\Hrm^2(P_r,\widetilde V)\xrightarrow{\ \pr_r\circ\,\delta^2\ }\Kscr_r .
\]
            \end{prop}
            \begin{proof}
The operator $\partial_2-1$ acts on $t^j\Kscr_r$ by $j-1$.
Therefore, its image on $\widetilde V$ is $t^2\widetilde\Kscr_r$, which contains $\partial_1\widetilde V$.
The quotient is therefore $t\Kscr_r$ (see also~\cite[Proposition~2.4]{colmez2004conjecture}).
            \end{proof}
            \begin{prop}\label{propEichlerShimuraRestriction}
Let
\[
 \omega=f(q_r)\frac{dq}q,\qquad f(q_r)=\sum_{n\geq0}\widetilde a_n\,q_r^n,
\]
be an element of $\BdR^+\otimes_{\Qp}\Hrm^0(X_r,\Omega^1_{X_r}(\log))$, and put $F(q_r)\coloneq p^r\sum_{n\geq1}\widetilde a_n\,q_r^n/n$.
Then the restriction of $\ESC(\omega)$ to $B^r_{\Cp}$ is represented in $\Hrm^1(U_r,M_r)$ by the cocycle
\[
 c_\omega(u)=-\widetilde a_0\,u\,t-\bigl(F(e^{tu/p^r}\tq_r)-F(\tq_r)\bigr),
\]
and $\delta^1(c_\omega)$ is the class of $-t\,f(\tq_r)$.
            \end{prop}
            \begin{proof}
We have $q\frac d{dq}F=f-\widetilde a_0$, and the series $F$ converges on the closed ball modulo every power of $t$.
The element $(u,0)$ multiplies $\tq_r$ by $e^{tu/p^r}$, so that it sends $\log(q/\tq)$ to $\log(q/\tq)-ut$.
By Proposition~\ref{propPrimitiveColmezWang} and by $\BdR^+$-linearity, the cocycle $c_\omega$ represents the restriction of $\ESC(\omega)$.
Since $q_r\frac d{dq_r}=p^r\,q\frac d{dq}$, the coefficient of $u$ in $c_\omega$ is
\[
 -\widetilde a_0\,t-\frac t{p^r}\Bigl(q_r\frac d{dq_r}F\Bigr)(\tq_r)=-t\,f(\tq_r),
\]
and we conclude by Lemma~\ref{lemH1Issimple}.
            \end{proof}
We now compare the dual exponential with the isomorphism established in Proposition~\ref{propIdentifyingH2WithQExp}.
The tame level plays no role in the rest of this subsubsection: the statements hold, with the same proofs, for the curves $X^1(N')_r$ attached to any integer $N'\geq1$ prime to $p$.
Let $D_r\coloneq X_r\setminus Y_r$ be the divisor of the cusps, and put
\[
\begin{aligned}
  &L\coloneq K_r,\qquad V\coloneq\Hrm^1_{\et}(Y_r/\Qpbar,\Qp(1)),\\
  &\Omega_r\coloneq\Hrm^0\bigl(X_r,\Omega^1_{X_r}(\log D_r)\bigr)\otimes_{\Qp}\breve K_r .
\end{aligned}
\]
By the logarithmic comparison, we have $V\otimes_{\Qp}\BdR^+\simeq\Hrm^1_{\proket}(\cX_r/\Cp,t\Bb_{\dR}^+)$.
The representation $V$ has Hodge--Tate weights $0$ and $1$.
By \eqref{eqnHodgeTateIsFalt} and by Lemma~\ref{lemDualExpForNotDeeplyRam}(a), the map $\ESC$ induces an isomorphism
\[
 \Omega_r\xrightarrow{\ \sim\ }\Hrm^0(L,V\otimes_{\Qp}\BdR^+).
\]
We use it to view the dual exponential introduced in Lemma~\ref{lemDualExpForNotDeeplyRam}(c) as a map $\exp^*_{V,L}:\Hrm^1(L,V)\to\Omega_r$.
The restriction to the ball $\breve B_r^r$, followed by the cyclotomic descent \eqref{eqnCohomologyOfBbreveAndPB} and by the normalized trace $\Rbf_r$, defines a map
\[
 \Res_r:\Hrm^1(L,V\otimes_{\Qp}\BdR^+)\longrightarrow\Hrm^1\bigl(\Gamma_r,\Hrm^1(U_r,t\widetilde\Kscr_r)\bigr).
\]
We define the \emph{geometric dual exponential} as the composite
\[
 \EXP^*_{V,L}:\Hrm^1(L,V\otimes_{\Qp}\BdR^+)\xrightarrow{\ \Res_r\ }\Hrm^1\bigl(\Gamma_r,\Hrm^1(U_r,t\widetilde\Kscr_r)\bigr)\xrightarrow{\ \pr_r\circ\,\delta^2\ }\Kscr_r
\]
of $\Res_r$ with the map constructed in Proposition~\ref{propIdentifyingH2WithQExp}.
For $\omega=f(q_r)\,dq/q$ in $\Omega_r$, we write $\operatorname{qexp}_\infty(\omega)\coloneq f(q_r)$.
\begin{prop}\label{propCompatibilityOfColmezExpAndTheUsualOne}
For every $z\in\Hrm^1(L,V)$, with image $\iota_{\dR}(z)$ in $\Hrm^1(L,V\otimes_{\Qp}\BdR^+)$, one has
\[
 \EXP^*_{V,L}\bigl(\iota_{\dR}(z)\bigr)=\operatorname{qexp}_\infty\bigl(\exp^*_{V,L}(z)\bigr).
\]
\end{prop}
\begin{proof}
For $\omega\in\Omega_r$, let $Z_\omega\in\Hrm^1(L,V\otimes_{\Qp}\BdR^+)$ be the class of the cocycle $\sigma\mapsto\log(\varepsilon_{\cyc}(\sigma))\,\ESC(\omega)$.
By Lemma~\ref{lemDualExpForNotDeeplyRam}(b) and (c), we have $\iota_{\dR}(z)=Z_\omega$ for $\omega=\exp^*_{V,L}(z)$.
It suffices therefore to prove that $\EXP^*_{V,L}(Z_\omega)=f(q_r)$ for $\omega=f(q_r)\,dq/q$, with $f(q_r)=\sum_{n\geq0}a_n\,q_r^n$.
Put $F(q_r)\coloneq p^r\sum_{n\geq1}a_n\,q_r^n/n$, and
\[
 e_\omega(u,v)\coloneq-a_0\,u\,t-\bigl(F(e^{tu/p^r}\tq_r)-F(\tq_r)\bigr)\in t\widetilde\Kscr_r .
\]
By Lemma~\ref{lemDifferentialOperatorsCritical}, this is a cocycle on $P_r$.
It extends the cocycle constructed in Proposition~\ref{propEichlerShimuraRestriction}, and its coefficient of $u$ is $-t\,f(\tq_r)$.
Therefore, the class $\Res_r(Z_\omega)$ corresponds to the class of the cup product
\[
 C_\omega(g,h)\coloneq\log(\varepsilon_{\cyc}(g))\cdot g\bigl(e_\omega(h)\bigr)
\]
in $\Hrm^2(P_r,t\widetilde\Kscr_r)$.
For $g=(u,v)$ and $h=(x,y)$, we have $\log(\varepsilon_{\cyc}(g))=v$, and the term of degree two of $C_\omega$ is $-t\,f(\tq_r)\,v\,x$.
Therefore $\delta^2(C_\omega)=t\,f(\tq_r)$, and $\pr_r$ sends this class to $f(q_r)$.
\end{proof}
            \begin{rema}
Proposition~\ref{propCompatibilityOfColmezExpAndTheUsualOne} compares the geometric dual exponential of Colmez with the dual exponential of Bloch and Kato, for logarithmic differentials of weight two.
This is the question raised in footnote~(44) of~\cite{colmez2004conjecture}.
            \end{rema}

             \subsection{Theta and Eisenstein classes \textit{\`a la Colmez}}
\label{subsecCriticalMeasureClasses}
Following~\cite[\S\S2.1 and 2.4]{colmez2004conjecture}, we interpret the norm relations of the theta and Eisenstein classes as classes in group cohomology with values in spaces of measures.
We then describe explicit representatives of these classes near the cusp $\infty$.
We use the conventions for cochains fixed in Subsubsection~\ref{subsectionLieAlgebraCoho}.

\subsubsection{Measures}\label{subsecCriticalMeasures}
Let $W\coloneq\Zp^2\setminus p\Zp^2$ be the set of the primitive vectors of $\Zp^2$, and for $r\geq1$ let $W_r$ be the set of the primitive vectors of $(\Z/p^r\Z)^2$.
Vectors are row vectors, and $\GL_2(\Zp)$ acts on them on the right.
Let $S$ be a compact open subset of $W$ or of $W\times W$, and let $T$ be a $p$-adic Banach space.
An \emph{algebraic distribution} on $S$ with values in $T$ is a finitely additive function on the compact open subsets of $S$, and we write $\mathcal D(S,T)$ for the space of these distributions.
A \emph{measure} is an algebraic distribution $\mu$ whose values are bounded, and we put $\|\mu\|\coloneq\sup_U\|\mu(U)\|_T$.
We write $D_0(S,T)$ for the space of the measures.
For a continuous function $f:S\to\Qp$, the integral $\int_Sf\,d\mu$ is defined by uniform approximation of $f$ by locally constant functions.
For integral coefficients, we have $D_0(W,\Zp(1))=\varprojlim_r\Zp(1)[W_r]$.
We call the value of a distribution at a coset $w+p^r\Zp^2$ a \emph{coset mass}.

For the period rings, we use the quotient norms defined in~\cite[\S3.2.1]{Wang2013}.
Recall that $M_{\breve\cyc}=\Hrm^0(\breve B^\infty_{\cyc},\Bb_{\dR}^+)$.
Put $R^+\coloneq\Hrm^0(\breve B^\infty_{\cyc},\widehat{\Ocal}^{+})$ and $R^{+\flat}\coloneq\varprojlim_{x\mapsto x^p}R^+/p$, and let $\Abb_{\mathrm{inf}}(R^+)$ be the ring of Witt vectors of $R^{+\flat}$.
For $F\in M_{\breve\cyc}$ and $m\geq1$, we put
\[
 \|F\|_m\coloneq\mathrm{inf}\bigl\{p^{-n}:\ n\in\Z,\ F\bmod t^m\in p^n\operatorname{im}\bigl(\Abb_{\mathrm{inf}}(R^+)\to M_{\breve\cyc}/t^m\bigr)\bigr\}.
\]
These norms define the topology of $M_{\breve\cyc}$.
The Teichm\"uller elements $\widetilde\ebf(y)$, for $y\in\Qp$, and $\tq^{\lambda}$, for $\lambda\in\Z[1/p]_{\geq0}$, have norm at most one.
A measure with values in $M_{\breve\cyc}$, or in one of its submodules $tM_{\breve\cyc}$ and $t\widetilde\Kscr_r$, is an algebraic distribution whose values are bounded for each of the norms $\|\cdot\|_m$, and the bound may depend on $m$.
The integral against such a measure is defined modulo each power of $t$.
We say that a family of measures is \emph{uniformly bounded} if, for each $m$, the bound does not depend on the member of the family.

Let $\Pi$ be a group which acts on the coefficients $T$, and let $\rho:\Pi\to\GL_2(\Zp)$ be an anti-homomorphism.
Then $\Pi$ acts on $\mathcal D(W,T)$ and on $D_0(W,T)$ by
\[
\begin{aligned}
  &(\sigma*\mu)(U)\coloneq\sigma\bigl(\mu(U\rho(\sigma)^{-1})\bigr),\\
  &\text{so that}\quad \int_Wf\,d(\sigma*\mu)=\sigma\Bigl(\int_Wf(w\rho(\sigma))\,\mu(dw)\Bigr).
\end{aligned}
\]
For an algebraic distribution $F$, we write $dF$ for the cocycle $\sigma\mapsto\sigma*F-F$.

\subsubsection{The norm-compatible classes}\label{subsecCriticalNormCompatible}
For an integer $N'\geq1$ prime to $p$ and for $r\geq0$, we put
\[
 \Pi_{N',r}\coloneq\pi_1^{\proket}\bigl(X_1(N'p^r)_{/\breve\Q_p},\log(\mathrm{cusps})\bigr),\qquad\Pi_{N'}\coloneq\Pi_{N',1}.
\]
We fix compatible geometric base points of the modular curves and a basis of the Tate module of the universal elliptic curve.
The monodromy action on this Tate module, written in row coordinates, is a surjective anti-homomorphism $\rho:\Pi_{N',0}\to\GL_2(\Zp)$ such that $\det\rho=\varepsilon_{\cyc}$.
It identifies $\Pi_{N',r}$ with the stabilizer of the vector $(0,1)$ modulo $p^r$, so that $\Zp(1)[W_r]$ is the module induced by the representation $\Zp(1)$ of $\Pi_{N',r}$.
The cyclotomic character of $G_{\breve\Q_p}$ is non-trivial, so that $\varprojlim^1_r\Hrm^0(\Pi_{N',r},\Zp(1))=0$.
Therefore, the lemma of Shapiro gives
\begin{equation}\label{eqnCriticalShapiro}
 \varprojlim_{r\geq1}\Hrm^1_{\et}\bigl(Y_1(N'p^r)_{/\breve\Q_p},\Zp(1)\bigr)=\Hrm^1\bigl(\Pi_{N',0},D_0(W,\Zp(1))\bigr),
\end{equation}
where the class of level $r$ is the restriction to $\Pi_{N',r}$ of the coset mass at $(0,1)+p^r\Zp^2$.

We use the first variant of the theta classes, that introduced in Definitions~\PartIref{defnBigEtaleThetaClass} and~\PartIref{defnWeight2Specialisations}, before the change of the model of the modular curve by $V_{Np^r}^*$.
Its component of level $r$ is the class ${}_{\cfrk}\Theta^{\et}_{1/\Nfrk\pfrk^r}=w_{Np^r}U_p^{-r}\,{}_{\cfrk}\vartheta^{\et}_{\Nfrk\pfrk^r}$ considered in Lemma~\ref{lemFaltThetaCritical}.
By Lemma~\PartIref{lemGaloisActionInWt2Theta}, the group $G_\Kcal$ acts on these classes through a character which is unramified at $\pfrk$.
As in Theorem~\PartIref{thmAbsoluteTheta}, they have unique lifts to the cohomology over $\breve\Q_p$ which are killed by the operators $T_\ell$, for the primes $\ell$ inert in $\Kcal$, and these lifts are compatible with the trace maps.
By \eqref{eqnCriticalShapiro}, they define a class
\[
 A_\Theta^{\mathrm{glob}}\in\Hrm^1\bigl(\Pi_{N,0},D_0(W,\Zp(1))\bigr).
\]
For the Eisenstein classes, we use the tower of the stabilizers of the vector $(1,0)$ modulo $p^r$.
Let ${}_{c_\circ}E^{\et}_{1/Mp^r}$ be the Kummer class of the Siegel unit whose image is the class ${}_{c_\circ}E^{\BdR}_{1/Mp^r}$ introduced in Definition~\ref{defnEisThetaBigDeRham}, normalized as in Section~\PartIref{secEisensteinClasses}.
These classes satisfy the distribution relations proved in Proposition~\PartIref{propDistributionRelationF}.
The same argument yields the class constructed in~\cite[\S2.1]{colmez2004conjecture},
\[
 A_E^{\mathrm{glob}}\in\Hrm^1\bigl(\Pi_{M,0},D_0(W,\Zp(1))\bigr),
\]
whose coset mass at $(1,0)+p^r\Zp^2$ is the class ${}_{c_\circ}E^{\et}_{1/Mp^r}$.
We put $N_{\mathrm{hyb}}\coloneq\operatorname{lcm}(M,N)$ and
\[
 G\coloneq\Pi_{N_{\mathrm{hyb}}},
\]
and we denote by the same symbols the restrictions of the two classes to $G$.

\subsubsection{The theta primitives at the cusp}\label{subsecCriticalThetaPrimitives}
The group $P_1$ defined in Subsubsection~\ref{subsectionLieAlgebraCoho} is a quotient of the fundamental group of the ball $\breve B_1^1$, which maps to $G$, and the two maps $\rho$ are compatible.
We write
\[
 A_\Theta^{\BdR},\ A_E^{\BdR}\in\Hrm^1\bigl(P_1,D_0(W,tM_{\breve\cyc})\bigr)
\]
for the \emph{negatives} of the images of $A_\Theta^{\mathrm{glob}}$ and $A_E^{\mathrm{glob}}$ under the composite of the restriction to the ball, the map induced by $\Zp(1)\to\Filt^1\Bb_{\dR}^+$ (\emph{cf.} Lemma~\ref{lemTateTwistandBdR}) and the cyclotomic descent \eqref{eqnCohomologyOfBbreveAndPB}.

Let $U=(z,x)+p^r\Zp^2$ be a coset in $W$, with representatives $0\leq z,x<p^r$.
With the partial theta series defined in Appendix~A of Part~I and in Equation~\PartIeqref{eqnThetaQExpTwisted}, we put
\begin{equation}\label{eqnCriticalFullThetaPrimitive}
 \widetilde\theta_{r,\cfrk}(z,x)\coloneq\Delta_N\,p^{-r}\sum_{\substack{0\neq\alpha\in(\bar\cfrk\bar\ffrk)^{-1}\pfrkbar^{-r}\\ N\,N(\cfrk)\,\alpha_\pfrk\equiv z\ (\bmod\,p^r)}}\bar\alpha^{-1}\,\ebf_{\ffrk}(\bar\alpha)\,\widetilde\ebf(x\bar\alpha)\,\tq^{\,N\,N(\cfrk\alpha)}\in M_{\breve\cyc}.
\end{equation}
Therefore, $\widetilde\theta_{r,\cfrk}(0,x)$ is the lifted primitive ${}_{\cfrk}\widetilde\Theta^0_{x/\Nfrk\pfrk^r}$ introduced in Definition~\ref{defnBdRQExp}.
An ideal $\afrk$ prime to the level acts by $[\afrk]\,\widetilde\theta_{r,\cfrk}=\widetilde\theta_{r,\cfrk\bar\afrk}$, and the unramified period constructed in Proposition~\PartIref{propUnramifiedPeriods} acts on this family through these operators.
We fix $\cfrk$, and we omit it from the notation.
Let $r_0\geq1$, and let $\Xi$ be a basis of the $\Zp$-module of the locally constant functions $W\to\Zp$ of the following kind: it contains the indicators of the cosets modulo $p^{r_0}$ and, for each $r\geq r_0$ and each coset modulo $p^r$, the indicators of all but one of its $p^2$ subcosets modulo $p^{r+1}$.
Let $L_\Xi\in\mathcal D(W,M_{\breve\cyc})$ be the algebraic distribution such that $L_\Xi(U)=\widetilde\theta_r(z,x)$ for every coset $U=(z,x)+p^r\Zp^2$ whose indicator belongs to $\Xi$.
We put
\begin{equation}\label{eqnCriticalLocalThetaCocycle}
 A_{\Theta,\Xi}\coloneq dL_\Xi,\qquad\text{so that}\qquad A_{\Theta,\Xi}(\sigma)(U)=\sigma\bigl(L_\Xi(U\rho(\sigma)^{-1})\bigr)-L_\Xi(U).
\end{equation}
\begin{lemm}\label{lemCriticalUniformPrimitiveChoices}
\leavevmode
\begin{enumerate}[(i)]
\item The cochain $A_{\Theta,\Xi}$ is a continuous cocycle on $P_1$ with values in $D_0(W,tM_{\breve\cyc})$, and the measures $A_{\Theta,\Xi}(\sigma)$ are uniformly bounded in $\sigma$ and in $\Xi$.
\item Let $U=(z,x)+p^r\Zp^2$, with stabilizer $P_U\subseteq P_1$. Then the class of $\sigma\mapsto A_{\Theta,\Xi}(\sigma)(U)$ in $\Hrm^1(P_U,tM_{\breve\cyc})$ is the class of $\sigma\mapsto\sigma\,\widetilde\theta_r(z,x)-\widetilde\theta_r(z,x)$. For $U=(0,1)+p^r\Zp^2$, its product with $\Omega_{\Nfrk\pfrk^r}$ is the negative of the restriction of ${}_{\cfrk}\Theta^{\BdR}_{1/\Nfrk\pfrk^r}$.
\item If $\Xi'$ is another basis of the same kind, then $L_\Xi-L_{\Xi'}$ is a measure with values in $tM_{\breve\cyc}$, which is bounded uniformly in $\Xi$ and $\Xi'$.
\end{enumerate}
\end{lemm}
\begin{proof}
We fix $m\geq2$.
The action of $P_1$ preserves the image of $\Abb_{\mathrm{inf}}(R^+)$, so that it preserves the norm $\|\cdot\|_m$.

Let $U=(z,x)+p^r\Zp^2$ and $\sigma=(u,v)\in P_1$.
Then $U\rho(\sigma)^{-1}=(z,x')+p^r\Zp^2$ with $x'\equiv e^{-v}(x-uz)$ modulo $p^r$.
For an index $\alpha$ of the sum \eqref{eqnCriticalFullThetaPrimitive}, put $A\coloneq N\,N(\cfrk)\,\alpha_\pfrk$, so that $N\,N(\cfrk\alpha)=A\bar\alpha$, and $k\coloneq(e^vx'-x+uA)/p^r$, which belongs to $\Zp$.
By \eqref{eqnCriticalMonomialAction}, we have $\sigma\bigl(\widetilde\ebf(x'\bar\alpha)\,\tq^{A\bar\alpha}\bigr)=\widetilde\ebf\bigl((e^vx'+uA)\bar\alpha\bigr)\,\tq^{A\bar\alpha}$.
Therefore, the term of index $\alpha$ of $\sigma\,\widetilde\theta_r(z,x')-\widetilde\theta_r(z,x)$ is the product of an element of norm at most one with
\[
 p^{-r}\bar\alpha^{-1}\bigl(\exp(t\,p^rk\bar\alpha)-1\bigr)=\sum_{h\geq1}\frac{t^h}{h!}\,(p^r\bar\alpha)^{h-1}k^h .
\]
Since $p^r\bar\alpha\in\Zp$, this element belongs to $tM_{\breve\cyc}$, and its norm is bounded by a constant $C_m$ which only depends on $m$.

Put
\[
 D_r(U)\coloneq\sum_{i,j=0}^{p-1}\widetilde\theta_{r+1}(z+p^ri,x+p^rj)-\widetilde\theta_r(z,x).
\]
An index $\alpha$ of the first sum belongs to $(\bar\cfrk\bar\ffrk)^{-1}\pfrkbar^{-(r+1)}$ and satisfies $A\equiv z$ modulo $p^r$, and the sum over $i$ selects the residue of $A$ modulo $p^{r+1}$.
Put $a\coloneq p^r\bar\alpha\in p^{-1}\Zp$ and $\zeta\coloneq\ebf(a)\in\mubf_p$.
The index $\alpha$ occurs in $\widetilde\theta_r(z,x)$ if and only if $a\in\Zp$.
By \eqref{eqnExpTildeAndExp}, the contribution of $\alpha$ to $D_r(U)$ is the product of an element of norm at most one with
\[
 \frac1{pa}\Bigl(\sum_{j=0}^{p-1}\zeta^j\exp(jat)-p\,\mathbf 1_{\Zp}(a)\Bigr)=\sum_{h\geq1}\frac{a^{h-1}t^h}{p\,h!}\sum_{j=0}^{p-1}j^h\zeta^j .
\]
The constant term in $t$ vanishes because $\sum_j\zeta^j=p\,\mathbf 1_{\Zp}(a)$.
Therefore, $D_r(U)$ belongs to $tM_{\breve\cyc}$, and $\|D_r(U)\|_m\leq C_m$ after enlarging $C_m$.

We can now conclude.
For a coset $U$ as above, put $E_\Xi(U)\coloneq L_\Xi(U)-\widetilde\theta_r(z,x)$.
This element vanishes when the indicator of $U$ belongs to $\Xi$.
For $r\geq r_0$, if $U'$ is the subcoset of $U$ whose indicator does not belong to $\Xi$, the additivity of $L_\Xi$ implies that $E_\Xi(U')=E_\Xi(U)-D_r(U)$.
For $r<r_0$, the element $E_\Xi(U)$ is a sum of elements $D_{r'}(U'')$ with $r\leq r'<r_0$.
By induction on $r$, we obtain $E_\Xi(U)\in tM_{\breve\cyc}$ and $\|E_\Xi(U)\|_m\leq C_m$ for every coset $U$.
Together with what was shown in the first paragraph, this proves that the coset masses of $A_{\Theta,\Xi}(\sigma)$ and $L_\Xi-L_{\Xi'}$ are bounded by $C_m$, and the same bound holds on every compact open subset by additivity.
The continuity in $\sigma$ follows from these bounds and from the continuity of the action on each coset mass.
This proves (i) and (iii).
For $\sigma\in P_U$, the difference between $A_{\Theta,\Xi}(\sigma)(U)$ and $\sigma\,\widetilde\theta_r(z,x)-\widetilde\theta_r(z,x)$ is the coboundary $\sigma E_\Xi(U)-E_\Xi(U)$.
The last assertion of (ii) then follows from Proposition~\ref{propExplicitCocycleThetaAndEis}.
\end{proof}

\subsubsection{The ambiguity in the constant Fourier coefficient}\label{subsecCriticalConstantCoefficient}
The classes of finite level determine the cocycle $A_\Theta^{\BdR}$ up to the constant Fourier coefficient of a primitive.
Let $s\geq1$.
We put
\[
 \mathcal U_s\coloneq(0,1)+p^s\Zp^2=p^s\Zp\times\Gamma_s,\qquad\mathcal U'_s\coloneq(1,0)+p^s\Zp^2=\Gamma_s\times p^s\Zp .
\]
These open subsets of $W$ are stable under $P_s$.
Recall from Appendix~\ref{subsecBernoulliDist} the Bernoulli distributions $\mathcal B_k$ on $\Zp$, and write $\delta_z$ for the Dirac measure at a point $z$.
We write $\Omega_{\Nfrk\pfrk^\infty}$ for the action of the unramified periods on the family of the primitives.
Let $h_{\Nfrk\pfrk^r}$ be the order of the ray class group of $\Kcal$ of modulus $\Nfrk\pfrk^r$.
By the definition of the unramified period (\emph{cf.} Proposition~\PartIref{propUnramifiedPeriods}), this action on the primitives of level $r$ is
\[
 \Omega_{\Nfrk\pfrk^\infty}\,\widetilde\theta_{r,\cfrk}=\sum_{i=0}^{h-1}\Frob_p^i\bigl(c^{\ur}_{h}\bigr)\,\widetilde\theta_{r,\cfrk\pfrkbar^i},\qquad h=h_{\Nfrk\pfrk^r}.
\]
\begin{prop}\label{propCriticalPrimitiveAmbiguity}
Let $A_\Theta\in Z^1(P_1,D_0(W,tM_{\breve\cyc}))$ be a cocycle which represents $A_\Theta^{\BdR}$.
There is an algebraic distribution $F_0\in\mathcal D(W,t\breve K_s\llbracket t\rrbracket)$ such that $dF_0(\sigma)$ is a measure for every $\sigma\in P_s$, and such that
\begin{equation}\label{eqnCriticalRequiredComparison}
 [\Rbf_sA_\Theta]=\bigl[d\bigl(\Rbf_s\,\Omega_{\Nfrk\pfrk^\infty}L_\Xi+F_0\bigr)\bigr]\qquad\text{in }\Hrm^1\bigl(P_s,D_0(W,t\widetilde\Kscr_s)\bigr).
\end{equation}
Moreover, the following assertions hold.
\begin{enumerate}[(i)]
\item The restriction of $F_0$ to $\Zp^\times\times\Zp$ is a measure.
\item For every $a\in\Zp^\times$, there are unique scalars $b_{k,a}\in\breve K_s$, for $k\geq1$, such that the restriction of $F_0$ to $p\Zp\times a(1+p^s\Zp)$ is congruent to $\delta_0\otimes\sum_{k\geq1}b_{k,a}\,t^k\,\mathcal B_k$ modulo measures.
\end{enumerate}
\end{prop}
\begin{proof}
By Lemma~\ref{lemCriticalUniformPrimitiveChoices}(i), the cocycle
\[
 C\coloneq\Rbf_s\bigl(A_\Theta-\Omega_{\Nfrk\pfrk^\infty}A_{\Theta,\Xi}\bigr)\in Z^1\bigl(P_s,D_0(W,t\widetilde\Kscr_s)\bigr)
\]
is defined.
Let $r\geq s$, and let $U$ be a coset modulo $p^r$.
By Propositions~\ref{propBdRClassesAreEichlerShimura} and~\ref{propPrimitiveColmezWang} and by Lemma~\ref{lemCriticalUniformPrimitiveChoices}(ii), the class of $\sigma\mapsto C(\sigma)(U)$ on the stabilizer of $U$ in $P_s$ vanishes.
By the lemma of Shapiro, applied to each orbit of $P_s$ in $W_r$, there is a function $F_r:W_r\to t\widetilde\Kscr_s$ such that $C(\sigma)(U)=\sigma F_r(U\rho(\sigma)^{-1})-F_r(U)$.
The element $(0,\log(1+p^r))$ fixes $W_r$, $\breve K_s$ and $\tq_s$, and it multiplies $t$ by $1+p^r$.
Evaluating the identity at this element, we obtain, for every $k\geq1$,
\[
 [t^k]\,F_r(U)=\frac{[t^k]\,C\bigl((0,\log(1+p^r))\bigr)(U)}{(1+p^r)^k-1},
\]
where $[t^k]$ denotes the coefficient of $t^k$.
Therefore, $F_r$ is unique.
Since $C$ is additive, the functions $F_r$ are compatible, and they define an algebraic distribution $F$ such that $dF=C$.
By Proposition~\ref{propClosedBallColmezWang} and Remark~\ref{rmqCriticalFixedQuotientNorms}, the coefficients of the powers of $t$ in $F$ have values in the ring of the analytic functions on the ball $\breve B_s^s$.

Let $\mathscr A_s^0\subset\Kscr_s$ be the space of the series $\sum_{n\geq1}a_nq_s^n$, which are the functions on $\breve B_s^s$ vanishing at the cusp.
We write $[q_s^0]$ for the constant Fourier coefficient, and we put $F_0\coloneq[q_s^0]F$ and $F_{>0}\coloneq F-F_0$.
By Lemma~\ref{lemDifferentialOperatorsCritical}, the action of $P_s$ commutes with $[q_s^0]$.
Therefore, $dF_0=[q_s^0]C$ and $dF_{>0}=C-[q_s^0]C$ have values in the measures, and $F_{>0}$ has values in $t\mathscr A_s^0\llbracket t\rrbracket$.
The operator $\partial=p^{-s}q_s\frac d{dq_s}$ is bounded and injective on $\mathscr A_s^0$.
By Proposition~\ref{propCriticalBoundedPositivePrimitive}(iii), the distribution $F_{>0}$ is therefore a measure.
Since
\[
 \Rbf_sA_\Theta=d\bigl(\Rbf_s\,\Omega_{\Nfrk\pfrk^\infty}L_\Xi+F_0\bigr)+dF_{>0},
\]
this proves \eqref{eqnCriticalRequiredComparison}.

It remains to describe $F_0$.
The group $P_s$ fixes $\breve K_s$, so that its action on $t\breve K_s\llbracket t\rrbracket$ is the action defined in Equation~\eqref{eqAppCoefficientAction} for $V=\breve K_s$ and $\partial=0$.
Since $dF_0$ has values in the measures, Proposition~\ref{propCriticalBoundedPositivePrimitive} applies to the distribution $F_0$.
Its assertions (i) and (ii) are the assertions (i) and (ii) in the statement of Proposition~\ref{propCriticalPrimitiveAmbiguity}, where $b_{k,a}$ is the element $b_k$ attached to $a$.
\end{proof}

For the Eisenstein class, let $\widetilde\mu_{1,\Xi}$ be the algebraic logarithmic distribution constructed in~\cite[\S2.4.3]{colmez2004conjecture}.
Its value at a coset $w+p^r\Zp^2\subseteq\mathcal U'_s$ whose indicator belongs to $\Xi$ is the lifted primitive
\begin{equation}\label{eqnCriticalEisensteinPrimitive}
 -\frac1M\,\log g_{c_\circ}\bigl(\tq^M,\tq_r^{\,w_{1,r}}\,\widetilde\ebf(w_2/p^r)\bigr),
\end{equation}
with Wang's logarithmic lift of the Siegel unit, as in Definition~\ref{defnBdRQExp}.
Here $0\leq w_2<p^r$ is the representative of the second coordinate, and $0<w_{1,r}<Mp^r$ is the representative of the first coordinate modulo $p^r$ such that $w_{1,r}\equiv1$ modulo $Mp^s$.
The cocycle
\[
 A_E\coloneq d\widetilde\mu_{1,\Xi}
\]
represents $A_E^{\BdR}$, and the measures $A_E(\sigma)$ are uniformly bounded by~\cite[Lemme~2.7(ii)]{colmez2004conjecture}.

\begin{rema}
  We remark that we could also imitate the argument employed for the theta measure to characterize $A_E$ up to the constant term, thus dispensing with the use of Kummer theory at this step.
  This would be enough for the calculation at hand, but for simplicity we use directly the characterization supplied by Kummer theory. An alternative, is to invoke the results of \cite{sangiovanniCohomologicalSiegelWeil}, as in Remark \ref{rmqCriticalIgusaThetaMeasure} below.
\end{rema}

\subsubsection{The representatives modulo \texorpdfstring{$t^2$}{t2}}\label{subsecCriticalRepresentativesModT2}
We now describe the two cocycles modulo $t^2$, after the normalized trace $\Rbf_s$, on the subsets $\mathcal U_s$ and $\mathcal U'_s$.
For $z\in\Zp$ and $g=(u_g,v_g)\in P_s$, recall from \eqref{eqAuxAffineBernoulliDifference} the distribution
\[
 \nu_{z,g}=u_g\,z\,\mathcal B_0+e^{v_g}\,g_*\mathcal B_1-\mathcal B_1,
\]
where $g_*$ is the push-forward by the map $x\mapsto e^{v_g}x+u_gz$.
By Lemma~\ref{lemAffineBernoulliMoments}, it is a measure of norm at most one on each coset of $p^s\Zp$ in $\Zp$, and $\nu_{z,1}=0$.
We define the series of weight one
\[
\begin{aligned}
  &{}_{\cfrk}\Theta^1_{1/\Nfrk\pfrk^s}(q)\coloneq\Delta_N\,p^{-s}\sum_{\alpha\in(\bar\cfrk\bar\ffrk)^{-1}\pfrkbar^{-s}\pfrk^s}\ebf_{\ffrk\pfrk}(\bar\alpha)\,q^{\,N\,N(\cfrk\alpha)},\\
  &{}_{c_\circ}E^1_{1/Mp^s}(q^M)\coloneq D_2\log g_{c_\circ}(q^M,q_s),
\end{aligned}
\]
where $D_2f(x_1,x_2)\coloneq x_2\,\partial f/\partial x_2$.
The second series is the normalized Eisenstein series of weight one defined in Section~\PartIref{secEisensteinClasses}.
Let $B_1(T)=T-\frac12$, and let $\{\cdot\}$ denote the fractional part.
For a coset $I=w_{1,r}+p^r\Zp$ in $\Gamma_s$, with the representative $w_{1,r}$ used in Equation~\eqref{eqnCriticalEisensteinPrimitive}, we put $\xi\coloneq w_{1,r}/Mp^r$ and
\begin{equation}\label{eqnCriticalConstantEisensteinMeasures}
 \mu_E(I)\coloneq c_\circ^2\,B_1(\xi)-c_\circ\,B_1(\{c_\circ\xi\}).
\end{equation}
This defines a measure $\mu_E$ on $\Gamma_s$ with values in $\Qp$.
Finally, with the scalar $b_{1,1}$ introduced in Proposition~\ref{propCriticalPrimitiveAmbiguity}(ii), we define two measures with values in $\Kscr_s$, on $p^s\Zp$ and on $\Gamma_s$ respectively, by
\begin{equation}\label{eqnCriticalFourierCocycleMeasures}
\begin{aligned}
\mathfrak m_\Theta&\coloneq\Delta_N\,\Omega_{\Nfrk\pfrk^s}\sum_{0\neq\alpha\in(\bar\cfrk\bar\ffrk)^{-1}\pfrkbar^{-s}\pfrk^s}\ebf_{\ffrk\pfrk}(\bar\alpha)\,q^{\,N\,N(\cfrk\alpha)}\,\delta_{N\,N(\cfrk)\alpha_\pfrk}\ +\ b_{1,1}\,\delta_0,\\
\mathfrak m_E&\coloneq\frac{c_\circ^2}M\sum_{\substack{j,\ell\geq1\\ \pm j\equiv1\ (\bmod\,Mp^s)}}(\pm1)\,q_s^{\,j\ell}\,\delta_{\pm j}\\
&\qquad {}-\frac{c_\circ}M\sum_{\substack{j,\ell\geq1\\ \pm j\equiv c_\circ\ (\bmod\,Mp^s)}}(\pm1)\,q_s^{\,j\ell}\,\delta_{\pm j/c_\circ}\ -\ \frac1M\,\mu_E .
\end{aligned}
\end{equation}
In these sums, an expression which contains the sign $\pm$ stands for the sum of the two corresponding terms, and the period $\Omega_{\Nfrk\pfrk^s}$ acts on the first sum through its action on $\cfrk$.
\begin{lemm}\label{lemCriticalFourierCocycleRepresentatives}
Let $\Xi$ be a basis as in Subsubsection~\ref{subsecCriticalThetaPrimitives}, with $r_0=s$.
There are algebraic distributions $F_\Theta$ on $\mathcal U_s$ and $F_E$ on $\mathcal U'_s$, with values in $t\widetilde\Kscr_s$, with the following properties.
The measures $dF_\Theta(g)$ and $dF_E(g)$ are uniformly bounded for $g\in P_s$, and the cocycles
\begin{equation}\label{eqnCriticalChosenRepresentatives}
 A_\Theta\coloneq\Omega_{\Nfrk\pfrk^\infty}A_{\Theta,\Xi}+dF_\Theta,\qquad A_E\coloneq d\widetilde\mu_{1,\Xi}+dF_E
\end{equation}
on $P_s$, with values in the measures on $\mathcal U_s$ and on $\mathcal U'_s$ respectively, satisfy the following assertions.
\begin{enumerate}[(i)]
\item The cocycle $\Rbf_sA_\Theta$ represents the image of $A_\Theta^{\BdR}$ under $\Rbf_s$, and the cocycle $A_E$ represents $A_E^{\BdR}$.
\item For every $g\in P_s$ and for all compact open subsets $I$ and $J$,
\[
\begin{aligned}
 (\Rbf_sA_\Theta)(g)(I\times J)&\equiv t\int_I\nu_{z,g}(J)\,\mathfrak m_\Theta(dz)\pmod{t^2},&&I\subseteq p^s\Zp,\ J\subseteq\Gamma_s,\\
 (\Rbf_sA_E)(g)(I\times J)&\equiv t\int_I\nu_{z,g}(J)\,\mathfrak m_E(dz)\pmod{t^2},&&I\subseteq\Gamma_s,\ J\subseteq p^s\Zp,
\end{aligned}
\]
where the series $\mathfrak m_\Theta(I)$ and $\mathfrak m_E(I)$ are evaluated at $\tq_s$.
\item The total masses of the two measures are
\begin{equation}\label{eqnCriticalZeroMoment}
\begin{aligned}
 \mathfrak m_\Theta(p^s\Zp)&=p^s\Bigl(\Omega_{\Nfrk\pfrk^s}\,{}_{\cfrk}\Theta^1_{1/\Nfrk\pfrk^s}(q)-\Delta_N\,p^{-s}\,c^{\ur}_1+\lambda_s\Bigr),\\
 \mathfrak m_E(\Gamma_s)&=-\frac1M\,{}_{c_\circ}E^1_{1/Mp^s}(q^M),
\end{aligned}
\end{equation}
where $\lambda_s\coloneq p^{-s}b_{1,1}$.
\end{enumerate}
\end{lemm}
\begin{proof}
We first consider the theta class.
We take $F_\Theta=F_0-G_\Theta$, where $F_0$ is the distribution constructed in Proposition~\ref{propCriticalPrimitiveAmbiguity} and $G_\Theta$ is a measure on $\mathcal U_s$ with values in $t\widetilde\Kscr_s$ which we define in the course of the proof.
Then $\Rbf_sA_\Theta=d(\Rbf_s\,\Omega_{\Nfrk\pfrk^\infty}L_\Xi+F_0-G_\Theta)$, and the first assertion of (i) follows from \eqref{eqnCriticalRequiredComparison}.
Let $r\geq s$, and let $I=v_{1,r}+p^r\Zp\subseteq p^s\Zp$ and $J=h+p^r\Zp\subseteq\Gamma_s$, with $0\leq v_{1,r},h<p^r$.
For an index $\alpha$, put $v_1\coloneq N\,N(\cfrk)\,\alpha_\pfrk$.
Since $h\in\Gamma_s$, a term of \eqref{eqnCriticalFullThetaPrimitive} is fixed by $\Rbf_s$ when $\bar\alpha\in p^{-s}\Zp$, and it is killed by $\Rbf_s$ otherwise.
By \eqref{eqnExpTildeAndExp}, we obtain
\begin{equation}\label{eqnCriticalLowerPartitionTrace}
 \Rbf_s\,\widetilde\theta_r(v_{1,r},h)=\Delta_N\sum_{0\neq\alpha\in(\bar\cfrk\bar\ffrk)^{-1}\pfrkbar^{-s}\pfrk^s}\ebf_{\ffrk\pfrk}(\bar\alpha)\,\tq^{\,v_1\bar\alpha}\,\mathbf 1_I(v_1)\cdot p^{-r}\bar\alpha^{-1}e^{h\bar\alpha t}.
\end{equation}
For $\eta\neq0$, the definition of the Bernoulli distributions gives
\begin{equation}\label{eqnCriticalBernoulliNormalization}
 p^{-r}\eta^{-1}e^{h\eta t}\equiv\eta^{-1}\mathcal B_0(J)+t\,\mathcal B_1(J)+\frac t2\pmod{t^2}.
\end{equation}
Let $L'_\Theta$ be the algebraic distribution on $\mathcal U_s$ which is the sum over $\alpha$ of the distributions
\[
 \Delta_N\,\Omega_{\Nfrk\pfrk^s}\,\ebf_{\ffrk\pfrk}(\bar\alpha)\,\tq^{\,v_1\bar\alpha}\,\delta_{v_1}\otimes\bigl(\bar\alpha^{-1}\mathcal B_0+t\,\mathcal B_1\bigr).
\]
On a coset $I\times J$ whose indicator belongs to $\Xi$, the values of $\Rbf_s\,\Omega_{\Nfrk\pfrk^\infty}L_\Xi$ and $L'_\Theta$ differ, modulo $t^2$, by the sum of the terms $t/2$.
This sum is bounded independently of the coset, because the coefficients in Equation~\eqref{eqnCriticalLowerPartitionTrace} are bounded and its series converges on $\breve B_s^s$.
Since $r_0=s$, the indicator of every coset contained in $\mathcal U_s$ is a combination with integral coefficients of indicators which belong to $\Xi$ and whose supports are contained in $\mathcal U_s$.
Therefore, there is a measure $G_\Theta$ on $\mathcal U_s$ with values in $t\widetilde\Kscr_s$ such that
\[
 \Rbf_s\,\Omega_{\Nfrk\pfrk^\infty}L_\Xi\equiv L'_\Theta+G_\Theta\pmod{t^2}.
\]
Let $z\in\Zp$ and $\eta\neq0$.
For $z\eta\in p^{-s}\Z_{\geq0}$, an element $g\in P_s$ multiplies $\tq^{\,z\eta}$ by $\exp(u_gz\eta t)$ and $t$ by $e^{v_g}$ (\emph{cf.} Lemma~\ref{lemDifferentialOperatorsCritical}).
Since $\mathcal B_0$ is invariant under $g_*$, we obtain
\begin{equation}\label{eqnCriticalBernoulliGroupDifference}
 d\Bigl(\tq^{\,z\eta}\,\delta_z\otimes\bigl(\eta^{-1}\mathcal B_0+t\,\mathcal B_1\bigr)\Bigr)(g)\equiv t\,\tq^{\,z\eta}\,\delta_z\otimes\nu_{z,g}\pmod{t^2}.
\end{equation}
By Proposition~\ref{propCriticalPrimitiveAmbiguity}(ii) for $a=1$, the distribution $F_0$ is congruent to $b_{1,1}\,t\,\delta_0\otimes\mathcal B_1$ modulo $t^2$ and modulo the measures on $\mathcal U_s$, and $d(t\,\delta_0\otimes\mathcal B_1)(g)=t\,\delta_0\otimes\nu_{0,g}$.
This proves the first formula of (ii).

For the Eisenstein class, we recall that $d\widetilde\mu_{1,\Xi}$ represents $A_E^{\BdR}$.
We take $F_E\coloneq-G_E$, where $G_E$ is the measure on $\mathcal U'_s$ with values in $t\widetilde\Kscr_s$ which the terms $t/2$ of \eqref{eqnCriticalBernoulliNormalization} define, as for the theta class.
Let $I=w_{1,r}+p^r\Zp\subseteq\Gamma_s$ and $J=w_2+p^r\Zp\subseteq p^s\Zp$.
The primitive \eqref{eqnCriticalEisensteinPrimitive} is the sum of two terms. The first one is the logarithm $\mathcal L_r(w)$ of the leading monomial of the Siegel unit, which is of the form $a_0\log(q/\tq)+b_0\,t$ with $a_0,b_0\in\Qp$. The second one is the series whose terms, before the modification by $c_\circ$, are
\begin{equation}\label{eqnCriticalEisensteinFourierTerm}
 \frac1{Mp^r|\eta|}\,\tq^{\,w_1\eta}\,\widetilde\ebf(w_2\eta),\qquad w_1\in w_{1,r}+Mp^r\Z,\quad\eta\in p^{-r}\Z,\quad w_1\eta>0 .
\end{equation}
Since $w_1$ is a unit, the trace $\Rbf_s$ keeps the terms such that $\eta\in p^{-s}\Zp$, for which $\widetilde\ebf(w_2\eta)=e^{w_2\eta t}$, and it kills the others.
For the terms which remain, we write $\eta=\pm\ell/p^s$ and $w_1=\pm j$ with $j,\ell\geq1$, so that $\tq^{\,w_1\eta}=\tq_s^{\,j\ell}$ and the coefficient is $\pm M^{-1}\,p^{-r}\eta^{-1}$.
The replacement \eqref{eqnCriticalBernoulliNormalization} and the identity \eqref{eqnCriticalBernoulliGroupDifference} apply to these terms.
The modification by $c_\circ$ multiplies these terms by $c_\circ^2$, and it subtracts $c_\circ$ times the analogous terms for the vectors $(w_1/c_\circ,w_2)$ with $w_1\equiv c_\circ w_{1,r}$ modulo $Mp^r$.
This gives the two sums of $\mathfrak m_E$.
The coefficient of the logarithm of the second variable in $\mathcal L_r(w)$ is $-M^{-1}\mu_E(I)$, by \eqref{eqnCriticalConstantEisensteinMeasures}, and the same computation gives the last term of $\mathfrak m_E$.

(iii) The sum of the coefficients of $\mathfrak m_\Theta$ is $p^s\,\Omega_{\Nfrk\pfrk^s}\,{}_{\cfrk}\Theta^1_{1/\Nfrk\pfrk^s}(q)$, without its term of index $\alpha=0$, plus $b_{1,1}$.
The period $\Omega_{\Nfrk\pfrk^s}$ acts on the constant term $\Delta_Np^{-s}$ by the trace $c^{\ur}_1$ of the normal basis.
For the Eisenstein measure, the sum of the coefficients is the expansion of $-M^{-1}D_2\log g_{c_\circ}(q^M,q_s)$, in which $-M^{-1}\mu_E(\Gamma_s)$ is the contribution of the constant term.
\end{proof}

\begin{rema}\label{rmqCriticalIgusaThetaMeasure}
The cocycle $A_\Theta$ can also be obtained from the construction carried out in~\cite{sangiovanniCohomologicalSiegelWeil}, without Proposition~\ref{propCriticalPrimitiveAmbiguity} and the results of Appendix~\ref{appBoundedPrimitives}.
Let $\Ocal_{\mathrm{Ig}}$ be the ring of the functions on the Igusa tower over the ordinary locus of $X_1(N)$, and let $A_\infty$ be the global sections of the $\Abb_{\mathrm{inf}}$-period sheaf over the perfectoid cover $\mathrm{Ig}_\infty$.
By~\cite[Theorem~10.0.1]{sangiovanniCohomologicalSiegelWeil}, there is a measure $\Theta_\cfrk$ on $\Zp^2$ with values in $\Ocal_{\mathrm{Ig}}$ whose integrals against the locally constant functions are the partial theta series of the lattice $\cfrk$, for a fixed tame datum.
The coordinates on $\Zp^2$ record the components of the Fourier index $\alpha$ at $\pfrk$ and $\pfrkbar$. The measure includes the terms with $\alpha=0$.
Let $G_{\mathrm{geom}}=\mathbb U\rtimes\Zp^\times$ be the Galois group of $\mathrm{Ig}_\infty$ over the ordinary locus.
Here $\mathbb U\simeq\Zp(1)$ is the group of the automorphisms of $\mathrm{Ig}_\infty$ over the Igusa tower, and $\Zp^\times$ is the group of the automorphisms of the Igusa tower over the ordinary locus.
The lift $\widetilde\Theta_\cfrk$ of the measure $\Theta_\cfrk$ to $A_\infty$ is a measure, and by~\cite[Proposition~10.1.2]{sangiovanniCohomologicalSiegelWeil} the cocycle
\[
 G_{\mathrm{geom}}\ni g\longmapsto\int_{\Zp^2}(g\cdot P-P)\,d\widetilde\Theta_\cfrk,\qquad P(y)\coloneq\frac{[\epsilon]-1}{[\epsilon]^y-1},
\]
defines the theta classes over the ordinary locus.
The kernels $g\cdot P-P$ are continuous functions on $\Zp^2$, and the image of $P(y)$ in $\BdR^+$ is congruent to $y^{-1}$ modulo $t$, where $y^{-1}$ corresponds to the factor $p^{-r}\bar\alpha^{-1}$ of the primitives \eqref{eqnCriticalFullThetaPrimitive}.
The disc $\breve B_1^1$ is contained in the ordinary locus, and the tower $\breve B^\infty_{\cyc}$ maps to the perfectoid cover of the Igusa tower.
Therefore, the cocycle on $G_{\mathrm{geom}}$ restricts to a cocycle on $P_1$ with values in the measures, which lifts the theta classes of all the levels $\Nfrk\pfrk^r$ and represents $A_\Theta^{\BdR}$ before the normalized trace.
After the Fourier transform in the variable $y$ which the characters $\widetilde\ebf(x\bar\alpha)$ appearing in Equation~\eqref{eqnCriticalFullThetaPrimitive} define, it is of the form \eqref{eqnCriticalChosenRepresentatives}: its values are series of the monomials $\widetilde\ebf(v_2y)\,\tq^{\,v_1y}$, the distribution $F_\Theta$ is explicit, and its constant Fourier coefficient is the term of index $\alpha=0$ of the theta measure.
This yields Lemma~\ref{lemCriticalFourierCocycleRepresentatives} with $\lambda_s=\Delta_N\,p^{-s}\,c^{\ur}_1$.
The calculation of the cup product only uses the restrictions of the classes to the disc $\breve B_s^s$, so that this lift on the Igusa tower is sufficient to characterize it.
\end{rema}

\begin{rema}\label{rmqCriticalPrimitiveBeforeTrace}
The argument used in the proof of Proposition~\ref{propCriticalPrimitiveAmbiguity} extends to the coefficients $tM_{\breve\cyc}$, before the normalized trace.
It gives a second proof, independent of~\cite{sangiovanniCohomologicalSiegelWeil}, that the constant Fourier coefficient of a primitive is the only ambiguity of the theta cocycle.
We sketch this extension.

Let $A'_\Theta\in Z^1(P_1,D_0(W,tM_{\breve\cyc}))$ be a cocycle which represents $A_\Theta^{\BdR}$, and put $C'\coloneq A'_\Theta-\Omega_{\Nfrk\pfrk^\infty}A_{\Theta,\Xi}$.
By the cocycle relation and the Baire property of the compact group $P_1$, the measures $A'_\Theta(\sigma)$ are uniformly bounded in $\sigma$.
By Lemma~\ref{lemCriticalUniformPrimitiveChoices}(i), the measures $C'(\sigma)$ are then uniformly bounded in $\sigma$.
\begin{enumerate}[(i)]
\item
Let $r\geq s$, and let $U$ be a coset modulo $p^r$.
By Propositions~\ref{propBdRClassesAreEichlerShimura} and~\ref{propPrimitiveColmezWang} and by Lemma~\ref{lemCriticalUniformPrimitiveChoices}(ii), the class of $\sigma\mapsto C'(\sigma)(U)$ on the stabilizer of $U$ in $P_s$ vanishes.
By Proposition~\ref{propNormalizedTraceIsIso} and Lemma~\ref{lemDifferentialOperatorsCritical}, we have $\Hrm^0(P_r,M_{\breve\cyc})=\breve K_r$, so that $\Hrm^0(P_r,tM_{\breve\cyc})=0$.
As in the proof of Proposition~\ref{propCriticalPrimitiveAmbiguity}, the lemma of Shapiro then gives a unique algebraic distribution $F'\in\mathcal D(W,tM_{\breve\cyc})$ such that $dF'=C'$ on $P_s$.
We write $[\tq^{\,0}]$ for the coefficient of $\tq^{\,0}$ in the expansion described in Proposition~\ref{propClosedBallColmezWang}, and we put
\[
 F'_0\coloneq[\tq^{\,0}]F',\qquad F'_{>0}\coloneq F'-F'_0 .
\]
By \eqref{eqnCriticalMonomialAction}, the action of $P_s$ commutes with $[\tq^{\,0}]$ and with the traces $\Rbf_n$, for $n\geq s$.

\item
Let $n\geq s$.
By uniqueness, $\Rbf_nF'$ is the distribution $F$ of the proof of Proposition~\ref{propCriticalPrimitiveAmbiguity}, for the integer $n$ in place of $s$.
The results of Appendix~\ref{appBoundedPrimitives} apply to it without change.
By the proof of Proposition~\ref{propCriticalPrimitiveAmbiguity}, the distribution $\Rbf_nF'_{>0}$ is a measure on $W$, and the restriction of $\Rbf_nF'_0$ to $\Zp^\times\times\Zp$ is a measure.
For $n=s$, we obtain $\Rbf_sF'_0=F_0$, where $F_0$ is the distribution constructed in Proposition~\ref{propCriticalPrimitiveAmbiguity} for the cocycle $A'_\Theta$.

\item
The bounds of the measures in (ii) depend on $n$ a priori, because the constants introduced in Remark~\ref{rmqCriticalFixedQuotientNorms} depend on the level.
The following estimate completes the argument used in Appendix~\ref{appBoundedPrimitives}.
Let $a\in\Zp^\times$ and $m\geq2$.
There is a constant $C_m$, which does not depend on $n$, such that every measure $F$ on $p\Zp\times a\Gamma_s$ with values in $t\widetilde\Kscr_n/t^m$ satisfies
\[
 \|F\|_m\leq C_m\,\sup_{c\in\Gamma_s}\bigl\|dF\bigl((0,\log c)\bigr)\bigr\|_m .
\]
The proof has two steps, and we leave the details to the reader.
First, in the basis of $\widetilde\Kscr_n/t^m$ over $\Kscr_s$ which consists of the monomials $t^k\,\widetilde\ebf(y)\,\tq^{\lambda}$, the norm $\|\cdot\|_m$ is equivalent to the supremum of the norms of the coefficients, with constants which do not depend on $n$.
By \eqref{eqnCriticalMonomialAction}, an element $(0,\log c)$ with $c\in\Gamma_n$ multiplies such a monomial by $c^k\exp\bigl((c-1)y\,t\bigr)$, where $(c-1)y\in\Zp$.
Second, let $I\subseteq p\Zp$ be a compact open subset and let $r\geq n-s$.
By additivity, the mass of $F$ on $I\times a\Gamma_{s+r}$ is the product of a unit multiple of $p$ with its mass on $I\times a\Gamma_{s+r+1}$, up to an error which the norms of the measures $dF\bigl((0,\log c)\bigr)$ bound.
A mass which is larger than this bound would therefore grow without limit with $r$, and the measure $F$ is bounded.
On the subsets of $\Zp^\times\times\Zp$ defined by the conditions $x/z\in b+p^s\Zp$, the same estimate holds with the elements $(p^{s+r},0)$ in place of the elements $(0,\log c)$.

We apply this estimate to the restrictions of the measures $\Rbf_nF'_{>0}$ to $p\Zp\times\Zp^\times$ and to the restrictions of the measures $\Rbf_nF'$ to $\Zp^\times\times\Zp$.
Their coboundaries are the images of $C'$ under the operators $\Rbf_n(1-[\tq^{\,0}])$ and $\Rbf_n$, which are uniformly bounded in $n$.
Since $\Rbf_nf$ tends to $f$ for every $f\in M_{\breve\cyc}$, the distribution $F'_{>0}$ is a measure on $W$, and the restriction of $F'_0$ to $\Zp^\times\times\Zp$ is a measure.
\end{enumerate}
Therefore,
\begin{equation}\label{eqnCriticalComparisonBeforeTrace}
 [A'_\Theta]=\bigl[\Omega_{\Nfrk\pfrk^\infty}A_{\Theta,\Xi}+dF'_0\bigr]\qquad\text{in }\Hrm^1\bigl(P_s,D_0(W,tM_{\breve\cyc})\bigr),
\end{equation}
and the values of $F'_0$ do not depend on $\tq$.
On $\mathcal U_s$, let $A_\Theta$ and $F_\Theta$ be the cocycle and the distribution constructed in Lemma~\ref{lemCriticalFourierCocycleRepresentatives}, defined with this distribution $F_0$.
By the proof of Lemma~\ref{lemCriticalFourierCocycleRepresentatives}, $F_0-F_\Theta$ is a measure.
We deduce that the cocycle
\begin{equation}\label{eqnCriticalRepresentativeBeforeTrace}
 A_\Theta+d(F'_0-F_0)=A'_\Theta-d\bigl(F'_{>0}+F_0-F_\Theta\bigr)
\end{equation}
represents $A_\Theta^{\BdR}$ on $P_s$ before the normalized trace.
The values of $F'_0-F_0=(1-\Rbf_s)F'_0$ belong to the closed span over $\breve K_s\llbracket t\rrbracket$ of the elements $t\,\widetilde\ebf(y)$ with $y\notin p^{-s}\Zp$.
\end{rema}

             \subsection{Deformation in the critical range}\label{subsecCriticalDeformation}
The cup product of the two classes defined in Subsection~\ref{subsecCriticalMeasureClasses} has values in the measures on the pairs of vectors $(v,w)\in W\times W$.
In this subsection, we show that the determinant $\det(v,w)$ of the pair is the cyclotomic variable of the local Euler system classes.
We then write the critical deformation of these classes as the integral of the inverse of the determinant against the cup product.

\subsubsection{Soul\'e twists}\label{subsectionSoule}
Let $s\geq1$.
For $r\geq s$ and $a\in\Gamma_s$, let $\sigma_a\in\Gal(K_r/K_s)$ be the element such that $\sigma_a(\zeta_{p^r})=\zeta_{p^r}^a$.
Let $T$ be a $\Zp$-module of finite type with a continuous action of $G_{K_s}$, and let $z=(z_r)_{r\geq s}$ be a system of classes $z_r\in\Hrm^1(K_r,T(1))$ which is compatible for the corestriction maps.
The element $\zeta_{p^r}^{\otimes-1}$ is a basis of $\Hrm^0\bigl(K_r,(\Z/p^r\Z)(-1)\bigr)$, and the classes
\[
 \Cores_{K_r/K_s}\bigl(z_r\otimes\zeta_{p^r}^{\otimes-1}\bigr)\in\Hrm^1(K_s,T/p^rT),\qquad r\geq s,
\]
are compatible when $r$ varies.
The restriction of this class to $K_r$ is
\[
 \sum_{a\in\Gamma_s/\Gamma_r}a^{-1}\,\sigma_a(z_r)\otimes\zeta_{p^r}^{\otimes-1}.
\]
The groups $\Hrm^0(K_s,T/p^rT)$ are finite, so that $\Hrm^1(K_s,T)=\varprojlim_r\Hrm^1(K_s,T/p^rT)$.
We define the \emph{specialization at level $s$ of the Soul\'e twist of $z$} as the limit
\[
 \Tw(z)_s\coloneq\varprojlim_{r\geq s}\Cores_{K_r/K_s}\bigl(z_r\otimes\zeta_{p^r}^{\otimes-1}\bigr)\in\Hrm^1(K_s,T),
\]
as in~\cite[II, \S3]{colmez1998theorieIwasawaDeRham}.
The fields $K_r$ and $\breve K_r$ have the same absolute Galois group, and we use the same notation over the fields $\breve K_r$.

\subsubsection{The cup product on pairs of vectors}\label{subsecCriticalMeasureCup}
For two measures $\mu$ and $\nu$ on $W$, let $\mu\boxtimes\nu$ be the measure on $W\times W$ such that $(\mu\boxtimes\nu)(I\times J)=\mu(I)\otimes\nu(J)$ for all compact open subsets $I$ and $J$ of $W$.
The group $G$ acts diagonally on $W\times W$, and we define
\begin{equation}\label{eqnCriticalGlobalCupClass}
 A_{E\Theta}^{\mathrm{glob}}\coloneq A_\Theta^{\mathrm{glob}}\cup A_E^{\mathrm{glob}}\in\Hrm^2\bigl(G,D_0(W\times W,\Zp(2))\bigr).
\end{equation}
If $a_\Theta$ and $a_E$ are cocycles which represent $A_\Theta^{\mathrm{glob}}$ and $A_E^{\mathrm{glob}}$, then $A_{E\Theta}^{\mathrm{glob}}$ is represented by the cocycle
\begin{equation}\label{eqnCriticalGlobalCupCocycle}
 c(\sigma,\tau)\coloneq a_\Theta(\sigma)\boxtimes\bigl(\sigma*a_E(\tau)\bigr).
\end{equation}
We write $(v,w)$ for a point of $W\times W$.
Thus $v$ is the variable of the theta measure and $w$ is the variable of the Eisenstein measure.
We put
\[
 \det(v,w)\coloneq\det\begin{pmatrix}w\\ v\end{pmatrix}=w_1v_2-w_2v_1,
\]
so that $\det\bigl((0,1),(1,0)\bigr)=1$.
Since $\det\rho=\varepsilon_{\cyc}$, we have
\begin{equation}\label{eqnCriticalDeterminantEquivariance}
 \det\bigl(v\rho(\sigma),w\rho(\sigma)\bigr)=\varepsilon_{\cyc}(\sigma)\,\det(v,w),\qquad\sigma\in G.
\end{equation}
Let $s\geq1$.
With the subsets $\mathcal U_s$ and $\mathcal U'_s$ defined in Subsubsection~\ref{subsecCriticalConstantCoefficient}, we put
\begin{equation}\label{eqnCriticalProductDomain}
 D_s\coloneq\mathcal U_s\times\mathcal U'_s=(p^s\Zp\times\Gamma_s)\times(\Gamma_s\times p^s\Zp)\subset W\times W.
\end{equation}
It is the set of the pairs $(v,w)$ such that the matrix with rows $w$ and $v$ is congruent to the identity modulo $p^s$.
The determinant maps $D_s$ onto $\Gamma_s$, and for $r\geq s$ and $a\in\Gamma_s$ we put
\begin{equation}\label{eqnCriticalFibreRepresentatives}
 D_s(a,r)\coloneq\bigl\{(v,w)\in D_s:\ \det(v,w)\in a\Gamma_r\bigr\}.
\end{equation}
For $r\geq s$, let $G_{s,r}\subseteq G$ be the subgroup of the elements $\sigma$ such that $\rho(\sigma)\equiv1$ modulo $p^s$ and $\varepsilon_{\cyc}(\sigma)\in\Gamma_r$, and put $G_s\coloneq G_{s,s}$.
By \eqref{eqnCriticalDeterminantEquivariance}, the group $G_s$ preserves $D_s$ and the group $G_{s,r}$ preserves $D_s(a,r)$.
By the definition of the level structures (\emph{cf.} Subsubsection~\ref{subsecRecalledModularCurves}), $G_{s,r}$ is the fundamental group of the curve $Y^1(N_{\mathrm{hyb}})_s$ over $\breve K_r$, and we identify
\[
 \Hrm^i\bigl(G_{s,r},\Zp(j)\bigr)=\Hrm^i_{\et}\bigl(Y^1(N_{\mathrm{hyb}})_s/\breve K_r,\Zp(j)\bigr).
\]
The group $G_{r,r}$ fixes the vectors $(0,1)$ and $(1,0)$ modulo $p^r$.
By the construction of the two classes in Subsubsection~\ref{subsecCriticalNormCompatible}, the coset mass of $a_\Theta$ at $(0,1)+p^r\Zp^2$ and the coset mass of $a_E$ at $(1,0)+p^r\Zp^2$ are cocycles on $G_{r,r}$ which represent the pull-backs of ${}_{\cfrk}\Theta^{\et}_{1/\Nfrk\pfrk^r}$ and ${}_{c_\circ}E^{\et}_{1/Mp^r}$ to $Y^1(N_{\mathrm{hyb}})_r$.
For $r\geq s$, we define
\[
 E\Theta_{r,s}\coloneq(\pi_{r\to s})_*\Bigl({}_{\cfrk}\Theta^{\et}_{1/\Nfrk\pfrk^r}\cup{}_{c_\circ}E^{\et}_{1/Mp^r}\Bigr)\in\Hrm^2\bigl(G_{s,r},\Zp(2)\bigr),
\]
where $(\pi_{r\to s})_*$ is the corestriction from $G_{r,r}$ to $G_{s,r}$, which is the trace of the map $\pi_{r\to s}:Y^1(N_{\mathrm{hyb}})_r\to Y^1(N_{\mathrm{hyb}})_s$ over $\breve K_r$.
The group $G_s/G_{s,r}\simeq\Gal(\breve K_r/\breve K_s)$ acts on $\Hrm^2(G_{s,r},\Zp(2))$, and we write $\sigma_a^*$ for the action of $\sigma_a$.
\begin{lemm}\label{lemCriticalGlobalLocalCup}
Let $r\geq s\geq1$ and $a\in\Gamma_s$, and let $c$ be the cocycle \eqref{eqnCriticalGlobalCupCocycle}.
Then the cocycle $(\sigma,\tau)\mapsto c(\sigma,\tau)\bigl(D_s(a,r)\bigr)$ on $G_{s,r}$ satisfies
\begin{equation}\label{eqnCriticalFiniteLevelCup}
 \bigl[c\bigl(D_s(1,r)\bigr)\bigr]=E\Theta_{r,s}
\end{equation}
and, more generally,
\begin{equation}\label{eqnCriticalFiniteLevelCupGalois}
 \bigl[c\bigl(D_s(a,r)\bigr)\bigr]=\sigma_a^*\,E\Theta_{r,s}=(\pi_{r\to s})_*\Bigl({}_{\cfrk}\Theta^{\et}_{a/\Nfrk\pfrk^r}\cup{}_{c_\circ}E^{\et}_{1/Mp^r}\Bigr)
\end{equation}
in $\Hrm^2(G_{s,r},\Zp(2))$.
In particular, the classes $E\Theta_{r,s}$, for $r\geq s$, are compatible for the corestriction maps.
\end{lemm}
\begin{proof}
The map which sends $(v,w)$ to the matrix with rows $w$ and $v$ identifies $D_s(1,r)$ with the group $\rho(G_{s,r})$ of the matrices $h\equiv1$ modulo $p^s$ such that $\det h\in\Gamma_r$, and the action of $G_{s,r}$ with the multiplication on the right.
It identifies the subset $V_r\times V'_r$, with $V_r\coloneq(0,1)+p^r\Zp^2$ and $V'_r\coloneq(1,0)+p^r\Zp^2$, with the subgroup $\rho(G_{r,r})$.
Therefore, $D_s(1,r)$ is the disjoint union of the translates of $V_r\times V'_r$ by representatives of $G_{r,r}\backslash G_{s,r}$, and the class of $c(D_s(1,r))$ is the corestriction from $G_{r,r}$ to $G_{s,r}$ of the class of $c(V_r\times V'_r)$.
For $\sigma,\tau\in G_{r,r}$, we have
\[
 c(\sigma,\tau)(V_r\times V'_r)=a_\Theta(\sigma)(V_r)\otimes\sigma\bigl(a_E(\tau)(V'_r)\bigr),
\]
which is the cup product of the two coset masses.
This proves \eqref{eqnCriticalFiniteLevelCup}.
Let $g\in G_s$ be an element such that $\varepsilon_{\cyc}(g)\in a\Gamma_r$.
Then $D_s(a,r)=D_s(1,r)\rho(g)$ by \eqref{eqnCriticalDeterminantEquivariance}, and the inner automorphism defined by $g$ acts trivially on the class of $c$.
This proves the first equality in Equation~\eqref{eqnCriticalFiniteLevelCupGalois}, and the second one follows from Lemma~\ref{lemGaloisActionExplicitOnCocycle}.
Finally, $D_s(1,r)$ is the disjoint union of the sets $D_s(a,r+1)$ for $a\in\Gamma_r/\Gamma_{r+1}$, which are the translates of $D_s(1,r+1)$ by representatives of $G_{s,r+1}\backslash G_{s,r}$.
Therefore, $E\Theta_{r,s}$ is the corestriction of $E\Theta_{r+1,s}$.
\end{proof}
We deduce that the determinant $\det(v,w)$ is the cyclotomic variable of the system $(E\Theta_{r,s})_{r\geq s}$.
This is the principle which underlies the Euler system of Kato~\cite{katoPadicHodgeThoery2004}.

\subsubsection{The determinant twist}\label{subsecCriticalDeterminantTwist}
Let $e_1\coloneq(\zeta_{p^n})_{n\geq1}$ be the basis of $\Zp(1)$.
For a measure $\mu$ on $D_s$ with values in $\Zp(2)$, we put
\begin{equation}\label{eqnCriticalMeasureTwist}
 \Tw_s(\mu)\coloneq\int_{D_s}\det(v,w)^{-1}\,\mu(dv,dw)\otimes e_1^{\otimes-1}\in\Zp(1).
\end{equation}
For a measure $\mu$ on $D_s$ with values in $t^2M_{\breve\cyc}$, we put
\[
 \Tw_s(\mu)\coloneq t^{-1}\int_{D_s}\det(v,w)^{-1}\,\mu(dv,dw)\in tM_{\breve\cyc}.
\]
By Lemma~\ref{lemTateTwistandBdR}, these two definitions are compatible with the maps $\Zp(j)\to\Filt^j\Bb_{\dR}^+$.
By \eqref{eqnCriticalDeterminantEquivariance}, the map $\Tw_s$ commutes with the actions of $G_s$ and $P_s$.
We call it the \emph{determinant twist}, and we define
\begin{equation}\label{eqnCriticalCupMeasure}
 E\Theta_s^{\crit}\coloneq\Tw_s\bigl(A_{E\Theta}^{\mathrm{glob}}\big|_{D_s}\bigr)\in\Hrm^2\bigl(G_s,\Zp(1)\bigr)=\Hrm^2_{\et}\bigl(Y^1(N_{\mathrm{hyb}})_s/\breve K_s,\Zp(1)\bigr).
\end{equation}
Let $A_\Theta$ and $A_E$ be cocycles on $P_s$ which represent the restrictions of $A_\Theta^{\BdR}$ and $A_E^{\BdR}$.
We also define the cochain
\begin{equation}\label{eqnCriticalScalarCocycle}
 \{E\Theta\}_s^{\crit}(\sigma,\tau)\coloneq t^{-1}\int_{D_s}\det(v,w)^{-1}\,A_\Theta(\sigma)(dv)\,\bigl(\sigma*A_E(\tau)\bigr)(dw)
\end{equation}
on $P_s$ with values in $tM_{\breve\cyc}$.
In this integral, the product of the two measures is their external product, and their values are multiplied in $M_{\breve\cyc}$.
For $r\geq s$, let
\[
 \AJ_{\et}:\Hrm^2\bigl(G_{s,r},\Zp(j)\bigr)\longrightarrow\Hrm^1\Bigl(\breve K_r,\Hrm^1_{\et}\bigl(Y^1(N_{\mathrm{hyb}})_{s,\Qpbar},\Zp(j)\bigr)\Bigr)
\]
be the edge map of the Hochschild--Serre spectral sequence of the curve $Y^1(N_{\mathrm{hyb}})_s$ over $\breve K_r$.
\begin{prop}\label{propLimitSouleTwist}\label{corLimitFormalDualExp}
Let $s\geq1$.
\begin{enumerate}[(i)]
\item For every $r\geq s$, the image of $E\Theta_s^{\crit}$ in $\Hrm^2\bigl(G_s,(\Z/p^r\Z)(1)\bigr)$ is the corestriction from $G_{s,r}$ to $G_s$ of the class $E\Theta_{r,s}\otimes\zeta_{p^r}^{\otimes-1}$. Therefore,
\[
 \AJ_{\et}\bigl(E\Theta_s^{\crit}\bigr)=\Tw\bigl((\AJ_{\et}(E\Theta_{r,s}))_{r\geq s}\bigr)_s .
\]
\item The cochain $\{E\Theta\}_s^{\crit}$ is a continuous cocycle. Its class in $\Hrm^2(P_s,tM_{\breve\cyc})$ is the image of $E\Theta_s^{\crit}$ under the composite of the restriction to the ball $\breve B_s^s$, the map induced by $\Zp(1)\to\Filt^1\Bb_{\dR}^+$ and the cyclotomic descent.
\end{enumerate}
\end{prop}
\begin{proof}
(i) Let $c$ be the cocycle \eqref{eqnCriticalGlobalCupCocycle}.
The reduction modulo $p^r$ of $\Tw_s(c)$ is the total mass of the cocycle $\det(v,w)^{-1}\,c\otimes e_1^{\otimes-1}$, which has values in the measures on $D_s$ with values in $(\Z/p^r\Z)(1)$.
The set $D_s$ is the disjoint union of the sets $D_s(a,r)$ for $a\in\Gamma_s/\Gamma_r$, which are the translates of $D_s(1,r)$ by representatives of $G_{s,r}\backslash G_s$.
As in the proof of Lemma~\ref{lemCriticalGlobalLocalCup}, the total mass is therefore the corestriction from $G_{s,r}$ to $G_s$ of the mass on $D_s(1,r)$.
Since $\det(v,w)\equiv1$ modulo $p^r$ on $D_s(1,r)$, this mass is $c(D_s(1,r))\otimes\zeta_{p^r}^{\otimes-1}$, and its class is $E\Theta_{r,s}\otimes\zeta_{p^r}^{\otimes-1}$ by \eqref{eqnCriticalFiniteLevelCup}.
The map $\AJ_{\et}$ commutes with the corestriction maps, with the reduction modulo $p^r$ and with the product with $\zeta_{p^r}^{\otimes-1}$, which proves the second assertion.

(ii) The cochain $\{E\Theta\}_s^{\crit}$ is the image under $\Tw_s$ of the cup product of $A_\Theta$ and $A_E$, restricted to $D_s$, and $\Tw_s$ is equivariant and continuous.
By the definition of $A_\Theta^{\BdR}$ and $A_E^{\BdR}$ in Subsubsection~\ref{subsecCriticalThetaPrimitives}, the images of $a_\Theta$ and $a_E$ are cohomologous to $-A_\Theta$ and $-A_E$, and the two signs cancel in the cup product.
The cup product and the map $\Tw_s$ commute with the three maps of the statement.
\end{proof}
We write
\[
 \Res_s:\Hrm^2\bigl(G_s,\Zp(1)\bigr)\longrightarrow\Hrm^2(P_s,t\widetilde\Kscr_s)
\]
for the composite of the map constructed in Proposition~\ref{propLimitSouleTwist}(ii) with the normalized trace $\Rbf_s$.
It is compatible with the map $\Res_s$ defined in Subsubsection~\ref{subsectionLieAlgebraCoho}, under $\AJ_{\et}$ and the Hochschild--Serre isomorphism established in Proposition~\ref{propIdentifyingH2WithQExp}.
Put $\Omega'_s\coloneq\Hrm^0\bigl(X^1(N_{\mathrm{hyb}})_s,\Omega^1(\log)\bigr)\otimes_{\Qp}\breve K_s$.
The following diagram summarizes the constructions of this subsection.
\begin{equation}\label{eqnCriticalOrientationDiagram}
\begin{tikzcd}[column sep=2.4em,row sep=2.4em]
 \Hrm^1\bigl(G,D_0(W,\Zp(1))\bigr)^{2}\arrow[d,"\cup"'] & & \\
 \Hrm^2\bigl(G,D_0(W\times W,\Zp(2))\bigr)\arrow[r,"\Tw_s"]\arrow[d,"{\mu\mapsto(\mu(D_s(1,r)))_r}"'] &
 \Hrm^2\bigl(G_s,\Zp(1)\bigr)\arrow[r,"\Res_s"]\arrow[d,"\exp^*\circ\AJ_{\et}"] &
 \Hrm^2(P_s,t\widetilde\Kscr_s)\arrow[d,"\pr_s\circ\delta^2"]\\
 \varprojlim_{r\geq s}\Hrm^2\bigl(G_{s,r},\Zp(2)\bigr)\arrow[ru,dashed,"\text{Soul\'e twist}"'] &
 \Omega'_s\arrow[r,"\operatorname{qexp}_\infty"'] &
 \Kscr_s
\end{tikzcd}
\end{equation}
The pair $(A_\Theta^{\mathrm{glob}},A_E^{\mathrm{glob}})$ maps to the class $A_{E\Theta}^{\mathrm{glob}}$.
This class maps to the system $(E\Theta_{r,s})_{r\geq s}$ by Lemma~\ref{lemCriticalGlobalLocalCup}, to the class $E\Theta_s^{\crit}$ by definition, and to the class of $\Rbf_s\{E\Theta\}_s^{\crit}$ by Proposition~\ref{propLimitSouleTwist}(ii).
The triangle commutes in the sense of Proposition~\ref{propLimitSouleTwist}(i), and the square commutes by Proposition~\ref{propCompatibilityOfColmezExpAndTheUsualOne}.
In particular,
\begin{equation}\label{eqnCriticalReduction}
 \operatorname{qexp}_\infty\Bigl(\exp^*\bigl(\AJ_{\et}(E\Theta_s^{\crit})\bigr)\Bigr)=\pr_s\,\delta^2\bigl[\Rbf_s\{E\Theta\}_s^{\crit}\bigr].
\end{equation}

\subsection{The \texorpdfstring{$\BdR^+$}{BdR+}-Euler system classes}
We compute the right-hand side of \eqref{eqnCriticalReduction}.
We then deduce the dual exponential of the critical specializations of the Euler system classes.

\subsubsection{The calculation}\label{subsecCriticalCalculation}
In this subsubsection, $\{E\Theta\}_s^{\crit}$ is the cocycle \eqref{eqnCriticalScalarCocycle} defined with the cocycles $A_\Theta$ and $A_E$ of Equation~\eqref{eqnCriticalChosenRepresentatives}.
We first compute its normalized trace.
\begin{lemm}\label{lemCriticalFourierProduct}
For all $\sigma,\tau\in P_s$ and all compact open subsets $V\subseteq\mathcal U_s$ and $V'\subseteq\mathcal U'_s$, we have
\[
 \Rbf_s\Bigl(A_\Theta(\sigma)(V)\cdot\bigl(\sigma*A_E(\tau)\bigr)(V')\Bigr)=(\Rbf_sA_\Theta)(\sigma)(V)\cdot\bigl(\sigma*(\Rbf_sA_E)(\tau)\bigr)(V').
\]
Therefore,
\begin{equation}\label{eqnCriticalTraceCupFactorization}
 \Rbf_s\{E\Theta\}_s^{\crit}(\sigma,\tau)=t^{-1}\int_{D_s}\det(v,w)^{-1}\,(\Rbf_sA_\Theta)(\sigma)(dv)\,\bigl(\sigma*(\Rbf_sA_E)(\tau)\bigr)(dw).
\end{equation}
\end{lemm}
\begin{proof}
For a vector $v=(v_1,v_2)\in W$ and for $y\in\Qp$ such that $v_1y\in\Z[1/p]_{\geq0}$, we write $\mathbf m_v(y)\coloneq\widetilde\ebf(v_2y)\,\tq^{\,v_1y}$.
By \eqref{eqnCriticalMonomialAction}, an element $g\in P_s$ sends $\mathbf m_v(y)$ to $\mathbf m_{v\rho(g)}(y)$.
By \eqref{eqnCriticalFullThetaPrimitive} and since $r_0=s$, the values of $\Omega_{\Nfrk\pfrk^\infty}L_\Xi$ on the compact open subsets of $\mathcal U_s$ are convergent series of monomials $\mathbf m_v(y)$ with $v\in\mathcal U_s$, whose coefficients belong to $\breve\Q_p$.
The same holds for the values of $\Omega_{\Nfrk\pfrk^\infty}A_{\Theta,\Xi}(\sigma)$, because $\rho(\sigma)$ preserves $\mathcal U_s$.
By \eqref{eqnCriticalEisensteinFourierTerm}, the values of $\sigma*d\widetilde\mu_{1,\Xi}(\tau)$ on the compact open subsets of $\mathcal U'_s$ are sums of two terms.
The first term belongs to $t\Qp$: it is the coboundary of the term $a_0\log(q/\tq)+b_0\,t$ of the primitive \eqref{eqnCriticalEisensteinPrimitive}, and an element $(u,v)\in P_s$ sends $\log(q/\tq)$ to $\log(q/\tq)-ut$ and $t$ to $e^vt$.
The second term is a convergent series of monomials $\mathbf m_w(\eta)$ with $w\in\mathcal U'_s$.
Let $v\in\mathcal U_s$ and $w\in\mathcal U'_s$.
We have
\begin{equation}\label{eqnCriticalFourierProductExpansion}
 \mathbf m_v(y)\,\mathbf m_w(\eta)=\widetilde\ebf(v_2y+w_2\eta)\,\tq^{\,v_1y+w_1\eta},\qquad
 \begin{pmatrix}v_1y+w_1\eta\\ v_2y+w_2\eta\end{pmatrix}=\begin{pmatrix}v_1&w_1\\ v_2&w_2\end{pmatrix}\begin{pmatrix}y\\ \eta\end{pmatrix}.
\end{equation}
The matrix on the right is congruent to $\left(\begin{smallmatrix}0&1\\1&0\end{smallmatrix}\right)$ modulo $p^s$, so that it belongs to $\GL_2(\Zp)$.
Therefore,
\begin{equation}\label{eqnCriticalFourierTraceConditions}
 v_1y+w_1\eta,\ v_2y+w_2\eta\in p^{-s}\Zp\quad\Longleftrightarrow\quad y,\eta\in p^{-s}\Zp .
\end{equation}
By Definition~\ref{defnFieldDescendedKcurly}, the trace $\Rbf_s$ fixes a monomial $\widetilde\ebf(y')\,\tq^{\lambda}$ when $y'$ and $\lambda$ belong to $p^{-s}\Zp$, and it kills the other monomials.
Since $v_2$ and $w_1$ are units, the monomial $\mathbf m_v(y)$ is fixed if and only if $y\in p^{-s}\Zp$, and the monomial $\mathbf m_w(\eta)$ is fixed if and only if $\eta\in p^{-s}\Zp$.
By \eqref{eqnCriticalFourierTraceConditions}, we obtain $\Rbf_s\bigl(\mathbf m_v(y)\,\mathbf m_w(\eta)\bigr)=\Rbf_s\bigl(\mathbf m_v(y)\bigr)\,\Rbf_s\bigl(\mathbf m_w(\eta)\bigr)$.
The trace $\Rbf_s$ is continuous and linear over $\widetilde\Kscr_s$, and the measures $dF_\Theta(\sigma)$ and $dF_E(\tau)$ have values in $t\widetilde\Kscr_s$.
This proves the first formula, and \eqref{eqnCriticalTraceCupFactorization} follows by integration.
\end{proof}

\begin{rema}\label{rmqCriticalTraceTrueRepresentative}
Lemma~\ref{lemCriticalFourierProduct} also holds for the cocycle \eqref{eqnCriticalRepresentativeBeforeTrace} in place of $A_\Theta$.
In fact, let $y\notin p^{-s}\Zp$, and let $\mathbf m_w(\eta)$ be a monomial as in the proof of Lemma~\ref{lemCriticalFourierProduct}, with $w\in\mathcal U'_s$.
We have $\widetilde\ebf(y)\,\mathbf m_w(\eta)=\widetilde\ebf(y+w_2\eta)\,\tq^{\,w_1\eta}$.
If $\Rbf_s$ fixes this monomial, then $w_1\eta\in p^{-s}\Zp$.
Since $w_1$ is a unit and $w_2\in p^s\Zp$, this implies that $\eta\in p^{-s}\Zp$, then that $w_2\eta\in\Zp$, and then that $y\in p^{-s}\Zp$.
By the end of Remark~\ref{rmqCriticalPrimitiveBeforeTrace}, the values of $d(F'_0-F_0)(\sigma)$ are convergent series of the elements $t\,\widetilde\ebf(y)$ with $y\notin p^{-s}\Zp$, with coefficients in $\breve K_s\llbracket t\rrbracket$.
The trace $\Rbf_s$ is linear over $\widetilde\Kscr_s$.
Therefore, it kills these values and their products with the values of $\sigma*A_E(\tau)$ on $\mathcal U'_s$.
We deduce that the formula \eqref{eqnCriticalTraceCupFactorization} holds for the cocycle $\{E\Theta\}_s^{\crit}$ which is defined with representatives of the two classes before the normalized trace.
\end{rema}

\begin{rema}\label{rmqCriticalComparisonColmez}
Lemma~\ref{lemCriticalFourierProduct} is the analogue for the theta and Eisenstein classes of the computation in~\cite[Lemme~2.9 and Corollaire~2.10]{colmez2004conjecture}, which concerns the normalized trace of the cocycle of the element of Kato.
\end{rema}
For $v_1\in p^s\Zp$ and $w_1\in\Gamma_s$, we define a function on $P_s\times P_s$ by
\begin{equation}\label{eqnCriticalFourierCupFunction}
 \mathcal G_{v_1,w_1}(\sigma,\tau)\coloneq t\,e^{v_\sigma}\int_{\Gamma_s\times p^s\Zp}\frac{\nu_{v_1,\sigma}(dv_2)\,\nu_{w_1,\tau}(dw_2)}{w_1v_2-v_1\bigl(e^{v_\sigma}w_2+u_\sigma w_1\bigr)},
\end{equation}
where $\sigma=(u_\sigma,v_\sigma)$.
The denominator is the determinant $\det\bigl(v,w\rho(\sigma)\bigr)$.
The element $\sigma$ multiplies $t$ by $e^{v_\sigma}$, and it acts trivially on $\widetilde\Kscr_s$ modulo $t$.
By \eqref{eqnCriticalTraceCupFactorization} and Lemma~\ref{lemCriticalFourierCocycleRepresentatives}(ii), we therefore have
\begin{equation}\label{eqnCriticalProductRepresentativeSum}
 \Rbf_s\{E\Theta\}_s^{\crit}(\sigma,\tau)\equiv\int_{p^s\Zp}\int_{\Gamma_s}\mathcal G_{v_1,w_1}(\sigma,\tau)\,\mathfrak m_E(dw_1)\,\mathfrak m_\Theta(dv_1)\pmod{t^2},
\end{equation}
where the measures $\mathfrak m_\Theta$ and $\mathfrak m_E$ are evaluated at $\tq_s$.
For an analytic function $f$ on $P_s\times P_s$, we write $\delta^2f$ for the difference between the coefficient of $u_\sigma v_\tau$ and the coefficient of $v_\sigma u_\tau$ in the expansion of $f(\sigma,\tau)$ at the identity, as in Proposition~\ref{propDelta2}.
\begin{lemm}\label{lemCriticalDeltaLimit}
Let $v_1\in p^s\Zp$ and $w_1\in\Gamma_s$.
The function $\mathcal G_{v_1,w_1}$ is analytic on $P_s\times P_s$, and
\begin{equation}\label{eqnCriticalDeterminantCancellation}
 \delta^2\,\mathcal G_{v_1,w_1}=-t\,p^{-2s}.
\end{equation}
The right-hand side of \eqref{eqnCriticalProductRepresentativeSum} is analytic on $P_s\times P_s$, and
\begin{equation}\label{eqnCriticalDeltaInsideLimit}
 \delta^2\Bigl(\int_{p^s\Zp}\int_{\Gamma_s}\mathcal G_{v_1,w_1}\,\mathfrak m_E(dw_1)\,\mathfrak m_\Theta(dv_1)\Bigr)=-t\,p^{-2s}\,\mathfrak m_\Theta(p^s\Zp)\,\mathfrak m_E(\Gamma_s).
\end{equation}
\end{lemm}
\begin{proof}
We apply Proposition~\ref{propDeltaLimitCriterion} to the function $(\sigma,\tau)\mapsto\mathcal G_{v_1,w_1}(\tau,\sigma)$.
In the notation introduced in Equation~\eqref{eqAuxTwoMomentCochains}, we take $(z,y,X,J,h)=(w_1,v_1,p^s\Zp,\Gamma_s,s)$ and the analytic family
\[
 \phi_\tau(w_2,v_2)\coloneq\frac1{w_1v_2-v_1\bigl(e^{v_\tau}w_2+u_\tau w_1\bigr)} .
\]
In the coordinates $w_2=p^sZ_{\mathrm{an}}$ and $v_2=1+p^sB$, we have
\[
 \phi_\tau=w_1^{-1}\Bigl(1+p^sB-u_\tau v_1-p^s\,\frac{v_1}{w_1}\,e^{v_\tau}Z_{\mathrm{an}}\Bigr)^{-1},
\]
so that $\|\phi\|_{s,R}\leq1$ for $1<R<p^s$.
By Proposition~\ref{propDeltaLimitCriterion}(1), the function is analytic.
Since $(w_1v_2-v_1w_2)\,\phi_1(w_2,v_2)=1$ and $H_X(1)=H_J(1)=p^{-s}$, the formula \eqref{eqAuxDeltaLimit} gives the value $t\,p^{-2s}$.
The exchange of the two group variables changes the sign of $\delta^2$, which proves \eqref{eqnCriticalDeterminantCancellation}.

The coefficients of the Dirac measures in \eqref{eqnCriticalFourierCocycleMeasures} tend to zero in $\Kscr_s$, and $\mu_E$ is a measure with values in $\Qp$.
By Proposition~\ref{propDeltaLimitCriterion}(2) and (3), the integral is therefore analytic, and $\delta^2$ commutes with the sums over the Fourier indices and with the integral against $\mu_E$.
Therefore, \eqref{eqnCriticalDeltaInsideLimit} follows from \eqref{eqnCriticalDeterminantCancellation}.
\end{proof}
\begin{rema}\label{rmqCriticalDeltaLimitJustification}
The integral \eqref{eqnCriticalFourierCupFunction} is the limit of finite sums over the cosets modulo $p^r$.
These sums are analytic on neighborhoods of the identity which shrink when $r$ grows, and their uniform convergence does not imply that their images under $\delta^2$ converge to $\delta^2\,\mathcal G_{v_1,w_1}$.
Proposition~\ref{propDeltaLimitCriterion} computes $\delta^2\,\mathcal G_{v_1,w_1}$ directly, and Remark~\ref{rmqAuxRiemannSums} proves this convergence. This point is omitted in the calculations carried out in~\cite{colmez2004conjecture} and~\cite{Wang2013} uses.
The factor $w_1v_2-v_1w_2$ in the proof of Lemma~\ref{lemCriticalDeltaLimit} is the determinant $\det(v,w)$, which the operator $\delta^2$ also produces in~\cite[Lemme~2.11]{colmez2004conjecture}.
\end{rema}
\begin{prop}\label{propDualExponentialLimitFormulaGeometric}
We have
\[
 \pr_s\,\delta^2\bigl[\Rbf_s\{E\Theta\}_s^{\crit}\bigr]=\frac1{Mp^s}\Bigl(\Omega_{\Nfrk\pfrk^s}\,{}_{\cfrk}\Theta^1_{1/\Nfrk\pfrk^s}(q)\Bigr)\,{}_{c_\circ}E^1_{1/Mp^s}(q^M).
\]
\end{prop}
\begin{proof}
By the proof of Proposition~\ref{propIdentifyingH2WithQExp}, the map $\delta^2$ on $\Hrm^2(P_s,t\widetilde\Kscr_s)$ factors through the cohomology of the quotient of $t\widetilde\Kscr_s$ by $t^2\widetilde\Kscr_s$.
By Proposition~\ref{propDelta2} for this quotient, we may compute it on the reduction modulo $t^2$ of the cocycle, which is analytic by Lemma~\ref{lemCriticalDeltaLimit}.
By \eqref{eqnCriticalProductRepresentativeSum}, \eqref{eqnCriticalDeltaInsideLimit} and \eqref{eqnCriticalZeroMoment}, we obtain
\begin{equation}\label{eqnCriticalToricSum}
 \delta^2\bigl[\Rbf_s\{E\Theta\}_s^{\crit}\bigr]=\frac t{Mp^s}\Bigl(\Omega_{\Nfrk\pfrk^s}\,{}_{\cfrk}\Theta^1_{1/\Nfrk\pfrk^s}(\tq)-\Delta_N\,p^{-s}\,c^{\ur}_1+\lambda_s\Bigr)\,{}_{c_\circ}E^1_{1/Mp^s}(\tq^M),
\end{equation}
and therefore
\begin{equation}\label{eqnCriticalRegulatorWithAmbiguity}
 \pr_s\,\delta^2\bigl[\Rbf_s\{E\Theta\}_s^{\crit}\bigr]=\frac1{Mp^s}\Bigl(\Omega_{\Nfrk\pfrk^s}\,{}_{\cfrk}\Theta^1_{1/\Nfrk\pfrk^s}(q)-\Delta_N\,p^{-s}\,c^{\ur}_1+\lambda_s\Bigr)\,{}_{c_\circ}E^1_{1/Mp^s}(q^M).
\end{equation}
It remains to prove that $\lambda_s=\Delta_N\,p^{-s}\,c^{\ur}_1$. Note that this holds by Remark \ref{rmqCriticalIgusaThetaMeasure}; we now give a soft independent argument showing this equality.

By \eqref{eqnCriticalReduction}, the left-hand side of \eqref{eqnCriticalRegulatorWithAmbiguity} is the $q$-expansion of a modular form of weight two.
The product of $\Omega_{\Nfrk\pfrk^s}\,{}_{\cfrk}\Theta^1_{1/\Nfrk\pfrk^s}(q)$ and ${}_{c_\circ}E^1_{1/Mp^s}(q^M)$ is also the $q$-expansion of a modular form of weight two.
Therefore, the series $(\lambda_s-\Delta_N\,p^{-s}\,c^{\ur}_1)\,{}_{c_\circ}E^1_{1/Mp^s}(q^M)$ is the $q$-expansion of a modular form of weight two.
The series ${}_{c_\circ}E^1_{1/Mp^s}(q^M)$ is the $q$-expansion of a modular form of weight one, and it is non-zero, because its coefficient of $q_s$ is $\pm(c_\circ^2-c_\circ\xi)$, where $\xi$ is zero or a root of unity, and $c_\circ>1$.
A non-zero $q$-expansion is not the $q$-expansion of modular forms of two different weights.
Therefore $\lambda_s=\Delta_N\,p^{-s}\,c^{\ur}_1$.
\end{proof}

\subsubsection{The local Euler system classes}\label{subsecCriticalLocalEulerClasses}
We use the notation introduced in Theorem~\PartIref{thmEulerSystemAtPfrk} for the localizations of the Euler system classes:
\begin{equation}\label{eqnCriticalLocalClass}
 {}^{\cfrk'}_{\cfrk,c_\circ}\Ccal_{\Nfrk\pfrk^r}(Mp^s)=\loc_{\pfrk}\AJ_{\et}\bigl({}^{\cfrk'}_{\cfrk,c_\circ}G\Theta_{\Nfrk\pfrk^r,Mp^s}\bigr).
\end{equation}
The first factor of the hybrid class ${}^{\cfrk'}_{\cfrk,c_\circ}G\Theta_{\Nfrk\pfrk^r,Mp^s}$ is defined with the Eisenstein class of tame level $N_{\mathrm{hyb}}=\operatorname{lcm}(M,N)$.
In the rest of this subsection, we therefore apply the constructions and the results obtained in Subsections~\ref{subsecCriticalMeasureClasses} and~\ref{subsecCriticalDeformation} and in Subsubsection~\ref{subsecCriticalCalculation} with the integer $N_{\mathrm{hyb}}$ in place of $M$.
Therefore,
\[
\begin{aligned}
  &E\Theta_{r,s}=(\pi_{r\to s})_*\Bigl({}_{\cfrk}\Theta^{\et}_{1/\Nfrk\pfrk^r}\cup{}_{c_\circ}E^{\et}_{1/N_{\mathrm{hyb}}p^r}\Bigr)\\
  &\qquad {}\in\Hrm^2_{\et}\bigl(Y^1(N_{\mathrm{hyb}})_s/\breve K_r,\Zp(2)\bigr),\qquad r\geq s\geq1 .
\end{aligned}
\]
Let $\pi_s^{\mathrm{tame}}:Y^1(N_{\mathrm{hyb}})_s\to Y_{M,s}$ be the forgetful map, and put
\[
\begin{aligned}
  &T_s\coloneq\Hrm^1_{\et}\bigl(Y_{M,s,\Qpbar},\Zp(1)\bigr),\qquad V_s\coloneq T_s\otimes_{\Zp}\Qp,\\
  &\Zcal_{r,s}\coloneq\AJ_{\et}\bigl((\pi_s^{\mathrm{tame}})_*E\Theta_{r,s}\bigr)\in\Hrm^1\bigl(K_r,T_s(1)\bigr).
\end{aligned}
\]
\begin{lemm}\label{lemTechnicalFactorizationLocal}
Let $r\geq s\geq1$.
After restriction to $K_r$ and extension of the coefficients to $\breve\Z_p$, we have
\[
 \Res_{K_r}\,{}^{\cfrk'}_{\cfrk,c_\circ}\Ccal_{\Nfrk\pfrk^r}(Mp^s)=\pr_1^*\,\Zcal_{r,s}\cup\pr_2^*\,{}^{\cfrk'}\vartheta_{\pfrk}^{\et,-1}.
\]
The restriction, the trace and the Soul\'e twist in the first factor do not affect the auxiliary class ${}^{\cfrk'}\vartheta_{\pfrk}^{\et,-1}$ of the second factor.
\end{lemm}
\begin{proof}
For the auxiliary class, we use the arithmetic lift constructed in the proof of Theorem~\PartIref{thmAbsoluteTheta}, applied in degree one and restricted to $K_1$.
The formula follows from the projection formula and from the compatibility of the construction of the hybrid classes with base change and with cup products.
\end{proof}
By Lemma~\ref{lemCriticalGlobalLocalCup}, the classes $\Zcal_{r,s}$, for $r\geq s$, are compatible for the corestriction maps.
We write
\[
 \Zcal_s^{\crit}\coloneq\Tw\bigl((\Zcal_{r,s})_{r\geq s}\bigr)_s\in\Hrm^1(K_s,T_s)
\]
for the specialization at level $s$ of their Soul\'e twist (\emph{cf.} Subsubsection~\ref{subsectionSoule}).
\begin{lemm}\label{lemCriticalFiniteRepresentativeReduction}
We have $\Zcal_s^{\crit}=\AJ_{\et}\bigl((\pi_s^{\mathrm{tame}})_*E\Theta_s^{\crit}\bigr)$ and
\begin{equation}\label{eqnCriticalTracedRepresentativeSum}
 \exp^*_{V_s,K_s}\bigl(\Zcal_s^{\crit}\bigr)=(\pi_s^{\mathrm{tame}})_*\,\exp^*\bigl(\AJ_{\et}(E\Theta_s^{\crit})\bigr).
\end{equation}
\end{lemm}
\begin{proof}
The first formula follows from Proposition~\ref{propLimitSouleTwist}(i), because the trace $(\pi_s^{\mathrm{tame}})_*$ commutes with $\AJ_{\et}$, with the corestriction maps and with the products with the classes $\zeta_{p^r}^{\otimes-1}$.
The second formula follows from the first one and from the functoriality of the dual exponential.
\end{proof}
\begin{coro}\label{corFinalCalculationOfBigEXP}
We have
\[
  \exp^*_{V_s,K_s}\bigl(\Zcal_s^{\crit}\bigr)
 =\frac1{N_{\mathrm{hyb}}\,p^s}\,(\pi_s^{\mathrm{tame}})_*\Bigl(\bigl(\Omega_{\Nfrk\pfrk^s}\,{}_{\cfrk}\Theta^1_{1/\Nfrk\pfrk^s}(q)\bigr)\,{}_{c_\circ}E^1_{1/N_{\mathrm{hyb}}p^s}\bigl(q^{N_{\mathrm{hyb}}}\bigr)\,\frac{dq}q\Bigr).
\]
\end{coro}
\begin{proof}
By \eqref{eqnCriticalReduction} and Proposition~\ref{propDualExponentialLimitFormulaGeometric}, the differential $\exp^*\bigl(\AJ_{\et}(E\Theta_s^{\crit})\bigr)$ on $X^1(N_{\mathrm{hyb}})_s$ has the $q$-expansion
\[
 \frac1{N_{\mathrm{hyb}}\,p^s}\bigl(\Omega_{\Nfrk\pfrk^s}\,{}_{\cfrk}\Theta^1_{1/\Nfrk\pfrk^s}(q)\bigr)\,{}_{c_\circ}E^1_{1/N_{\mathrm{hyb}}p^s}\bigl(q^{N_{\mathrm{hyb}}}\bigr)
\]
at the cusp $\infty$.
The curve $X^1(N_{\mathrm{hyb}})_s$ is geometrically connected, so that this $q$-expansion determines the differential.
We conclude by \eqref{eqnCriticalTracedRepresentativeSum}.
\end{proof}

\subsubsection{The one-variable critical explicit reciprocity law}
We now state the main result of Section~\ref{secCriticalERL}.
Let $r,s\geq1$, and put $m\coloneq\max(r,s)$.
By Theorem~\PartIref{thmEulerSystemAtPfrk}, the classes \eqref{eqnCriticalLocalClass} are compatible for the corestriction maps when $r$ varies, and we put
\[
 \Zcal_\infty\coloneq\varprojlim_r\,{}^{\cfrk'}_{\cfrk,c_\circ}\Ccal_{\Nfrk\pfrk^r}(Mp^s).
\]
We write
\[
 \Zcal_r^{\crit}\coloneq\Tw(\Zcal_\infty)_r\in\Hrm^1(k_r,T_s)
\]
for the specialization at level $r$ of the Soul\'e twist of $\Zcal_\infty$.
Here the line of the auxiliary factor is identified with the coefficients by means of the generator $b_\tau$ of the line $\CM_\tau$ introduced in Definition~\PartIref{defnCMProjectionOfZetaElements}.
By Lemma~\ref{lemTechnicalFactorizationLocal}, the restriction of $\Zcal_s^{\crit}$ to $K_s$ is the class defined in Subsubsection~\ref{subsecCriticalLocalEulerClasses}.
With the order $h_{\Nfrk\pfrk^r}$ of the ray class group of $\Kcal$ of modulus $\Nfrk\pfrk^r$ (\emph{cf.} Subsubsection~\ref{subsecCriticalConstantCoefficient}), let
\[
\begin{aligned}
  &{}_{\cfrk}\Theta^1_{\Nfrk\pfrk^r,m}(q)\coloneq\Delta_N\,p^{-r}\sum_{\alpha\in(\bar\cfrk\bar\ffrk)^{-1}\pfrkbar^{-r}\pfrk^m}\ebf_{\ffrk\pfrk}(\bar\alpha)\,q^{\,N\,N(\cfrk\alpha)},\\
  &{}_{\cfrk}\breve\Theta^1_{\Nfrk\pfrk^r,m}\coloneq\sum_{i=0}^{h_{\Nfrk\pfrk^r}-1}\Frob_p^i\bigl(c^{\ur}_{h_{\Nfrk\pfrk^r}}\bigr)\,{}_{\cfrk\pfrkbar^i}\Theta^1_{\Nfrk\pfrk^r,m},
\end{aligned}
\]
where $c^{\ur}_{h}\in W(\Fbb_{p^{h}})$ is the member of index $h$ of the normal basis defined in Subsection~\PartIref{subsecUnramifiedPeriods}.
Finally, let ${}_{c_\circ}E^1_{N_{\mathrm{hyb}}p^m}\coloneq{}_{c_\circ}E^{(1)}_{1/N_{\mathrm{hyb}}p^m,0}$ be the Eisenstein series of weight one of Kato~\cite{katoPadicHodgeThoery2004}, and let $\pi_s^m:Y^1(N_{\mathrm{hyb}})_m\to Y^1(M)_s$ be the forgetful map.
\begin{theo}[One-variable critical explicit reciprocity law]\label{thmCriticalERL}
Let $r,s\geq1$ and $m=\max(r,s)$.
Then
\[
 \exp^*_{V_s,k_r}\bigl(\Zcal_r^{\crit}\bigr)=\frac1{N_{\mathrm{hyb}}\,p^m}\,(\pi_s^m)_*\Bigl({}_{c_\circ}E^1_{N_{\mathrm{hyb}}p^m}\bigl(q^{N_{\mathrm{hyb}}}\bigr)\,{}_{\cfrk}\breve\Theta^1_{\Nfrk\pfrk^r,m}(q)\,\frac{dq}q\Bigr)
\]
in $\Hrm^0\bigl(X_{M,s}/k_r,\Omega^1_{X_{M,s}}(\log\,\mathrm{cusps})\bigr)$.
\end{theo}
\begin{proof}
The dual exponential is functorial: it commutes with the restriction to $K_r$, which is injective on the differentials, with the traces of the modular curves and with the corestriction maps.
For $r=s$, the formula is Corollary~\ref{corFinalCalculationOfBigEXP}, because $\Omega_{\Nfrk\pfrk^s}\,{}_{\cfrk}\Theta^1_{1/\Nfrk\pfrk^s}={}_{\cfrk}\breve\Theta^1_{\Nfrk\pfrk^s,s}$ by the definition of the unramified period (\emph{cf.} Proposition~\PartIref{propUnramifiedPeriods}).
For $r>s$, the class $\Zcal_r^{\crit}$ is the image under the trace $(\pi_s^r)_*$ of the analogous class of modular level $r$, and the formula follows from the case of equal levels $r$.
For $r<s$, we have $\Zcal_r^{\crit}=\Cores_{k_s/k_r}(\Zcal_s^{\crit})$, so that its dual exponential is the trace from $k_s$ to $k_r$ of the form given by the case of equal levels $s$; by Lemma~\ref{lemGaloisActionExplicitOnCocycle}, by the orthogonality of the additive characters and by the compatibility of the normal bases for the traces, the trace of ${}_{\cfrk}\breve\Theta^1_{\Nfrk\pfrk^s,s}$ is ${}_{\cfrk}\breve\Theta^1_{\Nfrk\pfrk^r,s}$.
We leave the details to the reader.
\end{proof}

\subsection{Higher weight reciprocity laws}\label{subsecHigherWeight}
In this section we use the moment maps of Kings, Loeffler and Zerbes \cite{kingsRankinEisensteinClassesExplicit2017} to deform the Euler system classes for higher weight modular forms. We then compute the dual exponential of the critical moments (\emph{cf.} Theorem~\ref{thmCriticalERLHigherWeight}). We obtain a product of an Eisenstein series of weight $k-1-j$ and of a theta series of weight $j+1$, for $0\leq j\leq k-2$.
For $(k,j)=(2,0)$ this is Corollary~\ref{corFinalCalculationOfBigEXP}.
In general it is the theta analogue of the explicit reciprocity law of Kato \cite[Theorem~9.5]{katoPadicHodgeThoery2004}, whose zeta elements of weight $k$ are defined by the same procedure \cite[\S8.4]{katoPadicHodgeThoery2004}.

Throughout this subsection and the next one, we fix integers
\begin{equation}\label{eqnHigherWeightParameters}
 k\geq2\qquad\text{and}\qquad0\leq j\leq k-2,
\end{equation}
so that $j+1$ and $k-1-j$ are the weights of the theta factor and of the Eisenstein factor.

\subsubsection{Moment maps d'apr\`es Kings--Loeffler--Zerbes}\label{subsecMomentMaps}
Let $f:\Ecal\to Y^1(M)_s$ be the universal elliptic curve, and let
\[
 \Hscr_{\Zp}\coloneq\Hom\bigl(R^1f_*\Zp,\Zp\bigr)\simeq R^1f_*\Zp(1),\qquad\Hscr_{\Qp}\coloneq\Hscr_{\Zp}\otimes_{\Zp}\Qp,
\]
be its relative $p$-adic Tate module, so that $\det\Hscr_{\Zp}=\Zp(1)$ and $\Hscr_{\Qp}=\Hscr_{\et}(1)$ in the notation of Subsubsection~\ref{subsecPadicEichlerShimura}.
For $n\geq0$, let $\TSym^n\Hscr_{\Zp}\subseteq\Hscr_{\Zp}^{\otimes n}$ be the sheaf of the symmetric tensors, and write $x^{[n]}\coloneq x^{\otimes n}$ for a local section $x$ of $\Hscr_{\Zp}$ \cite[\S2.2]{kingsRankinEisensteinClassesExplicit2017}.
The map $\TSym^n\Hscr_{\Zp}\to\Sym^n\Hscr_{\Zp}$, $x^{[n]}\mapsto x^n$, is an isomorphism after tensoring with $\Qp$.
For $s\geq1$, we consider the $G_\Q$-modules
\begin{equation}\label{eqnHigherWeightCoefficients}
\begin{aligned}
  &T_{k,s}\coloneq\Hrm^1_{\et}\bigl(Y^1(M)_s/\Qbar,\TSym^{k-2}\Hscr_{\Zp}(1)\bigr),\\
  &V_{k,j,s}\coloneq T_{k,s}(-j)\otimes_{\Zp}\Qp=\Hrm^1_{\et}\bigl(Y^1(M)_s/\Qbar,\Sym^{k-2}\Hscr_{\Qp}(1-j)\bigr).
\end{aligned}
\end{equation}
The coefficient sheaf of $V_{k,j,s}$ is the sheaf $W^{\et}_{k-2,k-1-j}$ of Subsubsection~\ref{subsecPadicEichlerShimura}.
The representation $V_{k,j,s}$ of $G_{\Qp}$ is de Rham with Hodge--Tate weights $-j$ and $k-1-j$, where $\Qp(1)$ has weight $1$, and $V_{2,0,s}$ is the representation $V_s$ of Theorem~\ref{thmCriticalERL}.

By the definition \eqref{eqnIntroYMs} of its level structure, the curve $Y^1(M)_s$ carries a canonical section $\mathbf e_{1,s}$ of $\Hscr_{\Zp}/p^s$ of exact order $p^s$, which is defined over $\Q$.
In the description of the fundamental groups of Subsubsections~\ref{subsecCriticalNormCompatible} and~\ref{subsecCriticalMeasureCup}, it is the class modulo $p^s$ of the row vector $(1,0)$.
The reduction modulo $p^s$ of $\mathbf e_{1,s+1}$ is the pull-back of $\mathbf e_{1,s}$.
Let $n\geq0$ and $s'\geq s\geq1$, and let $\pi_{s'\to s}:Y^1(M)_{s'}\to Y^1(M)_s$ be the natural map.
We define $\mom^n_{s',s}$ as the composite
\begin{equation}\label{eqnMomentFiniteLevel}
\begin{aligned}
 \Hrm^1_{\et}\bigl(Y^1(M)_{s'}/\Qbar,\Zp(1)\bigr)&\longrightarrow\Hrm^1_{\et}\bigl(Y^1(M)_{s'}/\Qbar,(\Z/p^{s'}\Z)(1)\bigr)\\
 &\xrightarrow{\ \cup\,\mathbf e_{1,s'}^{[n]}\ }\Hrm^1_{\et}\bigl(Y^1(M)_{s'}/\Qbar,\TSym^n(\Hscr_{\Zp}/p^{s'})(1)\bigr)\\
 &\xrightarrow{\ (\pi_{s'\to s})_*\ }\Hrm^1_{\et}\bigl(Y^1(M)_{s}/\Qbar,\TSym^n(\Hscr_{\Zp}/p^{s'})(1)\bigr).
\end{aligned}
\end{equation}
Let $x=(x_{s'})_{s'\geq1}$ be an element of $\varprojlim_{s'}\Hrm^1_{\et}(Y^1(M)_{s'}/\Qbar,\Zp(1))$, where the limit is taken for the trace maps.
By the projection formula, the classes $\mom^n_{s',s}(x_{s'})$ are compatible when $s'$ varies, and the \emph{moment map of degree $n$ at level $s$} is
\begin{equation}\label{eqnMomentMap}
\begin{aligned}
  &\mom^n_s:\varprojlim_{s'}\Hrm^1_{\et}\bigl(Y^1(M)_{s'}/\Qbar,\Zp(1)\bigr)\longrightarrow\Hrm^1_{\et}\bigl(Y^1(M)_s/\Qbar,\TSym^n\Hscr_{\Zp}(1)\bigr),\\
  &\mom^n_s(x)\coloneq\varprojlim_{s'}\mom^n_{s',s}(x_{s'}).
\end{aligned}
\end{equation}
This is the moment map of \cite[\S4.4 and Theorem~4.5.1]{kingsRankinEisensteinClassesExplicit2017}.
We use the same notation for the maps which are defined in the same way with $\Zp(a)$ in place of $\Zp(1)$, with an extension of $\Q$ in place of $\Qbar$, and with the curves $Y^1(N_{\mathrm{hyb}})_s$.
\begin{lemm}\label{lemMomentMapProperties}
The map $\mom^n_s$ is equivariant for $G_\Q$, the map $\mom^0_s$ is the projection to the level $s$, and $(\pi_{s\to s-1})_*\circ\mom^n_s=\mom^n_{s-1}$ for $s>1$.
Moreover, $\mom^n_s$ commutes with the Hecke operators $T_\ell$, $T'_\ell$ and $S_\ell$ for the primes $\ell\nmid Mp$, which act on the cohomology with coefficients in $\TSym^n\Hscr_{\Zp}$ through the isomorphisms of $p$-adic Tate modules induced by the isogenies of degree prime to $p$.
\end{lemm}
\begin{proof}
The sections $\mathbf e_{1,s'}$ are defined over $\Q$, and the traces are transitive.
An isogeny of degree prime to $p$ preserves the marked sections, so that the cup product with $\mathbf e_{1,s'}^{[n]}$ commutes with the Hecke correspondences prime to $p$ (compare \cite[Lemma~4.4.2 and Remark~4.4.6]{kingsRankinEisensteinClassesExplicit2017}).
\end{proof}

\subsubsection{The deformed Euler system}\label{subsecDeformedES}
We use the notation of Subsection~\ref{subsecRecalledEulerSystems}.
For $r\geq1$, the classes $\prescript{\tau}{\cfrk,c_\circ}{\Zscr}_{\Nfrk\pfrk^r,Mp^s}$ of Theorem~I.B are compatible for the trace maps when $s$ varies, and their limit is the class of Definition~\PartIref{defnInfiniteLevelEulerSystems},
\[
 \prescript{\tau}{\cfrk,c_\circ}{\Zscr}_{\Nfrk\pfrk^r,Mp^\infty}\in\Hrm^1\Bigl(\Kcal[\Nfrk\pfrk^r],\ \varprojlim_s\Hrm^1_{\et}\bigl(Y^1(M)_s/\Qbar,\Ocal(1)\bigr)(\epsilon_\pfrk\tau)\Bigr),
\]
to which we apply the moment maps.
We also twist along the tower $\Kcal[\Nfrk\pfrk^\infty]$.
Let $T$ be an $\Ocal$-module of finite type with a continuous action of $G_\Kcal$, let $\eta$ be a continuous character of $\Gal(\Kcal[\Nfrk\pfrk^\infty]/\Kcal)$ with values in $\Ocal^\times$, and let $z=(z_r)_{r\geq1}$ be a system of classes $z_r\in\Hrm^1(\Kcal[\Nfrk\pfrk^r],T)$ which is compatible for the corestriction maps.
As in Subsubsection~\ref{subsectionSoule}, the classes $\Cores_{\Kcal[\Nfrk\pfrk^{r'}]/\Kcal[\Nfrk\pfrk^r]}(z_{r'}\otimes\eta)$ with coefficients in $(T/p^n)(\eta)$, for $r'$ large enough for $n$, do not depend on $r'$ and are compatible when $n$ varies.
We write $\Tw_\eta(z)_r\in\Hrm^1(\Kcal[\Nfrk\pfrk^r],T(\eta))$ for their limit, the \emph{twist of $z$ by $\eta$} \cite[Chapter~VI]{rubinEulerSystems2000}.
\begin{defi}\label{defnDeformedEulerSystem}
Let $r,s\geq1$.
The \emph{deformed class of weight $k$ and twist $j$} is the class
\[
\begin{aligned}
  &\prescript{\tau}{\cfrk,c_\circ}{\Zscr}^{[k,j]}_{\Nfrk\pfrk^r,Mp^s}\coloneq\Tw_{\epsilon_\pfrk^{-1-j}}\Bigl(\bigl(\mom^{k-2}_s\,\prescript{\tau}{\cfrk,c_\circ}{\Zscr}_{\Nfrk\pfrk^{r'},Mp^\infty}\bigr)_{r'\geq1}\Bigr)_r\\
  &\qquad {}\in\Hrm^1\Bigl(\Kcal[\Nfrk\pfrk^r],\,\bigl(T_{k,s}\otimes_{\Zp}\Ocal\bigr)(\epsilon_\pfrk^{-j}\tau)\Bigr).
\end{aligned}
\]
We define in the same way the deformed classes which are attached to the zeta elements $\prescript{\tau}{\cfrk,c_\circ}{\Zcal}_{\Nfrk\pfrk^r,Mp^s}$ and $\prescript{\tau}{\cfrk,c_\circ}{\Zcal}^{\aux}_{\Nfrk\pfrk^r,Mp^s}$ of Subsubsection~\ref{subsecRecalledPTower}.
\end{defi}
For $(k,j)=(2,0)$, the moment map is the projection to the level $s$: the deformed classes are then the classes which are studied in Section~\ref{secArithmeticApplications}.
\begin{prop}\label{propDeformedEulerSystem}
The deformed classes $\prescript{\tau}{\cfrk,c_\circ}{\Zscr}^{[k,j]}_{\Nfrk\pfrk^r,Mp^s}$, for $r,s\geq1$ and for the ideals $\Nfrk$ of Theorem~\PartIref{thmEulerSystemAtPfrk}, are compatible for the trace maps $(\pi_{s\to s-1})_*$, and they satisfy the norm relations of that theorem in which the Euler factor $P_\qfrk\bigl(Q^{-1}(\epsilon_\pfrk\tau)(\Frob_\qfrk)\,X\bigr)$ at a prime $\qfrk$ of norm $Q$ is replaced by
\[
 P_\qfrk\bigl(Q^{-1}(\epsilon_\pfrk^{-j}\tau)(\Frob_\qfrk)\,X\bigr).
\]
Here $P_\qfrk$ is the Hecke polynomial of Section~\PartIref{secEulerSystem}, whose coefficients act on $T_{k,s}$ as in Lemma~\ref{lemMomentMapProperties}.
\end{prop}
\begin{proof}
The moment maps commute with the corestriction maps and, by Lemma~\ref{lemMomentMapProperties}, with the traces and with the Hecke operators prime to $p$.
The twist by $\eta$ commutes with the corestriction maps, and it multiplies the argument of the Euler factor at $\qfrk$ by $\eta(\Frob_\qfrk)$ \cite[Chapter~VI, \S3]{rubinEulerSystems2000}; we apply this to $\eta=\epsilon_\pfrk^{-1-j}$.
\end{proof}
Therefore, the deformed classes form an Euler system with values in the cohomology of the modular curves with coefficients in $\TSym^{k-2}\Hscr_{\Zp}$, which contains the Galois representations of the eigenforms of weight $k$.

We now describe the associated local classes at $\pfrk$, by the cocycles with values in measures of Subsection~\ref{subsecCriticalMeasureClasses}.

\subsubsection{The local classes and the measures}
As in Subsubsection~\ref{subsecCriticalLocalEulerClasses}, we apply the constructions of Subsections~\ref{subsecCriticalMeasureClasses} and~\ref{subsecCriticalDeformation} with the integer $N_{\mathrm{hyb}}$ in place of $M$, so that $G=\Pi_{N_{\mathrm{hyb}}}$.
The group $G$ acts on the left on the module $\Zp^2$ of the row vectors by $\sigma\cdot z\coloneq z\rho(\sigma)$; this module is the fibre of $\Hscr_{\Zp}$ at the base point.
We write $\mathbf e_1\coloneq(1,0)$ and $\mathbf e_2\coloneq(0,1)$ for its canonical basis, so that $\mathbf e_{1,s}$ is the class of $\mathbf e_1$ modulo $p^s$, and, in this subsection, $\zeta_{p^\infty}\coloneq(\zeta_{p^n})_{n\geq1}$ for the Tate basis of $\Zp(1)$, which is denoted by $e_1$ in Subsubsection~\ref{subsecCriticalDeterminantTwist}.
As in Subsubsection~\ref{subsecCriticalMeasureCup}, for $r\geq s$ we identify $\Hrm^i\bigl(G_{s,r},\TSym^n(\Zp^2)(a)\bigr)$ with $\Hrm^i_{\et}\bigl(Y^1(N_{\mathrm{hyb}})_s/\breve K_r,\TSym^n\Hscr_{\Zp}(a)\bigr)$.
For a measure $\mu$ on the set $D_s$ of Equation~\eqref{eqnCriticalProductDomain} with values in $\Zp(2)$, we put
\begin{equation}\label{eqnHigherWeightMeasureTwist}
 \Tw^{k,j}_s(\mu)\coloneq\int_{D_s}w^{[k-2]}\otimes\bigl(\det(v,w)\,\zeta_{p^\infty}\bigr)^{\otimes-(j+1)}\,\mu(dv,dw),
\end{equation}
an element of $\TSym^{k-2}(\Zp^2)\otimes\Zp(1-j)$. Here, we fix conventions as before so that $w$ is the variable of the Eisenstein measure.
Since $(w\rho(\sigma))^{[k-2]}=\sigma\cdot w^{[k-2]}$, the equivariance \eqref{eqnCriticalDeterminantEquivariance} of the determinant implies that $\Tw^{k,j}_s$ commutes with the actions of $G_s$. For $(k,j)=(2,0)$, we note that this is the determinant twist as in Equation \eqref{eqnCriticalMeasureTwist}.
We define
\begin{equation}\label{eqnHigherWeightCupMeasure}
\begin{aligned}
  &E\Theta^{\crit}_{s;k,j}\coloneq\Tw^{k,j}_s\bigl(A^{\mathrm{glob}}_{E\Theta}\big|_{D_s}\bigr)\in\Hrm^2\bigl(G_s,\TSym^{k-2}(\Zp^2)(1-j)\bigr),\\
  &\Zcal^{\mathrm{univ}}_{r,s}\coloneq\AJ_{\et}(E\Theta_{r,s})\in\Hrm^1\Bigl(\breve K_r,\Hrm^1_{\et}\bigl(Y^1(N_{\mathrm{hyb}})_{s,\Qpbar},\Zp(2)\bigr)\Bigr),\qquad r\geq s .
\end{aligned}
\end{equation}
By Lemma~\ref{lemCriticalGlobalLocalCup}, the classes $\Zcal^{\mathrm{univ}}_{r,s}$ are compatible for the corestriction maps in $r$ and for the trace maps in $s$.
\begin{prop}\label{propMomentSouleTwist}
Let $s\geq1$.
\begin{enumerate}[(i)]
\item For every $r\geq s$, the image of $E\Theta^{\crit}_{s;k,j}$ in $\Hrm^2\bigl(G_s,\TSym^{k-2}((\Z/p^r\Z)^2)(1-j)\bigr)$ is the corestriction from $G_{r,r}$ to $G_s$ of the class $E\Theta_{r,r}\cup\bigl(\mathbf e_{1,r}^{[k-2]}\otimes\zeta_{p^r}^{\otimes-(j+1)}\bigr)$. Therefore,
\begin{equation}\label{eqnHigherWeightMomentSoule}
 \AJ_{\et}\bigl(E\Theta^{\crit}_{s;k,j}\bigr)=\varprojlim_{r\geq s}\Cores_{\breve K_r/\breve K_s}\Bigl(\mom^{k-2}_{r,s}\bigl(\Zcal^{\mathrm{univ}}_{r,r}\bigr)\otimes\zeta_{p^r}^{\otimes-(j+1)}\Bigr).
\end{equation}

\item Let $A_\Theta$ and $A_E$ be cocycles on $P_s$ which represent the restrictions of $A_\Theta^{\BdR}$ and $A_E^{\BdR}$. The cochain
\begin{equation}\label{eqnHigherWeightScalarCocycle}
 \{E\Theta\}^{\crit}_{s;k,j}(\sigma,\tau)\coloneq t^{-(j+1)}\int_{D_s}\det(v,w)^{-(j+1)}\,w^{k-2}\,A_\Theta(\sigma)(dv)\,\bigl(\sigma*A_E(\tau)\bigr)(dw)
\end{equation}
on $P_s$, with values in $t^{1-j}M_{\breve\cyc}\otimes_{\Qp}\Sym^{k-2}(\Qp\mathbf e_1\oplus\Qp\mathbf e_2)$, where $w^{k-2}=(w_1\mathbf e_1+w_2\mathbf e_2)^{k-2}$, is a continuous cocycle. Its class is the image of $E\Theta^{\crit}_{s;k,j}$ under the composite of the restriction to the ball $\breve B_s^s$, the map induced by $\Zp(1-j)\to t^{1-j}\Bb_{\dR}^+$ and the cyclotomic descent.
\end{enumerate}
\end{prop}
\begin{proof}
(i) We argue as in the proofs of Lemma~\ref{lemCriticalGlobalLocalCup} and of Proposition~\ref{propLimitSouleTwist}(i).
Let $c$ be the cocycle \eqref{eqnCriticalGlobalCupCocycle}, and let $V_r\times V'_r\subseteq D_s$ be the subset which is defined in the proof of Lemma~\ref{lemCriticalGlobalLocalCup}.
Modulo $p^r$, the integrand of \eqref{eqnHigherWeightMeasureTwist} is constant on the classes of $D_s$ modulo $p^r$, it is equivariant for $G_s$, and its value on $V_r\times V'_r$ is $\mathbf e_{1,r}^{[k-2]}\otimes\zeta_{p^r}^{\otimes-(j+1)}$.
Since $D_s$ is the disjoint union of the translates of $V_r\times V'_r$ by representatives of $G_{r,r}\backslash G_s$, the reduction modulo $p^r$ of $\Tw^{k,j}_s(c)$ is the corestriction from $G_{r,r}$ to $G_s$ of the cocycle $c(V_r\times V'_r)\otimes\mathbf e_{1,r}^{[k-2]}\otimes\zeta_{p^r}^{\otimes-(j+1)}$, and the class of $c(V_r\times V'_r)$ is $E\Theta_{r,r}$.
The corestriction from $G_{r,r}$ to $G_{s,r}$ is the trace of the modular curves over $\breve K_r$, and the group $G_{s,r}$ fixes $\zeta_{p^r}$: by \eqref{eqnMomentFiniteLevel}, we obtain the class $\mom^{k-2}_{r,s}(E\Theta_{r,r})\otimes\zeta_{p^r}^{\otimes-(j+1)}$.
The corestriction from $G_{s,r}$ to $G_s$ is the corestriction from $\breve K_r$ to $\breve K_s$, and $\AJ_{\et}$ commutes with these operations.

(ii) The proof of Proposition~\ref{propLimitSouleTwist}(ii) applies without change, because the map $\Tw^{k,j}_s$ is equivariant and continuous and, by Lemma~\ref{lemTateTwistandBdR}, compatible with the maps $\Zp(a)\to t^a\Bb_{\dR}$.
\end{proof}
Let $\pi_s^{\mathrm{tame}}:Y^1(N_{\mathrm{hyb}})_s\to Y_{M,s}$ be the forgetful map, as in Subsubsection~\ref{subsecCriticalLocalEulerClasses}.
We put
\begin{equation}\label{eqnHigherWeightLocalClass}
 \Zcal^{\crit}_{s;k,j}\coloneq\AJ_{\et}\bigl((\pi_s^{\mathrm{tame}})_*E\Theta^{\crit}_{s;k,j}\bigr)\in\Hrm^1\bigl(K_s,T_{k,s}(-j)\bigr),
\end{equation}
so that $\Zcal^{\crit}_{s;2,0}$ is the class $\Zcal_s^{\crit}$ of Subsubsection~\ref{subsecCriticalLocalEulerClasses}.
More generally, for a Galois level $r\geq1$ and a modular level $s\geq1$, we put
\begin{equation}\label{eqnHigherWeightLocalClassLevels}
 \Zcal^{\crit}_{r,s;k,j}\coloneq
 \begin{cases}
 (\pi_{r\to s})_*\,\Zcal^{\crit}_{r;k,j}&\text{if }r\geq s,\\[2pt]
 \Cores_{K_s/K_r}\,\Zcal^{\crit}_{s;k,j}&\text{if }r\leq s,
 \end{cases}
 \qquad\Zcal^{\crit}_{r,s;k,j}\in\Hrm^1\bigl(K_r,T_{k,s}(-j)\bigr),
\end{equation}
where $(\pi_{r\to s})_*:T_{k,r}\to T_{k,s}$ is the trace, so that $\Zcal^{\crit}_{s,s;k,j}=\Zcal^{\crit}_{s;k,j}$.
\begin{lemm}\label{lemHigherWeightLocalEulerClass}
Let $r,s\geq1$, and consider the deformed class of weight $k$ and twist $j$, of levels $\Nfrk\pfrk^r$ and $Mp^s$, which is attached to the Abel--Jacobi images of the hybrid classes ${}^{\cfrk'}_{\cfrk,c_\circ}G\Theta_{\Nfrk\pfrk^r,Mp^s}$.
After restriction to $K_r$ and extension of the coefficients to $\breve\Z_p$, its localization at the place above $\pfrk$ which $\iota_p$ determines is $\pr_1^*\,\Zcal^{\crit}_{r,s;k,j}\cup\pr_2^*\,{}^{\cfrk'}\vartheta_{\pfrk}^{\et,-1}$.
\end{lemm}
\begin{proof}
Both sides are compatible with the traces in $s$ and with the corestriction maps in $r$, and for $r=s$ the statement follows from Lemma~\ref{lemTechnicalFactorizationLocal} and Proposition~\ref{propMomentSouleTwist}(i) exactly as in weight two, since the moment maps and the twists only act on the first factor and $\epsilon_\pfrk=\varepsilon_{\cyc}$ on $G_{K_1}$.
\end{proof}
\begin{rema}\label{rmqHigherWeightUnramifiedTwist}
Over the field $k_r$ the characters $\epsilon_\pfrk$ and $\varepsilon_{\cyc}$ differ by the character $\omega_{\cyc}\epsilon_{\pfrkbar}$, whose second factor is unramified at $\pfrk$ and of infinite order.
For $j\geq1$, the dual exponential of the localization at $\pfrk$ of a deformed class therefore involves a period of the unramified character $\epsilon_{\pfrkbar}^{\,j}$, which does not belong to a finite unramified extension of $\Qp$.
For this reason we state Theorem~\ref{thmCriticalERLHigherWeight} over the fields $K_r$, with coefficients in $\breve K_r$; the period then appears in the theta series (\emph{cf.} Lemma~\ref{lemHigherWeightPeriod} and Equation~\eqref{eqnCriticalThetaXiWhittaker}).
\end{rema}

\subsubsection{The exponential dual of the critical moments}\label{subsecHigherWeightERL}
We first define the two factors of the reciprocity law.

\paragraph{\emph{The theta series.}}
With the notation of Notation~\ref{notForQExpansionsCriticalERL}, for integers $m\geq r\geq1$ and $s\geq1$ we put
\begin{equation}\label{eqnHigherWeightTheta}
\begin{aligned}
 &{}_{\cfrk}\Theta^{(j+1)}_{\Nfrk\pfrk^r,m}(q)\coloneq\Delta_N\,p^{-r}\sum_{\alpha\in(\bar\cfrk\bar\ffrk)^{-1}\pfrkbar^{-r}\pfrk^m}\bar\alpha^{\,j}\,\ebf_{\ffrk\pfrk}(\bar\alpha)\,q^{\,N\,N(\cfrk\alpha)},\\
 &{}_{\cfrk}\Theta^{(j+1)}_{1/\Nfrk\pfrk^s}\coloneq{}_{\cfrk}\Theta^{(j+1)}_{\Nfrk\pfrk^s,s},
\end{aligned}
\end{equation}
with the convention $0^0=1$, where the element $\bar\alpha$ of $\Kcal$ is viewed in $\Qp$ through $\iota_p$.
For $j=0$ these are the series ${}_{\cfrk}\Theta^1_{\Nfrk\pfrk^r,m}$ of Theorem~\ref{thmCriticalERL} and ${}_{\cfrk}\Theta^1_{1/\Nfrk\pfrk^s}$ of Subsubsection~\ref{subsecCriticalRepresentativesModT2}.
Since $z\mapsto\bar z^{\,j}$ is a harmonic polynomial on $\Kcal\otimes_\Q\mathbb{R}$, the series \eqref{eqnHigherWeightTheta} is the $q$-expansion at the cusp $\infty$ of a modular form of weight $j+1$ on $X_m$, which is a cusp form for $j\geq1$ (\emph{cf.} Definition~\PartIref{defnGeneralThetaPartial} and Lemma~\PartIref{lemActionOfwOnPartialThetaSeries}).

Let $m_0\coloneq h_{\Nfrk\pfrk^r}$ be the order of the ray class group of $\Kcal$ of modulus $\Nfrk\pfrk^r$, so that $h_{\Nfrk\pfrk^{r+n}}=m_0\,p^n$ for $n\geq0$, and let $\lambda\in\Ocal_\Kcal$ be the generator of the ideal $\pfrkbar^{m_0}$ such that $\lambda\equiv1$ modulo $\Nfrk\pfrk^r$; we view $\lambda$ as an element of $1+p^r\Zp$ through $\iota_p$.
\begin{lemm}\label{lemHigherWeightPeriod}
\leavevmode
\begin{enumerate}[(i)]
\item We have ${}_{\cfrk\pfrkbar^{m_0}}\Theta^{(j+1)}_{\Nfrk\pfrk^r,m}=\lambda^{-j}\,{}_{\cfrk}\Theta^{(j+1)}_{\Nfrk\pfrk^r,m}$.
\item The limit $C_{j}\coloneq\lim_{n\to\infty}\sum_{b=0}^{p^n-1}\lambda^{-bj}\,\Frob_p^{\,bm_0}\bigl(c^{\ur}_{m_0p^n}\bigr)$ exists in $\breve\Z_p$. It is a unit, it satisfies $\Frob_p^{m_0}(C_j)=\lambda^{j}\,C_j$, and $C_0=c^{\ur}_{m_0}$.
\item The limit
\begin{equation}\label{eqnHigherWeightBreveTheta}
 {}_{\cfrk}\breve\Theta^{(j+1)}_{\Nfrk\pfrk^r,m}\coloneq\lim_{n\to\infty}\ \sum_{i=0}^{m_0p^n-1}\Frob_p^i\bigl(c^{\ur}_{m_0p^n}\bigr)\,{}_{\cfrk\pfrkbar^i}\Theta^{(j+1)}_{\Nfrk\pfrk^r,m}
\end{equation}
exists, and it is equal to $\sum_{i=0}^{m_0-1}\Frob_p^i(C_j)\,{}_{\cfrk\pfrkbar^i}\Theta^{(j+1)}_{\Nfrk\pfrk^r,m}$.
\end{enumerate}
\end{lemm}
\begin{proof}
(i) We have $\cfrk\pfrkbar^{m_0}=\lambda\cfrk$, and the substitution $\alpha\mapsto\alpha/\bar\lambda$ is a bijection between the two lattices of summation.
It preserves the exponent of $q$, because $N(\lambda/\bar\lambda)=1$, and the additive character, because $\lambda\equiv1$ modulo $\Nfrk\pfrk^r$, and it multiplies $\bar\alpha^{\,j}$ by $\lambda^{-j}$.

(ii) and (iii) Let $C_j^{(n)}$ be the sum of index $n$, so that $C_j^{(0)}=c^{\ur}_{m_0}$ is a unit.
The normal bases are compatible for the traces, and $\lambda^{p^n}\in1+p^{r+n}\Zp$.
Writing the indices of $C_j^{(n+1)}$ in the form $b+ap^n$, and shifting the index of $C_j^{(n)}$, we obtain the congruences $C_j^{(n+1)}\equiv C_j^{(n)}$ and $\Frob_p^{m_0}(C_j^{(n)})\equiv\lambda^{j}\,C_j^{(n)}$ modulo $p^{r+n}$, and $C_0^{(n)}=c^{\ur}_{m_0}$ for every $n$.
By (i), the sum of index $n$ in \eqref{eqnHigherWeightBreveTheta} is $\sum_{i=0}^{m_0-1}\Frob_p^i(C_j^{(n)})\,{}_{\cfrk\pfrkbar^i}\Theta^{(j+1)}_{\Nfrk\pfrk^r,m}$.
\end{proof}
The series ${}_{\cfrk}\breve\Theta^{(j+1)}_{\Nfrk\pfrk^r,m}$ is the image of the theta series \eqref{eqnHigherWeightTheta} under the universal unramified period $\Omega_{\Nfrk\pfrk^\infty}$ of Subsubsection~\ref{subsecCriticalConstantCoefficient}, and we write ${}_{\cfrk}\breve\Theta^{(j+1)}_{1/\Nfrk\pfrk^s}\coloneq{}_{\cfrk}\breve\Theta^{(j+1)}_{\Nfrk\pfrk^s,s}$ for the series of equal levels.
For $j=0$ it is the series ${}_{\cfrk}\breve\Theta^1_{\Nfrk\pfrk^r,m}$ of Theorem~\ref{thmCriticalERL}, which is $\Omega_{\Nfrk\pfrk^s}\,{}_{\cfrk}\Theta^1_{1/\Nfrk\pfrk^s}$ for $r=m=s$; for $j\geq1$, the element $C_j$ gives the period of Remark~\ref{rmqHigherWeightUnramifiedTwist}.

\paragraph{\emph{The Eisenstein series.}}
Let $M'\geq1$ be an integer prime to $p$, and let $\mathfrak m_E$ and $\mu_E$ be the measures on $\Gamma_s$ of Equations~\eqref{eqnCriticalFourierCocycleMeasures} and~\eqref{eqnCriticalConstantEisensteinMeasures}, for the tame level $M'$.
We put
\begin{equation}\label{eqnHigherWeightEisenstein}
\begin{aligned}
 {}_{c_\circ}E^{(k-1-j)}_{1/M'p^s}\bigl(q^{M'}\bigr)&\coloneq-M'\int_{\Gamma_s}a^{k-2-j}\,\mathfrak m_E(da)\\
\end{aligned}
\end{equation}
By \eqref{eqnCriticalZeroMoment}, for $j=k-2$ this is the series ${}_{c_\circ}E^1_{1/M'p^s}(q^{M'})$ of Subsubsection~\ref{subsecCriticalRepresentativesModT2}.
In general, let $F^{(k-1-j)}_{\alpha,\beta}$ be the Eisenstein series of weight $k-1-j$ of Kato \cite[\S3.6]{katoPadicHodgeThoery2004}.
The comparison with the $q$-expansions of \cite[Proposition~3.10(3)]{katoPadicHodgeThoery2004} gives
\begin{equation}\label{eqnHigherWeightEisensteinKato}
 {}_{c_\circ}E^{(k-1-j)}_{1/M'p^s}\bigl(q^{M'}\bigr)=-(M'p^s)^{k-2-j}\Bigl(c_\circ^2\,F^{(k-1-j)}_{1/M'p^s,\,0}-c_\circ^{\,j+3-k}\,F^{(k-1-j)}_{c_\circ/M'p^s,\,0}\Bigr)\bigl(q^{M'}\bigr).
\end{equation}
The series in Equation \eqref{eqnHigherWeightEisenstein} is the $q$-expansion at the cusp $\infty$ of a modular form of weight $k-1-j$ on $X^1(M')_s$.

\paragraph{\emph{The dual exponential.}}
For $j\geq1$ the representation $V_{k,j,s}$ has a negative Hodge--Tate weight.
We apply Lemma~\ref{lemDualExpForNotDeeplyRam} to the representation $V_{k,j,s}$ of $G_{\Qp}$ and to the fields $K_r$, for $r\geq1$, so that the dual exponential $\exp^*_{V_{k,j,s},K_r}$ takes its values in $\Fil^0\DdR(V_{k,j,s})\otimes_{\Qp}\breve K_r$.
By the comparison theorem, $\Fil^0\DdR(V_{k,j,s})$ is the space
\[
 M_k(X_{M,s})\coloneq\Hrm^0\bigl(X_{M,s},\omega^{\otimes(k-2)}\otimes\Omega^1_{X_{M,s}}(\log\,\mathrm{cusps})\bigr)
\]
of the modular forms of weight $k$ on $X_{M,s}$ (\emph{cf.} \cite[\S11]{katoPadicHodgeThoery2004}, \cite[\S6.4]{colmez2024unefactorisationlacohomologie}), and we normalize this identification at the cusp $\infty$ as follows.
On the perfectoid cover of the ball $\breve B_s^s$, the section
\begin{equation}\label{eqnHigherWeightHodgeVector}
 \mathbf v\coloneq\mathbf e_1+t^{-1}\log(q/\tq)\,\mathbf e_2
\end{equation}
of $\Obb_{\dR,\log}\otimes\Hscr_{\Qp}$ is invariant under the fundamental group of the ball, it belongs to $\Fil^0$, and $\nabla\mathbf v=t^{-1}\mathbf e_2\,dq/q$: it is the canonical generator of the Hodge line of the Tate curve.
Here $t=\log[\epsilon]$ is Fontaine's element of $\BdR^+$, the period of the cyclotomic character attached to the system $\epsilon=(\zeta_{p^n})_{n\geq0}$ of \eqref{eqnCriticalEpsilon}.
We trivialize the Tate twists by the powers of $t$, as in Lemma~\ref{lemTateTwistandBdR}.
Then a modular form of weight $k$ with $q$-expansion $f(q_s)$ at the cusp $\infty$ corresponds to the invariant section $f(q_s)\,\mathbf v^{k-2}\,dq/q$, and we write $\operatorname{qexp}_\infty:M_k(X_{M,s})\otimes_{\Qp}\breve K_s\to\Kscr_s$ for the $q$-expansion at the cusp $\infty$.
We use the same notation for the curves $X^1(N_{\mathrm{hyb}})_s$.
\begin{theo}[Critical explicit reciprocity law in weight $k$]\label{thmCriticalERLHigherWeight}
Let $k\geq2$ and $0\leq j\leq k-2$ be integers, let $r,s\geq1$, and put $m=\max(r,s)$.
Then
\[
 \exp^*_{V_{k,j,s},K_r}\bigl(\Zcal^{\crit}_{r,s;k,j}\bigr)=\frac1{N_{\mathrm{hyb}}\,p^m\,j!}\,(\pi_s^m)_*\Bigl({}_{c_\circ}E^{(k-1-j)}_{1/N_{\mathrm{hyb}}p^m}\bigl(q^{N_{\mathrm{hyb}}}\bigr)\cdot{}_{\cfrk}\breve\Theta^{(j+1)}_{\Nfrk\pfrk^r,m}(q)\Bigr)
\]
in $M_k(X_{M,s})\otimes_{\Qp}\breve K_r$, where $\pi_s^m:Y^1(N_{\mathrm{hyb}})_m\to Y^1(M)_s$ is the forgetful map, and where the argument of the trace $(\pi^m_s)_*$ is a modular form of weight $k$ on $X^1(N_{\mathrm{hyb}})_m$ with given $q$-expansion at the $\infty$ cusp $\infty$.
\end{theo}
For $(k,j)=(2,0)$ this is the restriction to $K_r$ of Theorem~\ref{thmCriticalERL}.
For equal levels $r=s$, the formula reads
\begin{equation}\label{eqnHigherWeightEqualLevels}
 \exp^*_{V_{k,j,s},K_s}\bigl(\Zcal^{\crit}_{s;k,j}\bigr)=\frac1{N_{\mathrm{hyb}}\,p^s\,j!}\,(\pi_s^{\mathrm{tame}})_*\Bigl({}_{c_\circ}E^{(k-1-j)}_{1/N_{\mathrm{hyb}}p^s}\bigl(q^{N_{\mathrm{hyb}}}\bigr)\cdot{}_{\cfrk}\breve\Theta^{(j+1)}_{1/\Nfrk\pfrk^s}(q)\Bigr).
\end{equation}
It is the analogue of \cite[Theorem~9.5]{katoPadicHodgeThoery2004}, where the dual exponential is the product $(j!)^{-1}F^{(k-1-j)}\cdot E^{(j+1)}$ of two Eisenstein series: the series $E^{(j+1)}$ is replaced by the theta series of the same weight.
\begin{proof}
It suffices to prove the theorem for equal modular and Galois levels, that is, the formula \eqref{eqnHigherWeightEqualLevels}.
Indeed, the dual exponential commutes with the traces of the modular curves and with the corestriction maps.
We can now assume that $r=s$.
We follow the proof of Corollary~\ref{corFinalCalculationOfBigEXP} step by step, we only indicate the modifications, and we leave a few details to the reader.
By the functoriality of the dual exponential, and since the curve $X^1(N_{\mathrm{hyb}})_s$ is geometrically connected, it suffices to prove that
\begin{equation}\label{eqnHigherWeightGoal}
 \operatorname{qexp}_\infty\Bigl(\exp^*\bigl(\AJ_{\et}(E\Theta^{\crit}_{s;k,j})\bigr)\Bigr)=\frac1{N_{\mathrm{hyb}}\,p^s\,j!}\;{}_{c_\circ}E^{(k-1-j)}_{1/N_{\mathrm{hyb}}p^s}\bigl(q^{N_{\mathrm{hyb}}}\bigr)\;{}_{\cfrk}\breve\Theta^{(j+1)}_{1/\Nfrk\pfrk^s}(q).
\end{equation}
In the rest of the proof we write $M$ for $N_{\mathrm{hyb}}$.

\emph{Step 1: Lie algebra cohomology with coefficients.}
Let $\mathcal V\coloneq t^{1-j}\,\widetilde\Kscr_s\otimes_{\Qp}\Sym^{k-2}(\Qp\mathbf e_1\oplus\Qp\mathbf e_2)$, where the group $P_s$ acts on the row vectors through $\rho$, so that $(u,v)\,\mathbf e_1=\mathbf e_1+u\,\mathbf e_2$ and $(u,v)\,\mathbf e_2=e^v\,\mathbf e_2$.
By \cite[Proposition~4.10]{Wang2013}, as in Proposition~\ref{propDelta2}, the map $\delta^2$ induces an isomorphism from $\Hrm^2(P_s,\mathcal V)$ to $\mathcal V/(\partial_1\mathcal V+(\partial_2-1)\mathcal V)$.
By \cite[Proposition~5.2 and Recette~5.3]{Wang2013}, where the integer $j$ is our $j+1$, the map $f\mapsto t\,\mathbf e_1^{k-2}\,f(\tq_s)$ induces an isomorphism from $\Kscr_s$ to this quotient, and we write $\operatorname{res}_{k,j}$ for its inverse.
The quotient is spanned by the classes $L_i(f)$ of the elements $t^{1-i}\,\mathbf e_1^{k-2-i}\mathbf e_2^{\,i}\,f(\tq_s)$, for $0\leq i\leq j$ and $f\in\Kscr_s$, because $\partial_2-1$ acts on $t^a\,\mathbf e_1^{k-2-i}\mathbf e_2^{\,i}\,\Kscr_s$ by $a+i-1$.
With $\partial\coloneq q\,d/dq$, we have $\partial_1=t\,\partial+\mathbf e_2\,\partial/\partial\mathbf e_1$, and therefore $L_i(\partial f)+(k-2-i)\,L_{i+1}(f)=0$ for $0\leq i<j$, and therefore (compare \cite[Lemme~5.16]{Wang2013})
\begin{equation}\label{eqnHigherWeightResidue}
 \operatorname{res}_{k,j}\,L_i(f)=(-1)^i\,\frac{(k-2-i)!}{(k-2)!}\,\partial^if\qquad(0\leq i\leq j).
\end{equation}
For $(k,j)=(2,0)$ the map $\operatorname{res}_{k,j}$ is the map $\pr_s$ of Proposition~\ref{propIdentifyingH2WithQExp}.

\emph{Step 2: comparison with the dual exponential.}
The normalized trace of Proposition~\ref{propNormalizedTraceIsIso} extends to the coefficients $t^{1-j}M_{\breve\cyc}\otimes\Sym^{k-2}$ \cite[Propositions~4.15 and~4.19]{Wang2013}, and we obtain as in Subsubsection~\ref{subsectionLieAlgebraCoho} a map $\Res_s$ from $\Hrm^1(K_s,V_{k,j,s}\otimes_{\Qp}\BdR^+)$ to $\Hrm^2(P_s,\mathcal V)$.
We claim that, for every $z\in\Hrm^1(K_s,V_{k,j,s})$ with image $\iota_{\dR}(z)$ in the source of $\Res_s$,
\begin{equation}\label{eqnHigherWeightComparison}
 \operatorname{res}_{k,j}\,\delta^2\,\Res_s\bigl(\iota_{\dR}(z)\bigr)=\operatorname{qexp}_\infty\bigl(\exp^*_{V_{k,j,s},K_s}(z)\bigr).
\end{equation}
By Lemma~\ref{lemDualExpForNotDeeplyRam}, it suffices to compute the left-hand side for the class of the cocycle $\sigma\mapsto\log(\varepsilon_{\cyc}(\sigma))\,\omega$, where $\omega$ is a modular form of weight $k$ with $q$-expansion $f(q_s)$.
By \cite[Th\'eor\`eme~13.3]{colmez2024unefactorisationlacohomologie}, of which Proposition~\ref{propPrimitiveColmezWang} is the case of trivial coefficients, the restriction to the ball of the class of the section $f(q_s)\,\mathbf v^{k-2}\,dq/q$ is represented by the cocycle $g\mapsto(g-1)\,\mathcal P$ on $P_s$, where $\mathcal P$ is the primitive of this section which vanishes at $\log(q/\tq)=0$.
This cocycle has values in $t\,\widetilde\Kscr_s\otimes\Sym^{k-2}$, and its term of degree one in $g=(u,v)$ is $-u\,t\,f(\tq_s)\,\mathbf e_1^{k-2}$.
As in the proof of Proposition~\ref{propCompatibilityOfColmezExpAndTheUsualOne}, the image under $\delta^2$ of its cup product with $\log(\varepsilon_{\cyc})$ is $t\,f(\tq_s)\,\mathbf e_1^{k-2}=L_0(f)$, which proves \eqref{eqnHigherWeightComparison}.

\emph{Step 3: the representatives to the order $j+1$.}
The cochain \eqref{eqnHigherWeightScalarCocycle} involves the cocycles $A_\Theta$ and $A_E$ modulo $t^{j+2}$.
Let $X$ be a coset of $p^s\Zp$ in $\Zp$, let $z\in\Zp$, and let $\eta\in p^{-s}\Zp$ be such that $z\eta\in p^{-s}\Z_{\geq0}$.
We call \emph{Fourier atom of position $z$ and frequency $\eta$} the cocycle on $P_s$ with values in the measures on $\Zp\times X$
\begin{equation}\label{eqnHigherWeightAtom}
 \mathfrak a_{z,\eta}(g)\coloneq t\,\tq^{\,z\eta}\,\delta_z\otimes e^{\eta xt}\,\nu_{z,g}(dx),
\end{equation}
where $x$ is the second coordinate and $\nu_{z,g}$ is the measure \eqref{eqAuxAffineBernoulliDifference}.
For $m\geq1$ and $g=(u,v)\in P_s$, we have the identity of distributions on $X$
\begin{equation}\label{eqnHigherWeightBernoulliIdentity}
 \sum_{i=0}^{m}\binom{m}{i}(uz)^{m-i}\,e^{iv}\,g_*\mathcal B_i-\mathcal B_{m}=m\,x^{m-1}\,\nu_{z,g},
\end{equation}
which for $m=1$ is the definition of $\nu_{z,g}$: the two sides are additive, and by \eqref{eqAppBernoulliLeadingTerm} and \eqref{eqAuxCosetMass} their values at a coset modulo $p^r$ differ by an element of absolute value at most $C_m\,p^{-r}$.
Since $g\,\tq^{\,z\eta}=\tq^{\,z\eta}\,e^{uz\eta t}$ and $g\,t=e^v\,t$, it follows that, for $\eta\neq0$,
\begin{equation}\label{eqnHigherWeightAtomIdentity}
 d\Bigl(\tq^{\,z\eta}\,\delta_z\otimes\eta^{-1}\sum_{m=0}^{j+1}\frac{(\eta t)^m}{m!}\,\mathcal B_m\Bigr)(g)\equiv\mathfrak a_{z,\eta}(g)\pmod{t^{j+2}},
\end{equation}
and that $d\bigl(t^m\,\delta_0\otimes\mathcal B_m\bigr)(g)=m\,t^m\,\delta_0\otimes x^{m-1}\,\nu_{0,g}(dx)$ for $m\geq1$, which generalizes \eqref{eqnCriticalBernoulliGroupDifference}.
With these identities, the proof of Lemma~\ref{lemCriticalFourierCocycleRepresentatives}, in which the expansion \eqref{eqnCriticalBernoulliNormalization} is kept up to the order $j+1$, gives representatives $A_\Theta$ and $A_E$ of the form \eqref{eqnCriticalChosenRepresentatives} such that, modulo $t^{j+2}$,
\begin{equation}\label{eqnHigherWeightAtomExpansion}
\begin{aligned}
 \Rbf_sA_\Theta&\equiv\Delta_N\,\Omega_{\Nfrk\pfrk^\infty}\!\!\sum_{0\neq\alpha\in(\bar\cfrk\bar\ffrk)^{-1}\pfrkbar^{-s}\pfrk^s}\!\!\ebf_{\ffrk\pfrk}(\bar\alpha)\,\mathfrak a_{z_\alpha,\bar\alpha}\\
 &\qquad {}+\sum_{m=1}^{j+1}m\,b_{m,1}\,t^m\,\delta_0\otimes x^{m-1}\,\nu_{0,g}(dx),\\
 \Rbf_sA_E&\equiv\frac{c_\circ^2}M\sum_{\substack{i,n\geq1\\ \pm i\equiv1\ (\bmod\,Mp^s)}}(\pm1)\,\mathfrak a_{\pm i,\,\pm n/p^s}\\
 &\qquad {}-\frac{c_\circ}M\sum_{\substack{i,n\geq1\\ \pm i\equiv c_\circ\ (\bmod\,Mp^s)}}(\pm1)\,\mathfrak a_{\pm i/c_\circ,\,\pm c_\circ n/p^s}-\frac1M\int_{\Gamma_s}\mathfrak a_{w_1,0}\ \mu_E(dw_1),
\end{aligned}
\end{equation}
where $z_\alpha\coloneq N\,N(\cfrk)\,\alpha_\pfrk$, so that $z_\alpha\bar\alpha=N\,N(\cfrk\alpha)$, the period acts on the first sum through its action on $\cfrk$, and the scalars $b_{m,1}$ are those of Proposition~\ref{propCriticalPrimitiveAmbiguity}(ii).
Thus the positions of the atoms are the atoms of the measures $\mathfrak m_\Theta$ and $\mathfrak m_E$ of \eqref{eqnCriticalFourierCocycleMeasures}, and their frequencies are the Fourier indices of the theta series and of the Eisenstein series (this is why we call them "frequencies").

\emph{Step 4: the normalized trace of the product.}
The proof of Lemma~\ref{lemCriticalFourierProduct} does not involve the kernel of the integral.
Since the kernel $\det(v,w)^{-(j+1)}\,w^{k-2}$ is a uniform limit of locally constant functions on $D_s$, the cocycle $\Rbf_s\{E\Theta\}^{\crit}_{s;k,j}$ is given by the formula \eqref{eqnHigherWeightScalarCocycle} with $\Rbf_sA_\Theta$ and $\Rbf_sA_E$ in place of $A_\Theta$ and $A_E$.

\emph{Step 5: the coefficient $\delta^2$.}
By Step~1, the class $\delta^2[\Rbf_s\{E\Theta\}^{\crit}_{s;k,j}]$ only depends on $\Rbf_sA_\Theta$ and $\Rbf_sA_E$ modulo $t^{j+2}$.
Consider a theta atom of position $v_1$ and frequency $\eta$ and an Eisenstein atom of position $w_1$ and frequency $\eta'$, and put $A\coloneq v_1\eta+w_1\eta'$ and $B\coloneq v_2\eta+w_2\eta'$.
The corresponding term of the cocycle is an integral of the form \eqref{eqAuxTwoMomentCochains} against the product of the measures $\nu_{v_1,\sigma}(dv_2)$ and $\nu_{w_1,\tau}(dw_2)$, whose kernel has the value $t^{1-j}\,\det(v,w)^{-(j+1)}\,w^{k-2}\,e^{tB}\,\tq^{A}$ at the identity.
The proof of Proposition~\ref{propDeltaLimitCriterion} applies to the kernels with values in the space of finite dimension spanned by the monomials $t^a\,\mathbf e_1^{k-2-i}\mathbf e_2^{\,i}$.
As in Lemma~\ref{lemCriticalDeltaLimit}, the image of this term under $\delta^2$ is
\begin{equation}\label{eqnHigherWeightDeltaAtom}
 -\,t^{1-j}\,\bigl(H_{\Gamma_s}\otimes H_{p^s\Zp}\bigr)\Bigl(\det(v,w)^{-j}\,w^{k-2}\,e^{tB}\Bigr)\,\tq^{A},
\end{equation}
where the Volkenborn functionals \eqref{eqAuxBernoulliAverages} are applied in the variables $v_2\in\Gamma_s$ and $w_2\in p^s\Zp$.
In the quotient of Step~1, the class of $t^{1-j}\,w^{k-2}\,e^{tB}\,\tq^{A}$ is $\sum_{i=0}^j\binom{k-2}{i}\,w_1^{k-2-i}w_2^{\,i}\,\frac{B^{j-i}}{(j-i)!}\,L_i(q^A)$.
By \eqref{eqnHigherWeightResidue}, and since $\partial^i(q^A)=A^iq^A$, its image under $\operatorname{res}_{k,j}$ is, as in \cite[Corollaire~5.17]{Wang2013},
\begin{equation}\label{eqnHigherWeightBinomial}
\begin{aligned}
 q^A\sum_{i=0}^j\frac{w_1^{k-2-i}\,w_2^{\,i}\,B^{j-i}\,(-A)^i}{i!\,(j-i)!}&=\frac{w_1^{k-2-j}}{j!}\,\bigl(w_1B-w_2A\bigr)^j\,q^A\\
 &=\frac{w_1^{k-2-j}\,\eta^{\,j}}{j!}\,\det(v,w)^j\,q^A,
\end{aligned}
\end{equation}
because $w_1B-w_2A=\det(v,w)\,\eta$.
The powers of the determinant cancel, as in Remark~\ref{rmqCriticalDeltaLimitJustification}, and $H_{\Gamma_s}(1)=H_{p^s\Zp}(1)=p^{-s}$.
Therefore, the pair of atoms contributes
\[
 -\frac{p^{-2s}}{j!}\ w_1^{k-2-j}\,q^{\,w_1\eta'}\cdot\eta^{\,j}\,q^{\,v_1\eta}
\]
to $\operatorname{res}_{k,j}\,\delta^2[\Rbf_s\{E\Theta\}^{\crit}_{s;k,j}]$.
For the terms of the theta cocycle which are supported at $v_1=0$, the same computation applies with $\eta^{m-1}/(m-1)!$ replaced by $m\,b_{m,1}$; by homogeneity, only the term of index $m=j+1$ contributes, and $\eta^{\,j}$ is replaced by $(j+1)!\,b_{j+1,1}$.
Proposition~\ref{propDeltaLimitCriterion}(2) and (3) justifies the interchange of $\delta^2$ with the sums over the atoms and with the integral against $\mu_E$, as in the proof of Lemma~\ref{lemCriticalDeltaLimit}.
By \eqref{eqnHigherWeightEisenstein}, the sum over the Eisenstein atoms is $\int_{\Gamma_s}w_1^{k-2-j}\,\mathfrak m_E(dw_1)=-M^{-1}\,{}_{c_\circ}E^{(k-1-j)}_{1/Mp^s}(q^M)$.
The period $\Omega_{\Nfrk\pfrk^\infty}$ acts on the theta measure before the moment is taken: on the masses of the cosets modulo $p^{s+n}$ it acts by the sum of index $n$ of \eqref{eqnHigherWeightBreveTheta}, and by Lemma~\ref{lemHigherWeightPeriod} the sum over the theta atoms is $p^s$ times the series ${}_{\cfrk}\breve\Theta^{(j+1)}_{1/\Nfrk\pfrk^s}$.
We obtain
\begin{equation}\label{eqnHigherWeightWithAmbiguity}
 \operatorname{res}_{k,j}\,\delta^2\bigl[\Rbf_s\{E\Theta\}^{\crit}_{s;k,j}\bigr]=\frac{{}_{c_\circ}E^{(k-1-j)}_{1/Mp^s}(q^M)}{M\,p^s\,j!}\,\Bigl({}_{\cfrk}\breve\Theta^{(j+1)}_{1/\Nfrk\pfrk^s}(q)-\theta_0+\lambda_{s,j}\Bigr),
\end{equation}
where $\lambda_{s,j}\coloneq p^{-s}\,(j+1)!\,b_{j+1,1}$, and where $\theta_0=\Delta_N\,p^{-s}\,c^{\ur}_1$ for $j=0$ and $\theta_0=0$ for $j\geq1$.

\emph{Step 6: the constant term ambiguity.}
It remains to prove that $\lambda_{s,j}=\theta_0$.
The scalar $b_{j+1,1}$ is attached to the theta cocycle, and it does not depend on $k$.
For $j=0$, we have $\lambda_{s,0}=\Delta_N\,p^{-s}\,c^{\ur}_1$ by the proof of Proposition~\ref{propDualExponentialLimitFormulaGeometric}.
Let $j\geq1$, and apply the preceding steps to the weight $j+2$, for which the Eisenstein factor has weight one.
By \eqref{eqnHigherWeightComparison} and Proposition~\ref{propMomentSouleTwist}(ii), the left-hand side of \eqref{eqnHigherWeightWithAmbiguity} is the $q$-expansion of a modular form of weight $j+2$, and so is the product of ${}_{c_\circ}E^{(1)}_{1/Mp^s}(q^M)$ and ${}_{\cfrk}\breve\Theta^{(j+1)}_{1/\Nfrk\pfrk^s}(q)$.
Therefore, $\lambda_{s,j}\,{}_{c_\circ}E^{(1)}_{1/Mp^s}(q^M)$ is the $q$-expansion of a modular form of weight $j+2$.
Since ${}_{c_\circ}E^{(1)}_{1/Mp^s}(q^M)$ is the $q$-expansion of a non-zero modular form of weight one, we obtain $\lambda_{s,j}=0$, as in the proof of Proposition~\ref{propDualExponentialLimitFormulaGeometric}.
Together with \eqref{eqnHigherWeightComparison} and Proposition~\ref{propMomentSouleTwist}(ii), the formula \eqref{eqnHigherWeightWithAmbiguity} now proves \eqref{eqnHigherWeightGoal} for every weight $k\geq j+2$.
\end{proof}

\subsubsection{The classes of the Euler system}\label{subsecHigherWeightEulerClasses}
We now apply Theorem~\ref{thmCriticalERLHigherWeight}, for equal levels, to the components of the classes of the Euler system at the characters of the tower $\Kcal[\Nfrk\pfrk^\infty]$, which is the form in which it is used in Subsection~\ref{ssCriticalLValues}.
Let $\chi$ be a character of finite order of $\Gal(\Kcal[\Nfrk\pfrk^\infty]/\Kcal)$ whose conductor is $\Nfrk\pfrk^{r_\chi}$, and let $\xi\coloneq\epsilon_\pfrk^{\,j}\chi$, a Hecke character of infinity type $(j,0)$, which is $\chi$ for $j=0$.
We put $r\coloneq\max(1,r_\chi)$ and, for $n\geq1$, $H_n\coloneq\Kcal[\Nfrk\pfrk^n]$ and $G_n\coloneq\Gal(H_n/\Kcal)$.
Let $w$ be the place of $H_n$ above $\pfrk$ determined by $\iota_p$, with decomposition group $D_w\subseteq G_n$ and completion $k_n$, and let $k_0\coloneq\Kcal_\pfrk$.
Let $z_n^{\crit}\in\Hrm^1\bigl(H_n,T_{k,s}\otimes_{\Zp}\Ocal(\epsilon_\pfrk^{-j})\bigr)$ be the deformed classes of Definition~\ref{defnDeformedEulerSystem} which are attached to the Euler system of level $\Nfrk$ of Theorem~\PartIref{thmEulerSystemAtPfrk}(i), with the base level $\Nfrk_0=\Nfrk$ and with $\tau=1$; for $(k,j)=(2,0)$, they are the specializations of the Soul\'e twist of the classes $\prescript{\tau}{\cfrk,c_\circ}{\Zscr}_{\Nfrk\pfrk^n,Mp^s}$.
As in Theorem~\ref{thmCriticalERL}, the line of the auxiliary factor is identified with the coefficients \emph{via} the generator $b_\tau$ of \eqref{eqnRecallAuxTheta} (\emph{cf.} Definition~\PartIref{defnDeRhamCompForAuxTheta}).
For $n\geq r$, the class
\begin{equation}\label{eqnHigherWeightChiComponent}
 \sum_{g\in G_n}\chi^{-1}(g)\,\loc_w\bigl(g^*z_n^{\crit}\bigr)\in\Hrm^1\bigl(k_n,T_{k,s}\otimes_{\Zp}\Ocal(\epsilon_\pfrk^{-j})\bigr)
\end{equation}
belongs to the $\chi$-eigenspace of $D_w$.
After inverting $p$, it is therefore the restriction of a class
\[
 z^{\crit}(\xi)\in\Hrm^1\bigl(k_0,T_{k,s}\otimes_{\Zp}\Ocal(\xi^{-1})\bigr)\otimes_{\Zp}\Qp,
\]
which does not depend on $n$, because the classes $z_n^{\crit}$ are compatible for the corestriction maps.

\paragraph{\emph{The Eisenstein series.}}
The classes of the Euler system are defined with the Eisenstein classes $\prescript{}{c_\circ}{H}^{\et}_{N_{\mathrm{hyb}}p^m}(1,0;1)$ of Definition~\PartIref{defnTwistedHybridClassesHVariant}, which are the combinations, with the coefficients $N_{\mathrm{hyb}}^{-1}\ebf_f(-b/N_{\mathrm{hyb}})$, of the classes $\prescript{}{c_\circ}{G}^{\et}_{N_{\mathrm{hyb}}p^m}(1,0;b)$ with a tame component $b\in\Z/N_{\mathrm{hyb}}\Z$ \PartIeqref{eqnTameAuxiliaryFourierCombination}.
Let $E^{\aux}$ be the same combination of the series \eqref{eqnHigherWeightEisenstein} of tame level $N_{\mathrm{hyb}}$ in which the two congruences are replaced by $\pm i\equiv a_b$ and $\pm i\equiv c_\circ a_b$ modulo $N_{\mathrm{hyb}}p^s$, for an integer $a_b$ such that $a_b\equiv b$ modulo $N_{\mathrm{hyb}}$ and $a_b\equiv1$ modulo $p^s$.
By \eqref{eqnHigherWeightEisensteinKato} and by the proof of Lemma~\PartIref{lemHEisensteinLocalSections}, the series $E^{\aux}$ is a non-zero multiple of $c_\circ^2E^{(k-1-j)}(\phi)-c_\circ^{\,j+3-k}E^{(k-1-j)}(\phi^{c_\circ})$, where $E^{(k-1-j)}(\phi)$ is the Eisenstein series of weight $k-1-j$, at $s=0$, of Subsection~\PartIref{subsecGeneralNotationEisenstein}, where $\phi^{c_\circ}$ is the translate of $\phi$ by $c_\circ$, and where $\phi=\bigotimes_\ell\phi_\ell$ is the Schwartz function
\begin{equation}\label{eqnCriticalSchwartzFunctions}
 \phi_\ell\coloneq
 \begin{cases}
 \mathbf 1_{\Z_\ell^2},&\ell\nmid N_{\mathrm{hyb}}p,\\
 \mathbf 1_{(1+\ell^{v}\Z_\ell)\times\ell^{v}\Z_\ell},\quad v=v_\ell(N_{\mathrm{hyb}}),&\ell\mid N_{\mathrm{hyb}},\\
 \text{the Fourier transform of }\mathbf 1_{(N_{\mathrm{hyb}}^{-1}p^{-s}+\Zp)\times\Zp},&\ell=p.
 \end{cases}
\end{equation}

\paragraph{\emph{The theta series.}}
For an ideal $\afrk$ of $\Ocal_\Kcal$ prime to $\Nfrk\pfrk$, let $\epsilon_\pfrk(\afrk)$ be the value at $\afrk$ of the Hecke character $\epsilon_\pfrk$.
By the computation of Lemma~\ref{lemHigherWeightPeriod}(i), the series $\epsilon_\pfrk(\afrk)^{j}\,{}_{\cfrk\afrk}\breve\Theta^{(j+1)}_{1/\Nfrk\pfrk^s}$ only depends on the class $\sigma_\afrk$ of $\afrk$ in $G_s$, and we put
\[
 \breve\Theta_s(\xi)\coloneq\sum_{\sigma_\afrk\in G_s}\chi^{-1}(\sigma_\afrk)\,\epsilon_\pfrk(\afrk)^{j}\;{}_{\cfrk\afrk}\breve\Theta^{(j+1)}_{1/\Nfrk\pfrk^s}.
\]
Let $\Theta_s(\xi)$ be the same sum with the series \eqref{eqnHigherWeightTheta} for $\cfrk=\Ocal_\Kcal$.
A translation of $\cfrk$ by an ideal $\mathfrak b$ prime to $\Nfrk\pfrk$ multiplies these sums by $\chi(\sigma_{\mathfrak b})\,\epsilon_\pfrk(\mathfrak b)^{-j}$.
With $m_0=h_{\Nfrk\pfrk^s}$, $\lambda$ and $C_j$ as in Lemma~\ref{lemHigherWeightPeriod} for the equal levels $s$, we therefore have
\begin{equation}\label{eqnCriticalThetaXiWhittaker}
 \breve\Theta_s(\xi)=\Omega_\xi\;\chi(\sigma_\cfrk)\,\epsilon_\pfrk(\cfrk)^{-j}\;\Theta_s(\xi),\qquad\Omega_\xi\coloneq\sum_{i=0}^{m_0-1}\varrho_\xi^{\,i}\,\Frob_p^i(C_j),
\end{equation}
where $\varrho_\xi\coloneq\chi(\sigma_{\pfrkbar})\,\epsilon_\pfrk(\pfrkbar)^{-j}$.
Since $\varrho_\xi^{m_0}=\lambda^{-j}$, the terms of the sum which defines $\Omega_\xi$ are periodic of period $m_0$ in $i$, and $\Frob_p(\Omega_\xi)=\varrho_\xi^{-1}\,\Omega_\xi$: the element $\Omega_\xi$ is a period of the unramified character of Remark~\ref{rmqHigherWeightUnramifiedTwist}.
It is a unit of $\Ocal\otimes_{\Zp}\breve\Z_p$.

\begin{coro}\label{corHigherWeightEulerClasses}
Let $s\geq r$.
Then
\[
 \exp^*\bigl(\Res_{K_s}z^{\crit}(\xi)\bigr)=\frac{1}{N_{\mathrm{hyb}}\,p^s\,j!}\;(\pi_s^{\mathrm{tame}})_*\bigl(E^{\aux}\cdot\breve\Theta_s(\xi)\bigr)
\]
in $M_k(X_{M,s})\otimes_{\Qp}\breve K_s$, after extension of scalars to $\Ocal$.
\end{coro}
\begin{proof}
The group $G_s$ acts on the classes by translation of the ideal $\cfrk$ (\emph{cf.} Lemma~\PartIref{lemGaloisInvariance}), and the twist by $\epsilon_\pfrk^{-j}$ of Definition~\ref{defnDeformedEulerSystem} gives the factors $\epsilon_\pfrk(\afrk)^{j}$.
The proof of the formula \eqref{eqnHigherWeightEqualLevels} applies to every tame component $b$ and to every translate.
The formula follows by linearity and by Lemma~\ref{lemHigherWeightLocalEulerClass}; we leave to the reader the verification that the component of the Euler system is the claimed one, which is the same as in weight two.
\end{proof}

        \subsection{Relation to \texorpdfstring{$L$}{L}-values}\label{ssCriticalLValues}
We project the dual exponential of Theorem~\ref{thmCriticalERLHigherWeight} onto the component of an eigenform $f$ of weight $k$ and of a Hecke character $\xi$ of infinity type $(j,0)$, and we relate it to the value at $s=k-1-j$ of the $L$-function of $f$ over $\Kcal$ twisted by $\xi^{-1}$, with $k$ and $j$ as in \eqref{eqnHigherWeightParameters}; in weight two, this is the central value $L(f_{/\Kcal},\chi^{-1},1)$.
We do not compute the local factors at the bad primes: as in the work of Kato \cite[Theorems~6.6, 9.7 and~13.5]{katoPadicHodgeThoery2004}, we use the freedom in the choice of the auxiliary level and of the projection to $f$ to make them non-zero, under a mild condition at $p$. This condition is for example automatic in weight two.

\subsubsection{The eigenform and the test vectors}\label{subsecCriticalTestVectors}
Let $f^\circ$ be a newform of weight $k$, level $N_f$ and nebentype $\epsilon_f$, such that $N_f$ divides $Mp^s$, and let $L$ be a finite extension of $\Qp$ which contains $\Ocal$ and the Hecke field of $f^\circ$; we enlarge it when necessary.
Let $V$ be the quotient of $\Hrm^1_{\et}(Y_1(N_f)_{\Qbar},\Sym^{k-2}\Hscr_{\et})\otimes_{\Qp}L$ on which $T'_\ell$ acts by $a_\ell(f^\circ)$ for all primes $\ell\nmid N_fp$, and let $V_f$ be the subspace on which $T_\ell$ acts by the same eigenvalues.
We put $\rho_f\coloneq V(k-1)$, and Poincar\'e duality gives $\rho_f\simeq V_f^\vee$.
The largest quotient of $T_{k,s}\otimes_{\Zp}L$ on which $T'_\ell$ acts by $a_\ell(f^\circ)$ for all $\ell\nmid Mp$ is a direct sum of copies of $\rho_f$, and we fix a basis $\omega_f$ of the line $\Fil^0\DdR(\rho_f(-j))$.

Let $\langle\,,\rangle$ be the Petersson product, linear in the first variable and normalized as in Proposition~\PartIref{propGlobalRankinSelbergIntegral}.
A \emph{test vector} is a cusp form $f^\flat$ of weight $k$ on $X_{M,s}$ such that the linear form $\lambda_{f^\flat}(g)\coloneq\langle g,f^\flat\rangle/\langle f^\circ,f^\circ\rangle$ on $M_k(X_{M,s})\otimes\C$ factors through the quotient on which $T'_\ell$ acts by $a_\ell(f^\circ)$ for all $\ell\nmid Mp$.
By strong multiplicity one, the test vectors are the vectors of level $Mp^s$ of the automorphic representation attached to $f^\circ$, that is, its vectors which are cusp forms of weight $k$ on $X_{M,s}$; we denote this representation by $\pi_f$ in its unitary normalization, and we write $S_{M,s}(f)$ for the space of the test vectors.
A test vector is \emph{algebraic} if $\lambda_{f^\flat}$ takes algebraic values on the forms with algebraic $q$-expansion; such vectors span $S_{M,s}(f)$.
By the usual comparison theorem, for every algebraic test vector $f^\flat$ there is, after enlarging $L$, a unique map $e_{f^\flat}:T_{k,s}\otimes_{\Zp}L\to\rho_f$ which is equivariant for $G_\Q$ and which induces the map $g\mapsto\lambda_{f^\flat}(g)\,\omega_f$ on $\Fil^0\DdR$, the algebraic numbers being embedded by $\iota_\infty$ and $\iota_p$; we call it the \emph{projection to $\rho_f$} attached to $f^\flat$.

\subsubsection{The classes}\label{subsecCriticalERLSetUp}
Let $\chi$, $\xi=\epsilon_\pfrk^{\,j}\chi$ and $z^{\crit}(\xi)$ be the characters and the class of Subsubsection~\ref{subsecHigherWeightEulerClasses}; recall that $r=\max(1,r_\chi)$, $H_r=\Kcal[\Nfrk\pfrk^r]$, $G_r=\Gal(H_r/\Kcal)$ and $k_0=\Kcal_\pfrk$.
For an algebraic test vector $f^\flat$, we define the class
\[
 \Zcal_{f,\xi}^{\crit}\coloneq e_{f^\flat}\bigl(z^{\crit}(\xi)\bigr)\in\Hrm^1(k_0,\rho_f\otimes\xi^{-1}),
\]
so that $\Res_{k_r/k_0}\Zcal_{f,\xi}^{\crit}=e_{f^\flat}\sum_{g\in G_r}\chi^{-1}(g)\,\loc_w(g^*z_r^{\crit})$.
It depends on the level $Mp^s$ and on $f^\flat$, which we omit from the notation.
By Proposition~\ref{propDeformedEulerSystem}, we may assume that $s\geq r$, and Corollary~\ref{corHigherWeightEulerClasses} then gives
\begin{equation}\label{eqnAuxiliaryEisensteinFactor}
 \exp^*\bigl(\Res_{K_s}\Zcal_{f,\xi}^{\crit}\bigr)=\frac{1}{N_{\mathrm{hyb}}\,p^s\,j!}\;\lambda_{f^\flat}\Bigl((\pi_s^{\mathrm{tame}})_*\bigl(E^{\aux}\cdot\breve\Theta_s(\xi)\bigr)\Bigr)\,\omega_f .
\end{equation}
Let $\Theta(\xi)\coloneq\sum_{\afrk}\xi(\afrk)\,q^{N(\afrk)}$ be the theta series of $\xi$, a newform of weight $j+1$ and nebentype $\epsilon_{\Theta(\xi)}$, and let $\pi_{\Theta(\xi)}$ be its automorphic representation.
We put $\Pi\coloneq\pi_f\times\widetilde\pi_{\Theta(\xi)}$, with Rankin--Selberg $L$-function $L(\Pi,s)=\prod_\ell L_\ell(\Pi,s)$ \cite[Theorem~14.8]{jacquet1972automorphic}, and we define
\begin{equation}\label{eqnCriticalLNormalization}
 L(f_{/\Kcal},\xi^{-1},s)\coloneq L\bigl(\Pi,s-\tfrac{k-1-j}2\bigr),\qquad L_\ell(f_{/\Kcal},\xi^{-1},s)\coloneq L_\ell\bigl(\Pi,s-\tfrac{k-1-j}2\bigr),
\end{equation}
which for $j=0$ is the normalization of Lemma~\PartIref{lemFactorizationEisensteinTheta}.
The critical values of $L(f_{/\Kcal},\xi^{-1},s)$ are at the integers $1\leq s\leq k-1-j$, and the functional equation exchanges $s$ and $k-j-s$.
As in weight two, the form $\Theta_s(\xi)$ of \eqref{eqnCriticalThetaXiWhittaker} belongs to $\pi_{\Theta(\xi)}$, and its Whittaker function $\prod_\ell W_{\Theta,\ell}$ is factorizable.
The function $W_{\Theta,\ell}$ is the normalized newvector for $\ell\neq p$, because the conductor of $\chi$ away from $p$ is $\Nfrk$, and $W_{\Theta,p}=W^{(s)}_{\Theta,p}$ is non-zero.

\subsubsection{Local factors and test vectors}\label{subsecTestDataCriticalERL}
We use the notation of Subsection~\PartIref{subsecLocalRSIntegral} for the local Rankin--Selberg integrals, with the Whittaker functions in the unitary normalization and for opposite additive characters. We write $u_0\coloneq\tfrac{k-3-j}2$.
For irreducible generic representations $\pi_1$ and $\pi_2$ of $\GL_2(\Q_\ell)$, with central characters $\epsilon_1$ and $\epsilon_2$, the integral over the centre unfolds (\emph{cf.} \PartIeqref{eqnRankinSelbergLocal}): for $\chi=(\epsilon_1\epsilon_2)^{-1}$ and $e_1\coloneq\begin{psmallmatrix}1\\0\end{psmallmatrix}$,
\begin{equation}\label{eqnCriticalUnfoldedLocalIntegral}
 \zfrk_\ell\bigl(f_{\phi,u;\chi},W_1,W_2\bigr)=\int_{\Nbf(\Q_\ell)\backslash\GL_2(\Q_\ell)}\phi\bigl(g^{-1}e_1\bigr)\,W_1(g)\,W_2(g)\,|\det g|_\ell^{-(1+u)}\,dg.
\end{equation}
Here $f_{\phi,u;\chi}$ is a section of an induced representation: it is the local test vector for the Eisenstein series, which depends on a choice of a Schwartz function $\phi: \Q_\ell^2 = \Q_\ell e_1 \oplus \Q_\ell e_2 \to \C$.

Let $\mathcal W_\ell(\widetilde\pi_f)$ be the Whittaker model of the contragredient of $\pi_{f,\ell}$ which contains the local components of the Whittaker functions of the complex conjugates of the test vectors, and let $W_\ell^\circ$ be its normalized spherical function for $\ell\nmid N_fp$.
Let $S$ be the set of the primes which divide $N_{\mathrm{hyb}}p$, and let $\chi_E\coloneq\epsilon_f\epsilon_{\Theta(\xi)}^{-1}$. For $\ell\in S$ and $W\in\mathcal W_\ell(\widetilde\pi_f)$, we put
\begin{equation}\label{eqnCriticalNormalizedLocalIntegral}
 \mathcal I_\ell(W)\coloneq\frac{\zfrk_\ell\bigl(f_{\phi_\ell,\,u_0;\,\chi_E},W,W_{\Theta,\ell}\bigr)}{L_\ell(f_{/\Kcal},\xi^{-1},k-1-j)},\qquad L_\ell(f_{/\Kcal},\xi^{-1},k-1-j)=L_\ell(\Pi,u_0+1),
\end{equation}
where $\phi_\ell$ is the function \eqref{eqnCriticalSchwartzFunctions}, which for $\ell\neq p$ is the indicator function of a ball around $e_1$; the denominator is finite and non-zero, because the local components are tempered and $u_0+1>0$.
Let $\mathcal I_S$ be the linear form on $\bigotimes_{\ell\in S}\mathcal W_\ell(\widetilde\pi_f)$ such that $\mathcal I_S(\otimes_\ell W_\ell)=\prod_{\ell\in S}\mathcal I_\ell(W_\ell)$.
For a test vector $f^\flat$, we write $\mathcal I_S(f^\flat)$ for its value at the component at $S$ of the Whittaker function of the complex conjugate of $f^\flat$, whose components outside $S$ are the functions $W_\ell^\circ$.
\begin{lemm}[Kirillov test vectors]\label{lemStabilizedNorm}
Let $\pi_1$ and $\pi_2$ be irreducible generic representations of $\GL_2(\Q_\ell)$, let $W_2$ be a non-zero element of the Whittaker model of $\pi_2$, and let $e$ be a non-zero vector of $\Q_\ell^2$.
There are: an element $W_1$ of the Whittaker model of $\pi_1$, a neighbourhood $\mathcal N$ of $e$, and elements $c\in\C^\times$ and $d_0\in\Q_\ell^\times$ such that, for every compact open subset $C$ of $\mathcal N$ and every $u\in\C$,
\[
 \zfrk_\ell\bigl(f_{\mathbf 1_C,u;\chi},W_1,W_2\bigr)=c\,\vol(C)\,|d_0|_\ell^{-u}.
\]
\end{lemm}
\begin{proof}
The map $g\mapsto g^{-1}e_1$ identifies the quotient of $\GL_2(\Q_\ell)$ by the group of the matrices $\begin{psmallmatrix}1&b\\0&d\end{psmallmatrix}$ with $\Q_\ell^2\setminus\{0\}$.
Let $y\mapsto g_y$ be a continuous section of this map with values in $\SL_2(\Q_\ell)$, on a neighbourhood of $e$.
Above this neighbourhood, the elements of $\Nbf(\Q_\ell)\backslash\GL_2(\Q_\ell)$ are the classes of the matrices $\diag(1,d)\,g_y$, with $d\in\Q_\ell^\times$, and the invariant measure is $|d|_\ell\,d^\times d\,dy$.
In the Kirillov model, the restriction of the Whittaker functions to the diagonal matrices is injective, and its image contains the locally constant functions with compact support on $\Q_\ell^\times$ \cite[\S2]{jacquetLanglands1970}.
Therefore, the function $d\mapsto W_2(\diag(1,d)\,g_e)$ is equal to a constant $c_2\neq0$ on a compact open subset $A=d_0(1+\ell^n\Z_\ell)$, and there is a function $W_1$ such that $W_1(\diag(1,d)\,g_e)=\mathbf 1_A(d)$.
The functions $W_1$ and $W_2$ are invariant under right translation by an open subgroup, which contains $g_e^{-1}g_y$ for $y$ in a neighbourhood $\mathcal N$ of $e$.
For $C\subseteq\mathcal N$, the integral \eqref{eqnCriticalUnfoldedLocalIntegral} is therefore the integral of $c_2\,|d|_\ell^{-u}\,d^\times d\,dy$ over $A\times C$, which is $c_2\,\vol(A)\,\vol(C)\,|d_0|_\ell^{-u}$.
\end{proof}
\paragraph{\emph{The dual vector.}}
Assume that $v_\ell(M)\geq v_\ell(N)$ for every prime $\ell\mid M$, so that the level groups of $X_{M,s}$ and of $X^1(N_{\mathrm{hyb}})_s$ have the same component $U_\ell$ at the primes $\ell\mid Mp$.
The functions $\phi_\ell$ and $W_{\Theta,\ell}$ are invariant under $U_\ell$, and the integral \eqref{eqnCriticalUnfoldedLocalIntegral} is invariant under the simultaneous right translation of its three arguments by an element of $\GL_2(\Z_\ell)$; therefore $\mathcal I_\ell(W)=\mathcal I_\ell(e_{U_\ell}W)$, where $e_{U_\ell}$ is the averaging operator over $U_\ell$.
For a family $W=(W_\ell)_{\ell\mid Mp}$ of functions $W_\ell\in\mathcal W_\ell(\widetilde\pi_f)$, the \emph{dual vector} of $W$ is the test vector $f^\flat_W\in S_{M,s}(f)$ such that the Whittaker function of its complex conjugate is the product of the functions $e_{U_\ell}W_\ell$ for $\ell\mid Mp$ and $W_\ell^\circ$ for $\ell\nmid Mp$.
It satisfies $\mathcal I_S(f^\flat_W)=\prod_{\ell\in S}\mathcal I_\ell(W_\ell)$, with $W_\ell\coloneq W_\ell^\circ$ for $\ell\in S$ and $\ell\nmid Mp$, and the construction makes no hypothesis on the level, on the nebentype or on the local components of the eigenform.

We consider the following condition on the Euler factor at $p$ of the $L$-function $L(f_{/\Kcal},\xi^{-1},s)$, which is the product of its Euler factors at $\pfrk$ and at $\pfrkbar$:
\begin{equation}\tag{Reg}\label{hypCriticalReg}
 \text{the Euler factor }L_p(f_{/\Kcal},\xi^{-1},s)\text{ has no pole at }s=1 .
\end{equation}
Since $\pi_{\Theta(\xi),p}$ is a principal series and the local components are tempered, the poles of $L_p(f_{/\Kcal},\xi^{-1},s)$ lie on the line $\Re(s)=\tfrac{k-1-j}2$ if $\pi_{f,p}$ is a principal series and on the line $\Re(s)=\tfrac{k-2-j}2$ if $\pi_{f,p}$ is a twist of the Steinberg representation, and $L_p(f_{/\Kcal},\xi^{-1},s)=1$ if $\pi_{f,p}$ is supercuspidal.
Therefore, \eqref{hypCriticalReg} holds if $j=k-2$, in particular in weight two, and if $j\leq k-5$; it can only fail if $j=k-3$, for a principal series, or if $j=k-4$, for a twist of the Steinberg representation.
\begin{lemm}[Non-vanishing of the local factors]\label{lemLocalFactorsNonzero}
Assume the condition \eqref{hypCriticalReg}.
If the integers $v_\ell(M)$, for the primes $\ell\mid M$, are large enough, and if $s$ is large enough for this $M$, then there is an algebraic test vector $f^\flat\in S_{M,s}(f)$ such that $\mathcal I_S(f^\flat)\neq0$.
\end{lemm}
\begin{proof}
The algebraic test vectors span $S_{M,s}(f)$.
By the construction of the dual vector, it therefore suffices to find, for every $\ell\in S$, a function $W_\ell\in\mathcal W_\ell(\widetilde\pi_f)$ such that $\mathcal I_\ell(W_\ell)\neq0$.
The argument is the classical one which shows that the local zeta integrals do not vanish identically \cite[\S14]{jacquet1972automorphic}.

\emph{The primes $\ell\mid N$, $\ell\nmid Mp$.}
Put $v\coloneq v_\ell(N)$.
The representation $\pi_{f,\ell}$ is unramified, the function $W_{\Theta,\ell}$ is the normalized newvector of $\pi_{\Theta(\xi),\ell}$, whose conductor is $\ell^v$, and $\phi_\ell=\mathbf 1_{(1+\ell^v\Z_\ell)\times\ell^v\Z_\ell}$ is the function $\Phi^v_\ell$ of Lemma~\PartIref{lemCalculationSmallCellSection}.
By Corollary~\PartIref{corCalculationNewVectoRankinSelberg},
\[
 \mathcal I_\ell(W_\ell^\circ)=\frac{\zfrk_\ell\bigl(f_{\phi_\ell,u_0;\chi_E},W_\ell^\circ,W_{\Theta,\ell}\bigr)}{L_\ell(\Pi,u_0+1)}=\vol\bigl(K^1(\ell^v)\bigr)\neq0 .
\]

\emph{The primes $\ell\mid M$.}
Put $v\coloneq v_\ell(M)=v_\ell(N_{\mathrm{hyb}})$, so that $\phi_\ell=\mathbf 1_{C_v}$ with $C_v\coloneq e_1+\ell^v\Z_\ell^2$.
The function $W_{\Theta,\ell}$ is non-zero, and it does not depend on $M$.
Lemma~\ref{lemStabilizedNorm}, applied to $(\pi_1,\pi_2)=(\widetilde\pi_{f,\ell},\pi_{\Theta(\xi),\ell})$, to $W_2=W_{\Theta,\ell}$ and to $e=e_1$, gives a function $W_\ell\in\mathcal W_\ell(\widetilde\pi_f)$, a neighbourhood $\mathcal N$ of $e_1$ and elements $c\in\C^\times$ and $d_0\in\Q_\ell^\times$ such that
\[
 \zfrk_\ell\bigl(f_{\phi_\ell,u_0;\chi_E},W_\ell,W_{\Theta,\ell}\bigr)=c\,\ell^{-2v}\,|d_0|_\ell^{-u_0}\neq0\qquad\text{as soon as }C_v\subseteq\mathcal N .
\]

\emph{The prime $p$.}
We fix $M$, and we put $n\coloneq s-r$ and $\delta\coloneq\diag(p^{-n},1)$.
Let $\rho$ denote the action of $\GL_2(\Qp)$ on the Whittaker functions by right translation.
Since $\Theta_s(\xi)(q)=c_{r,s}\,\Theta_r(\xi)(q^{p^n})$, we have $W^{(s)}_{\Theta,p}=c_1\,\rho(\delta)\,W^{(r)}_{\Theta,p}$ with $c_1\in\C^\times$.
By Definition~\PartIref{defnKatoEisSeries}, we have $\phi_p(x)=\ebf_p\bigl(x_1/N_{\mathrm{hyb}}p^s\bigr)\,\mathbf 1_{\Zp^2}(x)$, where $\ebf_p$ is the component at $p$ of the additive character and $x=\begin{psmallmatrix}x_1\\x_2\end{psmallmatrix}$, so that
\[
 \phi_p(\delta x)=p^{-n}\,\widehat{\mathbf 1_{B_s}}(x),\qquad B_s\coloneq\bigl(N_{\mathrm{hyb}}^{-1}p^{-(s+n)}+p^{-n}\Zp\bigr)\times\Zp .
\]
The change of variable $g\mapsto g\delta^{-1}$ in \eqref{eqnCriticalUnfoldedLocalIntegral} gives, for every $W\in\mathcal W_p(\widetilde\pi_f)$,
\begin{equation}\label{eqnCriticalLocalTranslationAtP}
 \zfrk_p\bigl(f_{\phi_p,u_0;\chi_E},W,W^{(s)}_{\Theta,p}\bigr)=c_1\,p^{\,nu_0}\,\zfrk_p\bigl(f_{\widehat{\mathbf 1_{B_s}},u_0;\chi_E},\rho(\delta^{-1})W,W^{(r)}_{\Theta,p}\bigr).
\end{equation}
For irreducible generic representations $\pi_1$ and $\pi_2$ of $\GL_2(\Qp)$ with central characters $\epsilon_1$ and $\epsilon_2$, and for $W_i$ in the Whittaker model of $\pi_i$, the function $\widetilde W_i(g)\coloneq\epsilon_i(\det g)^{-1}\,W_i(g)$ belongs to the Whittaker model of $\widetilde\pi_i$.
With this notation and with $\iota(x_1,x_2)\coloneq(x_2,-x_1)$, the local functional equation \cite[Theorem~14.7]{jacquet1972automorphic} reads
\begin{equation}\label{eqnCriticalLocalFunctionalEquation}
 \frac{\zfrk_p\bigl(f_{\widehat\phi,u;\chi},W_1,W_2\bigr)}{L_p(\widetilde\pi_1\times\widetilde\pi_2,u+1)}=\varepsilon\cdot\frac{\zfrk_p\bigl(f_{\phi\circ\iota,-1-u;\chi^{-1}},\widetilde W_1,\widetilde W_2\bigr)}{L_p(\pi_1\times\pi_2,-u)},
\end{equation}
where the constant $\varepsilon\in\C^\times$ only depends on $u$, on $\pi_1$, on $\pi_2$ and on the additive character.
We apply it to $(\pi_1,\pi_2)=(\widetilde\pi_{f,p},\pi_{\Theta(\xi),p})$, to $u=u_0$ and to $\phi=\mathbf 1_{B_s}$, for which
\[
 (\mathbf 1_{B_s}\circ\iota)(x)=\mathbf 1_{C_s}\bigl(p^{s+n}x\bigr),\qquad C_s\coloneq p^{s+n}\Zp\times\bigl(N_{\mathrm{hyb}}^{-1}+p^s\Zp\bigr).
\]
The set $C_s$ is a ball around the vector $e\coloneq N_{\mathrm{hyb}}^{-1}\begin{psmallmatrix}0\\1\end{psmallmatrix}$, of volume $p^{-2s-n}$.
The substitution $g\mapsto ag$ in \eqref{eqnCriticalUnfoldedLocalIntegral}, for $a\in\Qp^\times$, gives
\[
 \zfrk_p\bigl(f_{\phi(a\,\cdot\,),u;\chi},W_1,W_2\bigr)=(\epsilon_1\epsilon_2)(a)\,|a|_p^{-2(1+u)}\,\zfrk_p\bigl(f_{\phi,u;\chi},W_1,W_2\bigr).
\]
Lemma~\ref{lemStabilizedNorm}, applied to $(\pi_{f,p},\widetilde\pi_{\Theta(\xi),p})$, to the function $\widetilde W^{(r)}_{\Theta,p}$ and to the vector $e$, gives a function $W'$ in the Whittaker model of $\pi_{f,p}$, a neighbourhood $\mathcal N$ of $e$ and elements $c\in\C^\times$ and $d_0\in\Qp^\times$, all independent of $s$, such that
\[
 \zfrk_p\bigl(f_{\mathbf 1_{C_s},-1-u_0;\chi_E^{-1}},W',\widetilde W^{(r)}_{\Theta,p}\bigr)=c\,p^{-2s-n}\,|d_0|_p^{1+u_0}\qquad\text{as soon as }C_s\subseteq\mathcal N .
\]
Let $W_1\in\mathcal W_p(\widetilde\pi_f)$ be the function such that $\widetilde W_1=W'$, and put $W_p\coloneq\rho(\delta)\,W_1$.
By \eqref{eqnCriticalLocalTranslationAtP} and \eqref{eqnCriticalLocalFunctionalEquation}, there is a constant $c_2\in\C^\times$ such that, for $s$ large enough,
\[
 \mathcal I_p(W_p)=c_2\cdot\frac{c\,p^{-2s-n}\,|d_0|_p^{1+u_0}}{L_p(\widetilde\Pi,-u_0)}.
\]
The denominator is the complex conjugate of $L_p(\Pi,-u_0)$, that is, of the value $L_p(f_{/\Kcal},\xi^{-1},1)$, which is finite by \eqref{hypCriticalReg}.
Therefore, $\mathcal I_p(W_p)\neq0$.
\end{proof}

\subsubsection{The explicit reciprocity law and \texorpdfstring{$L$}{L}-values}\label{subsecCriticalCentralValues}
We put
\[
 \mathfrak s_{c_\circ,\cfrk}(\xi)\coloneq\bigl(c_\circ^2-c_\circ^{\,j+3-k}\,(\epsilon_f^{-1}\epsilon_{\Theta(\xi)})(c_\circ)\bigr)\,\chi(\sigma_\cfrk)\,\epsilon_\pfrk(\cfrk)^{-j},
\]
which is non-zero because $c_\circ>1$.
\begin{theo}\label{thm_ERL_L_value}
Let $f^\flat\in S_{M,s}(f)$ be an algebraic test vector, with $s\geq\max(1,r_\chi)$, and let $\Zcal_{f,\xi}^{\crit}$ be the corresponding class, for $\xi=\epsilon_\pfrk^{\,j}\chi$ as in Subsubsection~\ref{subsecCriticalERLSetUp}.
Then
\[
\begin{aligned}
 &\exp^*_{\rho_f\otimes\xi^{-1},K_s}\bigl(\Res_{K_s}\Zcal_{f,\xi}^{\crit}\bigr)\\
 &\qquad{}=\Omega_\xi\cdot\frac{C_\infty\;\mathfrak s_{c_\circ,\cfrk}(\xi)}{N_{\mathrm{hyb}}\,p^s\,j!\;\langle f^\circ,f^\circ\rangle}\;\mathcal I_S(f^\flat)\;L(f_{/\Kcal},\xi^{-1},k-1-j)\cdot\omega_f
\end{aligned}
\]
in $\Fil^0\DdR(\rho_f(-j))\otimes_{\Qp}\breve K_s$, where $\Omega_\xi$ is the unit of \eqref{eqnCriticalThetaXiWhittaker}, $C_\infty$ is a non-zero constant which only depends on $k$, on $j$ and on the levels, and the product of the complex factors is an algebraic number, viewed in $L$ by means of $\iota_p$.
Under the condition \eqref{hypCriticalReg}, the level $Mp^s$ and the test vector $f^\flat$ can be chosen such that $\mathcal I_S(f^\flat)\neq0$.
\end{theo}
\begin{proof}
By \eqref{eqnAuxiliaryEisensteinFactor} and \eqref{eqnCriticalThetaXiWhittaker}, the left-hand side is the product of $\Omega_\xi\,\chi(\sigma_\cfrk)\,\epsilon_\pfrk(\cfrk)^{-j}$, of $(N_{\mathrm{hyb}}p^sj!)^{-1}\,\omega_f$ and of the value of $\lambda_{f^\flat}$ at the trace of the product $E^{\aux}\cdot\Theta_s(\xi)$, whose $q$-expansion is algebraic; the trace is the adjoint of the pull-back of $f^\flat$.
We apply Proposition~\PartIref{propGlobalRankinSelbergIntegral} and Lemma~\PartIref{lemFactorizationOfGlobalIntegral} to the forms $f^\flat$ and $\Theta_s(\xi)$, of weights $k$ and $j+1$, and to the Eisenstein series of weight $k-1-j$ of the function \eqref{eqnCriticalSchwartzFunctions}, together with Lemma~\PartIref{lemFactorizationEisensteinTheta}, whose proof applies in every weight, when $\Theta(\xi)$ is not cuspidal.
The local pair is $(\widetilde\pi_f,\pi_{\Theta(\xi)})$, the character of the section is $\chi_E$, its parameter is $u_0$, and $L(\Pi,u_0+1)=L(f_{/\Kcal},\xi^{-1},k-1-j)$.
The translate by $c_\circ$ of the Schwartz function acts on the integral by the scalar $(\epsilon_f^{-1}\epsilon_{\Theta(\xi)})(c_\circ)$, which gives the first factor of $\mathfrak s_{c_\circ,\cfrk}(\xi)$.
At the primes $\ell\notin S$, the Godement section gives the Euler factor $L_\ell(f_{/\Kcal},\xi^{-1},k-1-j)$ by Corollary~\PartIref{corCalculationNewVectoRankinSelberg}, and the product of the local integrals at the primes of $S$ is $\mathcal I_S(f^\flat)\prod_{\ell\in S}L_\ell(f_{/\Kcal},\xi^{-1},k-1-j)$.
The last assertion is Lemma~\ref{lemLocalFactorsNonzero}.
\end{proof}
\begin{coro}\label{corCriticalNonVanishing}
Assume the condition \eqref{hypCriticalReg}, and let the level $Mp^s$ and the test vector $f^\flat$ be such that $\mathcal I_S(f^\flat)\neq0$.
Then $\exp^*\bigl(\Zcal_{f,\xi}^{\crit}\bigr)\neq0$ if and only if $L(f_{/\Kcal},\xi^{-1},k-1-j)\neq0$, and if and only if $L(f_{/\Kcal},\xi^{-1},1)\neq0$.
These conditions hold if $j\leq k-3$.
In weight two, $\exp^*\bigl(\Zcal_{f,\chi}^{\crit}\bigr)\neq0$ if and only if $L(f_{/\Kcal},\chi^{-1},1)\neq0$.
\end{coro}
\begin{proof}
The dual exponential commutes with the restriction to $K_s$, which is injective on the de Rham side, and $\Omega_\xi$ is a unit; this gives the first equivalence.
The functional equation relates $L(f_{/\Kcal},\xi^{-1},s)$ to the complex conjugate of $L(f_{/\Kcal},\xi^{-1},k-j-\bar s)$, and the archimedean factors are finite and non-zero at the critical integers $k-1-j$ and $1$; this gives the second one.
If $j\leq k-4$, the integer $k-1-j$ lies in the domain of absolute convergence of the Euler product of $L(f_{/\Kcal},\xi^{-1},s)$.
If $j=k-3$, we have $L(f_{/\Kcal},\xi^{-1},2)=L(\Pi,1)\neq0$ by the theorem of Jacquet and Shalika \cite{jacquetShalika1976}, applied to the unitary twist of the base change of $\pi_f$ to $\GL_2(\Abb_\Kcal)$ \cite{langlandsBaseChange1980}, which is cuspidal unless $f^\circ$ has complex multiplication by $\Kcal$; in that case $L(\Pi,s)$ is a product of two $L$-functions of unitary Hecke characters, which do not vanish at $s=1$.
\end{proof}
\begin{rema}\label{rmqCriticalKatoComparison}
(i) The projection $e_{f^\flat}$ commutes with the Hecke operators prime to $Mp$.

(ii) The condition \eqref{hypCriticalReg} cannot be removed for the classes $\Zcal^{\crit}_{f,\xi}$: if the Euler factor at $\pfrk$ of $L(f_{/\Kcal},\xi^{-1},s)$ has a pole at $s=1$, the dual exponential vanishes on the whole of $\Hrm^1(\Kcal_\pfrk,\rho_f\otimes\xi^{-1})$, by the fundamental exact sequence of Bloch and Kato \cite[Corollary~3.8.4]{blochLFunctionsTamagawaNumbers1990}.
One then has to use the classes attached to the other end of the critical strip, as in \cite[\S14.13]{katoPadicHodgeThoery2004}: these are the reflected classes of Subsection~\ref{subsecReflected}.
\end{rema}

\subsection{The reflected classes}\label{subsecReflected}
Let $j\leq k-3$.
In this section we study ``reflected'' Euler system classes. The existence of these classes is based on an idea of Kato \cite{katoPadicHodgeThoery2004}. Informally, they are arithmetic versions of the functional equation of the $L$-function, inherited from the functional equation of the Eisenstein series.

\subsubsection{Mixed moments}\label{subsecMixedMoments}
The matrices of the level group of $Y^1(M)_s$ are congruent to $\begin{psmallmatrix}1&0\\0&*\end{psmallmatrix}$ modulo $p^s$, and $\det\Hscr_{\Zp}=\Zp(1)$.
Therefore, the class modulo $p^s$ of $\mathbf e_2\otimes(\mathbf e_1\wedge\mathbf e_2)^{\otimes-1}$, for the basis $\mathbf e_1=(1,0)$, $\mathbf e_2=(0,1)$, is a section $\mathbf e'_{2,s}$ of $(\Hscr_{\Zp}/p^s)(-1)$ over $Y^1(M)_s$, defined over $\Q$.
The \emph{mixed moment map} $\mom^{j,k-2-j}_s$, with values in $T_{k,s}(j+2-k)$, is the map \eqref{eqnMomentMap} of degree $k-2$ with the product $\mathbf e_{1,s'}^{[j]}\cdot\mathbf e_{2,s'}'^{\,[k-2-j]}$ in $\TSym^\bullet$ \cite[\S2.2]{kingsRankinEisensteinClassesExplicit2017} in place of $\mathbf e_{1,s'}^{[k-2]}$; it is equivariant for $G_\Q$ and compatible with the traces.
An isogeny of degree $D$ prime to $p$ multiplies the Weil pairing by $D$, and therefore maps $\mathbf e'_{2,s'}$ to $D$ times the corresponding section.
For the Hecke polynomial of Proposition~\ref{propDeformedEulerSystem} at a prime $\qfrk\nmid Mp$ of norm $Q$, we deduce that $\mom^{j,k-2-j}_s\circ P_\qfrk(X)=P_\qfrk\bigl(Q^{\,j+2-k}X\bigr)\circ\mom^{j,k-2-j}_s$.

\subsubsection{The reflected classes}\label{subsecReflectedClasses}
The Eisenstein factor of Part~I is not adapted to the mixed moments: at the primes $\ell\mid N_{\mathrm{hyb}}$, the Schwartz functions \eqref{eqnCriticalSchwartzFunctions} become the functions $\mathbf 1_{\Z_\ell\times(u+\ell^v\Z_\ell)}$, with $u\in\Z_\ell^\times$, and the integrals \eqref{eqnCriticalUnfoldedLocalIntegral} can vanish for every test vector, for example if $\pi_{f,\ell}$ is supercuspidal and $\ell\nmid N_\Theta$.
We therefore use the following variant, which is closer to the zeta elements $\{{}_cg_{1/M,0},{}_dg_{0,1/N}\}$ of Kato \cite[\S2.2]{katoPadicHodgeThoery2004}.
\begin{rema}[The Eisenstein factor of Kato]\label{rmqKatoVariant}
(i) \emph{Levels.}
We take $M$ divisible by $N_\Theta$, so that $N_{\mathrm{hyb}}=M$, and $\Nfrk$ only prime to $pc_\circ$, as the base level in Theorem~\PartIref{thmEulerSystemAtPfrk}(i).
The curve $Y^1(M)_s$ is replaced by $Y(U_s)$, where $U_s\subset\GL_2(\hat\Z)$ is the group of the matrices congruent to $\begin{psmallmatrix}1&0\\0&*\end{psmallmatrix}$ modulo $Mp^s$; we keep the notation $T_{k,s}$, $S_{M,s}(f)$ and $e_{f^\flat}$.

(ii) \emph{The Eisenstein factor.}
In place of the classes ${}_{c_\circ}G^{\et}_{Mp^m}(1,0;1)$ and ${}_{c_\circ}H^{\et}_{Mp^m}(1,0;1)$, we use the class ${}_{c_\circ}F^{\et}(1/Mp^m,0)=-\partial_{\Kum}\bigl({}_{c_\circ}g_{1/Mp^m,0}\bigr)$ of Subsubsection~\ref{subsecRecalledEisensteinClasses}, without the degeneracy map $\tau\mapsto M\tau$ of \eqref{eqnRecallGIsKummer} and without the Fourier combination \PartIeqref{eqnTameAuxiliaryFourierCombination} at the primes dividing $M$; the hybrid class \eqref{eqnRecallHybrid} is formed on $S(U_m)$ and pushed forward to $S(U_s)$. For the classes of conductor $\Nfrk\mfrk\pfrk^r$, the components of the Eisenstein factor at the primes which divide $N_{\Kcal/\Q}(\mfrk)$ are those of Part~I.

(iii) \emph{The proofs of Part~I.}
The compatibility for the traces in $s$ (\emph{cf.} Proposition~\PartIref{propTraceCompatibleHybrid}) and the norm relations at $\pfrk$ only involve the components at $p$ of the level groups, which are unchanged; the norm relation at a prime above $q\nmid Mpc_\circ$ only uses the component at $q$ of the Eisenstein class, which is unchanged, and its equivariance under $\GL_2(\Q_q)$ (\emph{cf.} Proposition~\PartIref{propDistributionRelationF}).
In the same way, the norm relations of the zeta elements of Kato only involve the primes at which the levels vary \cite[Lemma~1.7, Propositions~2.3 and~2.4]{katoPadicHodgeThoery2004}.
We obtain classes $\prescript{\tau}{\cfrk,c_\circ}{\Zscr}'_{\Nfrk\mfrk\pfrk^r,Mp^s}$ with the properties (ii)--(iv) of Theorem~\PartIref{thmEulerSystemAtPfrk}.

(iv) \emph{The local computation.}
The parameter $q^{1/Mp^s}$ of the cusp $\infty$ of $X(U_s)$ is a root of order prime to $p$ of the parameter $q_s$ of $X^1(M)_s$, and the constructions and the proofs of Subsections~\ref{subsecCriticalMeasureClasses}--\ref{subsecHigherWeight} apply to the classes of (ii): the theta series are unchanged, the Eisenstein series at $q^M$ are replaced by the same series at $q$, there is no trace at the primes dividing $M$, and the constants are multiplied by non-zero rational numbers.

(v) \emph{Weight two and trivial character.}
If $j=k-3$ and $\epsilon_f=\epsilon_{\Theta(\xi)}$ (see Subsection~\ref{ssCriticalLValues} for the notation), the Eisenstein factor has weight two and trivial character, and the smoothing by $c_\circ$ kills it.
We then fix a prime $q_0\nmid6Mp$, a power $D$ of $q_0$ and elements $b_x\in\Ocal$, for $x\in(\Z/D\Z)^2$, with $\sum_xb_x=0$.
The groups $U_s$ are replaced by their subgroups of the matrices congruent to $1$ modulo $D$, and the class of (ii) by $-\sum_xb_x\,\partial_{\Kum}({}_Dg_{t_x})$, with $t_x\coloneq(1/Mp^m,0)+D^{-1}x$, where ${}_Dg_t$ is the pull-back by $t$ of the function ${}_D\theta_E$ of \cite[Proposition~1.3]{katoPadicHodgeThoery2004}.
Since ${}_Dg_t=g_t^{D^2}g_{Dt}^{-1}$ up to torsion \cite[\S1.4]{katoPadicHodgeThoery2004} and $Dt_x$ does not depend on $x$, this class is $-D^2\sum_xb_x\,\partial_{\Kum}(g_{t_x})$ after inverting $p$.
The functions ${}_D\theta_E$ are compatible with the isogenies of degree prime to $D$, so that (iii) and (iv) apply with ${}_D$ in place of ${}_{c_\circ}$, the prime $q_0$ being excluded from the norm relations.
The curves are no longer geometrically connected, but the matrices $\diag(1,d)$, for $d\in(\Z/D\Z)^\times$, permute their components and the units ${}_Dg_{t_x}$, and preserve the theta classes, so that the computation at the cusp $\infty$ applies to each component.
\end{rema}
\begin{defi}\label{defnReflectedClasses}
Let $r,s\geq1$.
The \emph{reflected class of weight $k$ and twist $j$} is the class
\[
  \prescript{\tau}{\cfrk,c_\circ}{\widetilde\Zscr}^{[k,j]}_{\Nfrk\pfrk^r,Mp^s}\coloneq\Tw_{\epsilon_\pfrk^{-1-j}}\Bigl(\bigl(\mom^{j,k-2-j}_s\,\prescript{\tau}{\cfrk,c_\circ}{\Zscr}'_{\Nfrk\pfrk^{r'},Mp^\infty}\bigr)_{r'\geq1}\Bigr)_r
\]
of $\Hrm^1\bigl(\Kcal[\Nfrk\pfrk^r],(T_{k,s}(j+2-k)\otimes_{\Zp}\Ocal)(\epsilon_\pfrk^{-j}\tau)\bigr)$, for the classes $\prescript{\tau}{\cfrk,c_\circ}{\Zscr}'$ of Remark~\ref{rmqKatoVariant}.
\end{defi}
As in Proposition~\ref{propDeformedEulerSystem}, the reflected classes are compatible for the traces $(\pi_{s\to s-1})_*$ and satisfy the norm relations of Theorem~\PartIref{thmEulerSystemAtPfrk} with the Euler factor $P_\qfrk\bigl(Q^{\,j+1-k}(\epsilon_\pfrk^{-j}\tau)(\Frob_\qfrk)\,X\bigr)$ at a prime $\qfrk$ of norm $Q$.

\subsubsection{The reciprocity law}\label{subsecReflectedERL}
Let $\widetilde\Zcal^{\crit}_{r,s;k,j}\in\Hrm^1\bigl(K_r,T_{k,s}(2-k)\bigr)$ be the classes \eqref{eqnHigherWeightLocalClassLevels} for the Eisenstein factor of Remark~\ref{rmqKatoVariant}(ii) and for the kernel $w^{[j]}\cdot v^{[k-2-j]}\otimes(\det(v,w)\,\zeta_{p^\infty})^{\otimes(1-k)}$ in \eqref{eqnHigherWeightMeasureTwist}, where $v\otimes(\det(v,w)\,\zeta_{p^\infty})^{\otimes-1}$ is the translate of $\mathbf e_2'$.
As in Proposition~\ref{propMomentSouleTwist} and Lemma~\ref{lemHigherWeightLocalEulerClass}, the localization at $\pfrk$ of the reflected class which is attached to the hybrid classes is $\pr_1^*\,\widetilde\Zcal^{\crit}_{r,s;k,j}\cup\pr_2^*\,{}^{\cfrk'}\vartheta_{\pfrk}^{\et,-1}$.
With the series $E^{(k-1-j)}_{\alpha,\beta}$ of \cite[\S3]{katoPadicHodgeThoery2004}, we put ${}_{c_\circ}\widetilde E^{(k-1-j)}_{1/Mp^m}\coloneq c_\circ^2\,E^{(k-1-j)}_{1/Mp^m,0}-c_\circ^{\,k-1-j}\,E^{(k-1-j)}_{c_\circ/Mp^m,0}$.
For $f^\circ$, $\chi$ and $\xi=\epsilon_\pfrk^{\,j}\chi$ as in Subsection~\ref{ssCriticalLValues} and an algebraic test vector $f^\flat$ of level $U_s$, let $\widetilde\Zcal^{\crit}_{f,\xi}\in\Hrm^1\bigl(k_0,\rho_f\otimes\xi^{-1}(j+2-k)\bigr)$ be defined as the class $\Zcal^{\crit}_{f,\xi}$ of Subsubsection~\ref{subsecCriticalERLSetUp}, with the reflected classes of base level $\Nfrk$ and $\tau=1$ in place of the deformed classes.
\begin{theo}[Reciprocity law for the reflected classes]\label{thmReflectedERL}
Let $0\leq j\leq k-3$, let $r,s\geq1$ and $m=\max(r,s)$.

(i) With the notation of Theorem~\ref{thmCriticalERLHigherWeight}, there is a constant $C\in\Q^\times$ such that
\[
 \exp^*_{V_{k,k-2,s},K_r}\bigl(\widetilde\Zcal^{\crit}_{r,s;k,j}\bigr)=C\,(\pi_s^m)_*\Bigl({}_{c_\circ}\widetilde E^{(k-1-j)}_{1/Mp^m}(q)\cdot{}_{\cfrk}\breve\Theta^{(j+1)}_{\Nfrk\pfrk^r,m}(q)\Bigr).
\]

(ii) Without the condition \eqref{hypCriticalReg}, the level, the integer $c_\circ$, the data of Remark~\ref{rmqKatoVariant}(v) and the test vector $f^\flat$ can be chosen such that $\exp^*\bigl(\widetilde\Zcal^{\crit}_{f,\xi}\bigr)\neq0$.
\end{theo}
\begin{proof}
(i) By Remark~\ref{rmqKatoVariant}(iv), it suffices to indicate the modifications in the proof of Theorem~\ref{thmCriticalERLHigherWeight}.
Steps~1--4 apply to the representation $V_{k,k-2,s}$, that is, with $k-2$ in place of $j$ and with expansions up to the order $k-1$.
In Step~5, the identity \eqref{eqnHigherWeightBinomial} for $j=k-2$ holds for every vector $x$ in place of $w$, with $(x_1B-x_2A)^{k-2}\,q^A/(k-2)!$ on the right-hand side.
Since $w_1B-w_2A=\det(v,w)\,\eta$ and $v_1B-v_2A=-\det(v,w)\,\eta'$, polarization gives the residue $(-1)^{k-j}\,\eta^{\,j}\eta'^{\,k-2-j}\det(v,w)^{k-2}\,q^A/j!\,(k-2-j)!$ for the kernel $t^{1-k}\det(v,w)^{1-k}\binom{k-2}{j}\,w^{\,j}v^{\,k-2-j}$.
Therefore, a theta atom of frequency $\eta$ and an Eisenstein atom of frequency $\eta'$ contribute $\eta^{\,j}\eta'^{\,k-2-j}$ in place of $\eta^{\,j}w_1^{k-2-j}$.
In other words, the atoms of the Eisenstein measure are weighted by a power of their frequency, and no longer of their position.
By the $q$-expansions of \cite[\S3]{katoPadicHodgeThoery2004}, their sum is therefore a non-zero multiple of ${}_{c_\circ}\widetilde E^{(k-1-j)}_{1/Mp^m}$, in place of the series \eqref{eqnHigherWeightEisensteinKato}.
The atoms of frequency zero do not contribute, and the theta factor and Step~6 are unchanged.

(ii) By (i), the Eisenstein factor of the dual exponential is $c_\circ^2\,E^{(k-1-j)}(\widetilde\phi)-c_\circ^{\,k-1-j}\,E^{(k-1-j)}(\widetilde\phi^{\,c_\circ})$, in the notation of Subsubsection~\ref{subsecHigherWeightEulerClasses}, where $\widetilde\phi\coloneq\mathbf 1_{\hat\Z\times(1/Mp^s+\hat\Z)}$ is the function $\phi_{0,1/Mp^s}$ of Definition~\PartIref{defnKatoEisSeries} and $\widetilde\phi^{\,c_\circ}$ is its translate by $c_\circ$: the component at $p$ is an indicator function, and no longer a Fourier transform.
The proof of Theorem~\ref{thm_ERL_L_value} applies to every Schwartz function, with the same character $\chi_E$ and the same parameter $u_0$, and the translation by $c_\circ$ acts on the integral by $\chi_E(c_\circ)$.
Therefore, the dual exponential is the product of a non-zero constant, of $L(f_{/\Kcal},\xi^{-1},k-1-j)$, which is non-zero by the proof of Corollary~\ref{corCriticalNonVanishing}, of the local integrals \eqref{eqnCriticalNormalizedLocalIntegral} of the functions $\widetilde\phi_\ell$, for $\ell\mid Mp$, and of $\widetilde{\mathfrak s}\coloneq c_\circ^2-c_\circ^{\,k-1-j}\,\chi_E(c_\circ)$.

As in the proof of Lemma~\ref{lemLocalFactorsNonzero}, it suffices to find, for every $\ell\mid Mp$, a function $W_\ell\in\mathcal W_\ell(\widetilde\pi_f)$ with a non-zero local integral.
For $\ell\mid M$, the function $\widetilde\phi_\ell$ is, up to a homothety, the indicator function of the ball $e_2+\ell^v\Z_\ell^2$, with $e_2\coloneq\begin{psmallmatrix}0\\1\end{psmallmatrix}$ and $v\coloneq v_\ell(M)$; at $p$, the change of variable \eqref{eqnCriticalLocalTranslationAtP} replaces $\widetilde\phi_p$, up to a homothety, by the indicator function of the ball $C_s$ around $M^{-1}e_2$ of that proof.
Therefore, Lemma~\ref{lemStabilizedNorm}, applied to $W_{\Theta,\ell}$ and to $W^{(r)}_{\Theta,p}$, gives $W_\ell$ for $v_\ell(M)$ and $s$ large enough, without the local functional equation; the denominator $L_p(\Pi,u_0+1)$ is finite and non-zero.

If $k-1-j\geq3$, then $\widetilde{\mathfrak s}\neq0$, because $c_\circ>1$; if $k-1-j=2$ and $\epsilon_f\neq\epsilon_{\Theta(\xi)}$, we choose $c_\circ$ such that $\chi_E(c_\circ)\neq1$.
Let $k-1-j=2$ and $\epsilon_f=\epsilon_{\Theta(\xi)}$, so that $\widetilde{\mathfrak s}=0$ and $u_0=0$.
With the classes of Remark~\ref{rmqKatoVariant}(v), $\widetilde{\mathfrak s}$ is replaced by $D^2$ and the component of $\widetilde\phi$ at $q_0$ by the function $\sum_xb_x\,\mathbf 1_{D^{-1}(-x_2,x_1)+\Z_{q_0}^2}$, of integral zero.
Since the weights $k$ and $j+1$ are different, strong multiplicity one gives a prime $q_0\nmid6Mp$ such that $\pi_{f,q_0}\not\simeq\pi_{\Theta(\xi),q_0}$.
By Lemma~\ref{lemStabilizedNorm}, the integral \eqref{eqnCriticalUnfoldedLocalIntegral} at $q_0$ is non-zero for some $\phi$, $W_1$ and $W_2$.
If it vanished for all the $\phi$ of integral zero, it would be of the form $\bigl(\int\phi\bigr)\,B(W_1,W_2)$, with $B\neq0$, and $B$ would be an invariant pairing, because the simultaneous translation of $\phi$, $W_1$ and $W_2$ by an element $a$ of $\GL_2(\Q_{q_0})$ multiplies the integral, for $u=0$, and $\int\phi$ by $|\det a|_{q_0}$; this contradicts the choice of $q_0$.
Therefore, the integral is non-zero for some $\phi$ of integral zero, with $W_2=W_{\Theta,q_0}$, whose translates span the Whittaker model; after a homothety, $\phi$ is a combination, with algebraic coefficients $b_x$ of sum zero, of the indicator functions of the classes modulo a power $D$ of $q_0$, modulo which $W_1$ is invariant.
\end{proof}

\section{Arithmetic consequences}\label{secArithmeticApplications}

In this section we prove the conjecture of Bloch and Kato in analytic rank zero for the Rankin--Selberg motives of Subsection~\ref{ssCriticalLValues}, uniformly in the weight $k\geq2$.
After projection to an eigenform, the deformed classes of Subsection~\ref{subsecHigherWeight}, and the reflected classes of Subsection~\ref{subsecReflected}, form an Euler system in the sense of Rubin \cite{rubinEulerSystems2000}, whose classes are finite, in the sense of Bloch and Kato, at every place which does not lie above $\pfrk$ (\emph{cf.} Subsection~\ref{ss, zeta-ES}).
Such a system, if its base class is non-zero, kills the Selmer group of the Tate dual which is strict at $\pfrk$ (\emph{cf.} Subsection~\ref{ss, strict-Selmer}).
By the reciprocity law, the base class is not finite at $\pfrk$ when the $L$-value does not vanish, and the reflection principle of Kato \cite[\S14.13]{katoPadicHodgeThoery2004} then gives the vanishing of the Bloch--Kato Selmer groups of the representation and of its Tate dual (\emph{cf.} Subsection~\ref{ss, BK}).

Throughout this section, $k$ and $j$ are the integers of \eqref{eqnHigherWeightParameters}, $f^\circ$ is a newform of weight $k$ and level $N_f$, and $L$ and $\rho_f$ are as in Subsubsection~\ref{subsecCriticalTestVectors}; we write $\Ocal_L$ for the ring of integers of $L$.
Let $\xi$ be an algebraic Hecke character of $\Kcal$ of infinity type $(j,0)$, which we identify with its $p$-adic avatar $G_\Kcal\to L^\times$, and put
\begin{equation}\label{eqnArithmeticRepresentations}
 V_\xi\coloneq\rho_f|_{G_\Kcal}\otimes_LL(\xi^{-1}),\qquad V_\xi^\dagger\coloneq\Hom_L\bigl(V_\xi,L(1)\bigr).
\end{equation}
The representation $V_\xi^\dagger$ is the \emph{Tate dual} of $V_\xi$.
The Hodge--Tate weights of $V_\xi$ are $-j$ and $k-1-j$ at $\pfrk$, and $0$ and $k-1$ at $\pfrkbar$.
With the normalization \eqref{eqnCriticalLNormalization}, the conjecture of Bloch and Kato relates the Selmer groups of $V_\xi^\dagger$ and of $V_\xi$ to the values of $L(f_{/\Kcal},\xi^{-1},s)$ at the two ends $s=1$ and $s=k-1-j$ of the critical strip, which the functional equation exchanges.

We use freely the standard local conditions $\Hrm^1_{\rm f}\subseteq\Hrm^1_{\rm g}$ of Bloch and Kato \cite[\S3]{blochLFunctionsTamagawaNumbers1990}.
A class is \emph{finite}, respectively \emph{geometric}, if it belongs to $\Hrm^1_{\rm f}$, respectively to $\Hrm^1_{\rm g}$, and $\Hrm^1_{\rm s}$ denotes the singular quotient that is, the quotient of $\Hrm^1$ by $\Hrm^1_{\rm f}$.

\begin{rema}[The theorem of Momose and Ribet]\label{rmqMomoseRibet}
Assume that $f^\circ$ has no complex multiplication, and let $F$ be its Hecke field.
An \emph{inner twist} of $f^\circ$ is a pair $(\gamma,\chi_\gamma)$ of an automorphism $\gamma$ of $F$ and of a Dirichlet character $\chi_\gamma$ such that $\gamma(a_\ell)=\chi_\gamma(\ell)\,a_\ell$ for all but finitely many primes $\ell$, where $a_\ell$ is the eigenvalue of the Hecke operator $T_\ell$ on $f^\circ$.
The character $\chi_\gamma$ is determined by $\gamma$, because $f^\circ$ has no complex multiplication, and the automorphisms $\gamma$ which occur form an abelian subgroup $\Gamma_f$ of $\operatorname{Aut}(F)$ \cite[\S3]{Ribet85}, \cite[Definition~2.2.1]{loefflerImagesAdelicGalois2017}.
Let $F_0$ be the subfield of $F$ which is fixed by $\Gamma_f$, let $\lambda_0$ be the place of $F_0$ which is defined by $\iota_p$, and let $B$ be the quaternion algebra over $F_0$ which Momose attaches to $f^\circ$ \cite{Momose81}.
We put $\Dbf\coloneq B\otimes_{F_0}F_{0,\lambda_0}$, viewed in $\End_L(\rho_f)$, so that $\Dbf\otimes_{F_{0,\lambda_0}}L=\End_L(\rho_f)$; we write $\operatorname{Nrd}$ for its reduced norm, $\Dbf^1$ for the group of its elements of reduced norm one, and $\mathfrak{sl}_1(\Dbf)$ for the Lie algebra of $\Dbf^1$.
Let $G'$ be the intersection of the kernels of the characters $\chi_\gamma$, for $\gamma\in\Gamma_f$, viewed as characters of $G_\Q$; it is an open normal subgroup of $G_\Q$.
The theorem of Momose and Ribet \cite{Momose81,Ribet85}, in the form of \cite[Theorems~2.2.2 and~2.3.1]{loefflerImagesAdelicGalois2017}, states that
\[
 \rho_f(G')\ \text{is an open subgroup of}\ \bigl\{x\in\Dbf^\times\ :\ \operatorname{Nrd}(x)\in\Qp^\times\bigr\}.
\]
We will use this result in the following form.
Let $C$ be a closed normal subgroup of $G_\Kcal$ which is contained in $G_{\Kcal^{\mathrm{ab}}}$ and such that the group $G_\Kcal/C$ is solvable.
The characters $\chi_\gamma$ and $\det\rho_f$ are trivial on $C$, so that $\rho_f(C)\subseteq\Dbf^1$.
Moreover, $C$ contains the closure of a term of the derived series of $G'\cap G_\Kcal$, and the image of this closure is open in $\Dbf^1$, because the Lie algebra $\mathfrak{sl}_1(\Dbf)$ is perfect.
Therefore,
\begin{equation}\label{eqnImageLie}
 \rho_f(C)\ \text{is an open subgroup of}\ \Dbf^1,\qquad\mathfrak{sl}_1(\Dbf)\otimes_{F_{0,\lambda_0}}L=\mathfrak{sl}(\rho_f).
\end{equation}
\end{rema}

\subsection{The local conditions of the Euler system}\label{ss, zeta-ES}
In this subsection and in the next one, we assume that $\xi$ is unramified at $\pfrkbar$.
Therefore, $\xi=\epsilon_\pfrk^{\,j}\chi$, where $\chi$ is a character of finite order whose conductor is $\Nfrk\pfrk^{r_\chi}$ with $\Nfrk$ prime to $p$, and we use the notation of Subsubsections~\ref{subsecHigherWeightEulerClasses} and~\ref{subsecCriticalERLSetUp}.
In particular $r=\max(1,r_\chi)$, $N_{\mathrm{hyb}}=\operatorname{lcm}\bigl(M,\Delta_\Kcal N_{\Kcal/\Q}(\Nfrk)\bigr)$, and $f^\flat\in S_{M,s}(f)$ is a non-zero algebraic test vector, for a level $Mp^s$ such that $N_f$ divides $Mp^s$ and $s\geq r$.

\subsubsection{The Euler system}\label{ss, Rubin-ES}
The projection $e_{f^\flat}$ is surjective, because $\rho_f$ is irreducible.
Therefore, $T_f\coloneq e_{f^\flat}(T_{k,s}\otimes_{\Zp}\Ocal_L)$ is a lattice of $\rho_f$ which is stable under $G_\Q$, and we put
\[
 T_\xi\coloneq T_f\otimes_{\Ocal_L}\Ocal_L(\xi^{-1}),\qquad T_\xi^\dagger\coloneq\Hom_{\Ocal_L}\bigl(T_\xi,\Ocal_L(1)\bigr).
\]
Let $\Ncal$ be the product of $p$ and of the primes of $\Kcal$ which divide $N_{\mathrm{hyb}}\,c_\circ$ or occur in $\cfrk$, and let $\mathcal S^\natural$ be the set of the squarefree ideals of $\Kcal$ whose prime factors lie above pairwise distinct rational primes prime to $\Ncal$.
For $\mfrk\in\mathcal S^\natural$ and $n\geq r$, we consider the class
\begin{equation}\label{eqnArithmeticEulerClasses}
 c_{\mfrk,n}\coloneq e_{f^\flat}\Bigl(\prescript{\tau}{\cfrk,c_\circ}{\Zscr}^{[k,j]}_{\Nfrk\mfrk\pfrk^n,Mp^s}\Bigr)\in\Hrm^1\bigl(\Kcal[\Nfrk\mfrk\pfrk^n],T_\xi\bigr),
\end{equation}
the projection of the deformed class of Definition~\ref{defnDeformedEulerSystem}, for $\tau=1$ and for the Euler system of base level $\Nfrk$ of Theorem~\PartIref{thmEulerSystemAtPfrk}(i).
Following Rubin \cite{rubinEulerSystems2000}, for a field $\Kcal\subseteq\mathcal F\subseteq\Kcal[\Nfrk\mfrk\pfrk^n]$, let $\mfrk_{\mathcal F}$ be the product of the prime factors of $\mfrk$ which ramify in $\mathcal F$, so that $\mathcal F\subseteq\Kcal[\Nfrk\mfrk_{\mathcal F}\pfrk^n]$, and put
\[
 c_{\mathcal F}\coloneq\Cores_{\Kcal[\Nfrk\mfrk_{\mathcal F}\pfrk^n]/\mathcal F}\bigl(c_{\mfrk_{\mathcal F},n}\bigr)\in\Hrm^1(\mathcal F,T_\xi).
\]
\begin{theo}\label{thm, ES}
The classes $c_{\mathcal F}$ do not depend on $n$, and they form an Euler system for $T_\xi$ in the sense of \cite[Definition~2.1.1]{rubinEulerSystems2000}, indexed by $\mathcal S^\natural$: for $\mathcal F\subseteq\mathcal F'$,
\begin{equation}\label{eqnRubinES}
\begin{aligned}
 &\Cores_{\mathcal F'/\mathcal F}(c_{\mathcal F'})=\Bigl(\prod_{\qfrk\in\Sigma(\mathcal F'/\mathcal F)}P_{\qfrk,\xi}\bigl(\Frob_\qfrk^{-1}\bigr)\Bigr)\,c_{\mathcal F},\\
 &P_{\qfrk,\xi}(x)\coloneq\det\bigl(1-\Frob_\qfrk^{-1}x\mid T_\xi^\dagger\bigr),
\end{aligned}
\end{equation}
where $\Sigma(\mathcal F'/\mathcal F)$ is the set of the primes which ramify in $\mathcal F'$ and not in $\mathcal F$ and which do not divide $\Ncal\Nfrk$.
Moreover, the base class $c(\xi)\coloneq c_\Kcal\in\Hrm^1(\Kcal,T_\xi)$ satisfies $\loc_\pfrk c(\xi)=\Zcal^{\crit}_{f,\xi}$ in $\Hrm^1(\Kcal_\pfrk,V_\xi)$.
\end{theo}
\begin{proof}
This follows from the equivariance properties of the moment maps and of Soul\'e twisting.
Indeed, by Proposition~\ref{propDeformedEulerSystem}, the classes $c_{\mfrk,n}$ are compatible for the corestriction maps in $n$, and they satisfy the norm relations of Theorem~\PartIref{thmEulerSystemAtPfrk} with the Euler factor $P_\qfrk\bigl(Q^{-1}\epsilon_\pfrk^{-j}(\Frob_\qfrk)\,X\bigr)$ at a prime $\qfrk$ of norm $Q$, where $P_\qfrk$ is the Hecke polynomial of that proposition.
On the cohomology of $T_\xi$, on which the action of $\Frob_\qfrk$ is twisted by $\chi^{-1}(\Frob_\qfrk)$, this factor is $P_\qfrk\bigl(Q^{-1}\xi^{-1}(\Frob_\qfrk)\,X\bigr)$.
The projection $e_{f^\flat}$ commutes with the Hecke operators prime to $Mp$ (\emph{cf.} Remark~\ref{rmqCriticalKatoComparison}(i)), and by the relation of Eichler and Shimura it takes this polynomial to the polynomial $P_{\qfrk,\xi}(X)$ of \eqref{eqnRubinES}.
\end{proof}

\subsubsection{The local conditions}\label{ss, ES-inputs}
The Euler system of Theorem~\ref{thm, ES} has the following local property, which will be a key input to Subsection~\ref{ss, strict-Selmer}.
\begin{prop}\label{propZetaLocalConditionsOneVariable}
For every field $\mathcal F$ as in Theorem~\ref{thm, ES} and every finite place $w$ of $\mathcal F$ which does not lie above $\pfrk$, the class $\loc_w(c_{\mathcal F})$ is finite.
\end{prop}
Away from $p$ this is a general property of the universal norms.
At $\pfrkbar$ we show that the components of finite order of the classes are geometric, and that a geometric condition which holds at the points of finite order of an unramified family holds at every point.
\begin{lemm}[Geometric classes]\label{lemGeometricMomentClasses}
Let $\mfrk\in\mathcal S^\natural$, let $n\geq1$, and let $w$ be a place above $p$ of the field $H\coloneq\Kcal[\Nfrk\mfrk\pfrk^n]$.
The localization at $w$ of the class
\[
 \mom^{k-2}_s\bigl(\prescript{\tau}{\cfrk,c_\circ}{\Zscr}_{\Nfrk\mfrk\pfrk^n,Mp^\infty}\bigr)\in\Hrm^1\bigl(H,(T_{k,s}\otimes_{\Zp}\Ocal)(\epsilon_\pfrk\tau)\bigr)
\]
is geometric.
\end{lemm}
\begin{proof}
By Theorem~\PartIref{thmEulerSystemAtPfrk}(ii), the classes $\Zscr$ are linear combinations of restrictions of the Abel--Jacobi images of the hybrid classes \eqref{eqnRecallHybrid} of levels $\Nfrk'\pfrk^n$ and $Mp^t$, for the divisors $\Nfrk'$ of $\Nfrk\mfrk$, with a tame component $b$ in the Eisenstein factor.
The moment maps commute with these operations (\emph{cf.} Lemma~\ref{lemMomentMapProperties}), and $\AJ_{\et}$ commutes with the cup products by the sections $\mathbf e_{1,t}^{[k-2]}$ and with the traces, as in Proposition~\ref{propMomentSouleTwist}(i).
The section $\mathbf e_{1,t}$ is defined on the curve which carries the Eisenstein class of level $t$, and the absolute theta classes are compatible for the traces of the modular curves.
By the two Cartesian squares in the proof of Proposition~\PartIref{propTraceCompatibleHybrid} and the projection formula, the moment therefore falls on the Eisenstein factor: with $m\coloneq\max(n,s)$ and $N'\coloneq\operatorname{lcm}\bigl(M,\Delta_\Kcal N_{\Kcal/\Q}(\Nfrk')\bigr)$, the image under $\mom^{k-2}_s$ of the system of the hybrid classes is the push-forward to $S^1(M)_s$ of the class
\begin{equation}\label{eqnMomentOnEisensteinFactor}
 \prescript{\tau}{\cfrk}{\bm{\theta}}^{\abs}_{\Nfrk'\pfrk^n,m}\cup p_1^*\,\mom^{k-2}_m\Bigl(\bigl({}_{c_\circ}G^{\et}_{N'p^t}(1,0;b)\bigr)_{t\geq m}\Bigr).
\end{equation}
By \cite[Theorems~4.4.4 and~4.5.1]{kingsRankinEisensteinClassesExplicit2017}, the second factor is a combination of the \'etale realizations of the motivic Eisenstein classes of weight $k$ of Beilinson, which live on the fibre power of degree $k-2$ of the universal elliptic curve; the sheaf $\TSym^{k-2}\Hscr_{\Qp}$ is a direct factor of the cohomology of this fibre power.

We now invoke the syntomic cohomology of Nekov\'a\v{r} and Nizio\l, its period morphism to the \'etale cohomology, and the compatibility of the syntomic descent spectral sequence with the Hochschild--Serre spectral sequence \cite{nekovarSyntomicCohomologyAdic2016}.
The motivic classes have syntomic realizations, which lift their \'etale realizations.
The absolute theta class also has a syntomic lift.
Indeed, the Hecke projector of Theorem~\PartIref{thmAbsoluteTheta} kills the geometric cohomology of the surface $S$ of \eqref{eqnRecallSurfaces} outside the summand $\Hrm^1\otimes\Hrm^1$ in degree two, on which the syntomic descent identifies the syntomic cohomology with the space of the vectors $v$ of the geometric \'etale cohomology such that $v\otimes1$ is fixed by the Frobenius, is killed by the monodromy operator and lies in $\Fil^0$.
The geometric theta class is such a vector, because it is fixed by $G_{H_w}$ (\emph{cf.} Lemma~\PartIref{lemGaloisInvariance}).
Since the period morphism commutes with the cup products and with the push-forward maps, the push-forward of the class \eqref{eqnMomentOnEisensteinFactor} has a syntomic lift, and its Abel--Jacobi image belongs to the image of the semistable cohomology $\Hrm^1_{\st}$, which is contained in $\Hrm^1_{\rm g}$.
\end{proof}
\begin{lemm}[Unramified specialization]\label{lemUnramifiedTwistLocalCondition}
Let $F$ be a finite extension of $\Qp$, let $\Gamma$ be a group which is isomorphic to $\Zp$, and let $\Psi:G_F\to\Gamma$ be an unramified character with open image.
Let $\Lambda\coloneq\Ocal_L\llbracket\Gamma\rrbracket$, on which $G_F$ acts through $\Psi^{-1}$, let $T$ be a stable lattice in a de Rham representation $V$ of $G_F$ over $L$, and let $z\in\Hrm^1(F,T\otimes_{\Ocal_L}\Lambda)$.
For a continuous character $\eta$ of $\Gamma$ with values in a finite extension $L'$ of $L$, let $V(\eta)\coloneq V\otimes_LL'(\eta\circ\Psi)$, and let $z_\eta\in\Hrm^1(F,V(\eta))$ be the image of $z$ under the map $[\gamma]\mapsto\eta(\gamma)^{-1}$.
If $z_\eta$ is geometric for infinitely many characters $\eta$ of finite order, then $z_\eta$ is finite for every character $\eta$.
\end{lemm}
\begin{proof}
Let $F'$ be a finite extension of $F$ over which $V$ is semistable, and let $d\coloneq\dim_LV$.
The representations $V(\eta)$ are unramified twists of $V$.
Therefore, over $F'$, they are semistable, with the same Hodge--Tate weights as $V$ and the same rank, which we denote by $\varrho$, of the monodromy operator $N$.
Since the image of $\Psi$ is open, the Frobenius of $F'$ has infinite order in $\Gamma$, and the space $\Dcris\bigl(\Hom(V(\eta),L'(1))\bigr)^{\varphi=1}$ over $F'$ vanishes for all but finitely many characters $\eta$ of finite order.
Outside this finite set, the geometric classes over $F'$ are finite \cite[Proposition~3.8 and Corollary~3.8.4]{blochLFunctionsTamagawaNumbers1990}, so that there are infinitely many characters $\eta$ of finite order such that $z_\eta$ is finite over $F'$.

A cocycle which represents $z$ defines an extension $X$ of $\Lambda$ by $T\otimes_{\Ocal_L}\Lambda$, whose specialization $X_\eta$ at $\eta$ is the extension of $L'$ by $V(\eta)$ with $\operatorname{Ext}^1$ class $z_\eta$.
By \cite[Theorem~2.5.5]{kisinPotentiallySemistable2008}, the points $\eta$ of $\operatorname{Spec}\Lambda[1/p]$ at which $X_\eta$ is semistable over $F'$, with Hodge--Tate weights in a fixed interval, are the points of a closed subscheme $Z$, and the modules $\Dst(X_\eta)$ are the fibres of a projective module on $Z$ which is endowed with an operator $N$.
The condition that the rank of $N$ is at most $\varrho$ therefore defines a closed subscheme $Z'$ of $Z$.
If $z_\eta$ is finite over $F'$, then $X_\eta$ is semistable and the map $\Dcris(X_\eta)\to\Dcris(L')$ is surjective, so that the ranks of $N$ on $\Dst(X_\eta)$ and on $\Dst(V(\eta))$ are equal, so that the point $\eta$ belongs to $Z'$.
Therefore, $Z'$ contains infinitely many points.
A non-zero element of $\Lambda[1/p]\simeq\Ocal_L\llbracket X\rrbracket[1/p]$ has finitely many zeros, by the Weierstrass preparation theorem, and we obtain $Z'=\operatorname{Spec}\Lambda[1/p]$. It follows that the rank of $N$ on $\Dst(X_\eta)$ is always at most $\varrho$.

Let now $\eta$ be arbitrary.
Then $X_\eta$ is semistable over $F'$, and as we just showed the rank of $N$ on $\Dst(X_\eta)$ is at most $\varrho$.
On the other hand, $\Dst(V(\eta))$ is a submodule of $\Dst(X_\eta)$ which is stable under $N$ and on which $N$ has rank $\varrho$, and the rank of an endomorphism is at least the rank of its restriction to a stable submodule.
Therefore, $N$ has the same rank $\varrho$ on $\Dst(X_\eta)$ and on $\Dst(V(\eta))$.
Taking the kernels of $N$ in the exact sequence $0\to\Dst(V(\eta))\to\Dst(X_\eta)\to\Dst(L')\to0$, we see that the map $\Dcris(X_\eta)\to\Dcris(L')$ is surjective, as $\Dcris = \Dst^{N=0}$. We deduce that the class $z_\eta$ is finite over $F'$.
It is therefore finite over $F$.
Indeed, the restriction map from $\Hrm^1_{\rm s}(F,V(\eta))$ to $\Hrm^1_{\rm s}(F',V(\eta))$ is injective, because $\Hrm^1_{\rm f}$ is the kernel of the map to the cohomology of $V(\eta)\otimes_{\Qp}\Bcris$, on which the corestriction composed with the restriction is multiplication by $[F':F]$.
\end{proof}
\begin{proof}[Proof of Proposition~\ref{propZetaLocalConditionsOneVariable}]
Since the corestriction maps preserve the finite classes, we may assume that $\mathcal F$ is the field $H\coloneq\Kcal[\Nfrk\mfrk\pfrk^n]$, so that $c_{\mathcal F}=c_{\mfrk,n}$.
Let $\Gamma\coloneq\Gal(\Kcal[\Nfrk\mfrk\pfrk^\infty]/H)\simeq\Zp$.
By Proposition~\ref{propDeformedEulerSystem}, the class $c_{\mfrk,n}$ is a universal norm in this tower, in which no finite place of $H$ splits completely; away from $p$, it is therefore finite by \cite[Corollary~B.3.5]{rubinEulerSystems2000}.
At a place $w$ above $\pfrkbar$, we combine Lemmas~\ref{lemGeometricMomentClasses} and~\ref{lemUnramifiedTwistLocalCondition}.
By Shapiro's lemma, the projections to $f^\flat$ of the classes of Lemma~\ref{lemGeometricMomentClasses}, for $\tau=1$ and for the levels $n'\geq n$, define a class
\(
 y\in\Hrm^1\bigl(H,T_f(\epsilon_\pfrk)\otimes_{\Ocal_L}\Lambda\bigr),\) with \( \Lambda\coloneq\Ocal_L\llbracket\Gamma\rrbracket,
\)
whose specializations at the characters of finite order of $\Gamma$ are geometric at $w$, and whose specialization at $\epsilon_\pfrk^{-1-j}$ is $c_{\mfrk,n}$ (\emph{cf.} Definition~\ref{defnDeformedEulerSystem}).
The place $w$ is unramified in the tower, and the representation $\rho_f\otimes\epsilon_\pfrk$ is de Rham at $w$.
Therefore, Lemma~\ref{lemUnramifiedTwistLocalCondition}, applied to $F=H_w$ and to $z=\loc_w(y)$, shows that $\loc_w(c_{\mfrk,n})$ is finite.
\end{proof}

\subsubsection{The reflected Euler system}\label{ss, reflected-ES}
Let $j\leq k-3$, and let $\widetilde T_\xi\coloneq T_\xi(j+2-k)$.
With the modifications of Remark~\ref{rmqKatoVariant}, and with the lattice $T_f$ of an algebraic test vector $f^\flat$ of level $U_s$, the reflected classes of Definition~\ref{defnReflectedClasses}, for $\tau=1$, give classes $\widetilde c_{\mfrk,n}\coloneq e_{f^\flat}\bigl(\prescript{\tau}{\cfrk,c_\circ}{\widetilde\Zscr}^{[k,j]}_{\Nfrk\mfrk\pfrk^n,Mp^s}\bigr)$ in $\Hrm^1\bigl(\Kcal[\Nfrk\mfrk\pfrk^n],\widetilde T_\xi\bigr)$, and classes $\widetilde c_{\mathcal F}$ as in Subsubsection~\ref{ss, Rubin-ES}.
\begin{prop}\label{propReflectedES}
The classes $\widetilde c_{\mathcal F}$ form an Euler system for $\widetilde T_\xi$, as in Theorem~\ref{thm, ES}, their base class $\widetilde c(\xi)\coloneq\widetilde c_\Kcal$ satisfies $\loc_\pfrk\widetilde c(\xi)=\widetilde\Zcal^{\crit}_{f,\xi}$, and the class $\loc_w(\widetilde c_{\mathcal F})$ is finite for every finite place $w$ of $\mathcal F$ which does not lie above $\pfrk$.
\end{prop}
\begin{proof}
The first two assertions are proved as Theorem~\ref{thm, ES}: the Euler factor of the reflected classes becomes $\det\bigl(1-\Frob_\qfrk^{-1}X\mid\widetilde T_\xi^\dagger\bigr)=P_{\qfrk,\xi}\bigl(Q^{\,j+2-k}X\bigr)$.
The finiteness away from $p$ is proved as in Proposition~\ref{propZetaLocalConditionsOneVariable}.
Let $w$ be a place above $\pfrkbar$ of $H_n\coloneq\Kcal[\Nfrk\mfrk\pfrk^n]$.
As in the proof of that proposition, the projections to $f^\flat$ of the mixed moments of the classes $\prescript{\tau}{\cfrk,c_\circ}{\Zscr}'$ define a class $\widetilde y\in\Hrm^1\bigl(H_n,T_f(j+2-k)(\epsilon_\pfrk)\otimes_{\Ocal_L}\Lambda\bigr)$ whose specialization at $\epsilon_\pfrk^{-1-j}$ is $\widetilde c_{\mfrk,n}$.
By Lemma~\ref{lemUnramifiedTwistLocalCondition}, applied after the automorphism $[\gamma]\mapsto\epsilon_\pfrk^{\,k-2-j}(\gamma)^{-1}[\gamma]$ of $\Lambda$, it suffices to prove that the twists by $\epsilon_\pfrk^{\,k-2-j}$ of these mixed moments are geometric at $w$, at every level $n$; the argument of Lemma~\ref{lemGeometricMomentClasses} has to be modified, because a part of the moment now falls on the theta class.

The main point of the argument is the following.
In a mixed moment, the factor $\mathbf e_2'^{\,[k-2-j]}$ is a section over the curve of the theta class, and not over the curve of the Eisenstein class.
We show that, after the twist by $\epsilon_\pfrk^{\,k-2-j}$, this factor can be absorbed in the theta classes: the classes $\theta_t\cup\mathbf e_{2,t}'^{\,[k-2-j]}$ descend to the level $n$, where they form a compatible system $\Theta$ with the same properties as the theta classes.
The twisted mixed moment is then again the push-forward of the product of a class of theta type and of a moment of the Eisenstein classes, to which the argument of Lemma~\ref{lemGeometricMomentClasses} applies.

With the curves of the proof of Proposition~\PartIref{propTraceCompatibleHybrid}, the section $\mathbf e_{1,t}$ is defined on the curve of the Eisenstein class $E_t$, and the section $\mathbf e'_{2,t}$ on the curve of the theta class $\theta_t$.
Therefore, the mixed moment of the hybrid classes is, modulo $p^t$, the push-forward of $\bigl(\theta_t\cup\mathbf e_{2,t}'^{\,[k-2-j]}\bigr)\cup p_1^*\bigl(E_t\cup\mathbf e_{1,t}^{[j]}\bigr)$.
For an integer $b$ congruent to $1$ modulo $p^n$ and modulo the tame levels, the Artin symbol $\sigma_{(b)}\in\Gal(H_t/H_n)$ acts on $\theta_t$ through the diamond operator $\langle b\rangle$ which multiplies $\mathbf e'_{2,t}$ by $b$, and $\epsilon_\pfrk(\sigma_{(b)})=b$ (\emph{cf.} Lemmas~\PartIref{lemGaloisActionInWt2Theta} and~\PartIref{lemGaloisInvariance}, and the proofs of Section~\PartIref{secThetaClasses}).
We deduce that the class $\theta_t\cup\mathbf e_{2,t}'^{\,[k-2-j]}\otimes\epsilon_\pfrk^{\,k-2-j}$ modulo $p^t$ is invariant under the automorphisms $\langle b\rangle^{-1}\sigma_{(b)}$ and, by the uniqueness of the absolute lifts (\emph{cf.} Proposition~\PartIref{propAbsoluteTwistedClasses}), it descends to $H_n$; the push-forwards $\Theta_t$ of the descended classes to the level $n$ are compatible for the traces (\emph{cf.} Lemma~\PartIref{lemTwistedThetaTraceCompatible}).
By the two Cartesian squares of Proposition~\PartIref{propTraceCompatibleHybrid}, the twisted mixed moment at the level $n$ is the Abel--Jacobi image of the push-forward of the product of $\Theta\coloneq(\Theta_t)_t$ and of $p_1^*\,\mom^{j}_m\bigl((E_t)_{t\geq m}\bigr)$, for $m=\max(n,s)$.
We conclude as in the proof of Lemma~\ref{lemGeometricMomentClasses}: the second factor is a combination of motivic Eisenstein classes of weight $j+2$ (see \cite{kingsInterpolationEisenstein2016} for the units of Remark~\ref{rmqKatoVariant}(v)), and $\Theta$ has a syntomic lift.\footnote{Indeed, $\epsilon_\pfrk$ is unramified at $w$, the image of $\Theta$ in geometric \'etale cohomology is fixed by the Galois group and, after the Hecke projectors of Theorem~\PartIref{thmAbsoluteTheta}, the geometric cohomology with these coefficients is concentrated in degree two. We then have a unique Hecke equivariant lift in syntomic cohomology by the syntomic descent spectral sequence.}
\end{proof}

\subsection{Finiteness of the strict Selmer group}\label{ss, strict-Selmer}
Let $\Lcal$ be the Selmer structure on $V_\xi^\dagger$ which is the strict condition at $\pfrk$ and the finite condition at every other place:
\[
 \Hrm^1_\Lcal(\Kcal,V_\xi^\dagger)\coloneq\ker\Bigl(\Hrm^1(\Kcal,V_\xi^\dagger)\longrightarrow\Hrm^1(\Kcal_\pfrk,V_\xi^\dagger)\oplus\prod_{v\neq\pfrk}\Hrm^1_{\rm s}(\Kcal_v,V_\xi^\dagger)\Bigr).
\]
The theorem of Rubin \cite[Theorem~2.2.3]{rubinEulerSystems2000} concerns the Selmer group which is strict at every place above $p$, and it requires a hypothesis $\mathrm{Hyp}(\Kcal,V_\xi)$ on the image of $G_\Kcal$, which can fail when the algebra $\Dbf$ of Remark~\ref{rmqMomoseRibet} is not split.
The following theorem takes its place; compare \cite[Appendix~B]{leiEulerSystemsModular2015}.
\begin{theo}\label{propRationalMixedSelmerBound}
Assume that $f^\circ$ has no complex multiplication.
Let $(c_{\mathcal F})$ be an Euler system for $T_\xi$ as in Theorem~\ref{thm, ES}, whose classes are finite at every finite place which does not lie above $\pfrk$.
If its base class $c_\Kcal$ is non-zero in $\Hrm^1(\Kcal,V_\xi)$, in particular if $\exp^*_{V_\xi,\Kcal_\pfrk}(\loc_\pfrk c_\Kcal)\neq0$, then
\(
 \Hrm^1_\Lcal(\Kcal,V_\xi^\dagger)=0 .
\)
\end{theo}
The proof follows the argument of Rubin, with Kolyvagin derivatives at one prime only: we choose this prime near the identity of the image of Galois, and such that the local degrees at $\pfrkbar$ of its ray class field are bounded, in order to control the derivative class at $\pfrkbar$.
The theorem and its proof hold without change for the twists $T_\xi(a)$, for $a\in\Z$, in place of $T_\xi$, and for the Tate dual $V_\xi^\dagger(-a)$ of $V_\xi(a)$\footnote{In fact, the character $\varepsilon_{\cyc}$ is trivial on the group $C$ of the proof.}.

\subsubsection{Kolyvagin derivatives}\label{ss, BK-derivatives}
We write $T\coloneq T_\xi$ and $T^\dagger\coloneq T_\xi^\dagger$.
Let $n\geq1$.
A prime $\qfrk$ of $\Kcal$ whose residue characteristic is prime to $\Ncal\Nfrk$ is \emph{admissible modulo $p^n$} if it splits completely in $\Kcal[1]$ and if $p^n$ divides both $[\Kcal[\qfrk]:\Kcal[1]]$ and $P_{\qfrk,\xi}(1)$. These conditions are of course compatible with \cite[Definition~4.1.1]{rubinEulerSystems2000} at the bottom layer.
For such a prime, let $\sigma_\qfrk$ be a generator of the cyclic group $\Gal(\Kcal[\qfrk]/\Kcal[1])$, let $D_\qfrk\coloneq\sum_ii\,\sigma_\qfrk^i$, and let $N_0$ be a lift of the norm from $\Kcal[1]$ to $\Kcal$.
The construction of \cite[\S\S4.2--4.4]{rubinEulerSystems2000} gives a \emph{derivative class}
\[
 \kappa_{\qfrk,n}\in\Hrm^1(\Kcal,T/p^n)\qquad\text{such that}\qquad\Res_{\Kcal[\qfrk]}(\kappa_{\qfrk,n})=N_0D_\qfrk\,c_{\Kcal[\qfrk]}\bmod p^n .
\]
We fix a prime $\Qfrk$ of $\Qbar$ above $\qfrk$, with Frobenius $\phi$, we lift $\sigma_\qfrk$ to its inertia group, and we write $P_{\qfrk,\xi}(x)-P_{\qfrk,\xi}(1)=(x-1)\,Q_\qfrk(x)$.
\begin{lemm}\label{lemArithmeticFiniteSingularNormalization}
Let $\qfrk$ be admissible modulo $p^n$.
\begin{enumerate}[(i)]
\item The class $\kappa_{\qfrk,n}$ is finite at every finite place of $\Kcal$ which does not divide $p\qfrk$.
\item For cocycles which represent the classes, we have
\begin{equation}\label{eqnFiniteSingular}
 \kappa_{\qfrk,n}(\sigma_\qfrk)=Q_\qfrk(\phi^{-1})\,c_\Kcal(\phi)\qquad\text{in }(T/p^n)^{\phi=1},
\end{equation}
and both sides are independent of the choices of the cocycles.
\item For a class $x\in\Hrm^1(\Kcal_\qfrk,T^\dagger/p^n)$ which is unramified, the local pairing $\langle\kappa_{\qfrk,n},x\rangle_\qfrk$ is equal, up to a unit, to $\langle\kappa_{\qfrk,n}(\sigma_\qfrk),x(\phi)\rangle$.
\end{enumerate}
\end{lemm}
\begin{proof}
The assertion (i) is \cite[Theorem~4.5.1]{rubinEulerSystems2000}, and (iii) is \cite[Lemma~1.4.7]{rubinEulerSystems2000}.
For (ii), let $A$ be the action of $\phi$ on $T/p^n$.
Since $N_{\Kcal/\Q}(\qfrk)\equiv1$ modulo $p^n$, we have $P_{\qfrk,\xi}(x)\equiv\det(1-Ax)$, and therefore $P_{\qfrk,\xi}(A^{-1})\equiv0$ and, as $P_{\qfrk,\xi}(1)\equiv0$, also $(A-1)\,Q_\qfrk(A^{-1})\equiv0$.
Therefore, the right-hand side of \eqref{eqnFiniteSingular} is invariant under $\phi$ and does not change when $c_\Kcal(\phi)$ is modified by a coboundary; the left-hand side is independent of the cocycle because $T$ is unramified at $\qfrk$.
With these identifications, \eqref{eqnFiniteSingular} is the finite--singular relation \cite[Theorem~4.5.4]{rubinEulerSystems2000}.
\end{proof}
The comparison of orders in the argument of Rubin \cite[Lemma~5.3.1 and the proof of Theorem~2.2.3 in \S5.3]{rubinEulerSystems2000} is replaced by the following elementary lemma.
\begin{lemm}\label{lemNearIdentityPairing}
Let $T$ and $T^\dagger$ be free $\Ocal_L$-modules of rank two in perfect duality, let $u\in T$ and $u^\dagger\in T^\dagger$, let $b_0\geq0$, and let $\mathfrak g\subseteq\End_{\Ocal_L}(T)$ be a $\Zp$-lattice which spans $\mathfrak{sl}(T\otimes\Qp)$ over $L$.
Suppose that, for each $X\in\mathfrak g$ and for infinitely many $n$, there are $Y_n\in\End_{\Ocal_L}(T)$ with $Y_n\equiv p^nX$ modulo $p^{2n}$, $a_n\in T$ and $a_n^\dagger\in T^\dagger$ such that
\begin{equation}\label{eqnNearIdentityCongruences}
 \bigl\langle Y_n(iu+a_n),\,iu^\dagger+a^\dagger_n\bigr\rangle\equiv0\pmod{p^{2n-b_0}}\qquad(i=0,1,2).
\end{equation}
If $u\neq0$, then $u^\dagger=0$.
\end{lemm}
\begin{proof}
The left-hand side of \eqref{eqnNearIdentityCongruences} is a polynomial of degree two in $i$, with leading coefficient $\langle Y_nu,u^\dagger\rangle$.
Therefore we must have $2\langle Y_nu,u^\dagger\rangle\equiv0$ modulo $p^{2n-b_0}$.
Since $p$ is odd and $Y_n\in p^nX+p^{2n}\End_{\Ocal_L}(T)$, we obtain $\langle Xu,u^\dagger\rangle\in p^{n-b_0}\Ocal_L$ for infinitely many $n$.
We deduce that $\langle Xu,u^\dagger\rangle=0$ for every $X\in\mathfrak g$, and therefore for every $X\in\mathfrak{sl}(T\otimes\Qp)$.
As $u\neq0$, we have $\mathfrak{sl}(T\otimes\Qp)\,u=T\otimes\Qp$, so that $u^\dagger=0$.
\end{proof}

\subsubsection{Proof of Theorem~\ref{propRationalMixedSelmerBound}}\label{ss, BK-bound}
We write $V\coloneq V_\xi$, $V^\dagger\coloneq V_\xi^\dagger$ and $c\coloneq c_\Kcal$.
Suppose that $\Hrm^1_\Lcal(\Kcal,V^\dagger)$ contains a non-zero class.
After multiplication by a power of $p$, this class is represented by a cocycle $x$ with values in $T^\dagger$ such that $\loc_\pfrk(x)=0$ in $\Hrm^1(\Kcal_\pfrk,T^\dagger)$, because the torsion of this group is finite.

We first introduce the closed subgroup $C$ of $G_\Kcal$ which will contain the Frobenius elements of the Kolyvagin primes, and we show that its image under $\rho_V$ is open in the group $\Dbf^1$ of Remark~\ref{rmqMomoseRibet}.
Let $a_0$ be the order of the class of $\pfrkbar$ in the class group of $\Kcal$, let $\varpi$ be a generator of $\pfrkbar^{\,a_0}$, and let $b_0\coloneq v_p(a_0)$.
For $1\leq\nu\leq\infty$, we put $D_\nu\coloneq\Kcal(\mubf_{p^\nu},\varpi^{1/p^\nu})$, and we let $C\coloneq G_{\Kcal^{\mathrm{ab}}D_\infty}$.
The extension $\Kcal^{\mathrm{ab}}D_\infty/\Kcal^{\mathrm{ab}}$ is abelian, so that the group $G_\Kcal/C$ is solvable, and the characters $\xi$ and $\varepsilon_{\cyc}$ are trivial on $C$.
By \eqref{eqnImageLie}, the group $J\coloneq\rho_V(C)=\rho_f(C)$ is therefore open in $\Dbf^1$.
In particular, the representations $V$ and $V^\dagger$ are absolutely irreducible, and without non-zero invariants, under every open subgroup of $C$.

We next show that the classes $c$ and $x$ are detected by their restrictions to the subgroup $C_0\coloneq C\cap\ker\rho_V$, on which they are homomorphisms.
We have $\Hrm^1_{\mathrm{cts}}(J,V)=\Hrm^1_{\mathrm{cts}}(J,V^\dagger)=0$.
Indeed, a continuous cocycle $\alpha:J\to V$ defines an analytic homomorphism from $J$ to $V\rtimes J$, whose differential is a cocycle of the semisimple Lie algebra $\mathfrak{sl}_1(\Dbf)$, and therefore a coboundary by the first lemma of Whitehead \cite[Corollary~7.8.10]{weibelHomologicalAlgebra1994}.
After subtraction of the corresponding coboundary, $\alpha$ vanishes on an open normal subgroup $J_0$ of $J$; the cocycle relation then gives $\alpha(g)\in V^{J_0}=0$ for every $g\in J$.
The same argument applies to $V^\dagger$, on which $C$ acts through $J$ because $\varepsilon_{\cyc}$ is trivial on $C$.
The inflation--restriction sequences for $C\subseteq G_\Kcal$ and for $C_0\subseteq C$ then give injections
\begin{equation}\label{eqnDetection}
 \Hrm^1(\Kcal,V)\hookrightarrow\Hom_{\mathrm{cts}}(C_0,V),\qquad\Hrm^1(\Kcal,V^\dagger)\hookrightarrow\Hom_{\mathrm{cts}}(C_0,V^\dagger).
\end{equation}
The homomorphisms $c|_{C_0}$ and $x|_{C_0}$ are therefore non-zero.
Since a group is not the union of two proper subgroups, there is an element $\gamma\in C_0$ such that
\begin{equation}\label{eqnNonzeroValues}
 u\coloneq c(\gamma)\neq0\qquad\text{and}\qquad u^\dagger\coloneq x(\gamma)\neq0 .
\end{equation}

We now choose, for every $n\geq1$, three primes of $\Kcal$ whose Frobenius elements are close to the identity on $T$, and we show that the pairings of $x$ with their derivative classes force $u^\dagger=0$.
Let $X$ be an element of a lattice of $\mathfrak{sl}_1(\Dbf)$ which is small enough for $X$ to preserve $T$ and for $\exp(p^nX)$ to belong to $J$ for every $n\geq1$.
We choose $\tau_n\in C$ such that $\rho_V(\tau_n)=g_n\coloneq\exp(p^nX)$, and we put $\gamma_{i,n}\coloneq\gamma^i\tau_n$ for $i\in\{0,1,2\}$; these elements of $C$ act on $T$ by $g_n$, and $\det g_n=1$.
Let $\Omega_n$ be a finite Galois extension of $\Kcal$ which contains $\Kcal[1]$ and through which the actions on $T/p^{2n}$ and on $T^\dagger/p^{2n}$ and the cocycles $c$ and $x$ modulo $p^{2n}$ factor.
Let $\nu\geq2n$ be an integer such that $\Omega_n\cap D_\infty\subseteq D_\nu$.
The group $\Gal(\Kcal(\mubf_{p^\nu})/\Kcal)$ acts on $\Gal(D_\nu/\Kcal(\mubf_{p^\nu}))$ through the cyclotomic character, which is not trivial modulo $p$ because $p$ is odd and unramified in $\Kcal$; therefore $D_\nu\cap\Kcal^{\mathrm{ab}}=\Kcal(\mubf_{p^\nu})$, and the group $\Gal(D_\nu(\mubf_{p^{\nu+1}})/D_\nu)$ has order $p$.
Let $\delta$ be a generator of this group.
Since $\gamma_{i,n}$ fixes $D_\infty$ and $\Omega_n\cap D_\nu(\mubf_{p^{\nu+1}})\subseteq D_\nu$, there is an element of $\Gal(\Omega_nD_\nu(\mubf_{p^{\nu+1}})/\Kcal)$ whose restrictions to $\Omega_n$ and to $D_\nu(\mubf_{p^{\nu+1}})$ are $\gamma_{i,n}$ and $\delta$.
By the theorem of Chebotarev, there is a prime $\qfrk=\qfrk_{i,n}$ of $\Kcal$, of residue characteristic prime to $\Ncal\Nfrk$, whose Frobenius at a prime $\Qfrk$ above it is this element.
This Frobenius element has the following properties.
\begin{enumerate}[(a)]
\item The prime $\qfrk$ splits completely in $\Kcal[1]$, and $v_p\bigl(N_{\Kcal/\Q}(\qfrk)-1\bigr)=\nu\geq2n$. Therefore, $p^{2n}$ divides $[\Kcal[\qfrk]:\Kcal[1]]$\footnote{the number of roots of unity of $\Kcal$ is prime to $p$}.
\item The Frobenius $\phi$ of $\Qfrk$ acts on $T/p^{2n}$ by $g_n$, and on $T^\dagger/p^{2n}$ by the inverse of its transpose. We deduce that
\begin{equation}\label{eqnEulerPolynomialNearIdentity}
\begin{aligned}
 P_{\qfrk,\xi}(x)&\equiv1-\Tr(g_n)\,x+x^2\pmod{p^{2n}},\\
 P_{\qfrk,\xi}(1)&\equiv\det(1-g_n)\equiv0\pmod{p^{2n}},
\end{aligned}
\end{equation}
and $\qfrk$ is admissible modulo $p^{2n}$.
\item The element $\varpi$ is a $p^\nu$-th power modulo $\qfrk$, so that its order in $(\Ocal_\Kcal/\qfrk)^\times$ is prime to $p$. The $a_0$-th power of the Frobenius of $\pfrkbar$ in $\Gal(\Kcal[\qfrk]/\Kcal)$ is the image of $\varpi$ under the Artin map, and $\pfrkbar$ is unramified in $\Kcal[\qfrk]$; therefore, for every place $w$ of $\Kcal[\qfrk]$ above $\pfrkbar$,
\begin{equation}\label{eqnBoundedLocalDegree}
 v_p\bigl([\Kcal[\qfrk]_w:\Kcal_{\pfrkbar}]\bigr)\leq b_0 .
\end{equation}
\end{enumerate}

Let $\kappa\coloneq\kappa_{\qfrk,2n}$ be the derivative class.
We claim that
\begin{equation}\label{eqnFiniteDerivative}
 \langle\loc_v\kappa,\loc_vx\rangle_v\equiv0\pmod{p^{2n-b_0}}\qquad\text{for every place }v\neq\qfrk\text{ of }\Kcal .
\end{equation}
At $\pfrk$ the class $x$ is zero, and at the finite places $v\nmid p\qfrk$ both classes are finite (\emph{cf.} Lemma~\ref{lemArithmeticFiniteSingularNormalization}(i)).
Let $w$ be a place of $\Kcal[\qfrk]$ above $v=\pfrkbar$, with completion $E$.
The restriction of $\kappa$ to $E$ is the reduction modulo $p^{2n}$ of the class $\loc_w(N_0D_\qfrk\,c_{\Kcal[\qfrk]})$, which is finite by hypothesis, and the restriction of $x$ is finite.
The cup product of two finite classes with values in $T$ and in $T^\dagger$ vanishes: it vanishes after tensoring with $\Qp$, and $\Hrm^2(E,\Ocal_L(1))$ is torsion-free.
Therefore, $[E:\Kcal_{\pfrkbar}]\,\langle\loc_v\kappa,\loc_vx\rangle_v=0$ in $\Ocal_L/p^{2n}$, and \eqref{eqnBoundedLocalDegree} gives \eqref{eqnFiniteDerivative}.

By \eqref{eqnFiniteDerivative} and global Tate duality \cite[Theorem~1.7.3]{rubinEulerSystems2000}, for which the sum over all the places of the local pairings of two global classes is zero, the local pairing of $\kappa$ and $x$ at $\qfrk$ is also zero modulo $p^{2n-b_0}$.
The class $x$ is unramified at $\qfrk$, and the Frobenius $\phi$ is $\gamma_{i,n}$ on $\Omega_n$.
By Lemma~\ref{lemArithmeticFiniteSingularNormalization}(ii) and~(iii), we obtain
\begin{equation}\label{eqnRawReciprocity}
 \bigl\langle Q_\qfrk(g_n^{-1})\,c(\gamma_{i,n}),\,x(\gamma_{i,n})\bigr\rangle\equiv0\pmod{p^{2n-b_0}}.
\end{equation}
By \eqref{eqnEulerPolynomialNearIdentity} and the theorem of Cayley--Hamilton, $Q_\qfrk(g_n^{-1})\equiv g_n^{-1}+1-\Tr(g_n)=1-g_n$ modulo $p^{2n}$.
Since $\gamma$ acts trivially on $T$ and on $T^\dagger$, the cocycle relations give $c(\gamma_{i,n})=iu+c(\tau_n)$ and $x(\gamma_{i,n})=iu^\dagger+x(\tau_n)$.
Therefore,
\begin{equation}\label{eqnMixedQuaternionicReciprocity}
 \bigl\langle(1-g_n)\bigl(iu+c(\tau_n)\bigr),\,iu^\dagger+x(\tau_n)\bigr\rangle\equiv0\pmod{p^{2n-b_0}}.
\end{equation}
These are the congruences \eqref{eqnNearIdentityCongruences} for $Y_n=1-g_n\equiv-p^nX$ modulo $p^{2n}$, with $a_n=c(\tau_n)$ and $a_n^\dagger=x(\tau_n)$, and they hold for every $n\geq1$ and for every $X$ in a lattice which spans $\mathfrak{sl}(V)$ over $L$, by \eqref{eqnImageLie}.
Lemma~\ref{lemNearIdentityPairing} implies that $u^\dagger=0$, which contradicts \eqref{eqnNonzeroValues}.
This proves Theorem~\ref{propRationalMixedSelmerBound}.

\subsection{Finiteness of the Bloch--Kato Selmer groups}\label{ss, BK}
We return to an arbitrary Hecke character $\xi$ of infinity type $(j,0)$, and we prove the main result of this section.
\begin{theo}\label{thm, BK-rank 0}
Let $f^\circ$ be a newform of weight $k\geq2$ without complex multiplication, let $0\leq j\leq k-2$, and let $\xi$ be a Hecke character of $\Kcal$ of infinity type $(j,0)$.
Then
\[
 L(f_{/\Kcal},\xi^{-1},1)\neq0\quad\implies\quad\Hrm^1_{\rm f}\bigl(\Kcal,V_\xi^\dagger\bigr)=\Hrm^1_{\rm f}\bigl(\Kcal,V_\xi\bigr)=0 .
\]
In particular, both Selmer groups vanish if $j\leq k-3$.
\end{theo}

The hypothesis only involves the value at $s=1$, the end of the critical strip which the conjecture of Bloch and Kato relates to $V_\xi^\dagger$, whereas $V_\xi$ corresponds to the other end $s=k-1-j$.
The functional equation exchanges these two ends, and its archimedean factors are finite and non-zero at both of them.
Therefore, the value $L(f_{/\Kcal},\xi^{-1},1)$ is non-zero if and only if the value $L(f_{/\Kcal},\xi^{-1},k-1-j)$ is non-zero (\emph{cf.} Corollary~\ref{corCriticalNonVanishing} and its proof).
In other words, the $L$-value of $V_\xi^\dagger$ is non-zero if and only if the $L$-value of its Tate dual $V_\xi$ is, and the theorem is symmetric in the two representations.
We note that for $k=2$ and $j=0$, the character $\xi$ is of finite order.

\begin{lemm}\label{lemSingularQuotientAtP}
We have $\Hrm^0(\Kcal_\pfrk,V_\xi^\dagger)=0$.
Therefore, $\Hrm^1_{\rm f}(\Kcal_\pfrk,V_\xi^\dagger)$ and $\Hrm^1_{\rm s}(\Kcal_\pfrk,V_\xi)$ are one-dimensional over $L$, and the Tate local pairing is a perfect duality.
\end{lemm}
\begin{proof}
The first assertion follows from noticing that the Hodge--Tate weights of $V_\xi^\dagger$ at $\pfrk$ are $j+1$ and $j+2-k$, and, for $j=k-2$, from purity. In fact, an invariant vector would imply that the character $\xi\varepsilon_{\cyc}$, which is pure of weight $k$, is a quotient of $\rho_f|_{G_{\Qp}}$, whose quotient characters are pure of weight $k-1$ or $k-2$ \cite{saitoModularFormsHodge1997}.
The second assertion then follows from \cite[Corollary~3.8.4]{blochLFunctionsTamagawaNumbers1990}.
\end{proof}
\begin{proof}[Proof of Theorem~\ref{thm, BK-rank 0}]
By the proof of Corollary~\ref{corCriticalNonVanishing} (which does not use the condition \eqref{hypCriticalReg} for this point), the value $L(f_{/\Kcal},\xi^{-1},1)$ is non-zero if $j\leq k-3$, which implies the last assertion.

We first reduce the theorem to the characters $\xi$ which are unramified at $\pfrkbar$.
Let $\kappa$ be the Dirichlet character of $p$-power conductor whose restriction to the inertia group at $p$ is the inverse of the restriction of $\xi$ to the inertia group at $\pfrkbar$, which is of finite order.
Let $f_\kappa^\circ$ be the newform attached to $f^\circ\otimes\kappa$, so that $\rho_{f_\kappa}=\rho_f\otimes\kappa$, and let $\xi'\coloneq\xi\cdot(\kappa\circ N_{\Kcal/\Q})$.
The form $f^\circ_\kappa$ has no complex multiplication, the character $\xi'$ is unramified at $\pfrkbar$, and the pairs $(f^\circ,\xi)$ and $(f^\circ_\kappa,\xi')$ have the same representation $V_\xi$, and the same $L$-function.
As Sections~\ref{secCriticalERL} and~\ref{secArithmeticApplications} do not make any hypothesis on the level, on the nebentype or on the local component at $p$ of the eigenform, we may replace $(f^\circ,\xi)$ by $(f^\circ_\kappa,\xi')$ and assume that $\xi=\epsilon_\pfrk^{\,j}\chi$ is unramified at $\pfrkbar$.

Assume first that the condition \eqref{hypCriticalReg} holds, which is the case if $j=k-2$.
We show that the base class of the Euler system is not finite at $\pfrk$.
By Lemma~\ref{lemLocalFactorsNonzero}, we may choose the level $Mp^s$ and the algebraic test vector $f^\flat$ such that $\mathcal I_S(f^\flat)\neq0$.
Let $(c_{\mathcal F})$ be the Euler system of Theorem~\ref{thm, ES}, with base class $c(\xi)$.
By that theorem and by Corollary~\ref{corCriticalNonVanishing}, the hypothesis $L(f_{/\Kcal},\xi^{-1},1)\neq0$ gives
\begin{equation}\label{eqnBaseClassNotFinite}
 \exp^*_{V_\xi,\Kcal_\pfrk}\bigl(\loc_\pfrk c(\xi)\bigr)=\exp^*\bigl(\Zcal^{\crit}_{f,\xi}\bigr)\neq0 .
\end{equation}
The dual exponential vanishes on $\Hrm^1_{\rm f}(\Kcal_\pfrk,V_\xi)$.
Therefore, $c(\xi)$ is non-zero, and by Lemma~\ref{lemSingularQuotientAtP} the image of $\loc_\pfrk c(\xi)$ spans the one-dimensional space $\Hrm^1_{\rm s}(\Kcal_\pfrk,V_\xi)$.

We now prove that $\Hrm^1_{\rm f}(\Kcal,V_\xi^\dagger)=0$.
By Proposition~\ref{propZetaLocalConditionsOneVariable}, the classes of the Euler system are finite at every finite place which does not lie above $\pfrk$, and Theorem~\ref{propRationalMixedSelmerBound} gives $\Hrm^1_\Lcal(\Kcal,V_\xi^\dagger)=0$.
Let $x\in\Hrm^1_{\rm f}(\Kcal,V_\xi^\dagger)$.
For a place $v$ of $\Kcal$, let $\langle\ ,\ \rangle_v:\Hrm^1(\Kcal_v,V_\xi)\times\Hrm^1(\Kcal_v,V_\xi^\dagger)\to L$ be the local Tate pairing.
By global Tate duality, the sum over all the places of the local pairings of two global classes is zero \cite[Theorem~1.7.3]{rubinEulerSystems2000}; therefore $\sum_v\langle\loc_vc(\xi),\loc_vx\rangle_v=0$.
At every place $v\neq\pfrk$ both classes are finite, so that $\langle\loc_\pfrk c(\xi),\loc_\pfrk x\rangle_\pfrk=0$.
Since the image of $\loc_\pfrk c(\xi)$ spans $\Hrm^1_{\rm s}(\Kcal_\pfrk,V_\xi)$, Lemma~\ref{lemSingularQuotientAtP} gives $\loc_\pfrk(x)=0$.
Therefore, $x$ belongs to $\Hrm^1_\Lcal(\Kcal,V_\xi^\dagger)$, and $\Hrm^1_{\rm f}(\Kcal,V_\xi^\dagger)=0$.

Assume now that the condition \eqref{hypCriticalReg} does not hold, so that $j\leq k-3$; we prove that $\Hrm^1_{\rm f}(\Kcal,V_\xi)=0$ by means of the reflected classes.
Let $f^\star$ be the newform whose Fourier coefficients are the complex conjugates of those of $f^\circ$, and let $\eta\coloneq N_{\Kcal/\Q}^{\,j}/\xi^c$, a Hecke character of infinity type $(j,0)$.
Since $\rho_f^\vee\simeq\rho_{f^\star}(1-k)$, the conjugate $W\coloneq(V_\xi^\dagger)^c$ of $V_\xi^\dagger$ under $\Gal(\Kcal/\Q)$ is $\rho_{f^\star}|_{G_\Kcal}\otimes_LL(\eta^{-1})(j+2-k)$, that is, the representation $\widetilde T_\eta\otimes_{\Zp}\Qp$ of Subsubsection~\ref{ss, reflected-ES} for the pair $(f^\star,\eta)$, and $W^\dagger=V_\xi^{\,c}$.
As above, we may assume that $\eta$ is unramified at $\pfrkbar$, and by Theorem~\ref{thmReflectedERL}(ii) we may choose the data such that the base class $\widetilde c(\eta)$ of Proposition~\ref{propReflectedES} satisfies $\exp^*_{W,\Kcal_\pfrk}\bigl(\loc_\pfrk\widetilde c(\eta)\bigr)\neq0$.
The restriction of $W^\dagger$ to $G_{\Kcal_\pfrk}$, which is that of $V_\xi$ to $G_{\Kcal_{\pfrkbar}}$, has Hodge--Tate weights $0$ and $k-1$ and no non-zero invariant vector by the same reasoning as in the proof of Lemma~\ref{lemSingularQuotientAtP}.
Therefore, as in that lemma, the image of $\loc_\pfrk\widetilde c(\eta)$ spans the line $\Hrm^1_{\rm s}(\Kcal_\pfrk,W)$, which is dual to $\Hrm^1_{\rm f}(\Kcal_\pfrk,W^\dagger)$.
Since $f^\star$ has no complex multiplication, Proposition~\ref{propReflectedES}, Theorem~\ref{propRationalMixedSelmerBound} for the twist $\widetilde T_\eta$ and the argument of the preceding paragraph give $\Hrm^1_{\rm f}(\Kcal,W^\dagger)=0$, that is, $\Hrm^1_{\rm f}(\Kcal,V_\xi)=0$.

Finally, in both cases, the vanishing of the other Selmer group follows from the reflection principle of \cite[\S14.13]{katoPadicHodgeThoery2004}.
The formula of Greenberg and Wiles for the dimensions of the Selmer groups of a representation and of its Tate dual \cite[II, \S2.2]{fontainePerrinRiou1994} reads
\[
\begin{aligned}
 &\dim_L\Hrm^1_{\rm f}(\Kcal,V_\xi)-\dim_L\Hrm^1_{\rm f}(\Kcal,V_\xi^\dagger)\\
 &\qquad{}=\dim_L\Hrm^0(\Kcal,V_\xi)-\dim_L\Hrm^0(\Kcal,V_\xi^\dagger)\\
 &\qquad\quad{}+\sum_{v\mid p}\dim_L\DdR\bigl(V_\xi|_{G_{\Kcal_v}}\bigr)/\Fil^0-\dim_LV_\xi .
\end{aligned}
\]
The representations $V_\xi$ and $V_\xi^\dagger$ are irreducible and have no global invariants, and $V_\xi$ has one positive Hodge--Tate weight at $\pfrk$ and one at $\pfrkbar$.
The right-hand side is therefore $1+1-2=0$, so the two Selmer groups have the same dimension.
\end{proof}
\begin{rema}\label{rmqReflectionPrinciple}
(i) As in \cite[\S14.13]{katoPadicHodgeThoery2004}, the Euler system lives in $V_\xi$, which corresponds to the end $s=k-1-j$ of the critical strip, where the reciprocity law computes the $L$-value (\emph{cf.} Theorem~\ref{thm_ERL_L_value}). The Euler system then controls the Selmer group of the Tate dual $V_\xi^\dagger$, which corresponds to the end $s=1$ of the critical strip.
For $j\leq k-3$ the two ends are distinct and, as in \cite[Theorem~14.2(1)]{katoPadicHodgeThoery2004}, the Selmer groups vanish.

(ii) When the Euler factor at $\pfrk$ of $L(f_{/\Kcal},\xi^{-1},s)$ has a pole at $s=1$, the dual exponential vanishes on the whole of $\Hrm^1(\Kcal_\pfrk,V_\xi)$ (\emph{cf.} Remark~\ref{rmqCriticalKatoComparison}), and the classes of Theorem~\ref{thm, ES} cannot be used.
The proof then exchanges the roles of $V_\xi$ and of $V_\xi^\dagger$: the reflected classes of the pair $(f^\star,\eta)$ live in the conjugate of $V_\xi^\dagger$, they are not finite at $\pfrk$, and they control the Selmer group of $V_\xi$. This imitates the argument of Kato in \cite[\S14.13]{katoPadicHodgeThoery2004}. For modular forms over $\Q$ the argument goes as follows: by the duality \cite[(14.10.1)]{katoPadicHodgeThoery2004}, the Tate dual of $V_{F_\lambda}(f)(r)$ is $V_{F_\lambda}(f^*)(k-r)$, for the dual form $f^*$, and Kato deduces the finiteness of the Selmer groups of the twists $r\geq k/2$ from the zeta elements of the twists $r\leq k/2$ of the dual form.
\end{rema}

\appendix

\section{Bounded primitives of distributions}
\label{appBoundedPrimitives}
Let $F$ be an algebraic distribution on the set of the primitive vectors of $\Zp^2$, with values in a space of power series in a variable $t$ without constant term, and assume that the coboundary of $F$ for the action of the group $P_s$ has values in the measures.
In this appendix, we prove that $F$ is a measure on the vectors whose first coordinate is a unit, and that $F$ differs from a measure by explicit multiples of Bernoulli distributions (\emph{cf.} Proposition~\ref{propCriticalBoundedPositivePrimitive}).
The result is used in the proof of Proposition~\ref{propCriticalPrimitiveAmbiguity}.

Throughout this appendix, $p$ is odd, $s\geq1$ is an integer and $V$ is a Banach space over $\Qp$.
We put $\Gamma_s\coloneq1+p^s\Zp$ and $\gamma\coloneq1+p^s$.
The symbol $t$ is a formal variable.

\subsection{Distributions and measures}
Let $S$ be a compact open subset of $\Zp$ or of $\Zp^2$.
As in Subsubsection~\ref{subsecCriticalMeasures}, we write $\mathcal D(S,V)$ for the space of the algebraic distributions on $S$ with values in $V$, which are the finitely additive functions on the compact open subsets of $S$.
We write $D_0(S,V)$ for the subspace of the measures, which is a Banach space for the norm $\|\mu\|\coloneq\sup_U\|\mu(U)\|$.
Let $\mu\in D_0(S,V)$ and let $h:S\to\Qp$ be a continuous function.
We write $h\mu$ for the measure $U\mapsto\int_Uh\,d\mu$, and we have $\|h\mu\|\leq\|h\|_\infty\,\|\mu\|$.

Let $f:S\to S'$ be a continuous map between two such subsets.
The \emph{push-forward} of a distribution $\mu\in\mathcal D(S,V)$ is the distribution on $S'$ defined by
\[
 (f_*\mu)(U)\coloneq\mu\bigl(f^{-1}(U)\bigr).
\]
If $\mu$ is a measure, then $f_*\mu$ is a measure with $\|f_*\mu\|\leq\|\mu\|$, and $\int_{S'}h\,d(f_*\mu)=\int_S(h\circ f)\,d\mu$ for every continuous function $h:S'\to\Qp$.

Let $A$ and $X$ be compact open subsets of $\Zp$.
Every compact open subset of $A\times X$ is a finite disjoint union of products $I\times I'$ of compact open subsets $I\subseteq A$ and $I'\subseteq X$.
For $\mu\in\mathcal D(A,V)$ and $\beta\in\mathcal D(X,\Qp)$, the \emph{product} $\mu\otimes\beta\in\mathcal D(A\times X,V)$ is the distribution such that
\[
 (\mu\otimes\beta)(I\times I')=\beta(I')\,\mu(I).
\]
If $\mu$ and $\beta$ are measures, then $\mu\otimes\beta$ is a measure.
In this case, for the first projection $\operatorname{pr}_A:A\times X\to A$ and for every continuous function $h:X\to\Qp$, we have
\begin{equation}\label{eqAppProductProjection}
 (\operatorname{pr}_A)_*\bigl(h\,(\mu\otimes\beta)\bigr)=\Bigl(\int_Xh\,d\beta\Bigr)\,\mu .
\end{equation}
A distribution on $A\times X$ is a measure if and only if its values at the products $I\times I'$ are bounded.
Therefore, the map which sends a measure $\nu$ on $A\times X$ to the measure $I'\mapsto\nu(\,\cdot\times I')$ on $X$ is an isometric isomorphism
\begin{equation}\label{eqAppMeasureProduct}
 D_0(A\times X,V)\xrightarrow{\ \sim\ }D_0\bigl(X,D_0(A,V)\bigr).
\end{equation}

A distribution on $S$ with values in $V\llbracket t\rrbracket$ is a series $F=\sum_{k\geq0}t^kF_k$ with $F_k\in\mathcal D(S,V)$, and we write $[t^k]F\coloneq F_k$.
We say that $F$ is a \emph{measure} if every coefficient $F_k$ is a measure.
The operations defined above act on the distributions with values in $V\llbracket t\rrbracket$ coefficient by coefficient.

\begin{rema}\label{rmqCriticalFixedQuotientNorms}
In Section~\ref{secCriticalERL}, the measures with values in $\widetilde\Kscr_s$ are defined with the quotient norms $\|\cdot\|_m$ introduced in Subsubsection~\ref{subsecCriticalMeasures}.
The two definitions agree.
In fact, let $m\geq1$, and give $\Kscr_s$ the norm $\bigl\|\sum_{n\geq0}a_nq_s^n\bigr\|\coloneq\sup_n|a_n|_p\,p^{-n/p^s}$.
Then there is a constant $C_{s,m}>0$ such that
\[
 C_{s,m}^{-1}\,\max_{k<m}\|f_k\|\ \leq\ \Bigl\|\sum_{k<m}t^kf_k(\tq_s)\Bigr\|_m\ \leq\ C_{s,m}\,\max_{k<m}\|f_k\|
\]
for all $f_0,\dots,f_{m-1}\in\Kscr_s$.
By the description of the sections given in Proposition~\ref{propClosedBallColmezWang}, the norm $\|\cdot\|_m$ of a series $\sum_{n\geq0}c_n\tq_s^{\,n}$ with coefficients $c_n\in\BdR^+/t^m$ is equivalent to $\sup_n\|c_n\|_m\,p^{-n/p^s}$.
For the series $\sum_{k<m}t^kf_k(\tq_s)$, the coefficients $c_n$ belong to $\bigoplus_{k<m}t^k\breve K_s$.
This space has finite dimension over $\breve\Q_p$, so that the restriction of $\|\cdot\|_m$ to it is equivalent to the maximum of the absolute values of the coordinates.
Therefore, a distribution $F=\sum_{k\geq0}t^kF_k$ with values in $\widetilde\Kscr_s$ is a measure in the sense of Subsubsection~\ref{subsecCriticalMeasures} if and only if every $F_k$ is a measure with values in $\Kscr_s$.
\end{rema}

\subsection{Bernoulli distributions}\label{subsecBernoulliDist}
Let $B_j$ be the Bernoulli numbers, defined by $T/(e^T-1)=\sum_{j\geq0}B_jT^j/j!$, and let
\[
 B_k(Y)\coloneq\sum_{j=0}^k\binom kjB_j\,Y^{k-j}
\]
be the Bernoulli polynomials.
For $k\geq0$, the \emph{Bernoulli distribution} $\mathcal B_k\in\mathcal D(\Zp,\Qp)$ is defined by
\begin{equation}\label{eqAppBernoulliDefinition}
 \mathcal B_k(x+p^r\Zp)\coloneq p^{r(k-1)}B_k(x/p^r)\qquad(r\geq0,\ 0\leq x<p^r).
\end{equation}
It is additive by the multiplication formula $\sum_{i=0}^{p-1}B_k\bigl((Y+i)/p\bigr)=p^{1-k}B_k(Y)$.
We use the same symbol for the restriction of $\mathcal B_k$ to a compact open subset of $\Zp$.
For $0\leq x<p^r$, we have
\begin{equation}\label{eqAppBernoulliLeadingTerm}
 \mathcal B_k(x+p^r\Zp)=p^{-r}x^k+\sum_{j=1}^k\binom kjB_j\,x^{k-j}\,p^{r(j-1)} .
\end{equation}
In particular, $\mathcal B_0$ is the Haar distribution, whose mass at every coset $x+p^r\Zp$ is $p^{-r}$.
The absolute value of the sum over $j$ is bounded independently of $x$ and $r$.
Moreover, the element $p^{-r}x^k$ changes by an element of $\Zp$ when $x$ is replaced by another element of the coset $x+p^r\Zp$.
Therefore, there is a constant $C_k\geq1$, which only depends on $k$, such that
\begin{equation}\label{eqAppBernoulliEstimate}
 \bigl|\mathcal B_k(x+p^r\Zp)-p^{-r}x^k\bigr|_p\leq C_k\qquad\text{for all }x\in\Zp\text{ and }r\geq0 .
\end{equation}

Let $A$ be a compact open subset of $\Zp$, let $a\in\Zp^\times$, and put $X\coloneq a\Gamma_s$.
We write $\gamma_*$ for the push-forward of the distributions on $X$ by the multiplication by $\gamma$, and also for the push-forward of the distributions on $A\times X$ by the map $(z,x)\mapsto(z,\gamma x)$.
\begin{lemm}\label{lemAppBernoulliRegularization}
\leavevmode
\begin{enumerate}[(i)]
\item Let $k\geq1$. The distribution $(\gamma^k\gamma_*-1)\mathcal B_k$ on $X$ is a measure, and
\begin{equation}\label{eqAppBernoulliMoment}
 \int_Xx^{-k}\,d\bigl((\gamma^k\gamma_*-1)\mathcal B_k\bigr)=k\,p^{-s}\log\gamma .
\end{equation}
\item Let $j\geq0$, let $X'\subseteq\Zp$ be a non-empty compact open subset, and let $\mu\in\mathcal D(A,V)$. Then
\begin{equation}\label{eqAppBernoulliInjectivity}
 \mu\otimes\mathcal B_j\in D_0(A\times X',V)\quad\Longrightarrow\quad\mu=0 .
\end{equation}
\end{enumerate}
\end{lemm}
\begin{proof}
(i) Let $r\geq s$ and $x\in X$.
The mass of $(\gamma^k\gamma_*-1)\mathcal B_k$ at the coset $x+p^r\Zp$ is $\gamma^k\,\mathcal B_k(\gamma^{-1}x+p^r\Zp)-\mathcal B_k(x+p^r\Zp)$.
By \eqref{eqAppBernoulliEstimate}, each of the two terms differs from $p^{-r}x^k$ by an element of absolute value at most $C_k$.
Therefore, $(\gamma^k\gamma_*-1)\mathcal B_k$ is a measure.

Put $n\coloneq p^{r-s}$ and $X_j\coloneq a\gamma^j+p^r\Zp$ for $j\in\Z$.
Then $X_{j+n}=X_j$ and $\gamma^{-1}X_j=X_{j-1}$, and the subsets $X_0,\dots,X_{n-1}$ are the cosets of $X$ modulo $p^r$.
The Riemann sum of the function $x^{-k}$ at the points $a\gamma^j$ is a telescoping sum:
\[
 \sum_{j=0}^{n-1}(a\gamma^j)^{-k}\bigl(\gamma^k\,\mathcal B_k(X_{j-1})-\mathcal B_k(X_j)\bigr)=(\gamma^{kn}-1)\,(a\gamma^{n-1})^{-k}\,\mathcal B_k(X_{n-1}).
\]
By \eqref{eqAppBernoulliEstimate}, the element $(a\gamma^{n-1})^{-k}\,\mathcal B_k(X_{n-1})$ differs from $p^{-r}$ by an element of absolute value at most $C_k$.
Since $\gamma^{kn}-1=\exp(k\,p^{r-s}\log\gamma)-1$, the Riemann sums tend to $k\,p^{-s}\log\gamma$ when $r$ tends to infinity.

(ii) Let $I\subseteq A$ be a compact open subset, and let $x_0$ be a non-zero element of $X'$.
The mass of $\mu\otimes\mathcal B_j$ at $I\times(x_0+p^r\Zp)$ is $\mathcal B_j(x_0+p^r\Zp)\,\mu(I)$.
By \eqref{eqAppBernoulliEstimate}, the absolute value of $\mathcal B_j(x_0+p^r\Zp)$ tends to infinity with $r$.
If $\mu\otimes\mathcal B_j$ is a measure, we obtain $\mu(I)=0$.
\end{proof}

\subsection{The Amice transform and a division lemma}
We write $\mathrm{sh}_*$ for the push-forward of the distributions on $\Zp$ by the translation $y\mapsto y+1$, and also for the push-forward of the distributions on $A\times\Zp$ by the map $(z,y)\mapsto(z,y+1)$.
The \emph{Amice transform} of a measure $\mu\in D_0(\Zp,V)$ is the series
\[
 \operatorname{Am}(\mu)(T)\coloneq\sum_{n\geq0}\Bigl(\int_{\Zp}\binom yn\,\mu(dy)\Bigr)T^n\in V\llbracket T\rrbracket .
\]
The following Lemma is well-known.
\begin{lemm}\label{lem:amice-banach}
The Amice transform is an isomorphism from $D_0(\Zp,V)$ to the space of the series $\sum_{n\geq0}v_nT^n\in V\llbracket T\rrbracket$ whose coefficients are bounded, and the norm of a measure $\mu$ is the supremum of the norms of the coefficients of $\operatorname{Am}(\mu)$.
Moreover, for every $\mu\in D_0(\Zp,V)$ and every $T_0\in p\Zp$, we have
\begin{equation}\label{eqAppAmiceProperties}
 \operatorname{Am}(\mathrm{sh}_*\mu)(T)=(1+T)\operatorname{Am}(\mu)(T),\qquad\operatorname{Am}(\mu)(T_0)=\int_{\Zp}(1+T_0)^y\,\mu(dy).
\end{equation}
\end{lemm}

\begin{lemm}\label{lemCriticalBoundedDivision}
Let $c\in1+p\Zp$ and let $\nu\in\mathcal D(A\times\Zp,V)$.
\begin{enumerate}[(i)]
\item If $c\neq1$, then the operator $c\,\mathrm{sh}_*-1$ is bijective on $\mathcal D(A\times\Zp,V)$.
\item If $\mathrm{sh}_*\nu=\nu$, then $\nu=\lambda\otimes\mathcal B_0$, where $\lambda\in\mathcal D(A,V)$ is the distribution $I\mapsto\nu(I\times\Zp)$.
\item Assume that $\nu$ is a measure. There is a measure $\kappa$ on $A\times\Zp$ such that $(c\,\mathrm{sh}_*-1)\kappa=\nu$ if and only if
\begin{equation}\label{eqAppDivisionCriterion}
 \int_{I\times\Zp}c^{-y}\,\nu(dz,dy)=0\qquad\text{for every compact open subset }I\subseteq A .
\end{equation}
\end{enumerate}
\end{lemm}
\begin{proof}
Let $I\subseteq A$ be a compact open subset and let $r\geq0$.
The operator $\mathrm{sh}_*$ permutes cyclically the masses of a distribution at the $p^r$ subsets $I\times(y+p^r\Zp)$.
Therefore, $(c\,\mathrm{sh}_*)^{p^r}$ multiplies the family of these masses by $c^{p^r}$.
If $c\neq1$, then $c^{p^r}\neq1$ because $p$ is odd, so that $c\,\mathrm{sh}_*-1$ is invertible on the families of $p^r$ masses.
The inverses are compatible when $I$ and $r$ vary, which proves (i).
If $\mathrm{sh}_*\nu=\nu$, the $p^r$ masses of $\nu$ are equal and their sum is $\lambda(I)$, which proves (ii).

(iii) By \eqref{eqAppMeasureProduct}, a measure on $A\times\Zp$ is a measure on $\Zp$ with values in the Banach space $D_0(A,V)$, and Lemma~\ref{lem:amice-banach} applies to it.
We write $\operatorname{Am}(\nu)(T)=\sum_{n\geq0}\nu_nT^n$, with $\nu_n\in D_0(A,V)$, and we put $T_0\coloneq c^{-1}-1\in p\Zp$.
By \eqref{eqAppAmiceProperties}, for every measure $\kappa$ on $A\times\Zp$ we have
\[
 \operatorname{Am}\bigl((c\,\mathrm{sh}_*-1)\kappa\bigr)(T)=c\,(T-T_0)\operatorname{Am}(\kappa)(T),
\]
and $\operatorname{Am}(\nu)(T_0)$ is the measure $I\mapsto\int_{I\times\Zp}c^{-y}\,\nu(dz,dy)$ on $A$.
Therefore, the condition \eqref{eqAppDivisionCriterion} is equivalent to $\operatorname{Am}(\nu)(T_0)=0$, and it is necessary.
Conversely, assume that $\operatorname{Am}(\nu)(T_0)=0$, and put $\kappa_n\coloneq c^{-1}\sum_{j\geq0}T_0^{\,j}\,\nu_{n+1+j}$ for $n\geq0$.
The norms of the measures $\kappa_n$ are bounded by $\|\nu\|$, and $\operatorname{Am}(\nu)(T)=c\,(T-T_0)\sum_{n\geq0}\kappa_nT^n$.
By Lemma~\ref{lem:amice-banach}, the measure $\kappa$ with Amice transform $\sum_{n\geq0}\kappa_nT^n$ satisfies $(c\,\mathrm{sh}_*-1)\kappa=\nu$.
\end{proof}
We now return to the subset $X=a\Gamma_s$.
Since $p$ is odd, the map $x\mapsto\log(x/a)/\log\gamma$ is a homeomorphism from $X$ to $\Zp$.
It transforms the multiplication by $\gamma$ into the translation $y\mapsto y+1$, and the function $x^{-k}$ into the function $a^{-k}\gamma^{-ky}$.
Therefore, Lemma~\ref{lemCriticalBoundedDivision} applies to the operator $\gamma^k\gamma_*-1$ on $\mathcal D(A\times X,V)$, with $c=\gamma^k$.
For a measure $\nu$ on $A\times X$, the condition \eqref{eqAppDivisionCriterion} is then the condition $(\operatorname{pr}_A)_*(x^{-k}\nu)=0$.
\begin{lemm}\label{lemAppBernoulliDecomposition}
Let $k\geq1$, and let $F\in\mathcal D(A\times X,V)$ be a distribution such that $(\gamma^k\gamma_*-1)F$ is a measure.
Then there is a unique distribution $\mu\in\mathcal D(A,V)$ such that
\begin{equation}\label{eqAppBernoulliDecomposition}
 F-\mu\otimes\mathcal B_k\in D_0(A\times X,V).
\end{equation}
The distribution $\mu$ is the measure
\begin{equation}\label{eqAppObstructionMeasure}
 \mu=\frac{p^s}{k\log\gamma}\,(\operatorname{pr}_A)_*\bigl(x^{-k}\,(\gamma^k\gamma_*-1)F\bigr).
\end{equation}
\end{lemm}
\begin{proof}
The uniqueness follows from \eqref{eqAppBernoulliInjectivity}.
Let $\mu$ be the measure defined in Equation~\eqref{eqAppObstructionMeasure}, and put
\[
 \nu\coloneq(\gamma^k\gamma_*-1)(F-\mu\otimes\mathcal B_k)=(\gamma^k\gamma_*-1)F-\mu\otimes(\gamma^k\gamma_*-1)\mathcal B_k .
\]
By Lemma~\ref{lemAppBernoulliRegularization}(i), the distribution $\nu$ is a measure, and \eqref{eqAppProductProjection} and \eqref{eqAppBernoulliMoment} imply that
\[
 (\operatorname{pr}_A)_*(x^{-k}\nu)=(\operatorname{pr}_A)_*\bigl(x^{-k}\,(\gamma^k\gamma_*-1)F\bigr)-k\,p^{-s}\log\gamma\cdot\mu=0 .
\]
By Lemma~\ref{lemCriticalBoundedDivision}(iii), there is a measure $\kappa$ on $A\times X$ such that $(\gamma^k\gamma_*-1)\kappa=\nu$.
By Lemma~\ref{lemCriticalBoundedDivision}(i), we obtain $F-\mu\otimes\mathcal B_k=\kappa$.
\end{proof}

\subsection{Bounded primitives on the primitive vectors}
Let $W=\Zp^2\setminus p\Zp^2$ be the set of the primitive vectors, and let
\[
 P_s=\{g=(u_g,v_g):\ u_g,v_g\in p^s\Zp\},\qquad\rho(g)=\begin{pmatrix}1&u_g\\0&e^{v_g}\end{pmatrix},
\]
be the group and the anti-homomorphism defined in Subsubsection~\ref{subsectionLieAlgebraCoho}.
The group $\rho(P_s)$ acts on the right on the row vectors of $W$ by
\[
 (z,x)\,\rho(g)=(z,\ u_gz+e^{v_g}x).
\]
Let $\partial:V\to V$ be a bounded linear operator.
The group $P_s$ acts on the left on $tV\llbracket t\rrbracket$ by
\begin{equation}\label{eqAppCoefficientAction}
 g\Bigl(\sum_{k\geq1}t^kf_k\Bigr)\coloneq\sum_{k\geq1}e^{kv_g}\,t^k\exp(u_gt\,\partial)f_k,\qquad\exp(u_gt\,\partial)f\coloneq\sum_{j\geq0}\frac{u_g^{\,j}\,t^j}{j!}\,\partial^jf .
\end{equation}
In Section~\ref{secCriticalERL}, we will use the results of this appendix in two cases.
In the first case, $V$ is the subspace of $\Kscr_s$ of the series $\sum_{n\geq1}a_nq_s^n$ and $\partial=p^{-s}q_s\,d/dq_s$.
In the second case, $V=\breve K_s$ and $\partial=0$.
By Lemma~\ref{lemDifferentialOperatorsCritical}, in the two cases the action defined in Equation~\eqref{eqAppCoefficientAction} is the action of $P_s$ on the elements $\sum_{k\geq1}t^kf_k(\tq_s)$ of $t\widetilde\Kscr_s$.

For $g\in P_s$, we write $g_*$ for the push-forward of the distributions on $W$ by the map $w\mapsto w\rho(g)$.
As in Subsubsection~\ref{subsecCriticalMeasures}, the group $P_s$ acts on $\mathcal D(W,tV\llbracket t\rrbracket)$ by $(g*F)(U)\coloneq g\bigl((g_*F)(U)\bigr)$, and we put
\begin{equation}\label{eqAppGroupCoboundary}
 dF(g)\coloneq g*F-F .
\end{equation}
The operator $\partial$ acts on $\mathcal D(W,V)$ through the values of the distributions, and it preserves the measures.
Let $F=\sum_{k\geq1}t^kF_k\in\mathcal D(W,tV\llbracket t\rrbracket)$, let $k\geq1$ and let $u\in p^s\Zp$.
By the definition of the action in Equation~\eqref{eqAppCoefficientAction}, we have
\begin{align}
 [t^k]\,dF\bigl((0,\log\gamma)\bigr)&=\gamma^k\,(0,\log\gamma)_*F_k-F_k,\label{eqAppCocycleLk}\\
 [t^k]\,dF\bigl((u,0)\bigr)&=\sum_{\ell=1}^k\frac{u^{k-\ell}}{(k-\ell)!}\,\partial^{k-\ell}\bigl((u,0)_*F_\ell\bigr)-F_k .\label{eqAppUpperCoboundary}
\end{align}
We write $\delta_0$ for the Dirac measure at $0$.
\begin{prop}\label{propCriticalBoundedPositivePrimitive}
Let $F=\sum_{k\geq1}t^kF_k\in\mathcal D(W,tV\llbracket t\rrbracket)$ be a distribution such that $dF(g)$ is a measure for every $g\in P_s$.
\begin{enumerate}[(i)]
\item The restriction of $F$ to $\Zp^\times\times\Zp$ is a measure.
\item Let $a\in\Zp^\times$. For every $k\geq1$, there is a unique element $b_k\in V$ such that the restriction of $F_k$ to $p\Zp\times a\Gamma_s$ is congruent to $b_k\,\delta_0\otimes\mathcal B_k$ modulo the measures. Moreover, $\partial b_k=0$.
\item If $\partial$ is injective, then $F$ is a measure.
\end{enumerate}
\end{prop}
\begin{proof}
By hypothesis, the distributions \eqref{eqAppCocycleLk} and \eqref{eqAppUpperCoboundary} are measures.

We first  consider the subsets $p\Zp\times a\Gamma_s$.
Put $A\coloneq p\Zp$ and $X\coloneq a\Gamma_s$.
The group $\rho(P_s)$ preserves $A\times X$, and the restriction of $(0,\log\gamma)_*$ to the distributions on $A\times X$ is the operator $\gamma_*$.
By \eqref{eqAppCocycleLk} and Lemma~\ref{lemAppBernoulliDecomposition}, for every $k\geq1$ there is a unique measure $\mu_k$ on $A$ such that $F_k-\mu_k\otimes\mathcal B_k$ is a measure on $A\times X$.
We put $\mu_0\coloneq0$, and we first prove that
\begin{equation}\label{eqAppObstructionRecurrence}
 k\,z\,\mu_k=\partial\mu_{k-1}\qquad\text{for every }k\geq1 .
\end{equation}
Let $u\in p^s\Zp$, and write $u_*$ for the operator $(u,0)_*$, which is the push-forward by the map $(z,x)\mapsto(z,x+uz)$.
Let $\mu$ be a measure on $A$ and let $\ell\geq0$.
Let $I\subseteq A$ be a compact open subset, let $x\in X$ and let $r\geq s$.
We divide $I$ into finitely many compact open subsets $I_i$ on which $uz$ is constant modulo $p^r$, and we choose $z_i\in I_i$.
Then
\[
 u_*(\mu\otimes\mathcal B_\ell)\bigl(I\times(x+p^r\Zp)\bigr)=\sum_i\mathcal B_\ell(x-uz_i+p^r\Zp)\,\mu(I_i).
\]
By \eqref{eqAppBernoulliEstimate}, this mass differs from $p^{-r}\int_I(x-uz)^\ell\,\mu(dz)$ by an element of norm at most $C_\ell\,\|\mu\|$.
We expand $(x-uz)^\ell$, and we apply \eqref{eqAppBernoulliEstimate} to each element $p^{-r}x^{\ell-j}$.
We obtain
\begin{equation}\label{eqAppUnipotentBernoulli}
 u_*(\mu\otimes\mathcal B_\ell)\equiv\sum_{j=0}^{\ell}\binom{\ell}{j}(-u)^j\,(z^j\mu)\otimes\mathcal B_{\ell-j}\pmod{D_0(A\times X,V)} .
\end{equation}
The operators $u_*$ and $\partial$ preserve the measures.
Therefore, \eqref{eqAppUpperCoboundary} and \eqref{eqAppUnipotentBernoulli}, applied to the measures $\mu_\ell$, imply that
\begin{equation}\label{eqAppQuotientPolynomial}
 \sum_{\ell=1}^k\sum_{j=0}^{\ell}\frac{(-1)^j\binom{\ell}{j}}{(k-\ell)!}\,u^{k-\ell+j}\,\partial^{k-\ell}(z^j\mu_\ell)\otimes\mathcal B_{\ell-j}\ \equiv\ \mu_k\otimes\mathcal B_k\pmod{D_0(A\times X,V)} .
\end{equation}
The left-hand side is a polynomial in $u$ of degree at most $k$, whose coefficients are distributions which do not depend on $u$, and its constant coefficient is $\mu_k\otimes\mathcal B_k$.
The congruence holds for the $k$ values $u=ip^s$ with $1\leq i\leq k$.
Since the Vandermonde matrix of these values is invertible, the coefficient of each positive power of $u$ is a measure.
The coefficient of $u$ is $(\partial\mu_{k-1}-k\,z\,\mu_k)\otimes\mathcal B_{k-1}$, and \eqref{eqAppBernoulliInjectivity} implies \eqref{eqAppObstructionRecurrence}.

We now prove by induction on $k\geq0$ that $\mu_k=b_k\,\delta_0$ for an element $b_k\in V$, with $b_0=0$.
Let $k\geq1$, and assume that $\mu_{k-1}=b_{k-1}\,\delta_0$.
By \eqref{eqAppObstructionRecurrence}, we have $k\,z\,\mu_k=(\partial b_{k-1})\,\delta_0$.
We evaluate the two sides at $p^r\Zp$, for $r\geq1$, and we obtain
\[
 \|\partial b_{k-1}\|=\Bigl\|k\int_{p^r\Zp}z\,\mu_k(dz)\Bigr\|\leq p^{-r}\,\|\mu_k\| .
\]
Therefore, $\partial b_{k-1}=0$ and $z\,\mu_k=0$.
The function $z^{-1}$ is continuous on every compact open subset $I\subseteq A$ which does not contain $0$, so that $\mu_k(I)=0$ for such a subset.
We deduce that $\mu_k=b_k\,\delta_0$ with $b_k\coloneq\mu_k(A)$.
The induction proves that $\mu_k=b_k\,\delta_0$ and $\partial b_k=0$ for every $k\geq1$, which is the assertion (ii).
The uniqueness of $b_k$ follows from \eqref{eqAppBernoulliInjectivity}.

We now consider the subset $\Zp^\times \times \Zp$. Let $y_0\in\Zp$, put $J\coloneq y_0+p^s\Zp$, and let $W_J$ be the set of the vectors $(z,x)\in\Zp^\times\times\Zp$ such that $x/z\in J$.
In the coordinates $(z,y)\coloneq(z,x/z)$, which identify $W_J$ with $\Zp^\times\times J$, the matrix $\rho(g)$ acts by $(z,y)\mapsto(z,\ u_g+e^{v_g}y)$.
Therefore, $\rho(P_s)$ preserves $W_J$.
We prove by induction on $k\geq1$ that $F_k$ is a measure on $\Zp^\times\times J$.
Let $k\geq1$, and assume that $F_\ell$ is a measure on $\Zp^\times\times J$ for $1\leq\ell<k$.
The operator $(p^s,0)_*$ is the push-forward by the map $(z,y)\mapsto(z,y+p^s)$.
By \eqref{eqAppUpperCoboundary} for $u=p^s$ and by the induction hypothesis, the distribution $\nu\coloneq\bigl((p^s,0)_*-1\bigr)F_k$ is a measure, and $\nu(I\times J)=0$ for every compact open subset $I\subseteq\Zp^\times$.
In the coordinate $(y-y_0)/p^s$ on $J$, the operator $(p^s,0)_*$ is the operator $\mathrm{sh}_*$, and the condition \eqref{eqAppDivisionCriterion} holds for $\nu$ and $c=1$.
By Lemma~\ref{lemCriticalBoundedDivision}(iii) and (ii), there are a measure $\kappa$ on $\Zp^\times\times J$ and a distribution $\lambda\in\mathcal D(\Zp^\times,V)$ such that
\[
 F_k=\kappa+\lambda\otimes\mathcal B_0 .
\]
The operator $(0,\log\gamma)_*$ is the push-forward by the map $(z,y)\mapsto(z,\gamma y)$.
The multiplication by $\gamma$ permutes the cosets of $J$ modulo each power of $p$, so that $(0,\log\gamma)_*$ fixes $\lambda\otimes\mathcal B_0$.
By \eqref{eqAppCocycleLk}, the distribution
\[
 \bigl(\gamma^k\,(0,\log\gamma)_*-1\bigr)(F_k-\kappa)=(\gamma^k-1)\,\lambda\otimes\mathcal B_0
\]
is therefore a measure.
Since $\gamma^k\neq1$, \eqref{eqAppBernoulliInjectivity} implies that $\lambda=0$, so that $F_k=\kappa$ is a measure.
The subsets $W_J$ form a finite partition of $\Zp^\times\times\Zp$, which proves (i).

We can now conclude.
If $\partial$ is injective, then $b_k=0$ for every $k\geq1$ and every $a\in\Zp^\times$, by (ii).
The subset $\Zp^\times\times\Zp$ and the subsets $p\Zp\times a\Gamma_s$, where $a$ runs through a set of representatives of $\Zp^\times/\Gamma_s$, form a finite partition of $W$.
Therefore, (i) and (ii) imply (iii).
\end{proof}
\begin{rema}\label{rmqAppBernoulliPhantoms}
The assertion (ii) of Proposition~\ref{propCriticalBoundedPositivePrimitive} cannot be improved.
In fact, let $k\geq1$ and $a\in\Zp^\times$, let $b\in V$ be an element such that $\partial b=0$, and let $F$ be the extension by zero to $W$ of the distribution $t^k\,b\,\delta_0\otimes\mathcal B_k$ on $p\Zp\times a\Gamma_s$.
For $g\in P_s$, we have
\[
 dF(g)=t^k\,b\,\delta_0\otimes\bigl(e^{kv_g}\,(e^{v_g})_*\mathcal B_k-\mathcal B_k\bigr),
\]
where $(e^{v_g})_*$ is the push-forward by the multiplication by $e^{v_g}$ on $a\Gamma_s$.
By \eqref{eqAppBernoulliEstimate}, this distribution is a measure.
\end{rema}

\clearpage

\section{Extraction of a Taylor series coefficient in a limit}
\label{secDeltaLimitCriterion}
The cocycle of Subsubsection~\ref{subsecCriticalCalculation} is an integral against a product of two Bernoulli measures, and such an integral is a limit of finite sums.
In this appendix, we prove that it is an analytic function of the group variables, and we compute the Taylor coefficient which Proposition~\ref{propDelta2} requires.
The result is used in the proof of Lemma~\ref{lemCriticalDeltaLimit}.

Throughout this appendix, $p$ is odd, $s\geq1$ is an integer and $V$ is a Banach space over $\Qp$.
For $h\geq1$, we use the group
\[
 P_h=\{g=(u_g,v_g):\ u_g,v_g\in p^h\Zp\},\qquad\rho(g)=\begin{pmatrix}1&u_g\\0&e^{v_g}\end{pmatrix},
\]
with the group law and the anti-homomorphism $\rho$ of Subsubsection~\ref{subsectionLieAlgebraCoho}.
The symbol $t$ is a formal variable.
We identify $tV\llbracket t\rrbracket/t^2V\llbracket t\rrbracket$ with $V$ by $ta\mapsto a$, and we give it the norm $\|ta\|\coloneq\|a\|$.
The group $P_h$ acts on this space by $g(ta)=e^{v_g}\,ta$.
A function $f$ on $P_h\times P_h$ with values in this space is \emph{analytic} if it is a power series in the variables $u_\sigma/p^h$, $v_\sigma/p^h$, $u_\tau/p^h$ and $v_\tau/p^h$ whose coefficients tend to zero, and we write $\|f\|_{\mathrm{an}}$ for the supremum of the norms of these coefficients.
For such a function, we put
\[
 \delta^2f\coloneq[u_\sigma v_\tau]f-[v_\sigma u_\tau]f,
\]
where $[u_\sigma v_\tau]f$ and $[v_\sigma u_\tau]f$ are the coefficients of $u_\sigma v_\tau$ and of $v_\sigma u_\tau$ in the expansion of $f(\sigma,\tau)$.
For a cocycle, this is the element $\delta^2$ of Proposition~\ref{propDelta2}.
In Section~\ref{secCriticalERL}, the space $V$ is $\Hrm^0(\breve B_s^s,\Ocal_{\breve B_s^s})$.

\subsection{Bernoulli distributions and analytic test functions}
Let $X=c+p^s\Zp$, with $0\leq c<p^s$.
We write $\mathcal D(X,\Qp)$ for the space of the finitely additive functions on the compact open subsets of $X$ with values in $\Qp$, and $D_0(X,\Qp)$ for the subspace of the measures, with the norm
\[
 \|\nu\|\coloneq\sup_{U}|\nu(U)|_p .
\]
The Bernoulli distributions of Appendix~\ref{appBoundedPrimitives} restrict to elements of $\mathcal D(X,\Qp)$.
For $r\geq s$ and for $x\in X$ with $0\leq x<p^r$, we have
\[
 \mathcal B_0(x+p^r\Zp)=p^{-r},\qquad\mathcal B_1(x+p^r\Zp)=p^{-r}x-\frac12 .
\]
For $R>1$, let $\mathscr A_R(X,V)$ be the space of the analytic functions with values in $V$ on the closed disc $|x-c|_p\leq p^{-s}R$.
In the coordinate $Z_{\mathrm{an}}\coloneq(x-c)/p^s$, a function $\phi\in\mathscr A_R(X,V)$ is a series
\[
 \phi(c+p^sZ_{\mathrm{an}})=\sum_{n\geq0}c_nZ_{\mathrm{an}}^n,\qquad c_n\in V,\qquad\|c_n\|R^n\longrightarrow0,
\]
and we put $\|\phi\|_R\coloneq\sup_n\|c_n\|R^n$.
Let $J=d+p^s\Zp$, with $0\leq d<p^s$.
We define $\mathscr A_R(X\times J,V)$ in the same way, by the series
\[
 \phi(c+p^sZ_{\mathrm{an}},d+p^sB)=\sum_{i,j\geq0}c_{ij}Z_{\mathrm{an}}^iB^j,\qquad\|c_{ij}\|R^{i+j}\longrightarrow0,
\]
with the norm $\|\phi\|_R\coloneq\sup_{i,j}\|c_{ij}\|R^{i+j}$.
Let $B_n$ be the Bernoulli numbers, defined by $T/(e^T-1)=\sum_{n\geq0}B_nT^n/n!$.
For $r\geq s$ and $\phi\in\mathscr A_R(X,V)$, we put
\begin{equation}\label{eqAuxBernoulliAverages}
 H_{X,r}(\phi)\coloneq p^{-r}\sum_{j=0}^{p^{r-s}-1}\phi(c+p^sj),\qquad H_X(\phi)\coloneq p^{-s}\sum_{n\geq0}c_nB_n .
\end{equation}
We call $H_X$ the \emph{Volkenborn functional}.
We write $H_X\otimes H_J$ for the functional on $\mathscr A_R(X\times J,V)$ which applies $H_X$ in the first variable and $H_J$ in the second one.
\begin{lemm}\label{lemAuxVolkenbornLimit}
The operators $H_{X,r}$ and $H_X$ from $\mathscr A_R(X,V)$ to $V$ have norm at most $p^{s+1}$, and $H_{X,r}$ converges to $H_X$ in the operator norm when $r$ tends to infinity.
The same holds for $H_{X,r}\otimes H_{J,r}$ and $H_X\otimes H_J$, with the bound $p^{2s+2}$.
\end{lemm}
\begin{proof}
For all integers $m,n\geq0$, we have
\[
 \Bigl|p^{-m}\sum_{j=0}^{p^m-1}j^n\Bigr|_p\leq p,\qquad p^{-m}\sum_{j=0}^{p^m-1}j^n\longrightarrow B_n\quad(m\to\infty).
\]
The bound follows by induction on $m$ from the binomial expansion, and the limit follows from the formula for the sums of powers in terms of the Bernoulli polynomials.
This gives the bounds on the norms, because $\|c_n\|\leq\|\phi\|_R$.
Let $\|\phi\|_R\leq1$ and $d\geq1$.
The terms of degree at least $d$ of $\phi$ contribute at most $p^{s+1}R^{-d}$ to the norm of $(H_{X,r}-H_X)(\phi)$, and the values on the monomials of degree less than $d$ converge.
Therefore, $\|H_{X,r}-H_X\|$ tends to zero.
\end{proof}
Let $z\in\Zp$ and $g=(u_g,v_g)\in P_s$.
The map $x\mapsto e^{v_g}x+u_gz$ preserves $X$, and we write $g_*$ for the push-forward of the distributions by this map:
\[
 (g_*\nu)(U)\coloneq\nu\bigl(\{x\in X:\ e^{v_g}x+u_gz\in U\}\bigr).
\]
We define
\begin{equation}\label{eqAuxAffineBernoulliDifference}
 \nu_{z,g}\coloneq u_gz\,\mathcal B_0+e^{v_g}\,g_*\mathcal B_1-\mathcal B_1\in\mathcal D(X,\Qp).
\end{equation}
\begin{lemm}\label{lemAffineBernoulliMoments}
Let $z\in\Zp$ and $g\in P_s$.
\begin{enumerate}[(i)]
\item The distribution $\nu_{z,g}$ is a measure, and $\|\nu_{z,g}\|\leq1$.
\item Let $1<R'<R$, let $\phi\in\mathscr A_R(X,V)$, and let $\Phi\in\mathscr A_{R'}(X,V)$ be a primitive of $\phi$. Then
\begin{equation}\label{eqAuxExactAffineMoment}
 \int_X\phi(x)\,\nu_{z,g}(dx)=H_X\bigl(\Phi(e^{v_g}x+u_gz)-\Phi(x)\bigr).
\end{equation}
\item The integral \eqref{eqAuxExactAffineMoment} is an analytic function of $g\in P_s$ in the coordinates $u_g/p^s$ and $v_g/p^s$, and
\begin{equation}\label{eqAuxExactMomentDerivatives}
 \frac{\partial}{\partial u_g}\Big|_{g=1}\int_X\phi\,d\nu_{z,g}=z\,H_X(\phi),\qquad\frac{\partial}{\partial v_g}\Big|_{g=1}\int_X\phi\,d\nu_{z,g}=H_X(x\phi).
\end{equation}
\end{enumerate}
\end{lemm}
\begin{proof}
(i) Put $\gamma\coloneq e^{v_g}$.
Let $r\geq s$ and $x\in X$ with $0\leq x<p^r$, and let $x'$ be the representative in $[0,p^r)$ of $\gamma^{-1}(x-u_gz)$ modulo $p^r$.
Then
\begin{equation}\label{eqAuxCosetMass}
 \nu_{z,g}(x+p^r\Zp)=p^{-r}\bigl(\gamma x'+u_gz-x\bigr)+\frac{1-\gamma}2 .
\end{equation}
The element $\gamma x'+u_gz-x$ belongs to $p^r\Zp$, and $p$ is odd, which gives (i).

(ii) The primitive of $\phi$ which vanishes at $c$ is
\[
\begin{aligned}
  &\Phi(c+p^sZ_{\mathrm{an}})=p^s\sum_{n\geq0}\frac{c_n}{n+1}\,Z_{\mathrm{an}}^{n+1},\\
  &\|\Phi\|_{R'}\leq p^{-s}R'\,\sup_{n\geq0}\Bigl(\frac{R'}R\Bigr)^n|n+1|_p^{-1}\,\|\phi\|_R ,
\end{aligned}
\]
and the two sides of \eqref{eqAuxExactAffineMoment} do not depend on the primitive.
Since $\gamma x'+u_gz-x\in p^r\Zp$, the Taylor expansion of $\Phi$ at $x$ gives
\[
\begin{aligned}
  &p^{-r}\bigl(\Phi(\gamma x'+u_gz)-\Phi(x)\bigr)=p^{-r}\bigl(\gamma x'+u_gz-x\bigr)\phi(x)+\epsilon_r(x),\\
  &\|\epsilon_r(x)\|\leq C\,p^{-r}\|\phi\|_R ,
\end{aligned}
\]
where the constant $C$ only depends on $s$, $R$ and $R'$.
We sum over the representatives $x$.
The map $x\mapsto x'$ is a permutation of the representatives, so that the left-hand side becomes $H_{X,r}\bigl(\Phi(\gamma x+u_gz)-\Phi(x)\bigr)$.
By \eqref{eqAuxCosetMass}, the right-hand side becomes
\[
 \sum_x\phi(x)\,\nu_{z,g}(x+p^r\Zp)-\frac{1-\gamma}2\,p^r\,H_{X,r}(\phi)+\sum_x\epsilon_r(x).
\]
The second term tends to zero because the operators $H_{X,r}$ are uniformly bounded, the third one by the bound on $\epsilon_r(x)$, and the first one tends to the integral of $\phi$.
We conclude by the convergence of $H_{X,r}$ to $H_X$ on $\mathscr A_{R'}(X,V)$.

(iii) In the coordinate $Z_{\mathrm{an}}$, the substitution $x\mapsto e^{v_g}x+u_gz$ is
\[
 Z_{\mathrm{an}}\longmapsto e^{v_g}Z_{\mathrm{an}}+\frac{(e^{v_g}-1)c+u_gz}{p^s}.
\]
The two coefficients are power series in $u_g/p^s$ and $v_g/p^s$ with coefficients of norm at most one.
Therefore, the substitution preserves the disc of radius $R'$, and the composite of $\Phi$ with it is an analytic function of $g$ with values in $\mathscr A_{R'}(X,V)$, of norm at most $\|\Phi\|_{R'}$.
The functional $H_X$ is bounded, so that the right-hand side of \eqref{eqAuxExactAffineMoment} is analytic.
Its derivatives at the identity are $H_X(z\,\Phi')$ and $H_X(x\,\Phi')$, which gives \eqref{eqAuxExactMomentDerivatives}.
\end{proof}

\subsection{The criterion for a cup product}
Let $z,y\in\Zp$, let $X=c+p^s\Zp$ and $J=d+p^s\Zp$ be as above, and let $h\geq s$.
The group variables are $\sigma,\tau\in P_h$, with $\sigma=(u_\sigma,v_\sigma)$ and $\tau=(u_\tau,v_\tau)$.
An \emph{analytic family} $\tau\mapsto\phi_\tau$ in $\mathscr A_R(X\times J,V)$ is a series
\[
\begin{aligned}
  &\phi_\tau(c+p^sZ_{\mathrm{an}},d+p^sB)=\sum_{i,j,m,n\geq0}c_{ijmn}\,Z_{\mathrm{an}}^iB^j\,(u_\tau/p^h)^m(v_\tau/p^h)^n,\\
  &c_{ijmn}\in V,
\end{aligned}
\]
such that $\|c_{ijmn}\|R^{i+j}$ tends to zero when $i+j+m+n$ tends to infinity.
We put $\|\phi\|_{h,R}\coloneq\sup\|c_{ijmn}\|R^{i+j}$, and we write $\phi_1$ for the member of the family at $\tau=1$.
For an analytic family $\phi$, we define
\begin{equation}\label{eqAuxTwoMomentCochains}
 f(\sigma,\tau)\coloneq t\,e^{v_\tau}\int_{X\times J}\phi_\tau(x,b)\,\nu_{z,\sigma}(dx)\,\nu_{y,\tau}(db),
\end{equation}
where we integrate successively in $x$ and in $b$.
\begin{prop}\label{propDeltaLimitCriterion}
\leavevmode
\begin{enumerate}[(1)]
\item The function $f$ is analytic on $P_h\times P_h$, and
\begin{equation}\label{eqAuxDeltaLimit}
 \delta^2f=t\,(H_X\otimes H_J)\bigl((zb-yx)\,\phi_1(x,b)\bigr).
\end{equation}
Moreover, there is a constant $C$, which only depends on $s$ and $R$, such that $\|f\|_{\mathrm{an}}\leq C\,\|\phi\|_{h,R}$.
\item Let $(z_i,y_i)_{i\geq0}$ be a sequence in $\Zp^2$, and let $(\phi_i)_{i\geq0}$ be a sequence of analytic families such that $\|\phi_i\|_{h,R}$ tends to zero.
Let $f_i$ be the function \eqref{eqAuxTwoMomentCochains} attached to $z_i$, $y_i$ and $\phi_i$.
Then the series $\sum_if_i$ converges to an analytic function on $P_h\times P_h$, and
\[
 \delta^2\Bigl(\sum_{i\geq0}f_i\Bigr)=\sum_{i\geq0}\delta^2f_i .
\]
\item Let $Z$ and $Y$ be compact subsets of $\Zp$, and let $\mu$ be a measure on $Z\times Y$ with values in $\Qp$.
Let $(z,y)\mapsto\phi(z,y)$ be a map from $Z\times Y$ to the space of the analytic families which is continuous for the norm $\|\cdot\|_{h,R}$, and let $f(z,y)$ be the function \eqref{eqAuxTwoMomentCochains} attached to $z$, $y$ and $\phi(z,y)$.
Then the integral of $f(z,y)$ against $\mu$ is an analytic function on $P_h\times P_h$, and
\begin{equation}\label{eqAuxIntegratedDeltaLimit}
 \delta^2\Bigl(\int_{Z\times Y}f(z,y)\,\mu(dz,dy)\Bigr)=\int_{Z\times Y}\delta^2f(z,y)\,\mu(dz,dy).
\end{equation}
\end{enumerate}
\end{prop}
\begin{proof}
(1) We choose radii $1<R_2<R_1<R$.
For $1<b<a$, we put
\[
 \kappa(a,b)\coloneq p^{-s}\,b\,\sup_{n\geq0}(b/a)^n\,|n+1|_p^{-1}<\infty .
\]
As in the proof of Lemma~\ref{lemAffineBernoulliMoments}(ii), the primitive in $x$ which vanishes at $x=c$ maps $\mathscr A_R(X\times J,V)$ to $\mathscr A_{R_1}(X\times J,V)$ with norm at most $\kappa(R,R_1)$, and the primitive in $b$ which vanishes at $b=d$ maps this space to $\mathscr A_{R_2}(X\times J,V)$ with norm at most $\kappa(R_1,R_2)$.
We apply these two operations to the coefficients of the family $\phi$.
We obtain an analytic family $\Psi$ such that
\[
 \partial_x\partial_b\Psi_\tau=\phi_\tau,\qquad\|\Psi\|_{h,R_2}\leq\kappa(R,R_1)\,\kappa(R_1,R_2)\,\|\phi\|_{h,R}.
\]
We define the two difference operators
\[
\begin{aligned}
  &\Delta_{z,\sigma}F(x,b)\coloneq F(e^{v_\sigma}x+u_\sigma z,b)-F(x,b),\\
  &\Delta_{y,\tau}F(x,b)\coloneq F(x,e^{v_\tau}b+u_\tau y)-F(x,b).
\end{aligned}
\]
By the proof of Lemma~\ref{lemAffineBernoulliMoments}(iii), they have norm at most one on the space of radius $R_2$, when the group variables are included as analytic variables.
We apply Lemma~\ref{lemAffineBernoulliMoments}(ii) in the variable $x$ and then in the variable $b$, which gives
\[
 f(\sigma,\tau)=t\,e^{v_\tau}\,(H_X\otimes H_J)\bigl(\Delta_{z,\sigma}\Delta_{y,\tau}\Psi_\tau\bigr).
\]
By Lemma~\ref{lemAuxVolkenbornLimit}, the function $f$ is therefore analytic on $P_h\times P_h$, and
\[
 \|f\|_{\mathrm{an}}\leq p^{2s+2}\,\kappa(R,R_1)\,\kappa(R_1,R_2)\,\|\phi\|_{h,R}.
\]
The two measures $\nu_{z,\sigma}$ and $\nu_{y,\tau}$ vanish at the identity.
Therefore, the terms of degree two of $f$ are the products of a first derivative of each of the two measures, with the family and the factor $e^{v_\tau}$ taken at $\tau=1$.
By \eqref{eqAuxExactMomentDerivatives}, the part of degree two of $f$ is
\[
 t\,(H_X\otimes H_J)\Bigl((u_\sigma z+v_\sigma x)(u_\tau y+v_\tau b)\,\phi_1(x,b)\Bigr),
\]
which gives \eqref{eqAuxDeltaLimit}.

(2) By (1), the norms $\|f_i\|_{\mathrm{an}}$ tend to zero, so that the series converges in the Banach space of the analytic functions on $P_h\times P_h$.
The extraction of a coefficient is continuous on this space, because $\|\delta^2F\|\leq p^{2h}\|F\|_{\mathrm{an}}$.

(3) Let $E\coloneq C(Z\times Y,V)$ be the Banach space of the continuous functions with the supremum norm.
Since $Z\times Y$ is compact and $\phi$ is continuous, the coefficients of the families $\phi(z,y)$ tend to zero uniformly.
Therefore, $\phi$ is an analytic family with coefficients in $E$.
The substitutions of the proof of (1) act pointwise on this family, with $z$ and $y$ replaced by the coordinate functions on $Z\times Y$, and the multiplication by these functions has norm at most one.
Therefore the proof of (1) applies with $E$ in place of $V$.
It shows that $(z,y)\mapsto f(z,y)$ is an analytic function with values in $tE$, whose image under $\delta^2$ is the function $(z,y)\mapsto\delta^2f(z,y)$.
The integration against $\mu$ is a linear map from $E$ to $V$ of norm at most $\|\mu\|$.
We deduce that it commutes with the extraction of the coefficients, which proves \eqref{eqAuxIntegratedDeltaLimit}.
\end{proof}
\begin{rema}\label{rmqAuxRiemannSums}
For $r\geq s$, let
\[
 f_r(\sigma,\tau)\coloneq t\,e^{v_\tau}\sum_{x,b}\phi_\tau(x,b)\,\nu_{z,\sigma}(x+p^r\Zp)\,\nu_{y,\tau}(b+p^r\Zp)
\]
be the finite sum of level $r$ which approximates the integral \eqref{eqAuxTwoMomentCochains}, where $x$ and $b$ run through the representatives in $[0,p^r)$ of $X$ and $J$ modulo $p^r$.
The norms of the two measures are at most one, and the values of $\phi_\tau$ on a coset modulo $p^r$ differ by at most $p^{s-r}\|\phi\|_{h,R}$.
Therefore, $\|f_r(\sigma,\tau)-f(\sigma,\tau)\|\leq p^{s-r}\|\phi\|_{h,R}$ for all $\sigma,\tau\in P_h$.
The function $f_r$ is analytic on $P_{\max(h,r)}\times P_{\max(h,r)}$ only: for $\sigma\in P_r$, the representative $x'$ of \eqref{eqAuxCosetMass} is $x$, and the coset masses are analytic functions of $\sigma$.
The differentiation of \eqref{eqAuxCosetMass} gives
\begin{equation}\label{eqAuxFiniteMomentDerivatives}
\begin{aligned}
 \frac{\partial}{\partial u_g}\Big|_{g=1}\sum_x\phi(x)\,\nu_{z,g}(x+p^r\Zp)&=z\,H_{X,r}(\phi),\\
 \frac{\partial}{\partial v_g}\Big|_{g=1}\sum_x\phi(x)\,\nu_{z,g}(x+p^r\Zp)&=H_{X,r}(x\phi)-\frac{p^r}2\,H_{X,r}(\phi),
\end{aligned}
\end{equation}
and therefore
\begin{equation}\label{eqAuxFiniteMixedCoefficient}
 \delta^2f_r=t\,(H_{X,r}\otimes H_{J,r})\Bigl(\bigl(zb-yx+\tfrac{p^r}2(y-z)\bigr)\,\phi_1(x,b)\Bigr).
\end{equation}
By Lemma~\ref{lemAuxVolkenbornLimit} and \eqref{eqAuxDeltaLimit}, we obtain $\delta^2f=\lim_r\delta^2f_r$.
Therefore, the operator $\delta^2$ commutes with the limit of the finite sums, although the domains on which these sums are analytic shrink when $r$ grows.
This is the interchange which the calculation of~\cite[\S2.4.5]{colmez2004conjecture} uses.
\end{rema}

\printbibliography[heading=bibintoc,title={References}]
\end{document}